\documentclass[11pt,a4paper]{article}
\usepackage[T1]{fontenc}
\usepackage{lmodern,amsmath,amssymb,amsthm,mathtools,microtype,booktabs}
\usepackage[margin=25mm]{geometry}
\usepackage{xcolor}
\usepackage[colorlinks=true,linkcolor=teal,citecolor=teal,urlcolor=teal,pdftitle={The Erdos matching conjecture under joint growth}]{hyperref}
\usepackage{dsfont}
\usepackage{enumitem}
\usepackage{tikz,float,needspace}

\newcommand{\E}{\mathbb E}
\newcommand{\Var}{\operatorname{Var}}

\newcommand{\F}{\mathcal F}
\newcommand{\nc}{n_{\rm c}}
\newcommand{\G}{\mathcal G}
\newcommand{\HH}{\mathcal H}
\newcommand{\R}{\mathcal R}
\newcommand{\ind}{\mathbf 1}

\newcommand{\Pp}{\mathbb P}
\newcommand{\m}{\mathcal}
\newcommand{\ff}{\mathcal{F}}
\newcommand{\I}{\mathbb{I}}
\newcommand{\Law}{\mathcal L}
\newcommand{\tv}{d_{\mathrm{TV}}}
\newcommand{\Bin}{\operatorname{Bin}}
\newcommand{\abs}[1]{\lvert#1\rvert}
\newcommand{\bigabs}[1]{\bigl\lvert#1\bigr\rvert}
\newcommand{\sym}{\mathbin{\triangle}}

\newcommand{\head}[1]{\par\smallskip\noindent\textbf{#1.}\enspace}

\newcommand{\var}{{\operatorname{Var}}}
\newcommand{\cov}{{\operatorname{Cov}}}
\newcommand{\p}{{\operatorname{P}}}

\newcommand{\PP}{\mathbb{P}}
\newcommand{\EE}{\mathbb{E}}
\newcommand{\RR}{\mathbb{R}}
\newcommand{\bbC}{\mathbb{C}}
\newcommand{\indicator}{\mathds{1}}
\newcommand{\cL}{\mathcal{L}}
\newcommand{\cX}{\mathcal{X}}
\newcommand{\bV}{\mathbf{V}}
\newcommand{\starLimit}{T_{\operatorname{st}}}

\renewcommand{\ge}{\geqslant}
\renewcommand{\le}{\leqslant}
\newtheorem{theorem}{Theorem}
\newtheorem{conj}{Conjecture}
\newtheorem{definition}{Definition}
\newtheorem{proposition}[theorem]{Proposition}
\newtheorem{lemma}[theorem]{Lemma}
\newtheorem{corollary}[theorem]{Corollary}
\newtheorem{claim}[theorem]{Claim}
\title{The Erd\H{o}s matching conjecture for large $n$}
\author{
  Elizaveta Iarovikova \quad
  Mikhail Koshelev \quad
  Andrey Kupavskii \quad
  Fedor Noskov \\[0.6em]
  Yakov Shubin \quad
  Georgy Sokolov \quad
  Nikolai Terekhov \quad
  Anyuan Tian
}
\begin{document}
\maketitle
\date{}

\begin{abstract}
The Erd\H os Matching Conjecture states that any family $\mathcal F\subset {[n]\choose k}$ with no $s$ pairwise disjoint sets has size at most $\max\{{sk-1\choose k},{n\choose k}-{n-s+1\choose k}\}$. In this paper, we prove it for $n\ge n_0$ and all values of $s,k.$ 
\end{abstract}

\section{Introduction}\label{sec:intro}

For a positive integer \(n\), put \([n]=\{1,\ldots,n\}\), and write \(\binom Xk\) for the family of \(k\)-subsets of a set \(X\). A {\it matching} is a collection of pairwise disjoint sets. The \emph{matching number} \(\nu(\F)\) of a family \(\F\) is the largest matching contained in  \(\F\). The famous Erd\H{o}s--Ko--Rado theorem~\cite{ekr} states that for \(n\ge 2k\) any family \(\F\subset\binom{[n]}k\) with $\nu(\F) <2$ has size at most \(\binom{n-1}{k-1}\). The bound is attained by taking all \(k\)-sets containing a fixed element.

In 1965 Erd\H{o}s~\cite{erdos} posed the following influential conjecture, which aimed to generalize the EKR theorem. 
\begin{conj}[The Erd\H os Matching Conjecture (EMC)]
Let $n,s,k\ge 2$ be integers. Suppose that $n\ge sk$ and $\mathcal F\subset {[n]\choose k}$ satisfy $\nu(\mathcal F)<s$. Then 
$$|\mathcal F|\le \max\Big\{\binom nk-\binom{n-s+1}k, \binom{sk-1}k\Big\}.$$
\end{conj}
The inequality $n\ge sk$ is needed to exclude the trivial case when the whole of ${[n]\choose k}$ has no matching of size $s$. (Actually, the conjecture holds vacuously in the regime $n\le sk-1$.) 

There is a natural family of examples of families in ${[n]\choose k}$ with no matching of size $s$. For any $i=1,\ldots, k$, define
$$\mathcal A_i:=\big\{A\in\tbinom{[n]}k:|A\cap[is-1]|\ge i\big\}.$$
The two expressions in the EMC correspond to the sizes of $\mathcal A_1$ and $\mathcal A_k$, respectively. We call these families (as well as  their images under relabeling) a \emph{star} and a \emph{clique}, respectively, and denote $\m S:=\mathcal A_1$ and $\m C:=\mathcal A_k.$ For shorthand, we also denote $\alpha(n):= |\m S|$ and $\omega = |\mathcal C|.$ We remark that $\omega$ is independent of $n.$

The study of the EMC has a long and rich history. The graph case, $k=2$, was settled by Erd\H{o}s and Gallai~\cite{eg}. It took another 50 years for the \(k=3\) case to be settled: Frankl, R\"odl and Ruci\'nski~\cite{frr} proved it for \(n\ge4s\), then \L uczak and Mieczkowska~\cite{lm} for sufficiently large \(n\) and, finally, Frankl~\cite{f3} settled it for all $n,s$. (see also~\cite{frrshort}).

For general $k$, the most studied regime was when $n$ is large compared to $s,k$ and, consequently, when the star is the larger family. Let us list the series of consecutive improvements that gave \(|\F|\le \alpha(n)\) for $n\ge n_0(s,k)$ with better and better $n_0$. Erd\H{o}s~\cite{erdos}, the original EMC paper:  \(n>c_k s\); Bollob\'as, Daykin and Erd\H{o}s~\cite{bde}: \(n>2k^3(s-1)\); Frankl and F\"uredi: \(n>100ks^2\) (unpublished, see~\cite{fshift}); Huang, Loh and Sudakov~\cite{hls}: \(n>3k^2s\); Frankl, \L uczak and Mieczkowska~\cite{flm}: \(n>2k^2(s-1)/\log k\);  Frankl~\cite{flin}: \(n\ge(2k-1)(s-1)+k\); Frankl and Kupavskii~\cite{fk}: \(n\ge(5k-2)(s-1)/3\), $s\ge s_0$. 
For general $s,k$, the last two bounds are the best known up to date. 

The regime when $\m C$ is extremal (and the forbidden matching is almost perfect) was studied much less. For \(n=sk\), averaging over all partitions of \([sk]\) into \(s\) sets of size \(k\) gives \(|\F|\le\frac{s-1}{s}\binom{sk}k=\omega\). This was implicit in an old paper of Kleitman~\cite{kleitman}). Much more recently, Frankl~\cite{fnear} proved that \(|\F|\le \omega\) for \(sk\le n<s(k+k^{-2k-1}/2)\). Kolupaev and Kupavskii~\cite{kk} extended his approach and got the same conclusion for 
 $n<s\bigl(k+\tfrac{1}{100k}\bigr)$, $s\ge 200 k^3$.
Let us also mention that Martin and Patk\'os~\cite{mp} showed that already for \(n=sk+1\) the maximum density of a family with no $s$-matching is bounded away from \((s-1)/s\) (which is the trivial upper bound by averaging). 

In 2026 we saw great progress on the EMC. Frankl, Lu, Ma and Wu~\cite{flmw} proved the EMC for \(k=4\) and sufficiently large \(n\ge5(s-1)\). Then Hou, Hu and Liu~\cite{hhl} settled the  \(k=4\) case for \(s\ge 6005\). In both cases, the proof was combinatorial and heavily used  the $k=3$ case. 

The results that followed all relied on a connection to a certain question in probability, that was found by Alon, Frankl, Huang, R\"odl, Ruci\'nski and Sudakov~\cite{afhrrs} and then tightened by \L uczak, Mieczkowska and \v{S}ileikis~\cite{lms}. Let $X_1,\ldots, X_k\sim X$ be i.i.d. nonnegative random variables of mean $x\le 1/k$. Put 
$$\rho_k:=\max_{X}\Pr(X_1+\cdots+X_k\ge1).$$
\L uczak, Mieczkowska and \v{S}ileikis~\cite{lms} formulated the following conjecture.
\begin{conj}[LMS conjecture, \cite{lms}] \label{lms} For any positive integer $k$ and $x\le 1/k$ we have \[
\rho_k\le\max\{1-(1-x)^k,(kx)^k\}.
\]
\end{conj}
Then, they showed that it is equivalent to the following statement, which we call the {\it asymptotic fractional EMC}\footnote{Alon et al.~\cite{afhrrs} showed that a stronger version of the LMS conjecture, called Samuels conjecture, implies the asymptotic fractional EMC. After formulating Conjecture~2, the authors of~\cite{lms} note that the same reduction works for these two conjectures, and then prove the other implication as well.}:
\begin{conj}[Asymptotic fractional EMC] For any fixed $k$ and $s\ge s_0(k)$ family $\m F\subset {[n]\choose k}$ with $\nu^*(\m F)<s$ satisfies $$|\m F|\le (1+o(1))\max\{\alpha(n),\omega\}.$$
\end{conj} Here  $\nu^*(\m F)$ is the {\it fractional matching number} of $\m F$: it is the maximum value of $\sum_{e\in \m F} w(e)$ with $0\le w(e)\le 1$ and $\sum_{e: v\in e}w(e)\le 1$ for every $v\in [n].$

In fact, related questions in probability theory have been studied in 1940s-60s by Hoeffding and Shrikhande~\cite{hs} and  Birnbaum, Raymond and Zuckerman~\cite{brz} and Samuels~\cite{samuels}. Samuels proposed a conjecture, akin to the LMS conjecture, on the maximum of $\Pr(X_1+\cdots+X_k\ge1)$ for sums of $k$ independent nonnegative random variables with prescribed, possibly different, expectations (and distributions). He also settled it in some cases, and it is the connection with Samuels' question that Alon et al. established and used to settle Conjecture~3 in some cases. 

Maybe somewhat unexpectedly at first, the question of Samuels is actually easier to handle than the EMC, because in this case an easy variational reduction allows to assume that each random variable has only two values. The extra constraint of having the same distribution does not survive such a reduction. Later in 2026, there was great progress on the Samuels question. Fu et al.~\cite{fu} resolved his question for equal expectations at most \(x\le1/(k+1)\) (Samuels himself got the same result for $k\le 4$). In this regime, the answers to Samuels question coincide with the RHS in the LMS conjecture, so the LMS conjecture was settled as well. Ling~\cite{ling} subsequently settled the full Samuels' conjecture~\cite{samuels} for independent summands with prescribed means. It implied the LMS conjecture for an even larger range, but not fully, since allowing different distributions actually gives a different, larger maximum than the RHS in the LMS conjecture when $kx$ is close to $1.$ In particular, even the star regime was not fully covered. 

Cao, Liu and Zhang~\cite{clz} combined the results of \cite{fu} and then~\cite{ling} with a certain stability result for those probabilistic questions to absorb the errors that appear in the reduction and actually get the EMC (rather that asymptotic fractional EMC) for large $s$ and constant $k$ in the range when Samuels question and the LMS conjecture have the same answer. Specifically, they showed the star is extremal for fixed \(k\ge 5\), sufficiently large \(s\) and \(n\ge(k+0.6)(s-1)\).

This culminated in the result of Chi, Sun and Wang~\cite{csw}, who proved the LMS conjecture for all  $k$, and, via a similar reduction, got the proof of the EMC for any constant $k$ and $s\ge s_0(k)$.

In this paper, we prove the following result.

\begin{theorem}\label{emc}
There is an absolute $n_0,$ such that the following holds for $n\ge n_0$ and any positive integers $s,k$. If $\m F\subset {[n]\choose k}$ satisfies $\nu(\m F)<s$, then 
$$|\mathcal F|\le \max\Big\{\binom nk-\binom{n-s+1}k, \binom{sk-1}k\Big\}.$$
Unless $s=2$ and $n=2k$, the only families attaining
the maximum are the cliques and the stars.
\end{theorem}

First, in view of the result of Chi, Sun and Wang~\cite{csw}, we may restrict our attention to the case when $k\ge k_0$. In the main part of the paper, we give a proof of Theorem~\ref{emc} for $k\ge k_0,$ $s\ge s_0$. One interesting aspect of the proof is that its heart is again probabilistic. This time, we study the limiting behavior of sums of i.i.d. random variables, which naturally leads us to Lévy processes. As in the constant $k$ case, getting to the continuous world allows for certain transformations/tools that are not available in the discrete world. To get there, we however need quite a bit of effort.

We put the proof for all $s\ge 3$ in the appendix since it is much more technical. We plan to update/simplify the exposition in the next version.  

\textbf{AI statement. } The proofs for large $s,k$ (as well as some small $s$ cases) were obtained by ChatGPT in multiple iterations (and after feeding it all the ideas that we had on the question).  We then extensively rewrote and simplified the proofs. Once ChatGPT Astra 6.3 arrived, we managed to complete the small $s$ case and decided to put out the text that we have worked on, together with the small $s$ cases as an appendix. The authors take full responsibility for the correctness of the claims made in the paper.\\

\textbf{Structure of the paper. } In the next two sections, we give preliminaries and derive the main theorem for $s\ge s_0, k\ge k_0$ modulo several statements, as well as give their proof ideas. These statements are then proved throughout Sections~4--6 and Appendices A-D. 

Appendix E is dedicated to the proof of the EMC for small $s$.

\section{Preliminaries}

Write \(\mu_{n,k}\) for the uniform measure on \(\binom{[n]}k\). Every assertion involving \(o(1)\) below is
under the hypotheses that both \(s\) and
\(k\) tending to infinity.

\paragraph{The transition point between the two examples.}
The clique size is independent of \(n\), while \(\alpha(n)\) increases strictly with \(n\) for \(s,k\ge2\). At \(n=sk\), a uniform \(k\)-set meets \([s-1]\) with probability at most \(k(s-1)/n=(s-1)/s\), the density of the clique there. Let
\[
 \nc=\max\{n\ge sk:\alpha(n)\le \omega\},\quad \rho=1-e^{-1},\quad \beta=-\log\rho .
\]
The maximum exists since \(\alpha(n)\) tends to infinity. We note that $\beta=0.458...$

\begin{lemma}\label{lem:crossing}
The two integers \(\nc\) and \(\nc+1\) both satisfy
\begin{equation}\label{eq:crossing}
 n=sk+(\beta+o(1))s
 \qquad\text{as }\min\{s,k\}\longrightarrow\infty .
\end{equation}
and
\begin{equation*}
    \mu_{n,k}(\mathcal S)=\rho+o(1),
    \qquad
    \mu_{n,k}(\mathcal C)=\rho+o(1).
\end{equation*}

\end{lemma}
\begin{proof}
If \(n=sk+\lfloor bs\rfloor\) for fixed \(b>0\), a uniform \(k\)-set avoids a given block of \(m\) points with probability
\[
 \prod_{i=0}^{k-1}\left(1-\frac{m}{n-i}\right).
\]
For \(m=(a+o(1))s\) with fixed \(a>0\), this tends to \(e^{-a}\), since \(m/(n-i)=(a+o(1))/k\) uniformly in \(i\). Taking \(m=s-1\) and \(m=n-sk+1\) gives
$$\mu_{n,k}(\mathcal{S}) \rightarrow 1 - e^{-1}$$
and
$$\mu_{n,k}(\mathcal{C}) \rightarrow e^{-b}.$$
These limits are equal for $n = sk + \mathcal{\beta}s$. This implies % Compare them at \(b=\beta-\varepsilon\) and \(b=\beta+\varepsilon\), with \(0<\varepsilon<\beta\), to obtain~
\eqref{eq:crossing}. Consequently, for $n\in \{n_c,n_c+1\}$ both examples have density tending to \(\rho\).
\end{proof}

\paragraph{Shifting and its properties.}
Recall the definition of  \textit{shifting}. Given a  pair of indices $i<j\in [n]$ and a set $A \in 2^{[n]}$  define the $(i\leftarrow j)$-shift $S_{i\leftarrow j}(A)$ of $A$ as follows.
\[S_{i\leftarrow j}(A) := \begin{cases}A \ \ \ \ \ \ \ \ \ \ \ \ \ \ \ \ \ \ \ \ \text{if } i\in A\ \ \text{or }\ \ \ j\notin A;\\(A-\{j\})\cup \{i\}\ \ \text{if } i\notin A\ \ \text{and }\ j\in A.
\end{cases}\]
We say that a set $A$ {\it can be shifted to} $B$ if there is a sequence of $(i\leftarrow j)$-shifts with $i<j$ that transforms $A$ into $B$. For a family $\mathcal F\subset 2^{[n]}$, define the  $(i \leftarrow j)$-shift $S_{i\leftarrow j}(\mathcal F)$ as follows.
\[S_{i\leftarrow j}(\mathcal F) := \{S_{i,j}(A): A\in \mathcal F\}\cup \{A: A,S_{i\leftarrow j}(A)\in \mathcal F\}.\]
We call a family $\ff$ \textit{shifted}, if $S_{i\leftarrow  j}(\ff) = \ff$ for all $1\le i<j\le n$. It is well-known (see, for example, \cite{lm}) that the $(i \leftarrow j)$-shifts preserve size and cannot increase the matching number. Therefore, we may assume that $\mathcal{F}$ is shifted at least if we want only to prove the Erd\H{o}s Matching Conjecture without characterization of extremal families. The following lemma implies that we may also only work with shifted families  even if we are interested in the characterization of extremal families.

\begin{lemma}\label{reverseshifts}
Let \(s\ge3\), \(k\ge2\), \(n\ge sk\), and \(\nu(\F)<s\).
If shift of \(\F\) is a clique or a star,
then \(\F\) is, respectively, a clique or a star.
\end{lemma}

\begin{proof}
Write \(a<b\) for the vertices of the elementary shift.
Suppose the shifted family is the clique ${U \choose k}$.
The only case allowing a change is \(a\in U,\ b\notin U\). For
each \((k-1)\)-set \(B\subset U\setminus\{a\}\), exactly one of
\(B\cup\{a\},B\cup\{b\}\) belonged to the original family. Colour
\(B\) by this choice. If two disjoint sets of different colors
existed, their two chosen extensions, together with a partition of
the remaining \((s-2)k\) points of \(U\setminus\{a\}\) into \(k\)-sets,
would form a matching of size \(s\). The disjointness graph on
these \((k-1)\)-sets is connected. Indeed, sets differing in one point
have a common disjoint \((k-1)\)-set, since \(|U|-1=sk-2\ge2k-1\)
for \(s\ge3\). Hence all colors agree, giving a clique before
the shift as well.

For a star with center \(U\), the case to check is again \(a\in U\),
\(b\notin U\). Colour all \((k-1)\)-sets in
\([n]\setminus(U\cup\{b\})\) by the same choice. Two disjoint
sets of different colors have disjoint extensions through \(a,b\).
Use each of the \(s-2\) other center points in its own set and
complete these sets disjointly. There are enough unused points
because \(n\ge sk\). All these additional sets were present before
the shift, as their membership is unaffected by the exchange.
The disjointness graph is again connected, since its underlying set has
\(n-s\ge s(k-1)\ge2k-1\) points for \(s\ge3,\ k\ge2\).
Thus the original family is a star.
\end{proof}

Lemma \ref{reverseshifts} implies, that we may assume that $\mathcal{F}$ shifted in the proof of Theorem \ref{emc}. Indeed, for arbitrary family $\mathcal{F}$ with $\nu(\mathcal{F}) < s$ we apply shifts, until it is shifted. Then we use Theorem \ref{emc} for shifted family to get that $\mathcal{F}$ is either a clique or a star. Finally, we reverse shifts one by one and return to initial family. Lemma \ref{reverseshifts} implies that in each step the family remains either a clique or a star.

\begin{lemma} \label{l.requction_to_critical_n}
For any given $s,k$, the EMC for both $n = n_c$ and $n=n_c+1$ (with the characterization of extremal families) implies the EMC for all $n\ge sk$ (again, with the characterization). 
\end{lemma}
\begin{proof}
    Take the largest $\m F\subset {[n]\choose k}$ with $\nu(\m F)<s$. In view of the discussion after Lemma \ref{reverseshifts}, we may replace the family $\m F$ is shifted. If $n\le n_c$, then we may add points to the ground set so that the new ground set has size $n'=n_c$. The EMC for $n_c$ and the characterization of extremal examples implies that $\m F$ must be isomorphic to a clique. 

    Assume next that $n\ge n_c+1.$
    
For each $M\in [n_c+1,n]$, define a family of missing sets \(\mathcal H_M=\binom{[M]}k\setminus\F\).
If \(M<n\) and \(B\) is a \((k-1)\)-subset of a member
of \(\mathcal H_M\), then by shiftedness \(B\cup\{M+1\}\) is also missing from $\m F$. Thus, 
$$|\m H_{M+1}|\ge |\m H_M|+|\partial \m H_M|.$$
 By the Kruskal--Katona theorem~\cite{kruskal,katona},
\[
 |\mathcal H_M|\ge\binom{M-s+1}{k}
 \quad\Longrightarrow\quad
 |\mathcal H_{M+1}|\ge |\mathcal H_M|+\binom{M-s+1}{k-1}
                  \ge\binom{M-s+2}{k},
\]
moreover, strict inequality in the first inequality implies strict inequality in the second.
Using this implication inductively starting with the bound at \(\nc+1\) gives \(|\F|\le \alpha(n)\).
If the equality holds, the restriction of $\m F$ to \([\nc+1]\) must have
size $\alpha(n_c+1)$, and thus by shiftedness this restriction must be the star with center $[s-1]$. If $\m F$ contains a member disjoint from \([s-1]\), then by shiftedness it also contains \(\{s,\ldots,s+k-1\}\subset[\nc+1]\). This, in turn, contradicts the characterization of extremal examples for $n_c+1$. 
Thus all members of $\m F$ meet \([s-1]\). Using Lemma~\ref{reverseshifts}, we get that the family that we started with must also be a star.
\end{proof}

\section{Proof of the main theorem for $k\ge k_0,$ $s\ge s_0$}\label{sec:exactness}
Take the largest $\m F\subset {[n]\choose k}$ with $\nu(\m F)<s$. In view of the results from the previous section, we may assume that $n\in \{n_c,n_c+1\}$ and that $\m F$ is shifted. Lemma~\ref{lem:crossing}
implies that $\mu_{n,k}(\m F)\ge \rho-o(1)$ and, putting $n=sk+t$, we have  \(t/s\to\beta\) as $n$ grows.

The crucial step is to show that for such a family we have
\begin{equation}\label{eqcors} \mu_{n,k}(\F\triangle\mathcal S)=o(1)
 \quad\text{or}\quad
 \mu_{n,k}(\F\triangle\mathcal C)=o(1).\end{equation}
We prove that $\m F$ satisfies \eqref{eqcors} in Theorem~\ref{thm:transition-proximity} in Section~\ref{family}. This result encompasses most of the proof and has multiple ingredients, and in particular the L\'evy random processes part. Let us list the main steps.
\begin{itemize} 
\item In Section~\ref{sec:reduction}, we give a reduction from matchings to fractional matching similar to the one in previous works, but much more efficient in several ways: first, it works for a much wider range of parameters (for any $s,k$ such that $2\le k\le s^L$ with an absolute $L$) and, second, we pass from a family $\m F$ with $\nu(\m F)<s$ to its subfamily $\m G$ with $\nu^*(\m G)<s$ and $\mu_{n,k}(\m F\setminus G)=o(1)$. Here, it is important, that the matching numbers do not change, unlike in the previous reductions. Finally, we directly relate the sampling without replacement that arise from the fractional cover of our family, and sampling with replacement. (This is important, because sampling from the cover weights with replacement would give a significantly different sum distribution, unlike in the fixed $k$, large $s$ case.)

\item  Under the same assumption $k\le s^L$, in
Section~\ref{critical} we move from fractional matchings
to the probabilistic heart of the proof, L\'evy processes.
Roughly speaking, we proceed as follows: first we do the
standard translation from fractional matchings to fractional
covers and then to sums of random variables.
Our main probabilistic result is an asymptotic stability version
of the LMS inequality at the transition between its two
extremal examples (Lemma~\ref{prop:thirteen}),
whose proof is given in Appendix~\ref{app:levy-processes}.

L\'evy processes arise when we analyze the limiting behaviour of the (suitably scaled) sums $X_1+\ldots+X_k-1$. Any distributional limit of such sums as $k$  tends to infinity is infinitely divisible and can therefore be realized as the law of a L\'evy process at time one.
L\'evy processes have a very clean structural characterization
given by the L\'evy--Khintchine formula, which allows us
to perturb infinitely divisible distributions by adding
or removing jumps and modifying their intensities.
Such perturbations yield strong structural restrictions
on the extremal distributions. 

The characterisation of the L\'evy processes allows us to extract Lemma~\ref{lem:hit-avoid-interval}, which essentially gives proximity of our family $\m G$ from the previous point to either clique or star.

\item The previous two points have an unfortunate assumption $k\le s^L$. This is dealt with in Theorem~\ref{thm:transfer}. There, we start with a shifted family $\m F$ of arbitrary uniformity $k$ and extract a shifted `junta' $\m G$ of uniformity $k' \le s^L$ such that $|\m G\Delta \m E|$ approximates well $|\m F \Delta \m E|$ for any family $\m E$ on the first or last $Poly(s)$ coordinates. This allows us to transfer the structural result from $k\le s^L$ obtained in the previous step to larger $k$. In itself, this step may be seen as a more efficient variant of the shifted juntas approximation from the paper of Frankl and Kupavskii (see \cite{FrKup2020}).
\end{itemize}

Next, depending on which of the conditions on $\m F$ in \eqref{eqcors} holds, we apply one of the following two stability theorems below.
%Recall that $\beta = 0.458... <0.5,$ and also note that the condition on the difference in the theorems below is weaker than the condition on the symmetric difference. (We also use that ${sk-1\choose k}=\Omega({n\choose k})$ in the corresponding regime).  Thus, one of the theorems is indeed  applicable for sufficiently large $n.$ 

\begin{theorem}\label{thm:clique-repair}
There are constants $\delta>0$ and $s_0$ with the following property. Let $k\ge2$, $s\ge s_0$ and $sk\le n\le sk+s/2$. Suppose that $\F\subseteq\binom{[n]}k$ satisfies $\nu(\F)<s$.
If some $(sk-1)$-set contains at least $(1-\delta)\binom{sk-1}k$ members of $\F$, then
\[
 |\F|\le\binom{sk-1}k,
\]
with equality only if $\F$ is a clique.
\end{theorem}
The proof of this result is given in Appendix~\ref{app:almost-clique}. 

\begin{theorem}\label{thm:star-stability}
There is a constant $\delta>0$ such that the following holds for all
sufficiently large $s$ and $k$.
Suppose that $sk+s/4\le n\le sk+s/2$ and
$\F\subseteq\binom{[n]}k$ is shifted with $\nu(\F)<s$.
If $|\mathcal S\setminus\F|\le\delta\binom nk$, then
\[
 |\F|\le\binom nk-\binom{n-s+1}k,
\]
with equality only if $\F$ is a star.
\end{theorem}
The proof of this result is given in Appendix~\ref{app:almost-star}.

%Since $\beta\in(1/4,1/2)$ and $t/s\to\beta$, we have $sk+s/4\le n\le sk+s/2$ for sufficiently large $s$ and $k$. Moreover, since $\mu_{n,k}(\mathcal C)=\rho+o(1)$, the condition $\mu_{n,k}(\mathcal C\setminus\F)=o(1)$ implies $|\mathcal C\setminus\F|=o(|\mathcal C|)$.

Thus, by~\eqref{eqcors}, we can apply either
Theorem~\ref{thm:clique-repair} or Theorem~\ref{thm:star-stability}.
In either case, $|\F|\le\max\{|\mathcal C|,|\mathcal S|\}$,
with equality only if $\F$ is a clique or a star. This completes the proof.

\section{From matchings to fractional matchings}\label{sec:reduction}

Throughout this section, $L>0$ is fixed, and all $o(1)$ terms tend to zero as
$s\to\infty$, uniformly in $k$, $n$ and the families and events under consideration.

The following lemma allows us to pass from the matching number to the fractional
matching number. A related reduction for fixed $k$ was used by Cao, Liu and Zhang
\cite[Lemma~3.2]{clz}. Here we allow $k$ to grow polynomially with $s$.
%у Cao, Liu and Zhang использовалась слабая лемма о регулярности, поэтому важно было, что k фиксированное. Там еще несколько таких же важных мест было (для них с вовращением и без было одно и тоже по сути). Но они вообще не использовали shifted

\begin{lemma}\label{lem:reduction}
Suppose that $2\le k\le s^L$, $n\ge sk$ and
$\F\subseteq\binom{[n]}k$ is shifted with $\nu(\F)<s$.
Then there exists a shifted subfamily $\G\subseteq\F$ such that
\[
 \nu^*(\G)<s\qquad\text{and}\qquad
 \mu_{n,k}(\F\setminus\G)=o(1).
\]
\end{lemma}

The proof consists of three steps.

\begin{enumerate}
\item We construct a subfamily $\HH\subseteq\F$ with
$\mu_{n,k}(\F\setminus\HH)=o(1)$. The family $\HH$ satisfies a stronger version
of the prefix inequality: for any $s$ members of $\HH$, counted with
repetitions, the total number of their elements in some initial
segment exceeds the size of that segment by a sufficiently large margin.

\item We define a family $\R$ of typical $k$-sets, whose intersections
with all initial segments are close to their expected sizes.
Using concentration inequalities, we show that $\R$ contains almost
all $k$-sets and that $\nu^*(\HH\cap\R)<s$.

\item We obtain $\G$ by adding to $\HH\cap\R$ all sets that can be
obtained from its members by shifting. We show that
$\nu^*(\G)<s$ still holds.
\end{enumerate}

\subsection{Proof of Lemma~\ref{lem:reduction}}\label{sec:construct}

For sets $A=\{a_1<\cdots<a_k\}$ and $B=\{b_1<\cdots<b_k\}$ in $\binom{[n]}k$, write $A\preceq B$ if $a_i\le b_i$ for every $i\in[k]$. Since $\F$ is shifted, $F_1\in\F$ and $F_2 \preceq F_1$ imply $F_2\in\F$.
We use the following standard property of shifted families
(see \cite{fshift}).

\begin{claim}\label{cl:prefix}
For any $F_1,\ldots,F_s\in\F$, with repetitions allowed, there exists
$t\in[n]$ such that
\[
 \sum_{j=1}^s |F_j\cap[t]|>t.
\]
\end{claim}

\begin{proof}
Suppose that $\sum_{j=1}^s |F_j\cap[t]|\le t$ for every $t\in[n]$.
List all $sk$ elements of the sets $F_1,\ldots,F_s$ in nondecreasing order, counting repetitions. The element in position $i$ is at least $i$. Replacing each element by its position in the list gives $s$
pairwise disjoint $k$-sets, each of which is at most the corresponding $F_j$ in the order $\preceq$. By shiftedness, all these sets belong to $\F$, contradicting $\nu(\F)<s$.
\end{proof}

Put $p=k/n$. Since $n\ge sk$, we have $p\le 1/s$, so throughout the proof we may assume that $p$ is sufficiently small. Also, note that $n=k/p\le s^L/p \le p^{-L-1}$. For $t\in [0,n]$, define
\begin{equation}\label{eq:buffer}
 B_t=p^{-4/5}\sqrt{1+p\min\{t,n-t\}}.
\end{equation}
Define the function $\tau:[n]\to[n]$ by $\tau(i)=\min\{n,\lceil i+B_i\rceil\}$. For every $i\in[n]$, we have
\[
 |B_i-B_{i-1}|
 =\frac{p^{1/5}|\min\{i,n-i\}-\min\{i-1,n-i+1\}|}
 {\sqrt{1+p\min\{i,n-i\}}+\sqrt{1+p\min\{i-1,n-i+1\}}}
 \le\frac{p^{1/5}}2.
\]
Hence the function $\tau$ is nondecreasing.

Let $\HH$ consist of all $F=\{f_1<\cdots<f_k\}\in\binom{[n]}k$
for which there exists $E=\{e_1<\cdots<e_k\}\in\F$ such that
$\tau(f_i)\le e_i$ for every $i\in[k]$.
Since $\tau(i)\ge i$ for every $i\in[n]$, we have $\HH\subseteq\F$.

\begin{claim}\label{cl:prefix-H}
For any $F_1,\ldots,F_s\in\HH$, with repetitions allowed, there exists
$r\in[n]$ such that
\[
 \sum_{j=1}^s|F_j\cap[r]|>r+B_r.
\]
\end{claim}

\begin{proof}
For each $i\in[s]$, fix a set $E_i\in\F$ corresponding to $F_i$ and satisfying the conditions in the definition of $\HH$. By Claim~\ref{cl:prefix}, there exists $t\in[n]$ such that
$\sum_{i=1}^s|E_i\cap[t]|>t$.

Put $r=\max\{i\in[n]:\tau(i)\le t\}$, which is well defined by the choice of the $E_i$. We have $r+B_r\le t$ and $|F_j\cap[r]|\ge|E_j\cap[t]|$
for every $j\in[s]$. Thus
\[
 \sum_{j=1}^s|F_j\cap[r]|
 \ge\sum_{j=1}^s|E_j\cap[t]|>t\ge r+B_r. \qedhere
\]
\end{proof}

Let $A$ be chosen uniformly at random from $\binom{[n]}k$, and let
$V=(V_1,\ldots,V_k)$ be the elements of $A$ in a uniformly random order. For integers $0\le a\le k$ and $t\in[n]$, put $N_{a,t}=|\{j\in[a]:V_j\le t\}|$. The following claim gives a concentration bound for $N_{a,t}$ simultaneously for all $a$ and $t$.

\begin{claim}\label{cl:typical}
With probability at least $1-1/n$, we have
\begin{equation}\label{eq:typicalll}
 \left|N_{a,t}-\frac{at}{n}\right|\le p^{3/5}B_t
 \qquad\text{for all }0\le a\le k,\ t\in[n].
\end{equation}
\end{claim}

\begin{proof}
For $1\le a\le k$, consider $N_{a,t}$ if $t\le n/2$, and $a-N_{a,t}$ otherwise. The resulting variable has a hypergeometric distribution with mean $\frac an\min\{t,n-t\}\le p\min\{t,n-t\}$.
By the Chernoff bound for the hypergeometric distribution
\cite[Theorem~2.10]{JLR}, we have
\[
 \begin{aligned}
 \Pr\left(\left|N_{a,t}-\frac{at}{n}\right|>p^{3/5}B_t\right)
 &\le 2\exp\left(\frac{-p^{6/5}B_t^2}
 {2(p\min\{t,n-t\}+ p^{3/5}B_t/3)}\right)\\
 &\le 2\exp(-p^{-1/5}/3).
 \end{aligned}
\]
Since $n\le p^{-(L+1)}$, for sufficiently small $p$ we have
$2\exp(-p^{-1/5}/3)\le 1/n^3$. A union bound over all pairs $(a,t)$ with $a\ge1$ proves the claim.
\end{proof}

Consider the family
\[
 \R=\left\{F\in\binom{[n]}k:
 \big||F\cap[t]|-pt\big|\le p^{3/5}B_t
 \text{ for every }t\in[n]\right\}.
\]
Taking $a=k$ in Claim~\ref{cl:typical}, we obtain
$\mu_{n,k}(\R)\ge1-1/n$.

We now define our subfamily
\[
 \G=\left\{G\in\binom{[n]}k:
 G\preceq F\text{ for some }F\in\HH\cap\R\right\}.
\]
By definition, $\G$ is shifted and
$\HH\cap\R\subseteq\G\subseteq\F$.

We show that $\nu^*(\G)<s$.
Suppose otherwise and take a fractional matching $w:\G\to[0,1]$ of size $s$.
For each $G\in\G$, fix a set $F(G)\in\HH\cap\R$ such that
$G\preceq F(G)$.

Choose from $\G$ independent random sets $A_1,\ldots,A_s$ with
$\Pr(A_i=G)=w(G)/s$ for $G\in\G$. Since $|F(G)\cap[t]|\le |G\cap[t]|$ for every $G\in\G$, we have
\[
 \begin{aligned}
 \E\sum_{i=1}^s|F(A_i)\cap[t]|
 &\le\sum_{G\in\G}w(G)|G\cap[t]|\\
 &=\sum_{i=1}^t\sum_{G\in\G:\,i\in G}w(G)\le t.
 \end{aligned}
\]
Since $F(A_i)\in\R$ for every $i\in[s]$, the independent random
variables $|F(A_j)\cap[t]|$ lie in an interval of length
$2p^{3/5}B_t$. By Hoeffding's inequality,
\[
 \begin{aligned}
 \Pr\left(\sum_{j=1}^s|F(A_j)\cap[t]|>t+B_t\right)
 &\le \Pr\left(\sum_{j=1}^s|F(A_j)\cap[t]|
       -\E\sum_{j=1}^s|F(A_j)\cap[t]|>B_t\right)\\
 &\le \exp\left(-\frac{2B_t^2}{s(2p^{3/5}B_t)^2}\right) =\exp\left(-\frac{1}{2sp^{6/5}}\right) < \frac1n
 \end{aligned}
\]
where we used $s\le 1/p$ and $n\le p^{-(L+1)}$.
By a union bound, with positive probability we have
\[
 \sum_{j=1}^s|F(A_j)\cap[t]|\le t+B_t
 \qquad\text{for every }t\in[n].
\]
Since $F(A_i)\in\HH$ for every $i\in[s]$, this contradicts Claim~\ref{cl:prefix-H}. Thus $\nu^*(\G)<s$.

It remains to show that $\mu_{n,k}(\F\setminus\G)=o(1)$.
Since $\HH\cap\R\subseteq\G$ and $\mu_{n,k}(\R)\ge1-1/n$,
it suffices to show that $\mu_{n,k}(\F\setminus\HH)=o(1)$.

Let $X=(X_1,\ldots,X_k)$, where $X_1,\ldots,X_k$ are independent and uniform on $[n]$. Thus, $V$ and $X$ correspond to uniform sampling from $[n]$ without and with replacement, respectively.

For $x\in[n]^k$, put $\tau(x)=(\tau(x_1),\ldots,\tau(x_k))$. A set $\mathcal D\subseteq[n]^k$ is \emph{decreasing} if $x\in \mathcal D$ and $y\in[n]^k$ with $y_i\le x_i$ for every $i\in[k]$ imply $y\in \mathcal D$.
A set is \emph{increasing} if its complement is decreasing. The following lemma shows that for monotone events, sampling with and without replacement yields asymptotically the same probabilities.

\begin{lemma}\label{lem:compare}
For every decreasing set $\mathcal D\subseteq[n]^k$, we have
\[
 \Pr(X\in\mathcal D)-o(1)\le\Pr(\tau(V)\in\mathcal D)
 \le\Pr(V\in\mathcal D)\le\Pr(X\in\mathcal D)+o(1).
\]
\end{lemma}

\begin{proof}
Fix a decreasing set $\mathcal D\subseteq[n]^k$.
We first estimate the conditional distribution of $V_{a+1}$
given $V_1,\ldots,V_a$.
By Claim~\ref{cl:typical}, with probability at least $1-1/n$,
the inequalities in~\eqref{eq:typicalll} hold simultaneously
for all $a$ and $t$.

Fix $0\le a<k$ and any elements $V_1,\ldots,V_a$
satisfying~\eqref{eq:typicalll} for every $t\in[n]$.
For each $i\in[n]$, we have
\[
 \Pr(V_{a+1}\le i\mid V_1,\ldots,V_a)
 =\frac{i-N_{a,i}}{n-a}
 =\frac{i}{n}-\frac{N_{a,i}-ai/n}{n-a}
 \ge\frac{i}{n}-\frac{p^{3/5}B_i}{n-a}
 \ge\frac{i-B_i}{n}
\]
for sufficiently small $p$.

We first show that for every integer $0\le t\le n$,
\begin{equation}\label{eq:conditional}
 \Pr(\tau(V_{a+1})\le t\mid V_1,\ldots,V_a)
 \ge\frac{t-4B_t}{n}.
\end{equation}
It suffices to consider $4B_t<t<n$.
Take $i=\lfloor t-2B_t\rfloor$.
Since $|B_j-B_{j-1}|\le p^{1/5}/2$ for every $j\in[n]$, we have
\[
 |B_i-B_t|\le\frac{p^{1/5}}2(t-i)
 \le\frac{p^{1/5}}2(2B_t+1).
\]
Thus $i+B_i\le t$ and $i-B_i\ge t-4B_t$ for sufficiently small $p$.
As $\tau$ is nondecreasing, we obtain
\[
 \Pr(\tau(V_{a+1})\le t\mid V_1,\ldots,V_a)
 \ge\Pr(V_{a+1}\le i\mid V_1,\ldots,V_a)
 \ge\frac{i-B_i}{n}\ge\frac{t-4B_t}{n}.
\]
This proves~\eqref{eq:conditional}.

For $i\in[n]$, put $\Delta_i=B_i-B_{i-1}$ and
$q_i=(1-4\Delta_i)/n$.
The $q_i$ are positive for sufficiently small $p$. Moreover,
\[
 \sum_{i=1}^n q_i
 =\frac1n\sum_{i=1}^n(1-4(B_i-B_{i-1}))
 =1-\frac4n(B_n-B_0)=1.
\]
We now introduce an auxiliary random vector $Y=(Y_1,\ldots,Y_k)$,
independent of $V$, with independent coordinates satisfying
$\Pr(Y_j=i)=q_i$ for every $i\in[n]$ and $j\in[k]$.
Since
\[
 \sum_{i=1}^t q_i=\frac{t-4B_t+4B_0}{n},
\]
by~\eqref{eq:conditional}, whenever $V_1,\ldots,V_a$ satisfy
\eqref{eq:typicalll} for this $a$ and every $t\in[n]$, we have
\begin{equation}\label{eq:conditional-Y}
 \Pr(\tau(V_{a+1})\le t\mid V_1,\ldots,V_a)
 \ge\Pr(Y_{a+1}\le t)-\frac{4B_0}{n}
 \qquad(t\in\{0,\ldots,n\}).
\end{equation}

For $0\le a\le k$, put
\[
 P_a=\Pr((\tau(V_1),\ldots,\tau(V_a),
 Y_{a+1},\ldots,Y_k)\in \mathcal D).
\]
For $0\le a<k$, we compare $P_a$ and $P_{a+1}$ by conditioning
on $V_1,\ldots,V_a$ and $Y_{a+2},\ldots,Y_k$.
Since $\mathcal D$ is decreasing, there exists $t\in\{0,\ldots,n\}$ such that
\[
 (\tau(V_1),\ldots,\tau(V_a),x,Y_{a+2},\ldots,Y_k)\in \mathcal D
 \quad\Longleftrightarrow\quad x\le t
\]
for every $x\in[n]$.
By~\eqref{eq:conditional-Y} and Claim~\ref{cl:typical}, we obtain
\[
 P_{a+1}\ge P_a-\frac{4B_0}{n}-\frac1n.
\]
Summing over $0\le a<k$, we have
\[
 \Pr(\tau(V)\in \mathcal D)
 \ge\Pr(Y\in \mathcal D)-4pB_0-p
 =\Pr(Y\in \mathcal D)-o(1),
\]
since $pB_0=p^{1/5}$.

We next compare the distributions of $X$ and $Y$. We have
\[
 \begin{aligned}
 \sum_{i=1}^n\Delta_i^2
 &=2p^{2/5}\sum_{i=1}^{\lfloor n/2\rfloor}
 \frac{1}{(\sqrt{1+pi}+\sqrt{1+p(i-1)})^2}\\
 &\le 2p^{-3/5}\sum_{i=1}^{\lfloor n/2\rfloor}\frac1i
 \le 4p^{-3/5}\log n.
 \end{aligned}
\]
By Cauchy--Schwarz and independence of the coordinates of $X$
and of $Y$, we have
\[
 \begin{aligned}
 |\Pr(Y\in \mathcal D)-\Pr(X\in \mathcal D)|^2
 &=\left(\sum_{x\in \mathcal D}(\Pr(Y=x)-n^{-k})\right)^2\\
 &\le |\mathcal D|\sum_{x\in \mathcal D}(\Pr(Y=x)-n^{-k})^2
 \le n^k\sum_{x\in[n]^k}(\Pr(Y=x)-n^{-k})^2\\
 &=\left(n\sum_{i=1}^n q_i^2\right)^k-1
 =\left(1+\frac{16}{n}\sum_{i=1}^n\Delta_i^2\right)^k-1 \\
 &\le \exp\left(16p\sum_{i=1}^n\Delta_i^2\right)-1
 \le \exp(64p^{2/5}\log n)-1=o(1),
 \end{aligned}
\]
where the last equality follows from $n\le p^{-(L+1)}$.

Combining the two bounds, we obtain
\[
 \Pr(\tau(V)\in \mathcal D)\ge\Pr(X\in \mathcal D)-o(1).
\]

Since $\tau(i)\ge i$ for every $i\in[n]$ and $\mathcal D$ is decreasing,
we have $\Pr(\tau(V)\in \mathcal D)\le\Pr(V\in \mathcal D)$.

Finally, consider the decreasing set
\[
 \mathcal D'=\{x\in[n]^k:(n+1-x_1,\ldots,n+1-x_k)\notin \mathcal D\}.
\]
Since $\mathcal D'$ is decreasing, by the inequalities already proved, we have
\[
 \Pr(X\in\mathcal D')-o(1)
 \le\Pr(\tau(V)\in\mathcal D')
 \le\Pr(V\in\mathcal D').
\]
Since the distributions of $X$ and $V$ are invariant under reflection,
we have
\[
 1-\Pr(X\in \mathcal D)-o(1)\le1-\Pr(V\in \mathcal D),
\]
which gives the last inequality.
\end{proof}

For $x\in[n]^k$, write $x_{(1)}\le\cdots\le x_{(k)}$ for its
entries in nondecreasing order.
Let $\mathcal D$ consist of all $x\in[n]^k$ for which there exists
$E=\{e_1<\cdots<e_k\}\in\F$ with $x_{(i)}\le e_i$ for every $i\in[k]$.
Then $\mathcal D$ is decreasing.
By shiftedness, $V\in \mathcal D$ if and only if $A\in\F$.
Since $\tau$ is nondecreasing, $\tau(V)\in \mathcal D$ if and only if
$A\in\HH$. By Lemma~\ref{lem:compare},
\[
 \mu_{n,k}(\F\setminus\HH)
 =\Pr(V\in \mathcal D)-\Pr(\tau(V)\in \mathcal D)=o(1).
\]
Consequently,
\[
 \mu_{n,k}(\F\setminus\G)
 \le\mu_{n,k}(\F\setminus\HH)+1-\mu_{n,k}(\R)
 =o(1).
\]
This completes the proof of Lemma~\ref{lem:reduction}.

\subsection{Sampling a fractional vertex cover}

We now use the standard duality between fractional matchings and fractional vertex covers. A \emph{fractional vertex cover} of a family $\G\subseteq\binom{[n]}k$ is a function $w:[n]\to[0,1]$ such that $\sum_{i\in G}w(i)\ge1$ for every $G\in\G$.

\begin{claim}\label{lem:ordered-cover}
Every shifted family $\G\subseteq\binom{[n]}k$ has a nonincreasing fractional
vertex cover $w$ with $\sum_{i=1}^n w(i)=\nu^*(\G)$.
\end{claim}
\begin{proof}
By linear programming duality, the minimum weight of a fractional vertex cover
equals $\nu^*(\G)$, since weights above one can be reduced to one.
Take a minimum cover $w$. If $w(i)<w(i+1)$ for some $i\in[n-1]$, interchange
these two weights. A set $G\in\G$ loses weight only if $i+1\in G$ and $i\notin G$.
Its new weight equals the old weight of $(G\setminus\{i+1\})\cup\{i\}$, which
belongs to $\G$ by shiftedness. Repeating this operation puts the weights in
nonincreasing order.
\end{proof}

\begin{corollary}\label{cor:weights}
Suppose that $2\le k\le s^L$, $n\ge sk$ and $\F\subseteq\binom{[n]}k$
is shifted with $\nu(\F)<s$.
Let $V=(V_1,\ldots,V_k)$ and $X=(X_1,\ldots,X_k)$ be uniform samples
from $[n]$ without and with replacement, respectively, and put
$A=\{V_1,\ldots,V_k\}$.
Then there exists a nonincreasing function $w:[n]\to[0,1]$
with $\sum_{i=1}^n w(i)<s$ such that for every increasing
set $\mathcal D\subseteq[n]^k$,
\[
 \Pr(A\in\F,\ V\in\mathcal D)
 \le\Pr\left(\sum_{j=1}^k w(X_j)\ge1,\ X\in\mathcal D\right)+o(1).
\]
\end{corollary}

\begin{proof}
Let $\G$ be the family given by Lemma~\ref{lem:reduction} and let $w$
be its nonincreasing fractional vertex cover given by
Claim~\ref{lem:ordered-cover}.
Then $\sum_{i=1}^n w(i)=\nu^*(\G)<s$.
Put $\mathcal D_w=\{x\in[n]^k:\sum_{j=1}^k w(x_j)\ge1\}$.
Since $A\in\G$ implies $V\in\mathcal D_w$ and
$\mu_{n,k}(\F\setminus\G)=o(1)$, we have
\[
 \Pr(A\in\F,\ V\in\mathcal D)
 \le\Pr(V\in\mathcal D_w\cap\mathcal D)+o(1).
\]
Since $w$ is nonincreasing and $\mathcal D$ is increasing,
both $\mathcal D_w$ and $\mathcal D_w\cap\mathcal D^c$ are decreasing.
By Lemma~\ref{lem:compare},
\[
 \begin{aligned}
 \Pr(V\in\mathcal D_w\cap\mathcal D)
 &=\Pr(V\in\mathcal D_w)-\Pr(V\in\mathcal D_w\cap\mathcal D^c)\\
 &=\Pr(X\in\mathcal D_w)-\Pr(X\in\mathcal D_w\cap\mathcal D^c)+o(1)\\
 &=\Pr(X\in\mathcal D_w\cap\mathcal D)+o(1)\\
 &=\Pr\left(\sum_{j=1}^k w(X_j)\ge1,\ X\in\mathcal D\right)+o(1).
 \end{aligned}
\]
This completes the proof.
\end{proof}

\section{Probabilistic stability at the transition}\label{critical}
%сменить название главы на Probabilistic stability at the transition?
%старое название было Independent scores at the transition

\begin{lemma}\label{prop:thirteen}
For every $\varepsilon>0$, there exists $\delta\in(0,\beta)$
such that for all sufficiently large $k$ the following holds.
Let $W$ be a $[0,1]$-valued random variable and let
$W_1,\ldots,W_k$ be its independent copies. Put
\[
 Z=kW-1,\qquad Z_i=kW_i-1,\qquad T=\sum_{i=1}^k Z_i.
\]
Suppose that
\[
 \E T\le-\beta+\delta,\qquad \Pr(T\ge0)\ge\rho-\delta.
\]
Put $R=\E[-T\mid T<0]$. Then at least one of the following holds.
\begin{enumerate}
\renewcommand{\labelenumi}{\textup{(\roman{enumi})}}
\renewcommand{\theenumi}{\roman{enumi}}
\item\label{item:star}
\[
 |k\Pr(Z>R/2)-1|\le\varepsilon,\qquad
 \Pr\left(T\ge0,\ \max_{i\in[k]}Z_i\le R/2\right)\le\varepsilon.
\]
\item\label{item:clique}
\[
 |k\Pr(Z<-1/2)-\beta|\le\varepsilon,\qquad
 \Pr\left(T\ge0,\ \min_{i\in[k]}Z_i<-1/2\right)\le\varepsilon.
\]
\end{enumerate}
\end{lemma}

The proof of Lemma~\ref{prop:thirteen} is given in
Appendix~\ref{app:levy-processes}. We now apply this proposition to the nonincreasing weight function $w$ given by Corollary~\ref{cor:weights}.

\begin{lemma}\label{lem:hit-avoid-interval}
Fix $L,\varepsilon>0$. There exists $\delta>0$ such that
for all sufficiently large $s$ and $k$ the following holds.
Suppose that $k\le s^L$, $n=sk+t$, $t\ge0$ and
$|t/s-\beta|\le\delta$.
Let $\F\subseteq\binom{[n]}k$ be shifted with $\nu(\F)<s$
and $\mu_{n,k}(\F)\ge\rho-\delta$.
Let $A$ be chosen uniformly at random from $\binom{[n]}k$.
Then at least one of the following holds.
\begin{enumerate}
\item There is an initial segment $D$ of $[n]$ such that
\[
 \left|\frac{k|D|}{n}-1\right|\le\varepsilon,\qquad
 \Pr(A\in\F,A\cap D=\varnothing)\le\varepsilon.
\]
\item There is a final segment $D$ of $[n]$ such that
\[
 \left|\frac{k|D|}{n}-\beta\right|\le\varepsilon,\qquad
 \Pr(A\in\F,A\cap D\ne\varnothing)\le\varepsilon.
\]
\end{enumerate}
\end{lemma}

\begin{proof}
Choose $\delta\in(0,\varepsilon/2]$ such that
Lemma~\ref{prop:thirteen} holds with $\varepsilon/2$ and
$2\delta$ in place of $\varepsilon$ and $\delta$, respectively.

Let $V$ be the elements of $A$ in a uniformly random order and let
$X=(X_1,\ldots,X_k)$ be a uniform sample from $[n]$ with replacement.
Let $w$ be the nonincreasing function given by
Corollary~\ref{cor:weights}, where we may assume that the error term
is at most $\delta$ for sufficiently large $s$.

Put $W=w(X_1)$, $W_i=w(X_i)$ for $i\in[k]$, and
\[
 Z=kW-1,\qquad Z_i=kW_i-1,\qquad T=\sum_{i=1}^k Z_i.
\]
Since $\sum_{i=1}^n w(i)<s$, we have
\[
 \E T
 =\frac{k^2}{n}\sum_{i=1}^n w(i)-k
 \le\frac{k^2s}{n}-k
 =-\frac{kt}{n}
 =-\frac ts+\frac{t^2}{sn}
 \le-\beta+2\delta
\]
for sufficiently large $k$, since $|t/s-\beta|\le\delta$.
On the other hand, applying Corollary~\ref{cor:weights}
with $\mathcal D=[n]^k$, we obtain
\[
 \Pr(T\ge0)
 =\Pr\left(\sum_{i=1}^k w(X_i)\ge1\right)
 \ge\mu_{n,k}(\F)-\delta
 \ge\rho-2\delta.
\]

Put $R=\E[-T\mid T<0]$. By Lemma~\ref{prop:thirteen},
at least one of the following two cases holds.

\medskip
\noindent\textbf{Case (i).}
Put $D=\{a\in[n]:kw(a)-1>R/2\}$.
Since $w$ is nonincreasing, $D$ is an initial segment of $[n]$.
Moreover, by Lemma~\ref{prop:thirteen}~(i),
\[
 \left|\frac{k|D|}{n}-1\right|
 =|k\Pr(Z>R/2)-1|\le\varepsilon/2.
\]
Consider the increasing set
$\mathcal D=\{x\in[n]^k:x_i\notin D\text{ for every }i\in[k]\}$.
By Corollary~\ref{cor:weights} and
Lemma~\ref{prop:thirteen}~(i),
\[
 \begin{aligned}
 \Pr(A\in\F,\ A\cap D=\varnothing)
 &=\Pr(A\in\F,\ V\in\mathcal D)\\
 &\le\Pr(T\ge0,\ X\in\mathcal D)+\delta\\
 &=\Pr\left(T\ge0,\ \max_{i\in[k]}Z_i\le R/2\right)+\delta\\
 &\le\varepsilon/2+\delta\le\varepsilon.
 \end{aligned}
\]

\medskip
\noindent\textbf{Case (ii).}
Put $D=\{a\in[n]:kw(a)-1<-1/2\}$. Then $D$ is a final segment of $[n]$ and, by
Lemma~\ref{prop:thirteen}~(ii),
\[
 \left|\frac{k|D|}{n}-\beta\right|
 =|k\Pr(Z<-1/2)-\beta|\le\varepsilon/2.
\]
Consider the increasing set
$\mathcal D=\{x\in[n]^k:x_i\in D\text{ for some }i\in[k]\}$.
By Corollary~\ref{cor:weights} and
Lemma~\ref{prop:thirteen}~(ii),
\[
 \begin{aligned}
 \Pr(A\in\F,\ A\cap D\ne\varnothing)
 &=\Pr(A\in\F,\ V\in\mathcal D)\\
 &\le\Pr(T\ge0,\ X\in\mathcal D)+\delta\\
 &=\Pr\left(T\ge0,\ \min_{i\in[k]}Z_i<-1/2\right)+\delta\\
 &\le\varepsilon/2+\delta\le\varepsilon.
 \end{aligned}
\]
\end{proof}

\begin{lemma}\label{lem:interval-size}
For the intervals in Lemma~\ref{lem:hit-avoid-interval}, respectively,
\[
 |D\triangle[s-1]|=o(s),\qquad
 |D\triangle\{sk,\ldots,n\}|=o(s).
\]
\end{lemma}

\begin{proof}
Since \(n=sk+t\) and \(t/s\to\beta\), we have
\(
\frac{n}{k}=s+\frac{t}{k}=(1+o(1))s.
\)
In the first alternative of Lemma \ref{lem:hit-avoid-interval},
\(
|D|=(1+o(1))s=s-1+o(s).
\)
Since both \(D\) and \([s-1]\) are initial intervals of \([n]\), it follows that \(|D\triangle[s-1]| = o(s)\)

Similarly, in the second alternative of Lemma \ref{lem:hit-avoid-interval},
\(
|D|=(\beta+o(1))s=t+1+o(s).
\)
Since both \(D\) and \(\{sk,\ldots,n\}\) are terminal intervals of \([n]\), we obtain
\(
|D\triangle\{sk,\ldots,n\}|
=o(s).
\)
\end{proof}

\section{Proximity to a clique or a star}\label{family}

We first prove that if $k$ is polynomial in $s$, then any possible counterexample is close to either a clique or a star.

\begin{proposition}\label{prop:polynomial-proximity}
Suppose \(s,k\to\infty\), \(k\le s^{60}\), and \(n=sk+t\) with
\(t/s\to\beta\). Let \(\F\subseteq\binom{[n]}k\) be shifted,
\(\nu(\F)<s\), and \(\mu_{n,k}(\F)\ge\rho-o(1)\). Let $A$ be chosen uniformly
at random from $\binom{[n]}k$. 
Every subsequence has a further subsequence on which
\begin{equation}\label{eq:family-endpoints}
 \Pr(A\in\F,A\cap[s-1]=\varnothing)=o(1)\quad\text{or}\quad
 \Pr(A\in\F,A\not\subset[sk-1])=o(1).
\end{equation}
In the first case \(\mu_{n,k}(\F\triangle\mathcal S)=o(1)\); in the
second, \(\mu_{n,k}(\F\triangle\mathcal C)=o(1)\).
\end{proposition}

\begin{proof}

Apply Lemma \ref{lem:hit-avoid-interval} with \(L=60\) and pass to a further subsequence on which one of its two alternatives holds.

In the first case, by Lemma \ref{lem:interval-size},
\(
|D\triangle[s-1]|=o(s).
\)
Since every point of \([n]\) belongs to \(A\) with probability \(k/n\), we have
\[
\Pr\bigl(A\cap(D\triangle[s-1])\ne\varnothing\bigr)
\le\frac{k}{n}|D\triangle[s-1]|=o(1).
\]
Consequently, by Lemma \ref{lem:hit-avoid-interval},
\[
\begin{aligned}
\mu_{n,k}(\mathcal F\setminus\mathcal S)
&=\Pr(A\in\mathcal F,\ A\cap[s-1]=\varnothing)\\
&\le\Pr(A\in\mathcal F,\ A\cap D=\varnothing)\\
&\quad+\Pr\bigl(A\cap(D\triangle[s-1])\ne\varnothing\bigr)\\
&=o(1).
\end{aligned}
\]
Similarly, in the second case, put \(T=\{sk,\ldots,n\}\). By Lemma \ref{lem:interval-size},
\(
|D\triangle T|=o(s),
\)
and hence
\[
\Pr\bigl(A\cap(D\triangle T)\ne\varnothing\bigr)
\le\frac{k}{n}|D\triangle T|=o(1).
\]
Consequently, by Lemma~\ref{lem:hit-avoid-interval},
\[
\begin{aligned}
\mu_{n,k}(\mathcal F\setminus\mathcal C)
&=\Pr(A\in\mathcal F,\ A\cap T\ne\varnothing)\\
&\le\Pr(A\in\mathcal F,\ A\cap D\ne\varnothing)\\
&\quad+\Pr\bigl(A\cap(D\triangle T)\ne\varnothing\bigr)\\
&=o(1).
\end{aligned}
\]
It remains to prove the symmetric-difference assertions.  Let \(\mathcal M=\mathcal S\) in the first case and \(\mathcal M=\mathcal C\) in the second. In either case, we have just proved that
\(\mu_{n,k}(\mathcal F\setminus\mathcal M)=o(1)\) and Lemma \ref{lem:crossing} guarantees $\mu_{n,k}(\mathcal M)=\rho+o(1).$ Therefore,
\[
\begin{aligned}
\mu_{n,k}(\mathcal F\triangle\mathcal M)
&=\mu_{n,k}(\mathcal M)-\mu_{n,k}(\mathcal F)
+2\mu_{n,k}(\mathcal F\setminus\mathcal M)\\
&\le(\rho+o(1))-(\rho-o(1))+o(1) =o(1).
\end{aligned}
\]
\end{proof}

Now we reduce the case of larger $k$ to the previous proposition using the transfer theorem below.

\begin{theorem}[Rank transfer]\label{thm:transfer}
Let \(s\) be a sufficiently large positive integer. Let \(k>s^{60}\) and \(t\ge0\) be integers with \(t/s \leq b \) for some positive $b$, and set \(n=sk+t\). The smaller rank and its ground-set size are
\[
    k'=s^{24},\qquad n'=sk'+t .
\]
In each ground set, mark the first and the last \(l_0\) vertices, where
\[
    l_0=\left\lfloor \frac nk\,s^8\log^3(2s)\right\rfloor .
\]
% The two marked intervals are called the \emph{head} and the \emph{tail}. Identify the two heads by distance from the left end and the two tails by distance from the right end. 

If \(\mathcal{F}\subseteq\binom{[n]}k\) is shifted and has no matching of size \(s\), then there is a shifted \(\mathcal{G}\subseteq\binom{[n']}{k'}\) with no matching of size \(s\) such that, for every event \(\mathcal{E}\) determined by the selected marked vertices,
\begin{align}
 \big |{\Pp_k(\mathcal{F}\cap \mathcal{E})-\Pp_{k'}(\mathcal{G}\cap \mathcal{E})}|&=O(1/s),\label{eq:intersection}\\
 \big|{\Pp_k(\mathcal{F}\triangle \mathcal{E})-\Pp_{k'}(\mathcal{G}\triangle \mathcal{E})}|&=O(1/s).\label{eq:difference}
\end{align}
Here \(\Pp_k\) and \(\Pp_{k'}\) are the uniform probabilities on the respective layers, and \(\triangle\) denotes symmetric difference.  The constants and the lower bound on \(s\) depends only on $b$.
\end{theorem}

The proof of Theorem~\ref{thm:transfer} is postponed to
Appendix~\ref{app:reduction-to-small-k}.

Combining it with the polynomial-rank case gives proximity without a
restriction on the relative growth of \(s\) and \(k\).

\begin{theorem}\label{thm:transition-proximity}
Suppose \(s,k\to\infty\), \(n=sk+t\), and \(t/s\to\beta\).
If \(\F\subseteq\binom{[n]}k\) is shifted, \(\nu(\F)<s\), and
\(\mu_{n,k}(\F)\ge\rho-o(1)\), then every subsequence has a further
subsequence on which
\[
 \mu_{n,k}(\F\triangle\mathcal S)=o(1)
 \quad\text{or}\quad
 \mu_{n,k}(\F\triangle\mathcal C)=o(1).
\]
\end{theorem}

\begin{proof}
Pass to a subsequence on which either \(k\le s^{60}\) or \(k>s^{60}\).
The first case is Proposition~\ref{prop:polynomial-proximity}. Suppose that \(k>s^{60}\). Put
\(
k'=s^{24}\) and \(n'=sk'+t,
\)
and let \(\mathcal G\subseteq\binom{[n']}{k'}\) be the shifted family supplied by Theorem \ref{thm:transfer} with $b = 2\beta$. In particular, \(\nu(\mathcal G)<s\). Taking \(\mathcal E\) to be the whole probability space in the first inequality of Theorem \ref{thm:transfer}, we obtain
\[
\bigl|\mu_{n,k}(\mathcal F)-\mu_{n',k'}(\mathcal G)\bigr|
=O(1/s).
\]
Consequently,
\[
\mu_{n',k'}(\mathcal G)
\ge\mu_{n,k}(\mathcal F)-O(1/s)
\ge\rho-o(1).
\]
Since \(k'=s^{24}\le s^{60}\), \(n'=sk'+t\), and \(t/s\to\beta\), Proposition \ref{prop:polynomial-proximity} applies to \(\mathcal G\). Put \(\mathcal S'\) and $\mathcal C'$ to be the star and the clique for rank $k'$ and ground set size $n'$.
Passing to a further subsequence, we obtain
\[
\mu_{n',k'}(\mathcal G\triangle\mathcal S')=o(1)
\qquad\text{or}\qquad
\mu_{n',k'}(\mathcal G\triangle\mathcal C')=o(1).
\]
Since \(n/k\sim s\) and \(t/s\to\beta\), we have \(l_0\ge\max\{s-1,t+1\}\) for all sufficiently large \(s\).

\noindent \textbf{Case (i).} Suppose that
\(
\mu_{n',k'}(\mathcal G\triangle\mathcal S')=o(1).
\)
Let \(\mathcal E\) be the event of meeting the first \(s-1\) vertices. This event is determined by the selected vertices of the head and corresponds to \(\mathcal S\) and \(\mathcal S'\) on the two ground sets, respectively. Thus, by the second inequality of Theorem \ref{thm:transfer},
\[
\begin{aligned}
\mu_{n,k}(\mathcal F\triangle\mathcal S)
&\le\mu_{n',k'}(\mathcal G\triangle\mathcal S')
+O(1/s)=o(1).
\end{aligned}
\]
\noindent \textbf{Case (ii).} Suppose that
\(
\mu_{n',k'}(\mathcal G\triangle\mathcal C')=o(1).
\)
Let \(\mathcal E\) be the event of avoiding the last \(t+1\) vertices. This event is determined by the selected vertices of the tail. Since
\[
n-(t+1)=sk-1
\qquad\text{and}\qquad
n'-(t+1)=sk'-1,
\]
it corresponds to \(\mathcal C\) and \(\mathcal C'\) on the two ground sets, respectively. Again, by the second inequality of Theorem \ref{thm:transfer},
\[
\begin{aligned}
\mu_{n,k}(\mathcal F\triangle\mathcal C)
&\le\mu_{n',k'}(\mathcal G\triangle\mathcal C')
+O(1/s)=o(1).
\end{aligned}
\]
\end{proof}

\appendix

\section{Probabilistic stability via L\'evy processes}
\label{app:levy-processes}

We prove Lemma~\ref{prop:thirteen} by contradiction, considering a sequence
of counterexamples with $k\to\infty$ and $\delta\to0$. Write $N_\lambda$
for a Poisson random variable with mean $\lambda$.
In Section~\ref{section: preliminaries on Levy processes}, we recall the
necessary facts about L\'evy processes and use exponential tilting to show
that if $R\to\infty$, then $T/R$ converges in distribution to $N_1-1$.
We also extend the LMS inequality proved by Chi, Sun and Wang~\cite{csw}
to infinitely divisible laws with negative mean and jumps bounded below by $-1$.
In Section~\ref{sec:rigid}, we show that among laws with mean $-\beta$,
only the law of $-N_\beta$ attains equality in~\eqref{p13:cap}.
This identifies the only possible limit of $T$ when $R$ stays bounded.
Finally, in Section~\ref{sec:recovery}, we use the L\'evy measures of
these two limits to deduce alternatives~\eqref{item:star} and~\eqref{item:clique}
of Lemma~\ref{prop:thirteen}, respectively.

   \subsection{An introduction to L\'evy processes and infinitely divisible laws}
   \label{section: preliminaries on Levy processes}

    \paragraph{Basic facts.} All measures in this section are Borel measures.
    Write $\overline{\RR} = \RR \cup \{\infty\}$ for the one-point compactification of $\RR$.
    A sequence $\{x_n\}$ in $\RR$ converges to $\infty$ in $\overline{\RR}$ if and only if $|x_n| \to +\infty$.

    We start by some definitions.

    \begin{definition}
        Let $\cX$ be a locally compact subspace of $\overline{\RR}$ and let $\mu,\mu_1,\mu_2,\ldots$ be locally finite measures on $\cX$.
        We say that $\{\mu_n\}$ converges \emph{vaguely} to $\mu$ if for every nonnegative continuous function $f$ with compact support in $\cX$ we have
        \begin{align*}
            \int_{\cX} f\,d\mu_n \to \int_{\cX} f\,d\mu \quad \text{as } n \to \infty.
        \end{align*}
    \end{definition}

    Every sequence of probability measures on $\RR$ has a vaguely convergent subsequence~\cite[Theorem~5.19]{kallenberg_foundations_2002}.
    The limit may have mass less than one. For example, $\delta_n$ converges vaguely to the zero measure on $\RR$ and to $\delta_\infty$ on $\overline{\RR}$.

    \begin{definition}
    \label{definition: weak convergence}
        A sequence of finite measures $\{\mu_n\}$ on a metric space $S$ converges \emph{weakly} to a finite measure $\mu$ on $S$ if for every bounded continuous function $f \colon S \to \RR$ we have
        \begin{align*}
            \int_S f\,d\mu_n \to \int_S f\,d\mu \quad \text{as } n \to \infty.
        \end{align*}
    \end{definition}

    Convergence in distribution of random elements means weak convergence of their laws.

    \begin{definition}
     A sequence of probability measures $\{\mu_n\}$ on $\RR$ is \emph{tight} if
     \begin{align*}
        \lim_{r \to \infty} \limsup_{n \to \infty} \mu_n(\RR \setminus [-r, r]) = 0.
     \end{align*}
    \end{definition}

    This definition extends to an arbitrary metric space.

    \begin{definition}
    \label{definition: metric tightness}
    A sequence of probability measures $\{\mu_n\}$ on a metric space $S$ is \emph{tight} if for every $\varepsilon > 0$ there exist a compact set $C_\varepsilon \subseteq S$ and an integer $n(\varepsilon)$ such that
    \begin{align*}
        \sup_{n \ge n(\varepsilon)} \mu_n(S \setminus C_\varepsilon) \le \varepsilon.
    \end{align*}
    \end{definition}

    On $\RR$ the two definitions agree, since every compact subset of $\RR$ is contained in some interval $[-r,r]$. On $\overline{\RR}$ every sequence of probability measures is tight, since we may take $C_\varepsilon=\overline{\RR}$.

    \begin{theorem}[Prokhorov's theorem~{\cite[Theorem~16.3, p.~309]{kallenberg_foundations_2002}}]
    \label{theorem: Prokhorov}
        Let $\{\mu_n\}$ be a sequence of probability measures on a metric space $S$.
        If $\{\mu_n\}$ is tight, then every subsequence has a further subsequence that converges weakly to a probability measure on $S$.
        If $S$ is complete and separable, the converse also holds.
    \end{theorem}

    Regarding weak convergence, we  use Alexandrov's portmanteau lemma.

    \begin{lemma}[{\cite[Theorem~4.25, p.~75]{kallenberg_foundations_2002}}]
    \label{lemma: portmanteau}
        For any random elements $\xi, \xi_1, \xi_2, \ldots$ in a metric space $S$, the following conditions are equivalent:
        \begin{enumerate}[label=(\roman*)]
            \item $\xi_n \overset{d}{\rightarrow} \xi$.
            \item For every open set $G \subseteq S$, we have $\liminf_{n \to \infty} \PP(\xi_n \in G) \ge \PP(\xi \in G)$.
            \item For every closed set $F \subseteq S$, we have $ \limsup_{n \to \infty} \PP(\xi_n \in F) \le \PP(\xi \in F)$.
            \item For every Borel set $B \subseteq S$ with $\PP(\xi \in \partial B) = 0$, $\PP(\xi_n \in B) \to \PP(\xi \in B)$.
        \end{enumerate}
        Here $\partial B$ denotes the boundary of $B$ in $S$.
    \end{lemma}

    In application, it is useful to transfer weak convergence to convergence of expectations. For such purposes, we recall the definition of uniform integrability.

    \begin{definition}[{\cite[Eq.~(4), p.~67]{kallenberg_foundations_2002}}]
    \label{definition: uniform integrability}
        A sequence of integrable random variables $\{\xi_n\}$ is \emph{uniformly integrable} if
        \begin{align*}
            \lim_{r \to \infty} \sup_n \EE\bigl[|\xi_n| \indicator\{|\xi_n| > r\}\bigr] = 0.
        \end{align*}
    \end{definition}

    First, we show that uniform integrability is necessary and sufficient for convergence of expectations, provided that the sequence consists of non-negative integrable random variables.

    \begin{lemma}[{\cite[Lemma~4.11, p.~67]{kallenberg_foundations_2002}}]
    \label{lemma: convergence of means}
        Let $\{\xi_n\}$ be a sequence of nonnegative integrable random variables such that $\xi_n \overset{d}{\rightarrow} \xi$.
        Then $\EE \xi \le \liminf_{n \to \infty} \EE \xi_n$.
        Moreover, $\EE \xi_n \to \EE \xi < \infty$ if and only if $\{\xi_n\}$ is uniformly integrable.
    \end{lemma}

    Then, we extend this result to arbitrary integrable random variables.

    \begin{corollary}
    \label{corollary: convergence of expectations}
        Let $\xi, \xi_1, \xi_2, \ldots$ be real-valued random variables such that $\xi_n \overset{d}{\rightarrow} \xi$.
        If $\{\xi_n\}$ is uniformly integrable, then $\xi$ is integrable and $\EE \xi_n \to \EE \xi$.
        In particular, this holds if $\sup_n \EE |\xi_n|^p < \infty$ for some $p > 1$.
    \end{corollary}

    \begin{proof}
        Since continuos mappings preserve convergence in distribution, we have $(\xi_n)_+ \overset{d}{\rightarrow} \xi_+$ and $(\xi_n)_- \overset{d}{\rightarrow} \xi_-$.
        Both sequences are uniformly integrable since $(\xi_n)_\pm \le |\xi_n|$.
        By Lemma~\ref{lemma: convergence of means},
        \begin{align*}
            \EE (\xi_n)_+ \to \EE \xi_+ < \infty, \qquad
            \EE (\xi_n)_- \to \EE \xi_- < \infty.
        \end{align*}
        Thus $\xi$ is integrable and $\EE \xi_n \to \EE \xi$.
        If $\sup_n \EE |\xi_n|^p < \infty$ for some $p > 1$, then
        \[
            \sup_n \EE\bigl[|\xi_n| \indicator\{|\xi_n| > r\}\bigr]
            \le r^{1-p} \sup_n \EE |\xi_n|^p \to 0 \quad \text{as } r \to \infty. \qedhere
        \]
    \end{proof}

    For a real-valued random variable $\xi$, we denote its Laplace transform and its logarithm by
    \[
        L_\xi(\theta)=\EE e^{-\theta\xi},\qquad
        \psi_\xi(\theta)=\log L_\xi(\theta),\qquad \theta\in\RR,
    \]
    respectively, allowing the value $+\infty$. When the random variable is clear from the context, we write $L(\theta)$ and $\psi(\theta)$.
    For a nonnegative random variable, the values of its Laplace transform on $[0,\infty)$ uniquely determine its law.

    \begin{lemma}[{\cite[Theorem~5.3]{kallenberg_foundations_2002}}]
    \label{lemma: uniqueness of Laplace transforms}
        Let $\xi$ and $\eta$ be nonnegative random variables. If
        \[
            L_\xi(\theta)=L_\eta(\theta)
            \qquad\text{for every }\theta\ge0,
        \]
        then $\xi\overset{d}{=}\eta$.
    \end{lemma}

    \paragraph{L\'evy processes.} The proof of Lemma~\ref{prop:thirteen} relies on the notion of L\'evy processes~\cite[Definition~1.6, p.~3]{ken1999levy}.

    \begin{definition}
    \label{definition: Levy process}
    A real-valued process $X = (X_t)_{t \ge 0}$ is called a \emph{L\'evy process} if it satisfies the following conditions:
    \begin{enumerate}
        \item For every integer $m \ge 1$ and $0 \le t_0 < t_1 < \cdots < t_m$, the random variables
        \[
            X_{t_0},\ X_{t_1} - X_{t_0},\ \ldots,\ X_{t_m} - X_{t_{m-1}}
        \]
        are jointly independent.
        \item $X_0 = 0$ almost surely.
        \item For all $s,t \ge 0$, $X_{s+t} - X_s$ and $X_t$ have the same distribution.
        \item For every $t \ge 0$ and $\varepsilon > 0$,
        \[
            \PP\left(|X_s - X_t| > \varepsilon\right) \to 0
            \quad\text{as } s \to t \text{ in } [0,\infty).
        \]
        \item With probability one, the path $t \mapsto X_t$ is right-continuous on $[0,\infty)$ and has a finite left limit at each $t > 0$.
    \end{enumerate}
    \end{definition}

    In our analysis, L\'evy processes arise as limits of suitably normalized partial sum processes
    $t \mapsto \sum_{i = 1}^{\lfloor t k \rfloor} (k w(\bV_i) - 1)$ on $[0,1]$.

    For $s>0$, write $\Delta X_s=X_s-X_{s-}$, where $X_{s-}=\lim_{r\uparrow s}X_r$. Almost surely the process has at most countably many jumps.
    For a Borel set $\Lambda\subseteq\RR\setminus\{0\}$, define the jump count and the L\'evy measure by
    \[
        N_t(\Lambda)=\sum_{0<s\le t}\indicator\{\Delta X_s\in\Lambda\},
        \qquad \nu(\Lambda)=\EE N_1(\Lambda).
    \]
    If $\Lambda$ is bounded away from zero, then $\{N_t(\Lambda)\}_{t\ge0}$ is a Poisson process of finite rate $\nu(\Lambda)$.
    For every nonnegative Borel function $f$ on $\RR\setminus\{0\}$ we have
    \begin{align}
    \label{eq: expected sum over jumps}
        \EE \sum_{\substack{0<s\le t\\ \Delta X_s\in\Lambda}} f(\Delta X_s)
        =t\int_\Lambda f(x)\,\nu(dx).
    \end{align}
    These facts follow from~\cite[Lemmas~9.4 and~9.6]{schilling2016introduction} by monotone convergence.
    By linearity, the same identity holds for every Borel function $f$ such that $\int_\Lambda |f(x)|\,\nu(dx)<\infty$.
    The measure $\nu$ satisfies
    \begin{align}
    \label{eq: integrability of Levy measure}
        \int_{\RR\setminus\{0\}}(1\wedge x^2)\,\nu(dx)<\infty,
    \end{align}
    see~\cite[Corollary~9.10(c)]{schilling2016introduction}.
    
    We follow~\cite[Theorem~9.12]{schilling2016introduction} in describing the L\'evy--It\^o decomposition.
    We include jumps of absolute size exactly one among the large jumps. For $0<\varepsilon<1$, put
    \begin{align}
        J_t &= \sum_{0<s\le t}\Delta X_s\indicator\{|\Delta X_s|\ge1\},\notag\\
        \label{eq: compensated jump martingale}
        M^\varepsilon_t &= \sum_{0<s\le t}\Delta X_s\indicator\{\varepsilon<|\Delta X_s|<1\}
             -t\int_{\varepsilon<|x|<1}x\,\nu(dx),\\
        C^\varepsilon_t &= X_t-J_t-M^\varepsilon_t.\notag
    \end{align}
    The three processes are independent L\'evy processes. The compensated sum $M^\varepsilon_t$ is a square-integrable martingale, and for $0<\delta<\varepsilon<1$ we have
    \begin{align}
    \label{eq: second moment of compensated jumps}
        \EE\bigl(M^\varepsilon_t-M^\delta_t\bigr)^2
        =t\int_{\delta<|x|\le\varepsilon}x^2\,\nu(dx) \to 0 \quad \text{as } \delta, \varepsilon \to0.
    \end{align}
    By Doob's maximal inequality there is a martingale $M$ such that
    $\EE\sup_{0\le t\le T}|M^\varepsilon_t-M_t|^2\to0$ for every $T>0$.
    Along a subsequence, $C^\varepsilon$ thus converges almost surely uniformly on compact time intervals to $X-J-M$.
    Since every jump of $C^\varepsilon$ has absolute size at most $\varepsilon$, the limit has continuous paths almost surely.
    Any continuous L\'evy process is Brownian motion with drift~\cite[Theorem~8.4]{schilling2016introduction}. Hence
    \[
        X_t=\sigma W_t+ct+J_t+M_t,
    \]
    where $W$ is a standard Brownian motion and the continuous part, $J$, and $M$ are independent.

   For $\Lambda$ bounded away from zero with $\nu(\Lambda)>0$, let $\xi_i$ be the size of the $i$th jump in $\Lambda$ in chronological order.
   The $\xi_i$ are i.i.d. and independent of $N_t(\Lambda)$. We have
   \begin{align}
   \label{eq: compound Poisson representation}
        \sum_{0<s\le t}\Delta X_s\indicator\{\Delta X_s\in\Lambda\}
        =\sum_{i=1}^{N_t(\Lambda)}\xi_i,
        \qquad \PP(\xi_i\in B)=\frac{\nu(B\cap\Lambda)}{\nu(\Lambda)}
   \end{align}
   for every Borel set $B$.
   The sum on the right-hand side, viewed as a process in $t$,
   is called a \emph{compound Poisson process}.
   If $\nu(\Lambda)=0$, the jump sum vanishes almost surely.
   Applying this identity to $J_t$ and the jump sum in $M^\varepsilon_t$ and letting $\varepsilon\to0$ gives the following formula.

   \begin{theorem}[L\'evy--Khintchine representation~{\cite[Corollary~9.13 and Theorem~7.5]{schilling2016introduction}}]
    \label{theorem: Levy-Khintchine representation}
    For every L\'evy process $X$ there is a unique triple $(c,\sigma^2,\nu)$ with $c\in\RR$, $\sigma^2\ge0$ and $\nu$ a L\'evy measure such that for all $u\in\RR$ and $t\ge0$,
    \[
        \log \EE e^{iuX_t}
        = t\left(icu-\frac{\sigma^2u^2}{2}
          +\int_{\RR\setminus\{0\}}\bigl(e^{iux}-1-iux\indicator\{|x|<1\}\bigr)\,\nu(dx)\right).
    \]
    Here the logarithm is the continuous branch in $u$ that vanishes at $u=0$.
    Conversely, for any $c\in\RR$, $\sigma^2\ge0$ and nonnegative Borel measure
    $\nu$ on $\RR\setminus\{0\}$ satisfying~\eqref{eq: integrability of Levy measure},
    there exists a L\'evy process with triple $(c,\sigma^2,\nu)$.
   \end{theorem}

   The term $i u x \indicator\{|x| < 1\}$ arises because we center jumps smaller than $1$ in absolute value when constructing the martingale $M_t$. In what follows, we refer to $(c,\sigma^2,\nu)$ as \emph{the L\'evy triple} of $X_t$.

   \paragraph{Infinitely divisible distributions.}
   A random variable $X$ is \emph{infinitely divisible} if for each integer $n\ge1$ there exist i.i.d. random variables $X_{n,1},\ldots,X_{n,n}$ such that $X\overset{d}{=}X_{n,1}+\cdots+X_{n,n}$.
   Every marginal of a L\'evy process is infinitely divisible.
   Conversely, for every infinitely divisible $X$ there is a L\'evy process $L$ with $L_1\overset{d}{=}X$.
   The law of $X$ determines the triple $(c,\sigma^2,\nu)$ in Theorem~\ref{theorem: Levy-Khintchine representation}~\cite[Theorem~15.12]{kallenberg_foundations_2002}.
   For $b\ge0$, we say that the jumps of $X$ are bounded below by $-b$ if $\nu((-\infty,-b))=0$, or equivalently if $L$ almost surely has no jumps below $-b$.

   We next relate the characteristics of the limit of a triangular array to the laws of its summands.
   When considering measures on $\overline{\RR}\setminus\{0\}$, we restrict them to $\RR\setminus\{0\}$ and assign zero mass to $\infty$.

   \begin{theorem}[{\cite[Theorem~15.12 and Corollary~15.16]{kallenberg_foundations_2002}}]
    \label{theorem: triangular array theorem}
    Let $(U_{j1},\ldots,U_{jr_j})_{j\ge1}$ be a triangular array with $r_j\to\infty$ whose entries in each row $j$ are i.i.d. with law $\mu_j$.
    If $S_j=\sum_{m=1}^{r_j}U_{jm}$ converges in distribution to $X$, then $X$ is infinitely divisible and
    \begin{align*}
        r_j \EE (e^{i u U_{j1}} - 1) \to \log \EE e^{iuX} \quad \text{as } j \to \infty
    \end{align*}
    uniformly on compact subsets of $\RR$. Moreover, $r_j\mu_j$ converges vaguely to the L\'evy measure $\nu$ of $X$ on $\overline{\RR}\setminus\{0\}$, and for any $h>0$ with $\nu(\{-h,h\})=0$ we have
    \begin{align*}
        r_j \EE U_{j1}^2 \indicator \{|U_{j1}| \le h\}  & \underset{j \to \infty}{\longrightarrow} \sigma^2 + \int_{0 < |x| \le h} x^2 \nu(dx), \\
        r_j \EE U_{j1}\indicator\{|U_{j1}|\le h\}
        &\underset{j\to\infty}{\longrightarrow}
        c+\int_{\RR\setminus\{0\}} x\bigl(\indicator\{|x|\le h\}-\indicator\{|x|<1\}\bigr)\,\nu(dx),
    \end{align*}
    where $(c,\sigma^2,\nu)$ is the triple from Theorem~\ref{theorem: Levy-Khintchine representation}.
   \end{theorem}

   The difference of indicators in the last integral accounts for the truncation $|x|<1$ in Theorem~\ref{theorem: Levy-Khintchine representation}. In particular, if $h>1$, this integral includes any atoms at $-1$ and $1$.

 The following corollary describes the structure of
limiting distributions of sums with lower-bounded
summands and relates the L\'evy measure of the limit
to the distributions of the summands.

   \begin{corollary}
   \label{corollary: iid sum lower bounded convergence}
   Let $(U_{k,1},\ldots,U_{k,k})_{k\ge1}$ be a triangular array with i.i.d. entries in each row and $U_{k,i}\ge-b_k$, where $b_k\to b$ for some finite $b\ge0$.
   Put $S_k=\sum_{i=1}^k U_{k,i}$ and suppose that $\sup_k\EE|S_k|<\infty$.
   Then every subsequence of $\{S_k\}$ has a further subsequence that converges in distribution.
   Whenever $S_{k_j}\overset{d}{\rightarrow}X$, the random variable $X$ is integrable and infinitely divisible, and its jumps are bounded below by $-b$. Moreover,
   \begin{align}
   \label{eq: iid sum negative part and mean}
       \lim_{j\to\infty}\EE (S_{k_j})_-=\EE X_-,
       \qquad \EE X\le\liminf_{j\to\infty}\EE S_{k_j}.
   \end{align}
   Let $\nu$ be the L\'evy measure of $X$. For every Borel set $I\subseteq\RR$ bounded away from zero with $\nu(\partial I)=0$, we have
   \begin{align}
   \label{eq: iid sum jump intensity}
       k_j\PP(U_{k_j,1}\in I)\to\nu(I) \quad\text{as } j\to\infty.
   \end{align}
   \end{corollary}

   \begin{proof}
    Put $M=\sup_k\EE|S_k|$. By Markov's inequality,
    \[
        \sup_k\PP(|S_k|>R)\le\frac{M}{R}\to0
        \quad\text{as } R\to\infty.
    \]
    Thus $\{\cL(S_k)\}$ is tight on $\RR$.
    By Theorem~\ref{theorem: Prokhorov}, every subsequence of $\{S_k\}$ has a further subsequence that converges in distribution.

    Now fix any subsequence along which $S_{k_j}\overset{d}{\rightarrow}X$ and put $U_j=U_{k_j,1}$.
    Since $|S_{k_j}|\overset{d}{\rightarrow}|X|$, Lemma~\ref{lemma: convergence of means} gives
    \begin{align}
    \label{eq: iid sum first absolute moment}
        \EE|X|\le\liminf_{j\to\infty}\EE|S_{k_j}|\le M.
    \end{align}
    By Theorem~\ref{theorem: triangular array theorem}, $X$ is infinitely divisible and $k_j\cL(U_j)$ converges vaguely to its L\'evy measure $\nu$ on $\overline{\RR}\setminus\{0\}$. Let $f$ be a nonnegative continuous function with compact support in $(-\infty,-b)$. Since $b_{k_j} \to b$, the support of $f$ lies below $-b_{k_j}$ for all sufficiently large $j$. The bound $U_j\ge-b_{k_j}$ then gives
    \[
        \int f(x)\,\nu(dx) = \lim_{j \to \infty} k_j \EE f(U_j) = 0.
    \]
    It follows that $\nu((-\infty,-b)) = 0$. By the jump-count interpretation of $\nu$, the associated L\'evy process $(L_t)_{0 \le t \le 1}, L_1 = X,$ almost surely has no jumps below $-b$.

    To prove~\eqref{eq: iid sum negative part and mean}, choose $h>\sup_k b_k$ such that $\nu(\{-h,h\})=0$.
    Such a choice is possible since $\nu$ is finite on
    $\{x\in\RR: |x|\ge 1\}$ and hence has at most
    countably many atoms there.
    Since $U_j>-h$, we have $e^{-U_j}-1\le0$ on the event $\{|U_j|>h\}$.
    By independence within each row, the inequality $\log x\le x-1$ for $x>0$ and Taylor's formula on $[-h,h]$,
    \begin{align*}
        \psi_{S_{k_j}}(1)
        &= k_j\psi_{U_j}(1)\le k_j\EE(e^{-U_j}-1)\\
        &\le -k_j\EE\bigl[U_j\indicator\{|U_j|\le h\}\bigr]
        +\frac{e^h}{2}k_j\EE\bigl[U_j^2\indicator\{|U_j|\le h\}\bigr].
    \end{align*}
    Both terms on the right are bounded by Theorem~\ref{theorem: triangular array theorem}.
    Since $x_-^2\le 2e^{-x}$, the negative parts $(S_{k_j})_-$ have uniformly bounded second moments.
    As $(S_{k_j})_-\overset{d}{\rightarrow} X_-$, Corollary~\ref{corollary: convergence of expectations} gives $\EE(S_{k_j})_-\to\EE X_-$.
    Combining this convergence with~\eqref{eq: iid sum first absolute moment} and the identity $x=|x|-2x_-$ gives the second assertion in~\eqref{eq: iid sum negative part and mean}.

    Finally, let $I$ be a nonempty set as in~\eqref{eq: iid sum jump intensity} and let $d$ be a metric inducing the topology of $\overline{\RR}$, e.g., the chordal metric given for $x,y\in\RR$ by
    \[
        d(x,y)=\frac{|x-y|}{\sqrt{(1+x^2)(1+y^2)}},\qquad
        d(x,\infty)=d(\infty,x)=\frac{1}{\sqrt{1+x^2}},\qquad
        d(\infty,\infty)=0.
    \]
    Since the closure of $I$ in $\overline{\RR}$ does not contain zero, for all sufficiently large $m$ the continuous functions
    \[
        f_m(x)=\min\{1,m\,d(x,\overline{\RR}\setminus I)\},\qquad
        g_m(x)=(1-m\,d(x,I))_+
    \]
    have compact support in $\overline{\RR}\setminus\{0\}$ and satisfy $f_m\le\indicator_I\le g_m$.
    By the vague convergence of $k_j\cL(U_j)$ to $\nu$,
    \[
        \int f_m\,d\nu
        \le\liminf_{j\to\infty} k_j\PP(U_j\in I)
        \le\limsup_{j\to\infty} k_j\PP(U_j\in I)
        \le\int g_m\,d\nu.
    \]
    The boundary of $I$ in $\overline{\RR}$ is contained in $\partial I\cup\{\infty\}$, which has $\nu$-measure zero.
    Hence $f_m$ and $g_m$ both converge to $\indicator_I$ almost everywhere with respect to $\nu$, even when $I$ is unbounded.
    For any sufficiently large $m_0$, both functions are bounded by $g_{m_0}$ for $m\ge m_0$.
    Since $g_{m_0}$ is integrable with respect to $\nu$, dominated convergence gives~\eqref{eq: iid sum jump intensity}.
   \end{proof}

   \paragraph{Margulis--Russo-type formula for L\'evy processes.} Let $f:\RR \to \{0, 1\}$ be a monotone function on $\RR$. To start with, consider a random variable $Y = c + \sum_{i = 1}^n z_i N_i$, where $z_i \in \RR$ and $N_i$ are independent Poisson random variables with rates $\lambda_i$, which is a simplest example of inifinitely divisible random variable with discrete L\'evy measure. 

   The Margulis--Russo formula states that for an increasing Boolean function on the discrete cube, the derivative of its expectation under the $p$-biased measure with respect to $p$ is equal to the sum of the influences of its coordinates (see~\cite[eq.(8.9)]{o2014analysis}). In our setting, the tilt parameter $\theta$ plays the role of $p$. If $\mu$ is the law of $Y$ and $L(\theta)=\EE e^{-\theta Y}$, we define its exponential tilt $\mu_{\theta}$ by
   \begin{align*}
        \frac{d \mu_{\theta}}{d \mu}(y) = \frac{e^{-\theta y}}{L(\theta)}, \quad y, \theta \in \RR.
   \end{align*}
   As $\theta$ increases, the tilt gives more weight to smaller values of $Y$. Write $\mu_\theta(f)$ for the expectation of $f$ under $\mu_\theta$. Then $\theta\mapsto\mu_\theta(f)$ is nonincreasing if $f$ is increasing and nondecreasing if $f$ is decreasing.

   We can realize this tilt on the underlying probability space $(\Omega,\ff,\PP)$ by keeping the map $Y\colon\Omega\to\RR$ fixed and changing the probability measure.
   Whenever $L(\theta)<\infty$, define
   \[
       \PP_\theta(A)=\frac{\EE[\indicator_A e^{-\theta Y}]}{L(\theta)},
       \qquad A\in\ff,
   \]
   and write $\EE_\theta$ for expectation with respect to $\PP_\theta$.
   The law of $Y$ under $\PP_\theta$ is precisely $\mu_\theta$, since for every Borel set $B\subseteq\RR$,
   \[
       \PP_\theta(Y\in B)
       =\frac{\EE[\indicator\{Y\in B\}e^{-\theta Y}]}{L(\theta)}
       =\frac{\int_B e^{-\theta y}\,\mu(dy)}{\int_{\RR}e^{-\theta y}\,\mu(dy)}
       =\mu_\theta(B).
   \]
   In particular, $\mu_\theta(f)=\EE_\theta f(Y)$.

   To understand the derivative of $\mu_{\theta}(f)$ w.r.t. $\theta$, we first consider the partial derivatives of $\EE f(Y)$ w.r.t. $\lambda_i$. Note that enlarging $\lambda_i$ by $\varepsilon$ is equivalent to adding an independent Poisson random variable $N_i^\varepsilon$ with rate $\varepsilon$ to $N_i$. Hence, we have
   \begin{align*}
        \frac{\partial}{\partial \lambda_i} \EE f(Y) = \lim_{\varepsilon \downarrow 0} \frac{\EE f(Y + z_i N_i^\varepsilon) - \EE f(Y)}{\varepsilon} .
   \end{align*}
   Note that $\PP \left ( N_i^\varepsilon = 0 \right ) =1 - \varepsilon + O(\varepsilon^2)$, $\PP \left ( N_i^\varepsilon = 1 \right ) = \varepsilon + O(\varepsilon^2)$, and $\PP \left ( N_i^\varepsilon \ge 2 \right ) = O(\varepsilon^2)$. Hence, we have
   \begin{align*}
        \frac{\partial}{\partial \lambda_i} \EE f(Y) = \EE \left [ f(Y + z_i) - f(Y) \right ].
   \end{align*}
   We say that $N_i$ is \emph{pivotal} for $f$ if increasing $N_i$ by one changes the value of $f(Y)$. Since $f$ is Boolean, $|f(Y+z_i)-f(Y)|$ is the indicator of this event.

   Exponential tilting of $\mu$ is equivalent to multiplying each rate $\lambda_i$ by $e^{-\theta z_i}$ while leaving $c,z_1,\ldots,z_n$ unchanged.
   Indeed, for $Y$ the drift coefficient in the L\'evy--Khintchine formula (Theorem~\ref{theorem: Levy-Khintchine representation}) is $c+\sum_{j:\,|z_j|<1}\lambda_j z_j$, so the compensation terms cancel.
   Thus, for $u\in\RR$,
   \[
       \widehat{\mu}(u)=\EE e^{iuY}
       =\exp\left(icu+\sum_{j=1}^n\lambda_j(e^{iuz_j}-1)\right).
   \]
   To extend this identity to complex $u$, observe that for every $R>0$,
   \[
       \EE e^{R|Y|}\le
       \exp\left(R|c|+\sum_{j=1}^n\lambda_j(e^{R|z_j|}-1)\right)<\infty.
   \]
   For $|u|\le R$, the sum of the absolute values of the terms in the power series for $e^{iuY}$
   is at most $e^{R|Y|}$. We may therefore take expectations term by term, so $\widehat{\mu}$ is entire.
   The right-hand side of the formula for $\widehat{\mu}$ is also entire.
   Since the two functions agree on $\RR$, the identity theorem gives equality on $\bbC$.
   Using $\widehat{\mu}(i\theta)=L(\theta)$, we obtain for $u,\theta\in\RR$
   \[
       \int_{\RR} e^{iuy}\,\mu_\theta(dy)
       = \frac{\widehat{\mu}(u+i\theta)}{L(\theta)}
       = \exp\left(icu+\sum_{j=1}^n\lambda_j e^{-\theta z_j}(e^{iuz_j}-1)\right).
   \]

   Put $\lambda_i(\theta)=\lambda_i e^{-\theta z_i}$. Since $e^{-\theta Y}=e^{-\theta c}\prod_{i=1}^n e^{-\theta z_i N_i}$, under $\PP_\theta$ the $N_i$ remain independent and have Poisson distributions with rates $\lambda_i(\theta)$.
   Since $\lambda_i'(\theta)=-z_i\lambda_i(\theta)$, the chain rule and the formula for the partial derivatives above give
   \begin{align*}
        \frac{d}{d\theta}\mu_\theta(f)
        &= \sum_{i=1}^n \lambda_i'(\theta)\EE_\theta\bigl[f(Y+z_i)-f(Y)\bigr]= -\sum_{i=1}^n z_i\lambda_i e^{-\theta z_i}\EE_\theta\bigl[f(Y+z_i)-f(Y)\bigr].
   \end{align*}
   For nonconstant $f$, put $s_f=-1$ if $f$ is increasing and $s_f=1$ if $f$ is decreasing. Put $s_f=0$ if $f$ is constant. By monotonicity,
   \[
       -z_i\bigl[f(Y+z_i)-f(Y)\bigr]=s_f |z_i|\,|f(Y+z_i)-f(Y)| = s_f |z_i|\,\indicator\{f(Y+z_i) \neq f(Y)\}.
   \]
   We can also count the jumps whose removal changes $f(Y)$. In our setting, the Mecke formula (see~\cite[Theorem 4.1]{last2018lectures} for general case) gives
   \begin{align}
    \label{eq: simplie Mecke}
       \lambda_i(\theta)\EE_\theta g(Y)
       = \EE_\theta\bigl[N_i g(Y-z_i)\bigr]
   \end{align}
   for every bounded Borel function $g\colon\RR\to\RR$.
   Indeed, it suffices to condition on all $N_j$ with $j\ne i$ and use
   $k\PP_\theta(N_i=k)=\lambda_i(\theta)\PP_\theta(N_i=k-1)$ for $k\ge1$.
   Taking $g(y)=\indicator\{f(y+z_i)\ne f(y)\}$ for each $i$, we obtain
   \begin{align}
    \label{eq: Russo formula for finite Poisson measure}
        \frac{d}{d\theta}\mu_\theta(f)
        &=s_f \EE_\theta \sum_{i=1}^n |z_i| \lambda_i(\theta) \indicator\{f(Y+z_i)\ne f(Y)\} =s_f \EE_\theta \sum_{i=1}^n |z_i|N_i \indicator\{f(Y)\ne f(Y-z_i)\}.
   \end{align}
   In the last expectation, each pivotal jump is counted with weight equal to its absolute size. For generalization of the above discussion to arbitrary Poisson processes, we refer an interested reader to~\cite{last2014perturbation}.
   
   After necessary preliminaries, we extend both formulas to infinitely divisible random variables.

   \begin{lemma}[Moment criterion]
    \label{lemma: tilted first moment}
    Let $(X_t)_{t \ge 0}$ be a L\'evy process with L\'evy measure $\nu$ and put $Y=X_1$. For every $\theta\in\RR$,
    \[
        \EE\bigl[(1+|Y|)e^{-\theta Y}\bigr]<\infty
        \quad\Longleftrightarrow\quad
        \int_{|z|\ge1}(1+|z|)e^{-\theta z}\,\nu(dz)<\infty.
    \]
   \end{lemma}

   \begin{proof}
    The function $h(z)=(1+|z|)e^{-\theta z}$ is locally bounded and satisfies $h(x+y)\le h(x)h(y)$.
    Thus the assertion follows from~\cite[Theorem~2.1(a,e)]{berger2022levy} with $t=1$.
   \end{proof}

   \begin{lemma}[{\cite[Theorems~3.8,3.9]{kyprianou2006introductory}}]
    \label{lemma: Esscher transform}
    Let $X$ be a L\'evy process with triple $(c,\sigma^2,\nu)$ and put $Y=X_1$.
    Suppose that $\theta\in\RR$ satisfies $\int_{|z|\ge1}e^{-\theta z}\,\nu(dz)<\infty$.
    Then $L(\theta)<\infty$. Under the probability measure $\PP_\theta$ defined by
    \[
        \frac{d\PP_\theta}{d\PP}=\frac{e^{-\theta Y}}{L(\theta)},
    \]
    the process $(X_t)_{0\le t\le1}$ is a L\'evy process with triple $(c_\theta,\sigma^2,\nu_\theta)$, where
    \[
        c_\theta=c-\theta\sigma^2+\int_{0<|z|<1}z(e^{-\theta z}-1)\,\nu(dz),
        \qquad \nu_\theta(dz)=e^{-\theta z}\nu(dz).
    \]
   \end{lemma}

%    \begin{proof}
%     By~ with $h(z)=e^{-\theta z}$, we have $\EE e^{-\theta X_t}<\infty$ for every $t>0$.
%     On $[0,1]$, the change of measure from $\PP$ to $\PP_\theta$ is the Esscher transform with parameter $\beta=-\theta$.
%     The assertion follows from~\cite[Theorem~3.9, p.~78]{kyprianou2006introductory}, where the drift parameter $a$ equals $-c$ in the convention of Theorem~\ref{theorem: Levy-Khintchine representation}.
%    \end{proof}

   In particular, by Lemma~\ref{lemma: tilted first moment}, the hypothesis of Lemma~\ref{lemma: Esscher transform} holds whenever $\EE[(1+|Y|)e^{-\theta Y}]<\infty$.

   Now, we are ready to extend the above theory to infinitely divisible distributions. For a corresponding result for real-valued smooth functions, we refer the reader to~\cite[Chapter 3]{arras2019stein}.

   \begin{lemma}
    \label{lemma: Russo formula for Levy processes}
    Let $X$ be a L\'evy process with triple $(c,\sigma^2,\nu)$ and put $Y=X_1$.
    Suppose that $\EE[(1+|Y|)e^{-\theta Y}]<\infty$ for every $\theta$ in a nondegenerate interval $I$. For $\theta\in I$, put
    \[
        \frac{d\PP_\theta}{d\PP}=\frac{e^{-\theta Y}}{L(\theta)},
        \qquad \nu_\theta(dz)=e^{-\theta z}\nu(dz).
    \]
    Let $\mu_\theta$ be the law of $Y$ under $\PP_\theta$. Then for every monotone function $f\colon\RR\to\{0,1\}$, we have
    \begin{align}
    \label{eq: Russo formula for Levy processes}
        \frac{d}{d\theta}\mu_\theta(f)
        &=-\operatorname{Cov}_\theta(Y,f(Y))\notag\\
        &=s_f\left(\sigma^2p_\theta(a)+\int_{\RR\setminus\{0\}}|z|\,\PP_\theta(f(Y+z)\ne f(Y))\,\nu_\theta(dz)\right)\notag\\
        &=s_f\left(\sigma^2p_\theta(a)+\EE_\theta\sum_{0<s\le1}|\Delta X_s|\,\indicator\{f(Y)\ne f(Y-\Delta X_s)\}\right).
    \end{align}
    If $\sigma>0$ and $f$ is nonconstant, $p_\theta$ denotes the  continuous density of $\mu_\theta$ and $a$ is the unique point of discontinuity of $f$.
    Otherwise the term $\sigma^2p_\theta(a)$ is omitted. At any endpoint belonging to $I$ the derivative is one-sided.
   \end{lemma}

   \begin{proof}
    We may assume that $f$ is nonconstant. For $\theta\in[u,v]\subseteq I$, we have
    $|Y|e^{-\theta Y}\le |Y|(e^{-uY}+e^{-vY})$. Thus we may differentiate under the expectation to obtain
    \[
        \frac{d}{d\theta}\mu_\theta(f)
        =\frac{d}{d\theta}\frac{\EE[f(Y)e^{-\theta Y}]}{L(\theta)}
        =-\EE_\theta[Yf(Y)]+\EE_\theta Y\,\EE_\theta f(Y)
        =-\operatorname{Cov}_\theta(Y,f(Y)).
    \]

    Fix $\theta\in I$. By Lemma~\ref{lemma: tilted first moment},
    \[
        \int_{|z|\ge1}(1+|z|)\,\nu_\theta(dz)
        =\int_{|z|\ge1}(1+|z|)e^{-\theta z}\,\nu(dz)<\infty.
    \]
    Recall that $X_t$ is the value at time $t$ of the L\'evy process $X$ in the statement, so that $X_1=Y$.
    By Lemma~\ref{lemma: Esscher transform}, the restriction of $X$ to $[0,1]$ remains a L\'evy process under $\PP_\theta$ with triple $(c_\theta,\sigma^2,\nu_\theta)$.
    We use the L\'evy--It\^o decomposition under $\PP_\theta$,
    \[
        Y=c_\theta+G+J_1+M_1,
    \]
    where $G$ is a centered Gaussian random variable of variance $\sigma^2$ independent of the jumps.
    Here and below, $M^\varepsilon$ denotes the martingale in~\eqref{eq: compensated jump martingale} with $\nu$ replaced by $\nu_\theta$, and $M_1$ is the limit of $M_1^\varepsilon$ in $L^2(\PP_\theta)$.

    Suppose first that $\sigma>0$. Put $C=Y-G$ and let $\phi_\sigma$ be the density of $G$.
    Since $C$ and $G$ are independent, conditioning on $C$ gives the density
    $p_\theta(y)=\EE_\theta\phi_\sigma(y-C)$ of $Y$.
    It is continuous by bounded convergence since $\phi_\sigma$ is bounded and continuous.
    Using $x\phi_\sigma(x)=-\sigma^2\phi_\sigma'(x)$ and splitting the integral at the discontinuity $a-C$ of $x\mapsto f(C+x)$, we obtain
    \[
        \EE_\theta\bigl[Gf(Y)\,\big|\,C\bigr]
        =-\sigma^2\int_{\RR}f(C+x)\phi_\sigma'(x)\,dx
        =-s_f\sigma^2\phi_\sigma(a-C),
    \]
    since $f(a+)-f(a-)=-s_f$. Taking expectations gives $-\operatorname{Cov}_\theta(G,f(Y))=s_f\sigma^2p_\theta(a)$.
    If $\sigma=0$, then $G=0$ almost surely.

    For $0<\varepsilon<1$, put $\Lambda=\{z:|z|>\varepsilon\}$ and let $U_\Lambda$ be the sum of the jumps in $\Lambda$ up to time one.
    Since $\nu_\theta(\Lambda)<\infty$, the bound on the large jumps and~\eqref{eq: expected sum over jumps} give
    \[
        \EE_\theta\sum_{\substack{0<s\le1\\ \Delta X_s\in\Lambda}}|\Delta X_s|
        =\int_\Lambda |z|\,\nu_\theta(dz)<\infty,
        \qquad \EE_\theta U_\Lambda=\int_\Lambda z\,\nu_\theta(dz).
    \]

    By the L\'evy--It\^o decomposition, the jumps in $\Lambda$ are independent of $Y-U_\Lambda$.
    Their number $N=N_1(\Lambda)$ is Poisson with mean $\lambda=\nu_\theta(\Lambda)$.
    Suppose that $\lambda>0$. By~\eqref{eq: compound Poisson representation}, given $N=n\ge1$, the jump sizes $\xi_1,\ldots,\xi_n$ are independent with common law $\nu_\theta(\cdot\cap\Lambda)/\lambda$.
    Under this conditioning, $Y-\xi_i$ is the sum of $Y-U_\Lambda$ and the remaining $n-1$ jump sizes.
    Hence it is independent of $\xi_i$ and has the law of $Y$ given $N=n-1$.
    Thus for every Borel function $g$ with $|g(y,z)|\le |z|$,
    \[
        \EE_\theta\!\left[\sum_{i=1}^N g(Y-\xi_i,\xi_i)\,\Big|\,N=n\right]
        =\frac{n}{\lambda}\int_\Lambda \EE_\theta\bigl[g(Y,z)\,\big|\,N=n-1\bigr]\,\nu_\theta(dz).
    \]
    Multiplying by $\PP_\theta(N=n)$, using $n\PP_\theta(N=n)=\lambda\PP_\theta(N=n-1)$ and summing over $n\ge1$ gives the Mecke formula (cf.~\eqref{eq: simplie Mecke}) for the jumps of $X_t$ in $\Lambda$:
    \[
        \EE_\theta\sum_{\substack{0<s\le1\\ \Delta X_s\in\Lambda}}
        g(Y-\Delta X_s,\Delta X_s)
        =\int_\Lambda \EE_\theta g(Y,z)\,\nu_\theta(dz).
    \]
    If $\lambda=0$, both sides vanish.

    For $g(y,z)=zf(y)$ the right-hand side equals $\EE_\theta U_\Lambda\,\EE_\theta f(Y)$.
    Subtracting $\EE_\theta[U_\Lambda f(Y)]$ from both sides, we obtain
    \begin{align}
    \label{eq: covariance of truncated jump sum}
        -\operatorname{Cov}_\theta(U_\Lambda,f(Y))
        &=\EE_\theta\sum_{\substack{0<s\le1\\ \Delta X_s\in\Lambda}}
          \Delta X_s\bigl[f(Y-\Delta X_s)-f(Y)\bigr]\notag\\
        &=s_f\EE_\theta\sum_{\substack{0<s\le1\\ \Delta X_s\in\Lambda}}
          |\Delta X_s|\,\indicator\{f(Y)\ne f(Y-\Delta X_s)\}\notag\\
        &=s_f\int_\Lambda |z|\,\PP_\theta(f(Y+z)\ne f(Y))\,\nu_\theta(dz).
    \end{align}
    The second equality follows from monotonicity, and the last one follows from the Mecke formula with $g(y,z)=|z|\,\indicator\{f(y+z)\ne f(y)\}$.

    Finally, by~\eqref{eq: compensated jump martingale}, we have
    \[
        U_\Lambda=J_1+M_1^\varepsilon+\int_{\varepsilon<|z|<1}z\,\nu_\theta(dz).
    \]
    We apply~\eqref{eq: second moment of compensated jumps} under $\PP_\theta$ with $t=1$ and $\nu$ replaced by $\nu_\theta$.
    We let $\delta\downarrow0$ with $\varepsilon$ fixed. Using $M_1^\delta\to M_1$ in $L^2(\PP_\theta)$ on the left and monotone convergence on the right, we obtain
    \[
        \EE_\theta(M_1-M_1^\varepsilon)^2
        =\int_{0<|z|\le\varepsilon}z^2\,\nu_\theta(dz)\to0
        \qquad\text{as }\varepsilon\downarrow0
    \]
    by~\eqref{eq: integrability of Levy measure}. Since $M_1$ and $M_1^\varepsilon$ are centered and $|f|\le1$, the Cauchy--Schwarz inequality gives
    \begin{align*}
        \bigl|\operatorname{Cov}_\theta(Y,f(Y))-\operatorname{Cov}_\theta(G+U_\Lambda,f(Y))\bigr|
        &=\bigl|\EE_\theta[(M_1-M_1^\varepsilon)f(Y)]\bigr|\\
        &\le\bigl(\EE_\theta(M_1-M_1^\varepsilon)^2\bigr)^{1/2}\to0.
    \end{align*}
    Since $f$ is nonconstant, $s_f^2=1$. Multiplying~\eqref{eq: covariance of truncated jump sum} by $s_f$, we express $-s_f\operatorname{Cov}_\theta(U_\Lambda,f(Y))$ both as the expectation of a sum of nonnegative terms and as the integral of a nonnegative function.
    In both expressions only $\Lambda$ depends on $\varepsilon$. As $\varepsilon\downarrow0$, $\Lambda$ increases to $\RR\setminus\{0\}$, so we may pass to the limit under the expectation and the integral by monotone convergence.
    Multiplying by $s_f$ again and adding the Gaussian term $-\operatorname{Cov}_\theta(G,f(Y))=s_f\sigma^2p_\theta(a)$ gives~\eqref{eq: Russo formula for Levy processes}.
   \end{proof}

   We finish this section by the following lemma, which we will use to compute the normalizing factor of the tilt.

   \begin{lemma}
    \label{lemma: Levy-Khintchine upper half-plane}
    Let $U$ be an integrable infinitely divisible random variable with mean $m$,
    Gaussian variance $\sigma^2$ and L\'evy measure $\nu_U$.
    Suppose that its jumps are bounded below by $-b$ for some $b\ge0$.
    For every $u\in\bbC$ with $\operatorname{Im}u\ge0$, we have $\EE|e^{iuU}|<\infty$ and
    \[
        \EE e^{iuU}=\exp\left(imu-\frac{\sigma^2u^2}{2}
        +\int_{\RR\setminus\{0\}}(e^{iuz}-1-iuz)\,\nu_U(dz)\right),
    \]
    where the integral converges absolutely. In particular, for every $\theta\ge0$,
    \begin{equation}\label{eq:laplace}
        \psi_U(\theta)=\log L_U(\theta)=\log\EE e^{-\theta U}
        =-m\theta+\frac{\sigma^2\theta^2}{2}
        +\int_{\RR\setminus\{0\}}(e^{-\theta z}-1+\theta z)\,\nu_U(dz)<\infty.
    \end{equation}
   \end{lemma}

   \begin{proof}
    Write $U=X_1$ for a L\'evy process $X$ with triple $(c,\sigma^2,\nu_U)$ as in
    Theorem~\ref{theorem: Levy-Khintchine representation}.
    Using the extension of L\'evy--Khintchine formula~\cite[Theorem~25.17]{ken1999levy} to complex $u$, we get that
    if $u\in\bbC$ satisfies $\int_{|z|\ge1}e^{-z\operatorname{Im}u}\,\nu_U(dz)<\infty$,
    then $\EE|e^{iuU}|<\infty$ and
    \[
        \EE e^{iuU}=\exp\left(icu-\frac{\sigma^2u^2}{2}
        +\int_{\RR\setminus\{0\}}\bigl(e^{iuz}-1-iuz\indicator\{|z|<1\}\bigr)\,\nu_U(dz)\right),
    \]
    where the integral converges absolutely. For $\operatorname{Im}u\ge0$, the jump bound and~\eqref{eq: integrability of Levy measure} give
    \[
        \int_{|z|\ge1}e^{-z\operatorname{Im}u}\,\nu_U(dz)
        \le e^{b\operatorname{Im}u}\nu_U(\{|z|\ge1\})<\infty.
    \]

    Since $U$ is integrable, \eqref{eq: expected sum over jumps} and Lemma~\ref{lemma: tilted first moment}
    at $\theta=0$ give
    \[
        \EE|J_1|\le\EE\sum_{\substack{0<s\le1\\|\Delta X_s|\ge1}}|\Delta X_s|
        =\int_{|z|\ge1}|z|\,\nu_U(dz)<\infty.
    \]
    Applying~\eqref{eq: expected sum over jumps} to $f(z)=z$ on $|z|\ge1$ and taking expectations
    in the L\'evy--It\^o decomposition gives $\int_{|z|\ge1}z\,\nu_U(dz)=\EE J_1=m-c$.
    Thus we can compensate the large jumps as well by subtracting $iuz$ from the integrand on $|z|\ge1$
    and replacing $icu$ by $imu$ in the exponent (see also~\cite[Section~8.4, (8.8)]{papapantoleon2008introduction}).
    This proves the first identity. Setting $u=i\theta$ and taking the real logarithm gives~\eqref{eq:laplace}.
   \end{proof}

   \paragraph{Tilting and extremal laws.} Let us illustrate the application of tilting to the study of extremal distrbutions satisfying some inequalities.
   In the setting of Lemma~\ref{prop:thirteen}, consider a subsequence along which $R_k\to\infty$ and put $S_k=T_k/R_k$.
   For $\lambda>0$, let $N_\lambda$ denote a Poisson random variable with mean $\lambda$.

   By Theorem~\ref{theorem: chi-LMS-resolution} and the assumptions of Lemma~\ref{prop:thirteen}, $\PP(T_k<0)\to 1-\rho=e^{-1}$.
   By the definition of $R_k$ and since $\EE T_k \le - \beta + o(1) <0$ for all sufficiently large $k$, we have
   \[
       \EE(S_k)_-=\PP(T_k<0),\qquad
       \EE|S_k|=\EE S_k+2\EE(S_k)_-\le 2\PP(T_k<0).
   \]
   Since $Z_{k,i}/R_k\ge-1/R_k\to0$, Corollary~\ref{corollary: iid sum lower bounded convergence} gives a further subsequence along which $S_k\overset{d}{\rightarrow}\starLimit$.
   The limit $\starLimit$ is integrable and infinitely divisible and has no negative jumps.
   By~\eqref{eq: iid sum negative part and mean} and Lemma~\ref{lemma: portmanteau} applied to $(-\infty,0)$, we obtain
   \[
       \EE(\starLimit)_-=e^{-1},\qquad \EE\starLimit\le0,\qquad
       \PP(\starLimit<0)\le e^{-1}.
   \]
   The law of $N_1-1$ gives equality in both inequalities. To show that this is the only possible law of $\starLimit$, we will prove the reverse inequality $\PP(\starLimit<0)\ge e^{-1}$ and characterize the case of equality.
   We first record estimates for the probability of a negative value under the tilt. We will also use them when $R_k$ is bounded.

   \begin{lemma}
    \label{lemma: bounds on the tilted probability}
    Let $Y$ be an integrable random variable with $p=\PP(Y<0)>0$.
    Put $r=\EE[-Y\,\big|\,Y<0]$ and $m=\EE Y$.
    For $\theta\ge0$, write
    \begin{align}
    \label{eq: tilted probability of a negative value}
        L(\theta)=\EE e^{-\theta Y},\qquad
        q(\theta)=\PP_\theta(Y<0)=\frac{\EE[e^{-\theta Y}\indicator\{Y<0\}]}{L(\theta)},
    \end{align}
    where $q(\theta)$ is defined whenever $L(\theta)<\infty$. For every such $\theta$,
    \begin{align}
    \label{eq: conditional Jensen under the tilt}
        L(\theta)q(\theta)
        =p\,\EE[e^{-\theta Y}\,\big|\,Y<0]\ge pe^{r\theta}.
    \end{align}
    If $L$ is finite on $[0,\infty)$, then $q(0)=p$ and $q(\theta)\to1$ as $\theta\to\infty$.

    Suppose now that $Y=X_1$ for a L\'evy process $X=(X_t)_{t\ge0}$ with triple $(c,\sigma^2,\nu)$ and jumps bounded below by $-b$ for some $b\ge0$.
    Then $L$ is finite and $q$ is differentiable on $[0,\infty)$, with a right derivative at zero.
    Put $f(y)=\indicator\{y<0\}$ and $A_z=\{f(Y+z)\ne f(Y)\}$ for $z\ne0$.
    With $\nu_\theta(dz)=e^{-\theta z}\nu(dz)$, we have for every $\theta\ge0$
    \begin{align}
    \label{eq: derivative of the tilted probability}
        q'(0)&=-\operatorname{Cov}(Y,f(Y))=p(r+m),\notag\\
        q'(\theta)&=\sigma^2p_\theta(0)+\int_{\RR\setminus\{0\}}|z|\,\PP_\theta(A_z)\,\nu_\theta(dz).
    \end{align}
    Moreover, writing $z_-=\max\{-z,0\}$, we have
    \begin{align}
    \label{eq: upper bound on the tilted derivative}
        L(\theta)q'(\theta)
        \le\sigma^2p_0(0)+\int_{\RR\setminus\{0\}}|z|e^{\theta z_-}\,\PP(A_z)\,\nu(dz)
        \le e^{b\theta}q'(0).
    \end{align}
    Here $p_\theta$ denotes the continuous density of $Y$ under $\PP_\theta$ if $\sigma>0$.
    If $\sigma=0$, the Gaussian terms are omitted.
   \end{lemma}

   \begin{proof}
    The bound in~\eqref{eq: conditional Jensen under the tilt} follows from Jensen's inequality conditional on $\{Y<0\}$.
    We have $q(0)=p$. As $\theta$ increases, the tilt assigns more weight to negative values of $Y$ and less to positive ones.
    To see that $q(\theta)\to1$, we use~\eqref{eq: conditional Jensen under the tilt} to obtain
    \[
        0\le 1-q(\theta)
        =\frac{\EE[e^{-\theta Y}\indicator\{Y\ge0\}]}{L(\theta)}
        \le\frac{1-p}{L(\theta)}
        \le\frac{1-p}{p}e^{-r\theta}.
    \]
    Since $r>0$, this gives $q(\theta)\to1$ whenever $L$ is finite on $[0,\infty)$.

    Now let $Y=X_1$ as in the second part of the lemma.
    For $\theta\ge0$, we have $e^{-\theta z}\le e^{b\theta}$ for $\nu$-almost every $z$.
    Since $Y$ is integrable, Lemma~\ref{lemma: tilted first moment} applied first at $0$ and then at $\theta$ gives $\EE[(1+|Y|)e^{-\theta Y}]<\infty$.
    Thus we may apply Lemma~\ref{lemma: Russo formula for Levy processes} on $[0,\infty)$.
    Since $s_f=1$ and $\mu_\theta(f)=q(\theta)$, formula~\eqref{eq: Russo formula for Levy processes} gives~\eqref{eq: derivative of the tilted probability}, where we used
    $-\EE[Yf(Y)]=\EE Y_-=pr$.

    To prove~\eqref{eq: upper bound on the tilted derivative}, recall that $L(\theta)\PP_\theta(A_z)=\EE[e^{-\theta Y}\indicator_{A_z}]$ and $\nu_\theta(dz)=e^{-\theta z}\nu(dz)$.
    If $\sigma>0$, the continuous densities satisfy $L(\theta)p_\theta(y)=e^{-\theta y}p_0(y)$, so $L(\theta)p_\theta(0)=p_0(0)$.
    Multiplying the formula for $q'(\theta)$ in~\eqref{eq: derivative of the tilted probability} by $L(\theta)$, we obtain
    \[
        L(\theta)q'(\theta)
        =\sigma^2p_0(0)+\int_{\RR\setminus\{0\}}|z|\,\EE[e^{-\theta(Y+z)}\indicator_{A_z}]\,\nu(dz).
    \]
    On $A_z$, we have $Y<0\le Y+z$ if $z>0$ and $Y+z<0\le Y$ if $z<0$.
    In either case $Y+z\ge-z_-$, so $e^{-\theta(Y+z)}\le e^{\theta z_-}$. This proves the first inequality in~\eqref{eq: upper bound on the tilted derivative}.
    Finally, $z_-\le b$ for $\nu$-almost every $z$. Bounding $e^{\theta z_-}$ by $e^{b\theta}$ and using~\eqref{eq: derivative of the tilted probability} at $\theta=0$ gives the last inequality.
   \end{proof}

   We now use these estimates to bound $q(0)$ from below when $r>b$.

   \begin{lemma}
    \label{lemma: lower bound on the probability of a negative value}
    Let $Y$ be an integrable infinitely divisible random variable with jumps bounded below by $-b$ for some $b\ge0$.
    Suppose that $p=\PP(Y<0)>0$ and put
    \[
        r=\EE[-Y\,\big|\,Y<0],\qquad m=\EE Y.
    \]
    Suppose that $r>b$. Then
    \begin{align}
    \label{eq: lower bound on the probability of a negative value}
        p\ge\exp\left(-\frac{r+m}{r-b}\right).
    \end{align}
    If $p<1$, equality holds in~\eqref{eq: lower bound on the probability of a negative value} if and only if $b=0$ and
    \[
        Y\overset{d}{=}r(N_\lambda-1),
        \qquad \lambda=1+m/r>0.
    \]
   \end{lemma}

   \begin{proof}
    Since $Y$ is infinitely divisible, we may take $Y=X_1$ for a L\'evy process $X$ with jumps bounded below by $-b$.
    Let $L$ and $q$ be as in~\eqref{eq: tilted probability of a negative value}.
    By Lemma~\ref{lemma: bounds on the tilted probability}, $q(0)=p$ and $q(\theta)\to1$ as $\theta\to\infty$.
    Combining~\eqref{eq: upper bound on the tilted derivative} with $q'(0)=p(r+m)$ from~\eqref{eq: derivative of the tilted probability} and the lower bound in~\eqref{eq: conditional Jensen under the tilt}, we obtain
    \begin{align}
    \label{eq: upper bound on the logarithmic derivative}
        \frac{d}{d\theta}\log q(\theta)
        =\frac{L(\theta)q'(\theta)}{L(\theta)q(\theta)}
        \le\frac{p(r+m)e^{b\theta}}{L(\theta)q(\theta)}
        \le(r+m)e^{-(r-b)\theta}.
    \end{align}
    Put $\lambda=(r+m)/(r-b)$ and $g(\theta)=\log q(\theta)+\lambda e^{-(r-b)\theta}$.
    By~\eqref{eq: upper bound on the logarithmic derivative},
    \[
        g'(\theta)=\frac{q'(\theta)}{q(\theta)}-(r+m)e^{-(r-b)\theta}\le0.
    \]
    Thus $g$ is nonincreasing and tends to zero since $r>b$ and $q(\theta)\to1$.
    Hence $\log p+\lambda=g(0)\ge0$, proving~\eqref{eq: lower bound on the probability of a negative value}.

    Suppose now that $p<1$ and equality in~\eqref{eq: lower bound on the probability of a negative value} holds. Then $g(0)=0$, and, as $\lim_{\theta \to \infty} g(\theta) = 0$ and $g$ is nonincreasing, we get $g = 0$ identically.
    It follows that $q(\theta)=\exp(-\lambda e^{-(r-b)\theta})$ and, since $g'(\theta)=0$, both inequalities in~\eqref{eq: upper bound on the logarithmic derivative} are equalities.
    Since $\lambda=-\log p>0$, we have $r+m>0$, so the last equality forces $L(\theta)q(\theta)=pe^{r\theta}$.
    By strict convexity of $y\mapsto e^{-\theta y}$ for $\theta>0$, equality in~\eqref{eq: conditional Jensen under the tilt} implies that $Y=-r$ almost surely on $\{Y<0\}$.

    In particular, $Y+r\ge0$ almost surely. Its Laplace transform is
    \[
        L_{Y+r}(\theta)
        =e^{-r\theta}L(\theta)=\frac{p}{q(\theta)}
        =\exp\bigl(\lambda(e^{-(r-b)\theta}-1)\bigr)
        =L_{(r-b)N_\lambda}(\theta).
    \]
    By Lemma~\ref{lemma: uniqueness of Laplace transforms}, $Y+r\overset{d}{=}(r-b)N_\lambda$, and hence $Y\overset{d}{=}(r-b)N_\lambda-r$.
    If $b>0$, then $N_\lambda=1$ gives the negative value $Y = -b\ne-r$ with positive probability, a contradiction.
    Hence $b=0$ and $Y\overset{d}{=}r(N_\lambda-1)$ with $\lambda=1+m/r$.
    Conversely, for this law and $b=0$, we have $p=\PP(N_\lambda=0)=e^{-\lambda}$, as required.
   \end{proof}

   We now apply Lemma~\ref{lemma: lower bound on the probability of a negative value} to $\starLimit$ with $b=0$.
   Put $p=\PP(\starLimit<0)$ and $m=\EE\starLimit$. Since $\EE(\starLimit)_-=e^{-1}>0$, we have $p>0$ and $r=e^{-1}/p$.
   Using $p\le e^{-1}$ and $m\le0$, we obtain
   \[
       e^{-1}\ge p\ge \exp(-1-m/r)\ge e^{-1}.
   \]
   Thus $p=e^{-1}$, $m=0$ and $r=1$. By the equality case, $\starLimit\overset{d}{=}N_1-1$.

   \paragraph{Limiting probability of nonnegtive sums.} We complete the preliminaries section by extending the celebrated result of Chi et al.~\cite{csw} to infinitely divisible random variables. First, we recall the result.

   \begin{theorem}[{\cite[Theorem~1.2]{csw}}]
    \label{theorem: chi-LMS-resolution}
    Fix $k \ge 1$ and $0 \le x \le 1/k$. Let $X_1, \ldots, X_k$ be i.i.d. non-negative random variables such that $\EE X_i \le x$. Then, we have
    \begin{align*}
        \PP \left (X_1 + \ldots + X_k  \ge 1 \right ) \le \max \{1 - (1 - x)^k, (kx)^k\}.
    \end{align*}
    \end{theorem}

    Theorem~\ref{theorem: chi-LMS-resolution} resolves the conjecture of
    {\L}uczak, Mieczkowska and \v{S}ileikis~\cite{lms}.
    Chi et al.~\cite[Theorem~1.2]{csw} also show that equality can hold only if
    the common law of the $X_i$ is one of the two laws
    \[
        \mu_{\mathrm{star}}=(1-x)\delta_0+x\delta_1
        \qquad\text{and}\qquad
        \mu_{\mathrm{clique}}=(1-kx)\delta_0+kx\delta_{1/k}.
    \]
    Both laws have mean $x$. Under $\mu_{\mathrm{star}}$, the event $\{X_1+\cdots+X_k\ge 1\}$
    occurs precisely when at least one $X_i$ is positive. Under $\mu_{\mathrm{clique}}$,
    it occurs precisely when all $k$ variables are positive. By independence, the respective
    probabilities are $1-(1-x)^k$ and $(kx)^k$.

    For our purposes, it is natural to pass the limit $k \to \infty$. In this case, if $\sum_{i = 1}^k X_i$ converges after proper scaling and shifting, then the above theorem transfers the probability upper bound to the upper bound on probability, that the limiting infinitely divisible random variable is non-negative. As any infinitely divisible random variable can be presented as the sum of $k$ i.i.d. random variables, we get the following lemma.

    \begin{lemma}\label{p13:levy-cap}
    Let $D$ be an integrable infinitely divisible random variable
    with mean $m<0$ and jumps bounded below by $-1$. Then
    \begin{equation}\label{p13:cap}
        \PP(D\ge0)\le\max\{\rho,e^m\}.
    \end{equation}
    Moreover, if $m<-\beta$, then $\PP(D\ge0)<\rho$.
\end{lemma}

\begin{proof}
    Let $L$ be a L\'evy process with $L_1\overset{d}{=}D$
    and L\'evy measure $\nu_D$. For $i\in[k]$, put
    \[
        U_{k,i}=L_{i/k}-L_{(i-1)/k}.
    \]
    The random variables $U_{k,1},\ldots,U_{k,k}$ are i.i.d.,
    $\sum_{i=1}^k U_{k,i}=L_1$, and $k\EE U_{k,1}=m$.
    By Theorem~\ref{theorem: triangular array theorem},
    $k\cL(U_{k,1})$ converges vaguely to $\nu_D$ on
    $\overline{\RR}\setminus\{0\}$.

    Put $g(y)=e^{-y}-1+y$. By Lemma~\ref{lemma: Levy-Khintchine upper half-plane},
    $L_D(1)<\infty$. Since
    $\EE e^{-U_{k,1}}=L_D(1)^{1/k}$, we have
    \[
        k\EE g(U_{k,1})
        =k\bigl(L_D(1)^{1/k}-1\bigr)+m=O(1).
    \]
    Since $\nu_D((-\infty,-1))=0$, vague convergence gives $k\PP(U_{k,1}<-1-t)\to0$ for every $t>0$.
    Moreover, since $g$ is nonnegative and decreasing on
    $(-\infty,0)$,
    \[
        k\PP(U_{k,1}<-1-t)
        \le\frac{k\EE g(U_{k,1})}{g(-1-t)}
        =O\left(\frac1{e^{1+t}-2-t}\right).
    \]
    Since the function $t\mapsto(e^{1+t}-2-t)^{-1}$
    is integrable on $(0,\infty)$, dominated convergence gives
    \begin{equation}\label{p13:clipping}
        k\EE(-1-U_{k,1})_+
        =\int_0^\infty k\PP(U_{k,1}<-1-t)\,dt
        \to0.
    \end{equation}

    Put $V_{k,i}=(1+U_{k,i})_+/k$ for $i\in[k]$.
    By \eqref{p13:clipping}, the nonnegative i.i.d.\
    random variables $V_{k,1},\ldots,V_{k,k}$ have mean
    \[
        x_k=\EE V_{k,1}
        =\frac1k+\frac{m+k\EE(-1-U_{k,1})_+}{k^2}
        =\frac1k+\frac{m+o(1)}{k^2}.
    \]
    Since $m<0$, we have $x_k\le1/k$ for all sufficiently
    large $k$. Moreover,
    \[
        \sum_{i=1}^k V_{k,i}
        \ge 1+\frac1k\sum_{i=1}^k U_{k,i}
        =1+\frac{L_1}{k}.
    \]
    By Theorem~\ref{theorem: chi-LMS-resolution},
    \[
        \PP(D\ge0)
        \le\PP\left(\sum_{i=1}^k V_{k,i}\ge1\right)
        \le\max\{1-(1-x_k)^k,(kx_k)^k\}.
    \]
    As $k\to\infty$, we have $(1-x_k)^k\to e^{-1}$
    and $(kx_k)^k\to e^m$, proving \eqref{p13:cap}.

    Suppose now that $m<-\beta$ and $\PP(D\ge0)=\rho$.
    Let $N_\varepsilon$ be independent of $D$, where
    $0<\varepsilon<-\beta-m$. Since
    $\PP(D<0)=1-\rho>0$, we have
    \[
        \PP(D+N_\varepsilon\ge0)
        =\PP(D\ge0)
        +\int_{(-\infty,0)}
        \PP(N_\varepsilon\ge-y)\,\cL(D)(dy)
        >\rho.
    \]
    However, $D+N_\varepsilon$ is integrable and infinitely
    divisible, with jumps bounded below by $-1$ and mean
    $m+\varepsilon<-\beta$, contradicting \eqref{p13:cap}.
\end{proof}

\subsection{The second extremal law}\label{sec:rigid}

At the transition $x=1/k-(\beta+o(1))/k^2$, the two extremal examples
for the LMS inequality require different normalizations. For i.i.d.\
random variables $X_1,\ldots,X_k$, we have
\[
    \begin{aligned}
        \sum_{i=1}^k X_i-1
        &\overset{d}{\longrightarrow} N_1-1
        &&\text{if } X_i\sim\mu_{\mathrm{star}},\\
        k\left(\sum_{i=1}^k X_i-1\right)
        &\overset{d}{\longrightarrow} -N_\beta
        &&\text{if } X_i\sim\mu_{\mathrm{clique}}.
    \end{aligned}
\]
We proved the extremality of the first limit using the equality case in
Lemma~\ref{lemma: lower bound on the probability of a negative value}.
The corresponding characterization of the second limit, given in the
following lemma, requires a more involved argument. The rest of this section is dedicated to its proof.

\begin{lemma}\label{p13:bounded-limit}
Let \(X\) be integrable and infinitely divisible, with jumps at least \(-1\).
If \(\EE X\le-\beta\) and \(\PP(X\ge0)\ge\rho\), then \(X\overset{d}{=}-N_{\beta}\).
\end{lemma}

From now on, let $X$ satisfy the assumptions of
Lemma~\ref{p13:bounded-limit}, and let $\nu$ be its
L\'evy measure.

\subsubsection{Extraction of negative unit jumps}\label{sec:unit}

\begin{lemma}\label{p13:unit}
Under the assumptions of Lemma~\ref{p13:bounded-limit},
$\EE X=-\beta$, $\PP(X\ge0)=\rho$, and $\nu(\{-1\})\ge\beta$.
Consequently one can realize $X$ in the form
\begin{equation}\label{p13:split}
 X=Y-N_{\beta},\qquad N_{\beta}\ \text{is independent of }Y,
 \qquad \EE Y=0,
\end{equation}
where $Y$ is integrable and infinitely divisible with jumps at least $-1$.
\end{lemma}

\begin{proof}
By Lemma~\ref{p13:levy-cap}, the assumptions $\EE X\le-\beta$ and
$\PP(X\ge0)\ge\rho$ imply $\EE X=-\beta$ and $\PP(X\ge0)=\rho$.

Let $L$ be a L\'evy process with $L_1\overset{d}{=} X$.
For $1<c<2$, consider the process $cL$ and
replace each jump below $-1$ by a jump of size $-1$.
Writing $J_c=[-1,-1/c)$, we obtain the process
\[
 L'_t=cL_t+\sum_{0<s\le t}(-1-c\Delta L_s)
              \indicator\{\Delta L_s\in J_c\}.
\]
Since $J_c$ is separated from zero, the modification affects only a compound Poisson component of $cL$. Thus $L'$ is a L\'evy process with jumps at least $-1$.
Since
$L'_1\ge cL_1$, we have
$\PP(L'_1\ge0)\ge\rho$. By
Lemma~\ref{p13:levy-cap}, $\EE L'_1\ge-\beta$. Using the mean of a
compound Poisson sum~\eqref{eq: expected sum over jumps}, we obtain
\[
 -\beta\le\EE L'_1=-c\beta+\int_{J_c}(-1-cz)\,\nu(dz).
\]
For $z\in J_c$, we have $0\le -1-cz\le c-1$. Therefore
\begin{equation}\label{eq:unit-mass-bound}
 \beta\le\int_{J_c}\frac{-1-cz}{c-1}\,\nu(dz)\le\nu(J_c).
\end{equation}
As $c$ tends to $1$ from above, the sets $J_c$ decrease to $\{-1\}$ inside the
finite-intensity band $[-1,-1/2]$. Taking the limit in
\eqref{eq:unit-mass-bound} gives $\nu(\{-1\})\ge\beta$ by continuity
from above of $\nu$. Thus $\nu_Y=\nu-\beta\delta_{-1}$ is a L\'evy measure.

Let $(c_X,\sigma_X^2,\nu)$ be the L\'evy triple of $X$.
By the converse part of Theorem~\ref{theorem: Levy-Khintchine representation},
there exists an infinitely divisible random variable $Y$ with L\'evy triple
$(c_X,\sigma_X^2,\nu_Y)$. Take $N_\beta$ independent of $Y$.
Since the compensation term vanishes at $-1$, the L\'evy triple of
$-N_\beta$ is $(0,0,\beta\delta_{-1})$. Adding the two triples gives
$Y-N_\beta\overset{d}{=}X$. Hence $Y$ is integrable with
$\EE Y=\EE X+\beta=0$, and its jumps are at least $-1$ since $\nu_Y\le\nu$.
This proves \eqref{p13:split}.
\end{proof}

For the remainder of Section~\ref{sec:rigid}, fix a realization
$X=Y-N_{\beta}$ as in \eqref{p13:split}. It remains to prove that
$Y=0$ almost surely.

\subsubsection{Variational argument}\label{sec:contact}
As in Lemma~\ref{lemma: bounds on the tilted probability}, put $f(y)=\indicator\{y<0\}$ and, for a real-valued random variable
$U$ and $z\ne0$, write $A_z(U)=\{f(U+z)\ne f(U)\}$. For $z\in\RR$, define
\[
 G(z)=\PP(X+z\ge0)-\PP(X\ge0).
\]
For $z\ne0$, we have $G(z)=\operatorname{sgn}(z)\PP(A_z(X))$,
and we put $Q=\PP(A_{-1}(X))=\PP(0\le X<1)=-G(-1)$.

\begin{lemma} \label{p13:contact-probabilities}
Under the assumptions of Lemma~\ref{p13:bounded-limit}, we have $Q>0$ and
\begin{equation}\label{p13:contact-inequalities}
 G(z)\le Qz\qquad(z\ge-1).
\end{equation}
Moreover,
\begin{equation}\label{eq:contact-equality}
 \PP(A_z(X))=Q|z|\qquad\text{for $\nu$-almost every $z\ne0$}.
\end{equation}
\end{lemma}

\begin{proof}
By Lemma~\ref{p13:unit}, $\EE X=-\beta$, $\PP(X\ge0)=\rho$, and
$\nu(\{-1\})\ge\beta>0$.

We first compute how $\PP(X\ge0)$ changes when we perturb the L\'evy measure
of $X$. Let $\lambda_+$ and $\lambda_-$ be finite nonnegative measures
supported on bounded subsets of $[-1,\infty)$ separated from zero.
Suppose that $\varepsilon_0\lambda_-\le\nu$ for some $\varepsilon_0>0$.
For $0<\varepsilon\le\varepsilon_0$, we replace a compound Poisson component
of $X$ with intensity measure $\varepsilon\lambda_-$ by an independent one
with intensity measure $\varepsilon\lambda_+$. Writing $X_\varepsilon$ for
the resulting random variable, we will show that
\[
    \lim_{\varepsilon\downarrow0}
    \frac{\PP(X_\varepsilon\ge0)-\PP(X\ge0)}{\varepsilon}
    =\int G(z)\,(\lambda_+-\lambda_-)(dz).
\]
By the extremality of $X$, this directional derivative must be nonpositive
whenever the perturbation preserves the mean.

To make this construction precise, let $(c,\sigma^2,\nu)$ be the L\'evy
triple of $X$. Take independent compound Poisson sums $U_+$ and $U_-$ with
intensity measures $\varepsilon\lambda_+$ and $\varepsilon\lambda_-$,
respectively. Since $\log\EE e^{iuU_\pm}=\varepsilon\int(e^{iuz}-1)\,\lambda_\pm(dz)$,
the L\'evy triple of $U_\pm$ is
\[
    \left(\varepsilon\int_{|z|<1}z\,\lambda_\pm(dz),\ 0,\ \varepsilon\lambda_\pm\right).
\]
Since $0\le\nu-\varepsilon\lambda_-\le\nu$, the measure
$\nu-\varepsilon\lambda_-$ also satisfies~\eqref{eq: integrability of Levy measure}.
By the converse part of Theorem~\ref{theorem: Levy-Khintchine representation},
we may therefore take a random variable $C_\varepsilon$, independent of
$(U_+,U_-)$, with L\'evy triple
\[
    \left(c-\varepsilon\int_{|z|<1}z\,\lambda_-(dz),\ \sigma^2,\ \nu-\varepsilon\lambda_-\right).
\]
The L\'evy triples of independent summands add, so
$C_\varepsilon+U_-\overset{d}{=}X$. Thus we may realize $X$ and
$X_\varepsilon$ on the same probability space by setting
\[
    X=C_\varepsilon+U_-,\qquad X_\varepsilon=C_\varepsilon+U_+.
\]
In particular, the L\'evy measure of $X_\varepsilon$ is
$\nu+\varepsilon(\lambda_+-\lambda_-)$.

For each of the sums $U_+$ and $U_-$, the probability
of no jump is $e^{-\varepsilon\lambda_\pm(\RR)}$,
and the probability measure corresponding to exactly
one jump of size $z$ is
$\varepsilon e^{-\varepsilon\lambda_\pm(\RR)}
\lambda_\pm(dz)$.
The probability of at least two jumps is $O(\varepsilon^2)$.
Since $\PP(C_\varepsilon\ne X)\le\PP(U_-\ne0)=O(\varepsilon)$,
the probabilities $\PP(C_\varepsilon+z\ge0)$ and $\PP(X+z\ge0)$
differ by $O(\varepsilon)$ uniformly in $z\in\RR$.
Conditioning on the number of jumps in $U_+$ and $U_-$,
respectively, and using the definition of $G$, we obtain
\begin{subequations}\label{eq:contact-variation}
\begin{align}
 \PP(X_\varepsilon\ge0)-\PP(X\ge0)
 &=\varepsilon\int
 \bigl[\PP(C_\varepsilon+z\ge0)-\PP(C_\varepsilon\ge0)\bigr]
 (\lambda_+-\lambda_-)(dz)+O(\varepsilon^2)\notag\\
 &=\varepsilon\int G(z)(\lambda_+-\lambda_-)(dz)
 +O(\varepsilon^2),\label{eq:contact-prob-change}\\
 \EE X_\varepsilon-\EE X
 &=\varepsilon\int z\,(\lambda_+-\lambda_-)(dz).
 \label{eq:contact-mean-change}
\end{align}
\end{subequations}
If $\int z(\lambda_+-\lambda_-)(dz)=0$, then
$\EE X_\varepsilon=-\beta$ by \eqref{eq:contact-mean-change}. Since
$X_\varepsilon$ is integrable and infinitely divisible with jumps at
least $-1$, \eqref{p13:cap} gives $\PP(X_\varepsilon\ge0)\le\rho$.
Dividing \eqref{eq:contact-prob-change} by $\varepsilon$
and letting $\varepsilon$ tend to zero from above, we obtain
\begin{equation}\label{eq:mean-preserving-variation}
 \int G(z)(\lambda_+-\lambda_-)(dz)\le0.
\end{equation}
Fix $u\in[-1,\infty)\setminus\{0\}$. Take $\lambda_+$
and $\lambda_-$ to be the positive and negative parts
of the signed measure
\[
 \lambda_+-\lambda_-=\delta_u+u\delta_{-1}.
\]
The integral of $z$ against this measure is $u-u=0$.
Since $\lambda_-$ is supported on $\{-1\}$ and
$\nu(\{-1\})\ge\beta>0$ by Lemma~\ref{p13:unit},
we have $\varepsilon\lambda_-\le\nu$ for sufficiently
small $\varepsilon>0$. By
\eqref{eq:mean-preserving-variation},
\[
 G(u)+uG(-1)=G(u)-Qu\le0.
\]
Since $G(0)=0$, this proves
\eqref{p13:contact-inequalities} for every $u\ge-1$. As $u\to\infty$, $G(u)\to1-\rho=\eta>0$, so $Q>0$.

To prove equality at the existing jump sizes, let $J$ be any bounded
Borel subset of $[-1,\infty)\setminus\{0\}$ separated from zero. Take
$\lambda_+$ and $\lambda_-$ to be the positive and negative parts of
\[
 \lambda_+-\lambda_-=-\nu|_J
       -\left(\int_J z\,\nu(dz)\right)\delta_{-1}.
\]
This variation removes a fraction of the jump intensity on $J$ and
adjusts the intensity at $-1$ to preserve the mean. In fact,
$\int z(\lambda_+-\lambda_-)(dz)=0$. The negative part is bounded by
$\nu|_J+|\int_J z\,\nu(dz)|\delta_{-1}$, so
$\varepsilon\lambda_-\le\nu$ for sufficiently small $\varepsilon>0$.
By \eqref{eq:mean-preserving-variation}, using $G(-1)=-Q$,
\[
 \int_J \bigl(Qz-G(z)\bigr)\,\nu(dz)\le0.
\]
By \eqref{p13:contact-inequalities}, the integrand is nonnegative.  Since $J$ was arbitrary, we have $G(z)=Qz$ for $\nu$-almost every $z\ne0$. By the definition of $G$, this proves \eqref{eq:contact-equality}.
\end{proof}

For $z>0$, $A_z(X)\subseteq\{X<0\}$, so \eqref{eq:contact-equality}
gives $Qz=\PP(A_z(X))\le\eta = 1 - \rho$ for $\nu $-almost every $z>0$. Thus the
jumps of $X$ lie in $[-1,d]$, where $d=\eta/Q$.
If the Gaussian variance of $X$ is positive,
then $X$ has a continuous density $p_X$ by
Lemma~\ref{lemma: Russo formula for Levy processes}.
For $0<u\le1$, \eqref{p13:contact-inequalities}
and the definition of $A_z(X)$ give
\[
 \frac1u\int_{-u}^0 p_X(x)\,dx
 =\frac{\PP(A_u(X))}{u}
 \le Q\le
 \frac{\PP(A_{-u}(X))}{u}
 =\frac1u\int_0^u p_X(x)\,dx.
\]
By continuity of $p_X$ at zero, letting $u$ tend
to zero gives $p_X(0)=Q$.

For the remainder of Section~\ref{sec:rigid}, put
$R=\EE[-X\,\big|\, X<0]$. Since the jumps of $X$ lie in $[-1,d]$,
Lemma~\ref{lemma: tilted first moment} shows that $X$ has finite exponential moments of every order. By \eqref{p13:split},
$\operatorname{Var} X=\operatorname{Var} Y+\beta\ge\beta>0$.

\begin{lemma} \label{p13:contact}
We have
\begin{align}
 \operatorname{Var} X&=d(R-\beta),\label{p13:variance}\\
 \operatorname{Var}(X\,\big|\, X<0)&\le(R-\beta)(d+1-R).\label{p13:conditional-coarse}
\end{align}
\end{lemma}

\begin{proof}
Write $L=L_X$, $\psi=\psi_X$, and $q=q_X$.
Let $\sigma^2$ be the Gaussian variance of $X$.
Using $p_X(0)=Q$ when $\sigma^2>0$, we obtain
\[
 q'(0)
 \overset{\eqref{eq: derivative of the tilted probability}}{=}
 \sigma^2 Q+\int |z|\,\PP(A_z(X))\,\nu(dz)
 \overset{\eqref{eq:contact-equality}}{=}
 Q\left(\sigma^2+\int z^2\,\nu(dz)\right)
 =Q\operatorname{Var} X,
\]
where the last equality follows by differentiating \eqref{eq:laplace}
twice at zero. On the other hand, by \eqref{eq: derivative of the tilted probability} and the identities
$\EE X=-\beta$ and $\PP(X<0)=\eta$,
\[
 q'(0)=-\operatorname{Cov}(X,\indicator\{X<0\})=\eta(R-\beta).
\]
Since $d=\eta/Q$, this proves \eqref{p13:variance}.

By \eqref{eq: upper bound on the tilted derivative} with $b=1$, for every $\theta\ge0$,
$L(\theta)q'(\theta)\le e^\theta q'(0)$, with equality at $\theta=0$.
Comparing the right derivatives at zero gives
\begin{equation}\label{eq:H-derivative-bound}
 (Lq')'(0)\le q'(0)=\eta(R-\beta).
\end{equation}
Since $L'=\psi'L$, we have $Lq'=(Lq)'-\psi'Lq$.
Differentiating at zero gives
\[
 (Lq')'(0)=(Lq)''(0)-\psi''(0)(Lq)(0)
                         -\psi'(0)(Lq)'(0).
\]
By the definition of $q$,
$L(\theta)q(\theta)=\EE[e^{-\theta X}\indicator\{X<0\}]$,
so $(Lq)(0)=\eta$, $(Lq)'(0)=\eta R$, and
$(Lq)''(0)=\eta\EE[X^2\,\big|\, X<0]$.
Using $\psi'(0)=-\EE X=\beta$ and $\psi''(0)=\operatorname{Var} X$, we obtain
\[
 \begin{aligned}
 (Lq')'(0)
 &=\eta\EE[X^2\,\big|\, X<0]-\eta\operatorname{Var} X-\beta\eta R\\
 &=\eta\bigl(\operatorname{Var}(X\,\big|\, X<0)+R(R-\beta)-\operatorname{Var} X\bigr).
 \end{aligned}
\]
Combining this with \eqref{p13:variance} and \eqref{eq:H-derivative-bound}
gives \eqref{p13:conditional-coarse}.
\end{proof}

\subsubsection{A variance bound}\label{sec:residual}

Recall from \eqref{p13:split} that $X=Y-N$, where $N$
is a Poisson random variable with mean $\beta$,
independent of $Y$, and $\EE Y=0$.
If $Y=0$ almost surely, then $X=-N$ and all the
nonnegative mass of $X$ is concentrated at zero,
so $d=\eta/\rho=1/(e-1)$.

If $Y$ is nonconstant, then $\PP(Y<0)>0$.
Since $\PP(X\ge0)=\PP(N=0)=\rho$, the loss of
probability on the event $\{N=0,Y<0\}$ must be
compensated by the event $\{N\ge1,Y\ge N\}$.
This requires $Y$ to take sufficiently large positive values.
Recall that $
    d=\frac{\eta}{\rho-\PP(X\ge1)}.$
Thus a larger value of $d$ corresponds to a larger
value of $\PP(X\ge1)$.
The following lemma shows that if $Y$ is nonconstant,
then $d>4/3$.

\begin{lemma}\label{p13:entry}
Suppose that $Y$ in \eqref{p13:split} is nonconstant. Then
\begin{equation}\label{eq:unscaled-entry-bounds}
 d>\frac{4}{3},\qquad \operatorname{Var} X\le d(d+1-\beta).
\end{equation}
\end{lemma}

\begin{proof}

Since $\operatorname{Var} X>0$, \eqref{p13:variance} gives $R>\beta$.
By \eqref{p13:conditional-coarse}, we have $R\le d+1$.
Hence, by \eqref{p13:variance}, $
 \operatorname{Var} X=d(R-\beta)\le d(d+1-\beta).$
It remains to prove $d>4/3$.

Put $p=\PP(Y<0)$, $r=\EE[-Y\,\big|\, Y<0]$, and
$\alpha=p/\eta$. Since $Y$ is centered and nonconstant, $p>0$.
As $X=Y-N$ and $N\ge0$, we have $\{Y<0\}\subseteq\{X<0\}$,
so $\alpha=\PP(Y<0\,\big|\, X<0)$. Conditioning on $N$ and using the independence of $Y$ and $N$,
we obtain $
 e^{-\beta}=\PP(Y\ge N)
 =e^{-\beta}\sum_{j\ge0}\frac{(\beta)^j}{j!}\PP(Y\ge j).$
Since $\PP(Y\ge0)=1-p$, $0<\beta<1$, and
$\EE Y_+=\EE Y_-=pr$, we obtain
\[
 p=\sum_{j\ge1}\frac{(\beta)^j}{j!}\PP(Y\ge j)
 \le\beta\sum_{j\ge1}\PP(Y\ge j)
  =\beta\EE\lfloor Y_+\rfloor\le\beta pr.
\]
Thus $r\ge1/\beta>1$. By Lemma~\ref{p13:unit}, $Y$ is integrable and
infinitely divisible, with mean zero and jumps at least $-1$. Applying
Lemma~\ref{lemma: lower bound on the probability of a negative value} with $b=1$ and $m=0$ gives
$p\ge e^{-r/(r-1)}$. We use the numerical bounds
\begin{equation}\label{eq:numerical-constants}
 \frac{19}{7}<e<\frac{68}{25},\qquad
 \frac{11}{24}<\beta<\frac{23}{50}.
\end{equation}
In particular, $\beta/(1-\beta)<6/7$ and
$e^{-6/7}=e^{-1}e^{1/7}>(25/68)(8/7)>5/12$.
Since $\alpha=p/\eta$ and $r\ge1/\beta>50/23>13/6$, we obtain
\begin{equation}\label{eq:residual-failure-bounds}
 \alpha\ge e^{-1/(r-1)}\ge e^{-\beta/(1-\beta)}>\frac5{12},
 \qquad r>\frac{13}{6}.
\end{equation}

We next bound $\alpha$ from below in terms of $d$.
By independence of $Y$ and $N$ and the Poisson identity
$j\PP(N=j)=\beta\PP(N=j-1)$ for $j\ge1$,
\begin{equation}\label{eq:residual-poisson-identity}
 \EE[N\indicator\{Y\ge N\}]
=\sum_{j\ge1}j\PP(N=j)\PP(Y\ge j)
=\beta\sum_{j\ge0}\PP(N=j)\PP(Y\ge j+1)
 =\beta\PP(X\ge1).
\end{equation}
By independence of $Y$ and $N$, we have
$\PP(Y\ge N\,\big|\, N=j)=\PP(Y\ge j)$.
Since $j\mapsto j$ is increasing and
$j\mapsto\PP(Y\ge j)$ is nonincreasing,
the covariance inequality for oppositely monotone
functions, applied under the conditional law of $N$
given $N\ge1$, gives
\begin{equation}\label{eq:residual-poisson-cov}
 \EE[N\indicator\{Y\ge N\}\,\big|\, N\ge1]
 \le\EE[N\,\big|\, N\ge1]\PP(Y\ge N\,\big|\, N\ge1).
\end{equation}
By independence of $Y$ and $N$,
$\PP(X\ge0,N=0)=\rho(1-p)$, so
$\PP(X\ge0,N\ge1)=\rho p$.
Moreover, $\EE[N\,\big|\, N\ge1]=\beta/\eta$.
Multiplying \eqref{eq:residual-poisson-cov} by
$\PP(N\ge1)=\eta$ and using
\eqref{eq:residual-poisson-identity}, we obtain
\[
 \beta\PP(X\ge1)
 \le\EE[N\,\big|\, N\ge1]\PP(X\ge0,N\ge1)
 =\frac{\beta\rho p}{\eta}.
\]
Since $\alpha=p/\eta$ and $\beta>0$, this gives
$\PP(X\ge1)\le\rho\alpha$.
Thus $Q=\rho-\PP(X\ge1)\ge\rho(1-\alpha)$.
Using $Q=\eta/d$ and $e-1>12/7$ from
\eqref{eq:numerical-constants}, we obtain
\begin{equation}\label{eq:residual-alpha-scale}
 \alpha\ge1-\frac{1}{(e-1)d}>1-\frac{7}{12d}.
\end{equation}

Put $m_0=(d+1-\beta)/2$. By
\eqref{p13:conditional-coarse},
\begin{equation}\label{eq:residual-centered-moment}
 \begin{aligned}
 \EE[(-X-\beta-m_0)^2\,\big|\, X<0]
 &=\operatorname{Var}(X\,\big|\, X<0)+(R-\beta-m_0)^2\\
 &\le(R-\beta)(d+1-R)+(R-\beta-m_0)^2\\
 &=m_0^2.
 \end{aligned}
\end{equation}
Since $\{Y<0\}\subseteq\{X<0\}$ and
$\PP(Y<0\,\big|\, X<0)=\alpha$,
\eqref{eq:residual-centered-moment} gives
\begin{equation}\label{eq:residual-center-lower}
 \begin{aligned}
 m_0^2\ge\alpha\EE[(-X-\beta-m_0)^2\,\big|\, Y<0] &=\alpha\bigl(\beta+\EE[(-Y-m_0)^2\,\big|\, Y<0]\bigr)\\
 &\ge\alpha\bigl(\beta+(r-m_0)^2\bigr).
 \end{aligned}
\end{equation}
The equality in \eqref{eq:residual-center-lower} follows from
$-X-\beta-m_0=(N-\beta)-Y-m_0$,
$\EE N=\operatorname{Var} N=\beta$, and independence of $N$ and $Y$.
The last inequality follows from Jensen's inequality.

If $d\le7/6$, then $m_0<41/48<7/8$ and
$r-m_0>5/4$ by \eqref{eq:numerical-constants}
and \eqref{eq:residual-failure-bounds}.
Using $\alpha>5/12$ in \eqref{eq:residual-center-lower},
we obtain
\[
 \frac{49}{64}>m_0^2>
 \frac5{12}\left(\frac{11}{24}+\frac{25}{16}\right)
 =\frac{485}{576}>\frac{49}{64},
\]
a contradiction. Hence $d>7/6$.

By \eqref{eq:residual-alpha-scale}, we now have
$\alpha>1-7/(12d)>1/2$.
If $d\le4/3$, then $m_0<15/16<1$ and $r-m_0>7/6$.
Using $\alpha>1/2$ in \eqref{eq:residual-center-lower},
we obtain
\[
 \left(\frac{15}{16}\right)^2>m_0^2>
 \frac12\left(\frac{11}{24}+\frac{49}{36}\right)
 =\frac{131}{144}>
 \left(\frac{15}{16}\right)^2,
\]
a contradiction. Hence $d>4/3$.
\end{proof}

\subsubsection{Analysis of variance measure}\label{sec:hybrid}
Put $a=1/d=Q/\eta$, $S=aX$, and $v=\operatorname{Var} S=a^2\operatorname{Var} X>0$.
The jumps of $S$ lie in $[-a,1]$, with $\EE S=-\beta a$ and
$\PP(S<0)=\eta$. If $Y$ is nonconstant, \eqref{eq:unscaled-entry-bounds} gives
\begin{equation}\label{p13:entry-bounds}
 0<a<\frac34,\qquad 0<v\le1+(1-\beta)a.
\end{equation}
Write $L=L_S$, $\psi=\psi_S$, and $q=q_S$.
Let $\mu$ and $\mu^\star$ be the laws of $S$ and
$N_1-1$, respectively. Since both laws assign mass $\eta$ to $(-\infty,0)$,
\begin{equation}\label{p13:hybrid-law}
 \widehat\mu=\mu|_{(-\infty,0)}+\mu^\star|_{[0,\infty)}
\end{equation}
is a probability law. Write $\widehat L$ for its Laplace transform and
$\widehat q$ for its tilted failure probability. With $x=e^{-\theta}$, put
\begin{equation}\label{p13:star-transform}
 D(\theta)=\frac{\EE[e^{-\theta(N_1-1)}\indicator\{N_1\ge1\}]}{\eta}
 =\sum_{j\ge0}\frac{x^j}{(j+1)!}=\frac{e^x-1}{x}.
\end{equation}
By \eqref{p13:hybrid-law}, \eqref{p13:star-transform},
and the definitions of $q$ and $\widehat q$, we have
$\widehat L=Lq+\eta D$ and $\widehat L\widehat q=Lq$.  Define
\begin{equation}\label{p13:hybrid-M}
 M(\theta)=\frac{\widehat L(\theta)}{L(\theta)}
 =\frac{q(\theta)}{\widehat q(\theta)}
 =q(\theta)+\eta D(\theta)e^{-\psi(\theta)}.
\end{equation}
The law of $S$ has all exponential moments by
Lemma~\ref{lemma: tilted first moment}, as does the star law. By
\eqref{p13:hybrid-law}, so does $\widehat\mu$. Thus $q$ and $\widehat q$
are positive and continuously differentiable. Since
$q(0)=\widehat q(0)=\eta$, Lemma~\ref{lemma: bounds on the tilted probability}
applied to both laws gives $q(\theta)\to1$ and $\widehat q(\theta)\to1$
as $\theta\to\infty$. Hence
\begin{equation}\label{eq:hybrid-log-integrals}
 M(0) = 1 \quad \text{ and } \lim_{\theta \to \infty} M(\theta) = 1.
\end{equation}
Put $H(\theta)=L(\theta)q'(\theta)/\eta$. Differentiating
\eqref{p13:hybrid-M} gives
\begin{equation}\label{eq:Mprime}
 M'(\theta)=-\eta e^{-\psi(\theta)}
 [D(\theta)\psi'(\theta)-D'(\theta)-H(\theta)].
\end{equation}
To obtain a contradiction, it is enough to show that $M'(\theta) < 0$ for positive $\theta$ provided $Y$ is nonconstant.

\begin{lemma}\label{lem:comparison}
If $Y$ is nonconstant, then $M'(\theta)<0$ for every $\theta>0$.
\end{lemma}

\begin{proof}
Let $\nu_S$ and $\sigma_S^2$ be the L\'evy measure and Gaussian variance
of $S$. Define the variance measure of $S$ by $\mathcal V(dz)=z^2\nu_S(dz)+\sigma_S^2\delta_0(dz)$. Here $\mathcal{V}(dz)$ characterizes the impact of jumps of intensity $z$ to $\operatorname{Var}(S)$. For example, under the tilt $\theta$, the second derivative of the Laplace log-transform is
\begin{align*}
    \psi''(\theta) = \operatorname{Var}_\theta(S) = \int e^{-\theta z} \mathcal{V}(dz).
\end{align*}
We will use its first derivative instead.
For $\theta\ge0$ and $z\in\RR$, define
\[
 \ell_\theta(z)=\int_0^\theta e^{-uz}\,du
 =\begin{cases}
 \dfrac{1-e^{-\theta z}}{z}, & z\ne0,\\[6pt]
 \theta, & z=0.
 \end{cases}
\]
The measure $\mathcal V$ is supported on $[-a,1]$, and
$\mathcal V(\RR)=\psi''(0)=v$ by \eqref{eq:laplace}.
Differentiating \eqref{eq:laplace} and using
$z^2\ell_\theta(z)=z(1-e^{-\theta z})$ and $\ell_\theta(0)=\theta$, we obtain
\begin{equation}
 \psi'(\theta)=\beta a+\sigma_S^2\theta+\int z(1-e^{-\theta z})\,\nu_S(dz) =\beta a+\int\ell_\theta(z)\,\mathcal V(dz).\label{eq:one-K}
\end{equation}
Since $A_z(S)=A_{z/a}(X)$, $\nu_S$ is the image of $\nu$ under
multiplication by $a$, and $Q/a=\eta$, \eqref{eq:contact-equality} gives
$\PP(A_z(S))=\eta|z|$ for $\nu_S$-almost every $z\ne0$.
If $\sigma_S^2>0$, then $p_S(0)=p_X(0)/a=\eta$.
Applying the bound on the tilted derivative to $S$ and omitting the
Gaussian term when $\sigma_S^2=0$, we obtain
\begin{equation}\label{eq:one-H}
\begin{aligned}
 H(\theta)=\frac{L(\theta)q'(\theta)}{\eta}
 &\overset{\eqref{eq: upper bound on the tilted derivative}}{\le}
 \frac{1}{\eta}\left(\sigma_S^2p_S(0)
 +\int |z|e^{\theta z_-}\,\PP(A_z(S))\,\nu_S(dz)\right)\\
 &=\frac{1}{\eta}\left(\sigma_S^2\eta
 +\int |z|e^{\theta z_-}\,\eta|z|\,\nu_S(dz)\right)\\
 &=\sigma_S^2+\int z^2e^{\theta z_-}\,\nu_S(dz)\\
 &=\int e^{\theta z_-}\,\mathcal V(dz)
 =\int(1+z_-\ell_\theta(z))\,\mathcal V(dz).
\end{aligned}
\end{equation}
Note that the function $\ell_\theta$ is nonincreasing in $z$. Moreover,
\begin{equation}\label{eq:ell-reflection}
 \frac{\ell_\theta(z)}{1+z_-\ell_\theta(z)}=\ell_\theta(|z|),
\end{equation}
since for $z<0$ we have $1+z_-\ell_\theta(z)=e^{-\theta z}$ and
$\ell_\theta(z)=e^{-\theta z}\ell_\theta(-z)$, while for $z\ge0$ we have $z_-=0$.

Suppose that $Y$ is nonconstant and fix $\theta>0$.
Differentiating \eqref{p13:star-transform} gives
\begin{equation}\label{eq:hybrid-kappa}
 -D'(\theta)
 =\sum_{j\ge1}\frac{je^{-j\theta}}{(j+1)!}
 =1-(1-e^{-\theta})D(\theta)>0.
\end{equation}
For $z\in[-a,1]$, \eqref{p13:entry-bounds} gives
$|z|\le1$ and $0\le z_-\le a<3/4$.
By \eqref{eq:ell-reflection} and monotonicity of
$\ell_\theta$, we have
\[
 \frac{\ell_\theta(z)}{1+z_-\ell_\theta(z)}
 =\ell_\theta(|z|)
 \ge\ell_\theta(1)=1-e^{-\theta}.
\]
Since $1-z_-(1-e^{-\theta})>0$, this gives
\[
 \ell_\theta(z)\ge
 \frac{1-e^{-\theta}}{1-z_-(1-e^{-\theta})}.
\]
As $D(\theta)\ge1>z_-$, using
\eqref{eq:hybrid-kappa}, we obtain
\begin{equation}\label{eq:hybrid-kernel-bound}
 (D(\theta)-z_-)\ell_\theta(z)-1
 \ge
 \frac{(D(\theta)-z_-)(1-e^{-\theta})}
 {1-z_-(1-e^{-\theta})}-1
 =\frac{D'(\theta)}
 {1-z_-(1-e^{-\theta})}
 \ge\frac{D'(\theta)}
 {1-a(1-e^{-\theta})}.
\end{equation}
We next compare $D(\theta)$ and $-D'(\theta)$.
By the series expansions in \eqref{p13:star-transform}
and \eqref{eq:hybrid-kappa},
\[ e^{-\theta}D(\theta)
 +\left(2-\frac{e^{-\theta}}3\right)D'(\theta)
=
 \sum_{j\ge1}\frac{(j-1)(j-2)}{3(j+1)!}e^{-j\theta}
 \ge0.
\]
Consequently,
\begin{equation}\label{eq:hybrid-kappa-bound}
 \frac{D(\theta)}{-D'(\theta)}
 \ge e^\theta\left(2-\frac{e^{-\theta}}3\right).
\end{equation}
Since $a<3/4$ by \eqref{p13:entry-bounds} and
$\beta>11/24$ by \eqref{eq:numerical-constants},
we have
\[
 \begin{aligned}
 &\beta\left(2-\frac{e^{-\theta}}3\right)
 [1-a(1-e^{-\theta})]
 -e^{-\theta}(2-\beta-e^{-\theta})\\
 &\quad\ge
 \frac{\beta}{4}(1+3e^{-\theta})
 \left(2-\frac{e^{-\theta}}3\right)
 -e^{-\theta}(2-\beta-e^{-\theta})\\
 &\quad>
 \frac{255e^{-2\theta}-257e^{-\theta}+66}{288}\\
 &\quad=
 \frac{256(e^{-\theta}-1/2)^2
 +(1-e^{-\theta})(e^{-\theta}+2)}{288}>0.
 \end{aligned}
\]
Dividing by $e^{-\theta}$ and using
\eqref{eq:hybrid-kappa-bound}, we obtain
\begin{equation}\label{eq:hybrid-scalar-bound}
 \beta D(\theta)
 +\frac{(2-\beta-e^{-\theta})D'(\theta)}
 {1-a(1-e^{-\theta})}>0.
\end{equation}

Combining \eqref{eq:one-K} and \eqref{eq:one-H}
with \eqref{eq:hybrid-kernel-bound}, we obtain
\[
 \begin{aligned}
 &D(\theta)\psi'(\theta)-D'(\theta)-H(\theta)\\
 &\quad\ge\beta aD(\theta)-D'(\theta)
 +\int[(D(\theta)-z_-)\ell_\theta(z)-1]
 \,\mathcal V(dz)\\
 &\quad\ge\beta aD(\theta)-D'(\theta)
 +\frac{vD'(\theta)}{1-a(1-e^{-\theta})}\\
 &\quad\ge a\left[
 \beta D(\theta)
 +\frac{(2-\beta-e^{-\theta})D'(\theta)}
 {1-a(1-e^{-\theta})}
 \right]>0,
 \end{aligned}
\]
where the last line follows from
$v\le1+(1-\beta)a$ in \eqref{p13:entry-bounds}
and \eqref{eq:hybrid-scalar-bound}.
By \eqref{eq:Mprime}, $M'(\theta)<0$.
\end{proof}

\subsubsection{Proof of Lemma~\ref{p13:bounded-limit}}

\begin{proof}
Suppose that $Y$ is nonconstant. By Lemma~\ref{lem:comparison} and
\eqref{p13:hybrid-M}, for every $\theta>0$,
\[
 \frac{\widehat q'(\theta)}{\widehat q(\theta)}-\frac{q'(\theta)}{q(\theta)}
 =-\frac{M'(\theta)}{M(\theta)}>0,
\]
contradicting \eqref{eq:hybrid-log-integrals} upon integration over
$(0,\infty)$. Hence $Y$ is constant, and $\EE Y=0$ gives $Y=0$ almost
surely. By \eqref{p13:split}, $X\overset{d}{=}-N_{\beta}$.
\end{proof}
\subsection{Proof of Lemma~\ref{prop:thirteen}}\label{sec:recovery}

\begin{proof}
Suppose that the proposition fails for some $\varepsilon>0$.
For each positive integer $j$, put
$\delta_j=\min\{\beta/2,1/j\}$.
Since there exist counterexamples for arbitrarily large $k$
for each $\delta_j$, we may choose a sequence of counterexamples
with strictly increasing integers $k_j$. For ease of notation, we suppress the index $j$ and use the subscript $k$. Thus, as $k\to\infty$ along this sequence, we have
\begin{equation}\label{eq:recovery-assumptions}
    \EE T_k\le-\beta+o(1),\qquad
    \PP(T_k\ge0)\ge\rho-o(1),
\end{equation}
while neither of the two alternatives in the proposition holds.

Since $T_k=k(\sum_{i=1}^k W_{k,i}-1)$, we have
$\PP(T_k\ge0)=\PP(\sum_{i=1}^k W_{k,i}\ge1)$.
Put $x_k=\EE W_k$. By \eqref{eq:recovery-assumptions},
\[
    x_k=\frac{k+\EE T_k}{k^2}
    \le\frac1k+\frac{-\beta+o(1)}{k^2}.
\]
In particular, $x_k\le1/k$ for all sufficiently large $k$.
By Theorem~\ref{theorem: chi-LMS-resolution},
\[
    \PP(T_k\ge0)\le\max\{1-(1-x_k)^k,(kx_k)^k\}.
\]
Since both terms on the right-hand side are nondecreasing
in $x_k$, the bound on $x_k$ gives
\[
    \limsup_{k\to\infty}\PP(T_k\ge0)
    \le\max\{1-e^{-1},e^{-\beta}\}=\rho.
\]
Together with \eqref{eq:recovery-assumptions}, this gives
$\PP(T_k\ge0)\to\rho$, or equivalently
$\PP(T_k<0)\to\eta=1-\rho=e^{-1}$.
In particular, $R_k=\EE[-T_k\mid T_k<0]$ is well defined
and positive for all sufficiently large $k$.
Since $\EE T_k<0$ for all sufficiently large $k$, we have
\begin{equation}\label{p13:L1}
    \EE|T_k|=\EE T_k+2\EE(T_k)_-
    \le2R_k\PP(T_k<0).
\end{equation}

We first record a consequence of
Theorem~\ref{theorem: triangular array theorem} that will
be used in both cases below. Suppose that
$\sum_{i=1}^k U_{k,i}$, where $U_{k,1},\ldots,U_{k,k}$ are
i.i.d.\ random variables, converges in distribution to
an infinitely divisible random variable with L\'evy triple
$(c,0,\nu)$, where $\nu$ is supported on $\{-1,1\}$.
Applying Theorem~\ref{theorem: triangular array theorem}
with $h=1/2$, we obtain
\[
    k\EE[U_{k,1}\indicator\{|U_{k,1}|\le1/2\}]\to c,
    \qquad
    k\EE[U_{k,1}^2\indicator\{|U_{k,1}|\le1/2\}]\to0.
\]
Since the random variables
$U_{k,i}\indicator\{|U_{k,i}|\le1/2\}$, $i\in[k]$,
are independent, we have
\[
    \begin{aligned}
    &\EE\left(
        \sum_{i=1}^k U_{k,i}\indicator\{|U_{k,i}|\le1/2\}-c
    \right)^2\\
    &\quad\le
    k\EE[U_{k,1}^2\indicator\{|U_{k,1}|\le1/2\}]
    +\left(k\EE[U_{k,1}\indicator\{|U_{k,1}|\le1/2\}]-c\right)^2
    \to0.
    \end{aligned}
\]
Hence, 
\begin{equation}\label{eq:small-summands}
    \sum_{i=1}^k U_{k,i}\indicator\{|U_{k,i}|\le1/2\}
    \overset{\PP}{\longrightarrow}c.
\end{equation}

We now return to the sequence $(R_k)$.
Since it is either bounded or has a subsequence
tending to infinity, we consider the following two cases.

\medskip
\noindent\textbf{Case 1. $R_k\to\infty$.}

Put $S_k=T_k/R_k$. By \eqref{p13:L1},
$\EE|S_k|\le2\PP(T_k<0)\le2$.
Since $Z_{k,i}/R_k\ge-1/R_k\to0$,
Corollary~\ref{corollary: iid sum lower bounded convergence}
gives a further subsequence along which
$S_k\overset{d}{\longrightarrow}X$, where $X$ is integrable
and infinitely divisible with no negative jumps.
By the definition of $R_k$, we have
$\EE(S_k)_-=\PP(T_k<0)$. Hence
\eqref{eq: iid sum negative part and mean} gives
\[
    \EE X_-=\lim_{k\to\infty}\EE(S_k)_-=\eta,
    \qquad
    \EE X\le\liminf_{k\to\infty}\EE S_k\le0.
\]
Moreover, by Lemma~\ref{lemma: portmanteau} applied to
$(-\infty,0)$, we have
$\PP(X<0)\le\liminf_{k\to\infty}\PP(S_k<0)=\eta$.

Put $p=\PP(X<0)$ and $r=\EE[-X\mid X<0]$.
Since $\EE X_-=\eta>0$, we have $p>0$ and $r=\eta/p$.
Applying Lemma~\ref{lemma: lower bound on the probability of a negative value}
with $b=0$ and using $\EE X\le0$, we obtain
\[
    \eta\ge p\ge\exp\left(-1-\frac{\EE X}{r}\right)
    \ge e^{-1}=\eta.
\]
Thus equality holds throughout, so $p=\eta$, $\EE X=0$,
and $r=1$. Since $p<1$, the equality case in
Lemma~\ref{lemma: lower bound on the probability of a negative value}
gives $X\overset{d}{=}N_1-1$, with L\'evy triple
$(-1,0,\delta_1)$.

Applying \eqref{eq: iid sum jump intensity} to the normalized
summands $Z_{k,i}/R_k$ and the interval $(1/2,\infty)$, we obtain
$k\PP(Z_k>R_k/2)\to1$.
Since $Z_{k,i}/R_k\ge-1/R_k>-1/2$ for all sufficiently
large $k$, we have
$\{|Z_{k,i}/R_k|\le1/2\}=\{Z_{k,i}\le R_k/2\}$.
Thus, by \eqref{eq:small-summands},
\[
    D_k:=\sum_{i=1}^k\frac{Z_{k,i}}{R_k}
    \indicator\{Z_{k,i}\le R_k/2\}
    \overset{\PP}{\longrightarrow}-1.
\] 
On the event $\{\max_{i\in[k]}Z_{k,i}\le R_k/2\}$,
we have $D_k=S_k=T_k/R_k$. Since $R_k>0$,
\[
    \PP\left(T_k\ge0,\ \max_{i\in[k]}Z_{k,i}\le R_k/2\right)
    =\PP\left(D_k\ge0,\ \max_{i\in[k]}Z_{k,i}\le R_k/2\right)
    \le\PP(D_k\ge0)\to0,
\]
where the convergence follows from
$D_k\overset{\PP}{\longrightarrow}-1$.
Together with $k\PP(Z_k>R_k/2)\to1$, this shows that
alternative~\eqref{item:star} holds for all sufficiently
large $k$ along this subsequence, a contradiction.

\medskip
\noindent\textbf{Case 2. $R_k=O(1)$.}

By \eqref{p13:L1}, $\EE|T_k|$ is bounded.
Since $Z_{k,i}\ge-1$,
Corollary~\ref{corollary: iid sum lower bounded convergence}
gives a further subsequence along which
$T_k\overset{d}{\longrightarrow}X$, where $X$ is integrable
and infinitely divisible with jumps bounded below by $-1$.
By \eqref{eq: iid sum negative part and mean} and
\eqref{eq:recovery-assumptions}, we have
$\EE X\le\liminf_{k\to\infty}\EE T_k\le-\beta$.
On the other hand, by Lemma~\ref{lemma: portmanteau}
applied to $[0,\infty)$, we have
$\PP(X\ge0)\ge\limsup_{k\to\infty}\PP(T_k\ge0)=\rho$.
Thus Lemma~\ref{p13:bounded-limit} gives
$X\overset{d}{=}-N_\beta$, with L\'evy triple
$(0,0,\beta\delta_{-1})$.

Applying \eqref{eq: iid sum jump intensity} to the intervals
$(-\infty,-1/2)$ and $(1/2,\infty)$, respectively, we obtain
$k\PP(Z_k<-1/2)\to\beta$ and $k\PP(Z_k>1/2)\to0$.
Put
\[
    D_k'=\sum_{i=1}^k Z_{k,i}\indicator\{|Z_{k,i}|\le1/2\}.
\]
By \eqref{eq:small-summands}, we have
$D_k'\overset{\PP}{\longrightarrow}0$.
On the event $\{\min_{i\in[k]}Z_{k,i}<-1/2,\
\max_{i\in[k]}Z_{k,i}\le1/2\}$, we have
\[
    T_k=D_k'+\sum_{i=1}^k Z_{k,i}\indicator\{Z_{k,i}<-1/2\}
    <D_k'-1/2.
\]
Hence, by the union bound,
\[
    \begin{aligned}
    \PP\left(T_k\ge0,\ \min_{i\in[k]}Z_{k,i}<-1/2\right)
    &\le\PP\left(\max_{i\in[k]}Z_{k,i}>1/2\right)
        +\PP(D_k'>1/2)\\
    &\le k\PP(Z_k>1/2)+\PP(D_k'>1/2)\to0.
    \end{aligned}
\]
Together with $k\PP(Z_k<-1/2)\to\beta$, this shows that
alternative~\eqref{item:clique} holds for all sufficiently
large $k$ along this subsequence, a contradiction.
\end{proof}

\section{Proof of the reduction to polynomial rank}\label{app:reduction-to-small-k}

This appendix is dedicated to the proof of Theorem \ref{thm:transfer}.

Let us give an outline of the proof before we start. The proof consists of two main steps. On the first step we introduce the family $\mathcal{B} \subseteq \binom{[n]}{k}$ that is not far from $\mathcal{F}$, has the same properties as $\F$ and is well-structured. In the second part of the proof we construct $\G$ that satisfies the conditions of Theorem \ref{thm:transfer} for $\mathcal{B}$ in place of $\F$. It remains to notice that since $\mathcal{B}$ and $\F$ are almost equal, the same $\G$ will suffice for initial $\F$.

\subsection{Construction of \texorpdfstring{\(\mathcal{B}\)}{B}}
\subsubsection{The blocks}\label{sec:blocks}
Partition \([n]\) into consecutive blocks \(I_0,\ldots,I_m\) in their natural order. The two end blocks \(I_0\) and \(I_m\) are called \emph{the head} and \emph{the tail}. Write
\[
                l_i=|I_i|\quad(0\le i\le m),\qquad l_m=l_0 .
\]
The interior blocks \(I_1,\ldots,I_{m-1}\) will be called \emph{ordinary blocks}.

Take \(m\) to be the least odd integer \(m\ge3\) for which
\begin{equation}\label{eq:stop}
  2s^6\log^2(2s)\sum_{j=0}^{(m-3)/2}
       \left(1+\frac{j}{s^2\log(2s)}\right)^4 \ \ge\ \frac{k(n-2l_0)}{n}.
\end{equation}
For each ordinary block the factor
\[
             u_i=1+\frac{\min\{i-1,m-1-i\}}{s^2\log(2s)}
\]
records how far it lies from the nearer end of the middle. Distribute the \(n-2l_0\) middle vertices among these blocks in proportion to \(u_i^4\). More precisely, round each real length \((n-2l_0)u_i^4/\sum_{j=1}^{m-1}u_j^4\) down, then add one to the blocks with the largest fractional parts until the sum is \(n-2l_0\). Break ties by increasing index. The resulting lengths are nondecreasing from either end of the middle towards the central pair, with ties possible. In particular, the left central block \(I_{(m-1)/2}\) has maximum ordinary length. Indeed, rounding in this order preserves the weak order of unequal target lengths, and the left central block wins the tie if just one of the two central blocks is rounded up.

For each block, let \(\mu_i=kl_i/n\), its expected number of selected vertices. The stopping rule gives the following estimates. We write \(\asymp\) for bounds above and below by positive absolute constant multiples.
\begin{align}
 \mu_0=\mu_m&=s^8\log^3(2s)+O(k/n),\notag\\
 \mu_i&\asymp s^6\log^2(2s)\,u_i^4\qquad(1\le i<m),\label{eq:means}\\
 \sum_{i=0}^m \mu_i^{-1/2}&=O(1/s),\qquad
 \sum_{i=0}^m \mu_i^{-1}=O\!\left(\frac1{s^4\log(2s)}\right).
 \label{eq:recip}
\end{align}
Indeed \(k(n-2l_0)/n\) exceeds the first term of \eqref{eq:stop} for large \(s\). Successive fourth powers in the sum differ by a factor at most \((1+1/(s^2\log(2s)))^4\le2\). The first sum that reaches \(k(n-2l_0)/n\), including its prefactor, is therefore less than three times that target. Rescaling all the terms to reach the target exactly multiplies them by a common number between \(1/3\) and \(1\). Rounding lengths changes each mean by at most \(k/n\), proving \eqref{eq:means}. For every fixed \(a>1\), comparison with an integral gives
\begin{equation}\label{eq:sumlevels}
 \sum_{i=1}^{m-1}u_i^{-a}
 \le 2\left(1+\int_0^\infty
     \left(1+\frac{x}{s^2\log(2s)}\right)^{-a}\,dx\right)
 =2\left(1+\frac{s^2\log(2s)}{a-1}\right).
\end{equation}
Taking \(a=2,4\) gives \eqref{eq:recip}. In particular all blocks are nonempty. As \(\mu_i\ge1\) for large \(s\) and \(\sum_i\mu_i=k\), the number of blocks is at most \(k\).

\subsubsection{Profiles and signatures}\label{sec:signatures}
The \emph{profile} of a \(k\)-set \(U\) is the vector of counts
\[
       X(U)=(|U\cap I_0|,\ldots,|U\cap I_m|).
\]
A vector \(x=(x_0,\ldots,x_m)\) occurs as a profile precisely when its entries are integers with \(0\le x_i\le l_i\) for every \(i\) and \(\sum_{i=0}^{m}x_i=k\). Under these conditions we may choose \(x_i\) vertices in each block separately. Finally, a \emph{trace} of a $k$-set $U$ in $[n]$ is a pair of sets $(T_{\mathrm L}, T_{\mathrm R})$ such that $T_{\mathrm L} = U \cap I_0$ and $T_{\mathrm R} = \{n + 1 - i | i \in U \cap I_m\}$.

Let \(T=(T_{\mathrm L},T_{\mathrm R})\) be a trace and let \(x\) be a profile with \(x_0=|T_{\mathrm L}|\) and \(x_m=|T_{\mathrm R}|\). The \emph{signature} specified by this trace and profile is
\[
                   \sigma(T,x)=(T,x_1,\ldots,x_{m-1}).
\]
For a \(k\)-set \(U\), write \(\sigma(U)=\sigma(T(U),X(U))\). Its signature specifies exactly which vertices are selected in the head and the tail, and how many are selected in each ordinary block.

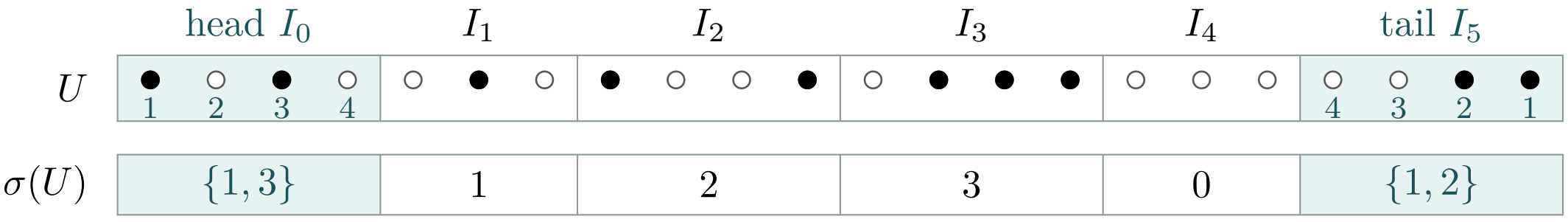
\begin{figure}[H]
\centering
\begin{tikzpicture}[x=.59cm,y=1cm,font=\small]
  \definecolor{endink}{RGB}{24,82,91}
  \definecolor{endwash}{RGB}{230,243,242}
  \definecolor{lightline}{RGB}{140,152,154}
  \foreach \leftedge/\rightedge/\shade in {0/4/endwash,4/7/white,7/11/white,11/15/white,15/18/white,18/22/endwash}{
    \fill[\shade] (\leftedge,0) rectangle (\rightedge,.59);
    \fill[\shade] (\leftedge,-.84) rectangle (\rightedge,-.30);
  }
  \draw[lightline] (0,0) rectangle (22,.59);
  \draw[lightline] (0,-.84) rectangle (22,-.30);
  \foreach \edge in {4,7,11,15,18}{
    \draw[lightline] (\edge,0)--(\edge,.59);
    \draw[lightline] (\edge,-.84)--(\edge,-.30);
  }
  \foreach \point in {1,...,22}
    \draw[black!65,fill=white,line width=.5pt] ({\point-.5},.37) circle[radius=2.15pt];
  \foreach \point in {1,3,6,8,11,13,14,15,21,22}
    \fill[black] ({\point-.5},.37) circle[radius=2.4pt];
  \foreach \point/\digit in {1/1,2/2,3/3,4/4,19/4,20/3,21/2,22/1}
    \node[font=\scriptsize,text=endink] at ({\point-.5},.12) {\digit};
  \node[text=endink] at (2,.86) {head \(I_0\)};
  \foreach \midpt/\idx in {5.5/1,9/2,13/3,16.5/4}
    \node at (\midpt,.86) {\(I_{\idx}\)};
  \node[text=endink] at (20,.86) {tail \(I_5\)};
  \node[anchor=east] at (-.22,.30) {\(U\)};
  \node[anchor=east] at (-.22,-.57) {\(\sigma(U)\)};
  \node[text=endink] at (2,-.57) {\(\{1,3\}\)};
  \node[text=endink] at (20,-.57) {\(\{1,2\}\)};
  \foreach \midpt/\countval in {5.5/1,9/2,13/3,16.5/0}
    \node at (\midpt,-.57) {\(\countval\)};
\end{tikzpicture}
\caption{Filled circles are the selected vertices. The signature keeps their labels at each end and only their count in each ordinary block. Tail labels are read from the right. Here \(T=(\{1,3\},\{1,2\})\) and \(\sigma(U)=(T,1,2,3,0)\).}
\label{fig:signature}
\end{figure}

For each signature \(\sigma\), let
\[
       \mathcal{F}_{\sigma}
          =\bigl\{U\in\textstyle\binom{[n]}k:\sigma(U)=\sigma\bigr\}
\]
be the family of \emph{all} \(k\)-sets having that signature. The proportion of these sets that belong to the given family \(\mathcal{F}\) is
$$
\rho(\sigma)=\frac{|\mathcal{F}\cap\mathcal{F}_{\sigma}|}{|\mathcal{F}_{\sigma}|}=\Pr_k\bigl(U\in\mathcal{F}\mid\sigma(U)=\sigma\bigr).
$$
We \emph{accept} \(\sigma\) precisely when \(\rho(\sigma)>1-1/s\), and set
\[
       \mathcal{B}=\bigcup_{\sigma:\,\rho(\sigma)>1-1/s}\mathcal{F}_{\sigma}.
\]
For \(\sigma=\sigma(T,x)\), a uniform member of \(\mathcal{F}_{\sigma}\) is obtained by taking the prescribed end vertices and choosing an \(x_i\)-subset of each ordinary block \(I_i\) uniformly and independently. Every tuple of such choices gives exactly one member of \(\mathcal{F}_{\sigma}\).

\subsection{Properties of \texorpdfstring{\(\mathcal{B}\)}{B}}
\subsubsection{Shiftedness and the matching number}
For sets of the same size, \(V\) can be obtained from \(U\) by shifts to the left if and only if
\begin{equation}\label{eq:order}
                      \abs{V\cap[h]}\ge\abs{U\cap[h]}
                         \qquad (0\le h\le n).
\end{equation}
This is equivalent to saying that the \(j\)-th smallest element of \(V\) is at most the \(j\)-th smallest element of \(U\) for every \(j\). Make the strict replacements in increasing order of \(j\). Each new vertex is free because the elements already placed are smaller and the unprocessed elements are larger.

\begin{lemma}\label{lem:boundary}
Regard each marked vertex as a separate interval and keep each ordinary block as a single interval. Let \(\sigma\) and \(\tau\) be signatures. Suppose that at the right endpoint of every such interval the cumulative count specified by \(\sigma\) is at least the count specified by \(\tau\). Then \(\rho(\sigma)\ge\rho(\tau)\). In particular, \(\mathcal{B}\) is shifted.
\end{lemma}
\begin{proof}
Choose one independent uniform permutation in each ordinary block. For each signature use the first entries of the same permutation, taking as many as its count prescribes. On the ends use its prescribed vertices. This gives a uniform set in \(\mathcal{F}_{\sigma}\) and a uniform set in \(\mathcal{F}_{\tau}\), respectively. Within each interval one of the two selected subsets contains the other. As we read an interval from left to right, the difference between the two cumulative counts is therefore monotone there. Its values at both endpoints are nonnegative by hypothesis, including the initial value zero. It is nonnegative at every position. By \eqref{eq:order}, membership of the second set in \(\mathcal{F}\) implies membership of the first. Taking probabilities proves the density comparison. If \(U\in \mathcal{B}\) and \(V\) is obtained from \(U\) by a left shift, the cumulative counts of \(V\) dominate those of \(U\) at all the stated boundaries. Its signature is therefore accepted, and \(V\in \mathcal{B}\).
\end{proof}

\begin{lemma}\label{lem:Bmatching}
The family \(\mathcal{B}\) has no matching of size \(s\).
\end{lemma}
\begin{proof}
Suppose \(U_1,\ldots,U_s\in \mathcal{B}\) are pairwise disjoint. Apply the same permutation of \([n]\) to all of them, formed by permuting every ordinary block independently and uniformly and fixing the marked vertices. For each \(a\), the image of \(U_a\) is uniform in \(\mathcal{F}_{\sigma(U_a)}\). Its probability of missing \(\mathcal{F}\) is strictly less than \(1/s\). By the union bound all \(s\) images lie in \(\mathcal{F}\) with positive probability. They remain pairwise disjoint, contradicting the hypothesis on \(\mathcal{F}\).
\end{proof}

\subsubsection{The probability that \texorpdfstring{\(\mathcal{F}\) and \(\mathcal{B}\)}{F and B} disagree}
\begin{proposition}\label{prop:close}
For a uniform \(k\)-set \(U\) on \([n]\), \(\Pr_k(U\in \mathcal{F}\sym \mathcal{B})=O(1/s)\).
\end{proposition}
Conditioning on each accepted signature gives \(\Pr_k(\mathcal{B}\setminus \mathcal{F})\le1/s\). For the other direction we change a random profile so that every signature with a typical profile and density greater than \(1/(4s)\) becomes an accepted signature. We then compare the laws of the original and changed signatures.

\head{Moving the counts to the left}
For each ordinary block \(I_i\), define
\begin{equation}\label{eq:height}
                 b_i=36s^3\log^{3/2}(2s)\,u_i^{9/4}
                 \qquad(1\le i<m).
\end{equation}
This number sets the scale for the fluctuations of the count within \(I_i\). For \(0\le i<m\), let \(d_i\) be the increase we prescribe in the number of vertices selected in the entire prefix \(I_0\cup\cdots\cup I_i\). The boundary after \(I_i\) is also the boundary before \(I_{i+1}\). At a boundary between two ordinary blocks the increase must be at least the bound for each of the two blocks. We therefore take
\[
  d_0=\lceil b_1\rceil,\qquad
  d_i=\lceil\max\{b_i,b_{i+1}\}\rceil\quad(1\le i\le m-2),\qquad
  d_{m-1}=\lceil b_{m-1}\rceil .
\]
Set \(d_{-1}=d_m=0\), since the counts in the empty prefix and in the whole ground set stay fixed. The count in \(I_i\) is the difference between the prefix counts immediately after and immediately before \(I_i\). Its prescribed change is therefore
\[
                   \Delta_i=d_i-d_{i-1}\qquad(0\le i\le m).
\]
Write \(\Delta=(\Delta_0,\ldots,\Delta_m)\), so the new profile is \(x+\Delta\). Telescoping gives \(\sum_{i=0}^j\Delta_i=d_j\) for every \(0\le j\le m\). In particular \(\sum_{i=0}^m\Delta_i=0\). The head gains \(\Delta_0=d_0\) vertices and the tail loses \(-\Delta_m=d_{m-1}\) vertices.

We will use the estimate
\begin{equation}\label{eq:energy}
                     \sum_{i=0}^m\frac{\Delta_i^2}{\mu_i}=O(s^{-2}).
\end{equation}
Since \(u_1=u_{m-1}=1\), the two end changes have absolute value \(\lceil36s^3\log^{3/2}(2s)\rceil\). Both end means are of order \(s^8\log^3(2s)\), so each end contributes \(O(s^{-2})\).

Fix an ordinary block \(I_i\) and an ordinary neighbor \(I_j\), so \(|j-i|=1\). Moving by one block changes the distance to the nearer end of the middle by at most one. The definition of \(u_i\) thus gives
\[
       |u_j-u_i|\le\frac1{s^2\log(2s)},\qquad
       \max(u_i,u_j)\le u_i+\frac1{s^2\log(2s)}\le2u_i ,
\]
where \(u_i\ge1\). If \(u_j=u_i\), then \(b_j=b_i\). Otherwise the derivative of \(u^{9/4}\) is \((9/4)u^{5/4}\), so the mean value theorem gives a number \(\xi\) between \(u_i\) and \(u_j\) such that
\begin{align*}
 |b_j-b_i|
 &=36s^3\log^{3/2}(2s)\,\frac94\,\xi^{5/4}|u_j-u_i|\\
 &\le81s^3\log^{3/2}(2s)\,(2u_i)^{5/4}\frac1{s^2\log(2s)}
   =81\cdot2^{5/4}s\sqrt{\log(2s)}\,u_i^{5/4}.
\end{align*}

For \(2\le i\le m-2\), the increase in the prefix ending immediately before \(I_i\) is \(d_{i-1}=\lceil\max\{b_{i-1},b_i\}\rceil\). The increase in the prefix ending immediately after \(I_i\) is \(d_i=\lceil\max\{b_i,b_{i+1}\}\rceil\). Before rounding, both maxima lie between \(b_i\) and \(b_i+\max\{|b_{i-1}-b_i|,|b_{i+1}-b_i|\}\). Their difference is therefore at most the largest difference between \(b_i\) and one of its neighbors. For \(i=1\), the unrounded value on the left is exactly \(b_1\). For \(i=m-1\), the unrounded value on the right is exactly \(b_{m-1}\). The same bound holds in both cases using the sole ordinary neighbor. Rounding can increase a difference by at most one, since \(|\lceil u\rceil-\lceil v\rceil|\le |u-v|+1\). Consequently
\[
 |\Delta_i|=|d_i-d_{i-1}|
 \le 1+\max_{\substack{1\le j<m\\ |j-i|=1}}|b_j-b_i|
 =O\!\left(1+s\sqrt{\log(2s)}\,u_i^{5/4}\right).
\]
Squaring the last bound and using the lower bound on \(\mu_i\) from \eqref{eq:means} yields
\[
 \frac{\Delta_i^2}{\mu_i}
  =O\!\left(\frac1{\mu_i}+
       \frac{s^2\log(2s)\,u_i^{5/2}}{s^6\log^2(2s)\,u_i^4}\right)
  =O\!\left(\frac1{\mu_i}+\frac{u_i^{-3/2}}{s^4\log(2s)}\right).
\]
Summing over the ordinary blocks using \eqref{eq:recip} and \eqref{eq:sumlevels} with \(a=3/2\), and adding the contributions of the head and tail, proves \eqref{eq:energy}.

Call a profile \(x\) \emph{typical} if \(\abs{x_i-\mu_i}\le\mu_i/2\) for all \(i\), including the end blocks. The marginal block count has variance at most \(\mu_i\), since inclusion indicators of distinct vertices of a uniform \(k\)-set have nonpositive covariance. Chebyshev's inequality and \eqref{eq:recip} give
\begin{equation}\label{eq:typical}
            \Pr_k\bigl(X(U)\text{ is not typical}\bigr)
                \le4\sum_{i=0}^m\mu_i^{-1}=O(s^{-4}).
\end{equation}
By \eqref{eq:energy}, \(\abs{\Delta_i}=O(\sqrt{\mu_i}/s)\le\mu_i/2\) for every \(i\) and large \(s\). For typical \(x\) this gives \(0\le x_i+\Delta_i\le2\mu_i\le l_i\), since \(k/n\le1/2\). The entries of \(x+\Delta\) are integers with sum \(k\), so \(x+\Delta\) is again a profile.

\head{Regularity within a signature}
For \(0\le v\le l_i\), let \(I_i(v)\) be the first \(v\) positions of \(I_i\). A set \(U\) with counts \(x_i\) is \emph{regular} if, for every ordinary block and every such \(v\),
\begin{equation}\label{eq:regular}
        \left|\abs{U\cap I_i(v)}-\frac{v}{l_i}x_i\right|\le b_i/3 .
\end{equation}
Fix a signature \(\sigma=\sigma(T,x)\) with \(x_i\le3\mu_i\) in every ordinary block. We will show that a uniform member of \(\mathcal{F}_\sigma\) fails to be regular with probability at most \(1/(4s)\).

\begin{theorem}[Dvoretzky--Kiefer--Wolfowitz inequality, sharp constant due to Massart]\label{thm:dkw}
Let \(n\ge1\) be an integer. Let \(Y_1,\ldots,Y_n\) be independent real random variables with the same distribution function \(D(y)=\Pr(Y_1\le y)\). Their empirical distribution function is
\[
       \widehat D_n(y)=\frac1n\sum_{i=1}^n \mathbf{1}_{\{Y_i\le y\}},
                 \qquad y\in\mathbb R ,
\]
where the indicator in the sum equals one when \(Y_i\le y\) and zero otherwise. For every \(\varepsilon>0\),
\[
       \Pr\!\left(\sup_{y\in\mathbb R}
               |\widehat D_n(y)-D(y)|>\varepsilon\right)
             \le 2\exp(-2n\varepsilon^2).
\]
\end{theorem}
Dvoretzky, Kiefer and Wolfowitz proved the inequality with an absolute prefactor \cite{dkw}. Massart proved that the sharp prefactor is \(2\) \cite{massart}.

Fix an ordinary block \(I_i\) and condition on \(\sigma(U)=\sigma(T,x)\). Then \(U\cap I_i\) is a uniform \(x_i\)-subset of \(I_i\). If \(x_i=0\), every prefix count is zero. Suppose \(x_i\ge1\). Draw \(l_i\) independent uniform numbers on \([0,1]\). Select in \(I_i\) the positions given by the ranks of the first \(x_i\) numbers among all \(l_i\). All orders are equally likely, so this gives the required uniform subset.

Use \(\widehat D_{x_i}\) for the empirical distribution function of the first \(x_i\) numbers and \(\widehat D_{l_i}\) for that of the whole sample. For \(1\le v\le l_i\), let \(Y_{(v)}\) be the \(v\)-th smallest number. Almost surely there are no ties, and
\[
 |U\cap I_i(v)|=x_i\widehat D_{x_i}(Y_{(v)}),
 \qquad \frac{v}{l_i}=\widehat D_{l_i}(Y_{(v)}).
\]
The deviation at \(v=0\) is zero. For all prefixes at once, the triangle inequality therefore gives
\[
 \max_{0\le v\le l_i}\left|\abs{U\cap I_i(v)}-\frac{v x_i}{l_i}\right|
 \le x_i\!\left(\sup_{0\le y\le1}|\widehat D_{x_i}(y)-y|
              +\sup_{0\le y\le1}|\widehat D_{l_i}(y)-y|\right).
\]
If both suprema are at most \(b_i/(6x_i)\), this bound is at most \(b_i/3\). Apply Theorem~\ref{thm:dkw} first with \(n=x_i\) and then with \(n=l_i\), at this same threshold. A union bound and \(l_i\ge x_i\) give
\begin{equation}\label{eq:dk}
 \begin{aligned}
 &\Pr_k\!\left(\max_{0\le v\le l_i}
       \left|\abs{U\cap I_i(v)}-\frac{v x_i}{l_i}\right|>\frac{b_i}{3}
       \,\middle|\,\sigma(U)=\sigma\right)\\
 &\hspace{1cm}\le 2e^{-b_i^2/(18x_i)}
                +2e^{-l_i b_i^2/(18x_i^2)}
          \le 4e^{-b_i^2/(18x_i)} .
 \end{aligned}
\end{equation}
By the rounding rule, \(\mu_i\le2s^6\log^2(2s)u_i^4\). Since \(x_i\le3\mu_i\), the definition of \(b_i\) gives
\[
 \frac{b_i^2}{18x_i}\ge
 \frac{36^2s^6\log^3(2s)\,u_i^{9/2}}
      {108s^6\log^2(2s)\,u_i^4}
 =12\log(2s)\sqrt{u_i}.
\]
For \(u\ge1\), \(\sqrt u\ge1+\tfrac12\log u\). It follows that \(e^{-12\log(2s)\sqrt{u_i}}\le(2s)^{-12}u_i^{-2}\) for large \(s\). Summing \eqref{eq:dk} over the ordinary blocks and using \eqref{eq:sumlevels} gives
\[
 \Pr_k(U\text{ is not regular}\mid\sigma(U)=\sigma)
 \le 4(2s)^{-12}\sum_{i=1}^{m-1}u_i^{-2}
 =O\bigl(s^{-10}\log(2s)\bigr)\le\frac1{4s}.
\]

\head{What happens to a signature}
Fix a signature \(\sigma\) with typical profile \(x\). Enlarge its head trace by any \(\Delta_0\) previously unselected head vertices. Reduce its tail trace by removing any \(-\Delta_m\) previously selected tail vertices. These two new end sets and the ordinary counts \(x_i+\Delta_i\) determine a new signature \(\sigma'\). The end inclusions hold for \emph{every} such choice.

Take regular sets \(U\in\mathcal{F}_{\sigma}\) and \(V\in\mathcal{F}_{\sigma'}\). At a prefix ending in the head, \(\abs{V\cap[h]}\ge\abs{U\cap[h]}\) follows from \(U\cap I_0\subseteq V\cap I_0\). For a prefix ending in the tail, the complementary suffix lies in the tail and \(V\cap I_m\subseteq U\cap I_m\). Subtracting its two counts from \(k\) gives the same inequality. At a prefix ending \(v\) positions inside \(I_i\), the contribution of the earlier blocks has increased by \(d_{i-1}\). By \eqref{eq:regular} the increase in the whole prefix is at least
\[
  d_{i-1}+\frac v{l_i}\Delta_i-\frac{2b_i}{3}
   =\left(1-\frac v{l_i}\right)d_{i-1}+\frac v{l_i}d_i-\frac{2b_i}{3}
   \ \ge\ \frac{b_i}{3}.
\]
Thus \eqref{eq:order} holds at every position. It follows that \(U\in \mathcal{F}\) implies \(V\in \mathcal{F}\).

If \(\rho(\sigma)>1/(4s)\), the conditional regularity bound shows that some \(U\in\mathcal{F}\cap\mathcal{F}_\sigma\) is regular. Fix such a \(U\). For each possible \(\sigma'\), its ordinary counts are at most \(2\mu_i\). At least a fraction \(1-1/(4s)\) of the sets in \(\mathcal{F}_{\sigma'}\) are regular, and each of those sets belongs to \(\mathcal{F}\) by the prefix comparison above. Hence \(\rho(\sigma')\ge1-1/(4s)>1-1/s\), so every such \(\sigma'\) is accepted.

\head{The law after the change}
Let \(X=X(U)\) for a uniform \(k\)-set \(U\), and let \(\Law(V)\) denote the probability law of a random vector \(V\). We first prove
\begin{equation}\label{eq:translate}
                 \tv\bigl(\Law(X),\Law(X+\Delta)\bigr)=O(1/s).
\end{equation}
Here \(X+\Delta\) is an integer vector of sum \(k\) for every \(X\). In \eqref{eq:translate} it may have an entry outside its allowed range.

\Needspace{5\baselineskip}
We will use the following inequality to bound the total variation distance between a Gaussian law and its translate.

\begin{theorem}[Pinsker's inequality {\cite[Proposition 2.2.9(a)]{duchi}}]\label{thm:pinsker}
Let \(P,Q\) be probability measures on the same measurable space. Their total variation distance is
\[
                \tv(P,Q)=\sup_{\mathcal A}|P(\mathcal A)-Q(\mathcal A)|,
\]
where the supremum runs over all measurable events. If \(P\) is absolutely continuous with respect to \(Q\), define its relative entropy by
\(D(P\|Q)=\int\log(dP/dQ)\,dP\), where \(dP/dQ\) is the Radon--Nikodym derivative and the logarithm is natural. In the remaining case set \(D(P\|Q)=+\infty\). Then
\[
                       \tv(P,Q)\le\sqrt{\tfrac12D(P\|Q)} .
\]
\end{theorem}

Fix one block of maximum length. Independently of \(X\), add independent uniform errors on \([-1/2,1/2]\) to the counts in the other blocks. Subtract the sum of these errors from the count in the fixed block. Call the resulting vector \(Y\), so \(\sum_iY_i=k\). On this same hyperplane let \(Z\) be the Gaussian vector with mean \(\mu=(\mu_0,\ldots,\mu_m)\) whose density, in the coordinates other than the fixed one, is proportional to
\[
             \exp\!\left(-\frac12\sum_{i=0}^m
                          \frac{(y_i-\mu_i)^2}{(1-k/n)\mu_i}\right).
\]
The four laws, in the order in which we compare them, are
\[
       \Law(Y),\qquad \Law(Z),\qquad
       \Law(Z+\Delta),\qquad \Law(Y+\Delta).
\]

\smallskip\noindent\emph{First transition.}
Apply Lemma~\ref{lem:normal} from \S\ref{app:normal} to all \(m+1\) blocks with sample size \(k\). Its error parameter is \(\sum_{i=0}^m\mu_i^{-1/2}=O(1/s)\) by \eqref{eq:recip}. Hence
\[
                       \tv(\Law(Y),\Law(Z))=O(1/s).
\]

\smallskip\noindent\emph{Second transition.}
Since \(\sum_i\Delta_i=0\), translation by \(\Delta\) preserves the hyperplane of the two Gaussian laws. If \(g(y)\) is the density of \(Z\), the density of \(Z+\Delta\) at \(y\) is \(g(y-\Delta)\). Their relative entropy is thus
\begin{align*}
 D\bigl(\Law(Z+\Delta)\,\|\,\Law(Z)\bigr)
 &=\E\log\frac{g(Z)}{g(Z+\Delta)}\\
 &=\frac12\sum_{i=0}^m
   \frac{\E[(Z_i-\mu_i+\Delta_i)^2-(Z_i-\mu_i)^2]}
        {(1-k/n)\mu_i}\\
 &=\frac1{2(1-k/n)}\sum_{i=0}^m\frac{\Delta_i^2}{\mu_i}
   =O(s^{-2}).
\end{align*}
In the last line the cross terms vanish because \(\E Z_i=\mu_i\). The bound follows from \eqref{eq:energy} and \(k/n\le1/2\). Theorem~\ref{thm:pinsker} gives
\(\tv(\Law(Z),\Law(Z+\Delta))=O(1/s)\).

\smallskip\noindent\emph{Third transition.}
Translating both laws by the same vector translates every event bijectively, so
\[
 \tv(\Law(Z+\Delta),\Law(Y+\Delta))
              =\tv(\Law(Z),\Law(Y))=O(1/s).
\]
The triangle inequality now gives \(\tv(\Law(Y),\Law(Y+\Delta))=O(1/s)\).

Finally, round all coordinates except the fixed one to their nearest integers, and recover the fixed coordinate by requiring the sum to equal \(k\). Almost surely this map sends \(Y\) to \(X\) and \(Y+\Delta\) to \(X+\Delta\), because each free error has absolute value less than \(1/2\) almost surely and each \(\Delta_i\) is an integer. The preimage of any event for the rounded vectors is an event for the original vectors. Taking the supremum over such preimages gives
\[
 \tv(\Law(X),\Law(X+\Delta))
 \le\tv(\Law(Y),\Law(Y+\Delta))=O(1/s),
\]
as claimed in \eqref{eq:translate}.

\head{From profiles to signatures}
Let \(\widetilde\sigma\) be the new random signature. Whenever \(X+\Delta\) is a profile, add \(\Delta_0\) uniformly chosen unused head vertices and remove \(-\Delta_m\) uniformly chosen tail vertices of \(U\), independently at the two ends. If \(X+\Delta\) is outside the allowed range, set \(\widetilde\sigma=\dagger\), a separate outcome denoting failure. Given \(X\), the two original end sets are uniform and independent at their prescribed sizes. The change preserves permutation symmetry within each end and preserves independence between the ends. Thus, given \(X+\Delta=y\) for a profile \(y\), the two new end sets are independent and uniform of sizes \(y_0,y_m\).

Fix a profile \(y\). It admits exactly \(\binom{l_0}{y_0}\binom{l_0}{y_m}\) signatures, one for each pair of end sets. For each signature \(\tau\) with this profile, the uniform end choices give
\[
 \Pr(\sigma(U)=\tau)
  =\frac{\Pr(X=y)}{\binom{l_0}{y_0}\binom{l_0}{y_m}},
 \qquad
 \Pr(\widetilde\sigma=\tau)
  =\frac{\Pr(X+\Delta=y)}{\binom{l_0}{y_0}\binom{l_0}{y_m}}.
\]
For discrete laws, total variation is half the sum of the absolute differences of the point masses. Grouping the signatures by their profiles and including the failure outcome gives
\begin{align*}
 \tv(\Law(\widetilde\sigma),\Law(\sigma(U)))
 &=\frac12\sum_{y\text{ a profile}}|\Pr(X+\Delta=y)-\Pr(X=y)|
      +\frac12\Pr(\widetilde\sigma=\dagger)\\
 &=\frac12\sum_{y\in\mathbb Z^{m+1}}|\Pr(X+\Delta=y)-\Pr(X=y)|\\
 &=\tv(\Law(X+\Delta),\Law(X))=O(1/s).
\end{align*}
The second equality uses \(\Pr(X=y)=0\) outside the allowed profiles and \(\Pr(\widetilde\sigma=\dagger)=\Pr(X+\Delta\text{ is outside those profiles})\).

\begin{proof}[Conclusion of Proposition~\ref{prop:close}]
On a typical profile, an original signature of density greater than \(1/(4s)\) always produces an accepted signature. By \eqref{eq:typical} and the comparison of signature laws,
\[
 \begin{aligned}
 \Pr_k\bigl(\rho(\sigma(U))>1/(4s)\bigr)
 &\le \Pr_k(X\text{ is not typical})+\Pr(\widetilde\sigma\text{ is accepted})\\
 &\le \Pr_k(U\in \mathcal{B})+O(1/s).
 \end{aligned}
\]
The event \(U\in \mathcal{B}\) means exactly \(\rho(\sigma(U))>1-1/s\). Subtracting its probability leaves
\[
        \Pr_k\bigl(1/(4s)<\rho(\sigma(U))\le1-1/s\bigr)=O(1/s).
\]
Conditional on any signature \(\sigma\) with \(\rho(\sigma)\le1/(4s)\), membership in \(\mathcal{F}\) has probability at most \(1/(4s)\). All other rejected signatures occur in the last display. Consequently \(\Pr_k(\mathcal{F}\setminus \mathcal{B})=O(1/s)\). Adding the bound for \(\Pr_k(\mathcal{B}\setminus \mathcal{F})\) proves the proposition.
\end{proof}

\subsection{Regions associated with \texorpdfstring{\(\mathcal{B}\)}{B}}
\subsubsection{The region of a signature}
Fix a trace \(T\). It leaves \(r=k-|T|\) vertices to choose from the \(n-2l_0\) middle vertices. Every trace is possible since \(2l_0<k\le n-2l_0\) for large \(s\). A profile \(x\) consistent with \(T\) satisfies \(0\le x_j\le l_j\) for every ordinary block and \(\sum_{j=1}^{m-1}x_j=r\). The conditional density of \(\mathcal{B}\) at this trace is
\begin{equation}\label{eq:density}
 \Pr_k(\mathcal{B}\mid T)
    =\sum_{\substack{x:\ \sigma(T,x)\\ \text{is accepted}}}
             \frac{\prod_{i=1}^{m-1}\binom{l_i}{x_i}}{\binom{n-2l_0}{r}}.
\end{equation}
Here \(\Pr_k(\mathcal{B}\mid T)\) means \(\Pr_k(U\in\mathcal{B}\mid T(U)=T)\) for a uniform \(k\)-set \(U\). We use this convention for conditioning on a trace throughout. The sum runs over profiles consistent with \(T\) whose signatures are accepted. The denominator counts all middle fillings of size \(r\), and the numerator counts exactly those with the prescribed counts.

For each ordinary block \(I_j\), write \(w_j=l_j/(n-2l_0)\) for its share of the middle. The conditional mean count in \(I_j\) is \(rw_j\). The centered vector \((x_j-rw_j)_{j=1}^{m-1}\) belongs to the hyperplane
\[
                      H=\{v\in\R^{m-1}:\ \sum_{j=1}^{m-1}v_j=0\}.
\]
For the construction of the region, fix \(i=(m-1)/2\), the index of the left central block. This block has maximum ordinary length by the rounding rule in \S\ref{sec:blocks}. In each coordinate \(j\ne i\) we choose an error \(e_j\) in the indicated interval. The remaining error is then determined by the requirement that the sum be zero. The region of \(\sigma(T,x)\) consists of all \(v\in H\) of the form
\begin{equation}\label{eq:oriented}
 \begin{aligned}
 v_j&=x_j-rw_j+e_j &&(1\le j<m),\\
 0&\le e_j\le1 &&(j<i),\\
 -1&\le e_j\le0 &&(j>i),\\
 e_i&=-\sum_{j\ne i}e_j . &&
 \end{aligned}
\end{equation}
Define \(K_T\) as the union of these regions over all profiles \(x\) consistent with \(T\) for which \(\sigma(T,x)\) is accepted. This is a finite union of compact sets. For a given \(T\), distinct profiles have disjoint region interiors in \(H\), since they differ in a free integer coordinate. Any common boundary has Lebesgue measure zero in those coordinates.

If a prefix ends before \(I_i\), every error in it is nonnegative. If it ends at or after \(I_i\), the sum of its errors is minus the sum on the complementary suffix, where every error is nonpositive. Hence every \(v\) in the region of \(\sigma(T,x)\) satisfies
\begin{equation}\label{eq:prefix-region}
           \sum_{j=1}^a x_j
               \le r\sum_{j=1}^a w_j+\sum_{j=1}^a v_j
                   \qquad(1\le a<m).
\end{equation}

\subsubsection{One Gaussian measure for every trace}
\begin{lemma}\label{lem:common}
There is a single centered Gaussian probability measure \(\gamma\) on \(H\) such that
\[
                         |\gamma(K_T)-\Pr_k(\mathcal{B}\mid T)|\le C/s
                              \qquad\text{for every trace }T,
\]
where \(C\) is independent of \(T,s,k,t\) once the upper bound for \(t/s\) is fixed.
\end{lemma}
\begin{proof}
First fix \(T\) and choose its middle filling uniformly. Center its ordinary counts at \(rw_j\), add independent uniform errors in the intervals in \eqref{eq:oriented} to the free coordinates, and balance their sum in the fixed central coordinate \(i=(m-1)/2\). For this random point the probability of \(K_T\) is exactly \(\Pr_k(\mathcal{B}\mid T)\) by \eqref{eq:density}, since the region boundaries have probability zero. Lemma~\ref{lem:normal} applies directly to these oriented intervals of length one. The resulting law differs by \(O(1/s)\) in total variation from the centered Gaussian on \(H\) with density proportional in its free coordinates to
\begin{equation}\label{eq:normal-r}
          \exp\!\left(-\frac12\sum_{j=1}^{m-1}
                     \frac{v_j^2}{r(1-r/(n-2l_0))w_j}\right).
\end{equation}
Here \(r/(n-2l_0)\le1/2\) for large \(s\), and \(rw_j=(r/k)\bigl(n/(n-2l_0)\bigr)\mu_j\). Since \(n/k=s+t/k\), the end length satisfies \(l_0=O(s^9\log^3(2s))\). Thus \(1-2l_0/k\le r/k\le1\) tends to \(1\) uniformly in \(T\). Equation \eqref{eq:recip} gives \(\sum_{j=1}^{m-1}(rw_j)^{-1/2}=O(1/s)\).

Define \(\gamma\) by replacing \(r\) with \(k\) in \eqref{eq:normal-r} and normalizing the density to integrate to one. The covariance for \eqref{eq:normal-r} is the covariance for \(\gamma\) multiplied by
\[
 c=\frac{r(n-2l_0-r)}{k(n-2l_0-k)}
   =\left(1-\frac{|T|}{k}\right)
      \left(1+\frac{|T|}{n-2l_0-k}\right)=1+O(l_0/k).
\]
In dimension \(m-2\), the relative entropy of the first centered Gaussian with respect to the second is \((m-2)(c-1-\log c)/2\). This follows by making the second covariance the identity and integrating the logarithm of the ratio of the two densities. By Theorem~\ref{thm:pinsker}, their total variation is at most \(\sqrt{(m-2)(c-1-\log c)}/2\). Since \(c-1-\log c=O((c-1)^2)\) and \(m\le k\), this is \(O(l_0/\sqrt k)=o(1/s)\). Both estimates are uniform in \(T\), proving the lemma.
\end{proof}

\subsubsection{What disjointness implies for the regions}
Call \(s\) traces \emph{compatible} if they are pairwise disjoint on the marked vertices and together leave at most \(t\) marked vertices free. These conditions are necessary for traces of a matching at either rank. At rank \(k\), without any restriction on the middle fillings, they are sufficient as well. Indeed the total number of distinct middle vertices required is
\[
          \sum_{a=1}^s(k-|T_a|)=sk-\sum_{a=1}^s|T_a|,
\]
which is at most \(n-2l_0=sk+t-2l_0\) precisely when \(2l_0-\sum_a|T_a|\le t\). The required vertices can then be allocated in turn. The same argument works at rank \(k'\).

\begin{lemma}\label{lem:zero}
If \(T_1,\ldots,T_s\) are compatible, there are no choices
\(v^{(a)}\in K_{T_a}\), \(1\le a\le s\), with \(\sum_{a=1}^s v^{(a)}=0\).
\end{lemma}
\begin{proof}
Suppose such points exist. For each \(a\), take an accepted signature whose region contains \(v^{(a)}\), and let \(x_i^{(a)}\) be its count in \(I_i\). Adding \eqref{eq:prefix-region} for these \(s\) choices yields, for every \(1\le j<m\),
\begin{align}
 \sum_{a=1}^s\sum_{i=1}^j x_i^{(a)}
 &\le \left(sk-\sum_{a=1}^s|T_a|\right)\sum_{i=1}^j w_i
          +\sum_{i=1}^j\underbrace{\sum_{a=1}^s v_i^{(a)}}_{=0}
 \ \le\ \sum_{i=1}^j l_i .\label{eq:capacity}
\end{align}
The last inequality uses compatibility and \((n-2l_0)w_i=l_i\).

We now construct \(s\) disjoint members of \(\mathcal{B}\). Process the ordinary blocks from left to right. At step \(j\) assign \(x_j^{(a)}\) previously unused vertices from \(I_1\cup\cdots\cup I_j\) to set \(a\), for every \(a\). At the start of the step exactly \(\sum_a\sum_{i=1}^{j-1} x_i^{(a)}\) vertices have been used, all in these first \(j\) blocks. Subtracting this count from the two sides of \eqref{eq:capacity} leaves at least \(\sum_a x_j^{(a)}\) available vertices, so the assignments can be made disjoint. Finally add trace \(T_a\) to set \(a\). Its size is \(k\), and all \(s\) sets are pairwise disjoint.

For each \(a\) the first \(j\) steps have assigned \(\sum_{i=1}^j x_i^{(a)}\) vertices to set \(a\) inside the first \(j\) ordinary blocks. Later steps can only increase the final count there. At every ordinary boundary the final cumulative count thus dominates that of the accepted signature chosen for \(a\). The two end traces agree and the total middle sizes are equal, so the cumulative counts at the individual marked positions agree as well. By Lemma~\ref{lem:boundary}, the final signature is accepted. All \(s\) constructed sets belong to \(\mathcal{B}\), contradicting Lemma~\ref{lem:Bmatching}.
\end{proof}

Let \(\Phi\) denote the distribution function of a standard normal random variable. For \(0<u<1\), its quantile \(\Phi^{-1}(u)\) is the unique real \(z\) for which \(\Phi(z)=u\). Set \(\Phi^{-1}(0)=-\infty\) and \(\Phi^{-1}(1)=+\infty\).

\Needspace{5\baselineskip}
To bound the sum of the Gaussian quantiles for compatible traces, we will use the following theorem with both weights equal to one.

\begin{theorem}[Ehrhard--Borell inequality {\cite[Theorem 1.1]{EB}}]\label{thm:ehrhard}
Let \(\gamma_d\) be standard Gaussian probability measure on \(\mathbb R^d\), where \(d\ge1\). Let \(A,B\) be closed subsets of \(\mathbb R^d\). For positive weights \(\lambda,\nu\), define
\(\lambda A+\nu B=\{\lambda a+\nu b:a\in A,\ b\in B\}\).
If \(\lambda+\nu\ge1\) and \(|\lambda-\nu|\le1\), then
\[
 \Phi^{-1}\!\bigl(\gamma_d(\lambda A+\nu B)\bigr)
 \ge\lambda\Phi^{-1}\!\bigl(\gamma_d(A)\bigr)
    +\nu\Phi^{-1}\!\bigl(\gamma_d(B)\bigr)
\]
whenever the right-hand side is defined. For convex \(A,B\), the condition \(\lambda+\nu\ge1\) alone suffices for positive weights.
\end{theorem}
\begin{lemma}\label{lem:quantile}
For any compatible \(T_1,\ldots,T_s\) for which all \(\gamma(K_{T_a})>0\),
\[
                          \sum_{a=1}^s
                 \Phi^{-1}\!\bigl(\gamma(K_{T_a})\bigr)\le0 .
\]
\end{lemma}
\begin{proof}
The Gaussian \(\gamma\) is nondegenerate on \(H\). An invertible linear change of its free coordinates sends it to standard Gaussian measure and commutes with addition. Thus Theorem~\ref{thm:ehrhard}, with \(\lambda=\nu=1\), gives
\[
 \Phi^{-1}\!\bigl(\gamma(A+B)\bigr)
  \ge \Phi^{-1}\!\bigl(\gamma(A)\bigr)+\Phi^{-1}\!\bigl(\gamma(B)\bigr)
\]
for compact \(A,B\subset H\) of positive \(\gamma\)-measure. Each \(K_{T_a}\) has positive measure by hypothesis. Each partial sum is compact and contains a translate of its first summand, so its measure is positive and strictly below one. Iterating the displayed inequality gives
\[
 \Phi^{-1}\!\bigl(\gamma(K_{T_1}+\cdots+K_{T_{s-1}})\bigr)
 \ge \sum_{a=1}^{s-1}\Phi^{-1}\!\bigl(\gamma(K_{T_a})\bigr).
\]
If the sum of all \(s\) quantiles were positive, the last display and \(\Phi(-z)=1-\Phi(z)\) would imply
\[
   \gamma(K_{T_1}+\cdots+K_{T_{s-1}})>1-\gamma(K_{T_s}).
\]
The reflection \(-K_{T_s}\) has the same measure as \(K_{T_s}\). Hence it meets the sum of the other sets. A point of the intersection gives \(v^{(1)}+\cdots+v^{(s-1)}=-v^{(s)}\) with \(v^{(a)}\in K_{T_a}\), contrary to Lemma~\ref{lem:zero}.
\end{proof}

\subsection{Construction of \texorpdfstring{\(\mathcal{G}\)}{G}}
Increase the constant \(C\) in Lemma~\ref{lem:common}, if necessary, so that \(C\ge1\). For each trace \(T\) set
\begin{equation}\label{eq:prob}
              p(T)=\max\{0,\Pr_k(\mathcal{B}\mid T)-C/s\}.
\end{equation}
Then \(0\le \Pr_k(\mathcal{B}\mid T)-p(T)\le C/s\) and \(p(T)\le\gamma(K_T)\). Since \(\Pr_k(\mathcal{B}\mid T)\le1\), we also have \(p(T)\le1-C/s<1\) for \(s>C\). Whenever \(p(T)>0\), define \(q(T)=\Phi^{-1}(p(T))\). Monotonicity of \(\Phi^{-1}\) and Lemma~\ref{lem:quantile} imply
\begin{equation}\label{eq:budget}
                \sum_{a=1}^s q(T_a)\le0
\end{equation}
for every compatible collection of traces with all \(p(T_a)>0\).

On \([n']\) keep the same head and tail labels. Let \(R\) be the last \(\lfloor n'/2\rfloor\) vertices of the \emph{whole} ground set. For a \(k'\)-set \(U\), let \(j=|U\cap R|\), including the selected vertices in the tail. Define \(\mathcal{G}\) by the following rule. If \(p(T(U))=0\), reject \(U\). Otherwise put
\begin{equation}\label{eq:G}
            U\in \mathcal{G}\quad\Longleftrightarrow\quad
                 \frac{2j-k'}{\sqrt{k'}}\le q(T(U))-\frac1s .
\end{equation}
Thus for a fixed trace with \(p(T)>0\), all fillings with
\(j\le\lfloor(k'+\sqrt{k'}(q(T)-1/s))/2\rfloor\) are accepted. There is one common cut of the ground set into halves, and the integer threshold depends on the trace through \(\Pr_k(\mathcal{B}\mid T)\).

\subsection{Properties of \texorpdfstring{\(\mathcal{G}\)}{G} and completion of the transfer}
\subsubsection{Shiftedness}
Suppose \(U\in \mathcal{G}\) and replace one of its vertices by a smaller vertex outside \(U\), obtaining \(V\). Write \(T=T(U)\) and \(T'=T(V)\). The count in \(R\) cannot increase. We show that
\begin{equation}\label{eq:trace-mono}
                             \Pr_k(\mathcal{B}\mid T')\ge \Pr_k(\mathcal{B}\mid T).
\end{equation}
These are probabilities for \(\mathcal{B}\) on the original ground set. To compare them, take one random permutation of the original middle. Use its first \(k-|T|\) entries to complete \(T\), and its first \(k-|T'|\) entries to complete \(T'\). Attach the appropriate traces. Each completion is uniform at its prescribed trace.

If both vertices of the shift are in the middle, the traces agree. If both are marked, the middle fillings coincide, and the new completed set is obtained by the same left shift on the marked vertices. This includes a move from the tail to the head. If the move is from the middle to the head, the new completion discards the last of the previously used middle vertices and adds the specified head vertex, which is smaller. If the move is from the tail to the middle, the new completion discards the specified tail vertex and adds the next vertex of the middle permutation, again a left shift. These are all possibilities. Since \(\mathcal{B}\) is shifted, membership of the old completion in \(\mathcal{B}\) implies membership of the new one. Taking probabilities gives \eqref{eq:trace-mono}. Consequently \(p(T')\ge p(T)>0\) and \(q(T')\ge q(T)\). Inequality \eqref{eq:G} is preserved, proving that \(\mathcal{G}\) is shifted.

\subsubsection{Exclusion of a matching}
Suppose \(U_1,\ldots,U_s\in \mathcal{G}\) are pairwise disjoint. Their union leaves exactly \(t\) vertices unused. Their traces \(T_a=T(U_a)\) are therefore compatible, and all \(p(T_a)>0\). Denote their respective counts in \(R\) by \(j_a\). Adding \eqref{eq:G} and using \eqref{eq:budget} gives
\begin{equation}\label{eq:G-upper}
          \sum_{a=1}^s(2j_a-k')
              \le\sqrt{k'}\left(\sum_{a=1}^s q(T_a)-1\right)
              \le-\sqrt{k'}.
\end{equation}
At most \(t\) vertices of \(R\) are unused, and the sets are disjoint. Hence
\[
 \sum_{a=1}^s(2j_a-k')\ge 2\lfloor n'/2\rfloor-2t-sk'
            \ge n'-1-2t-sk'=-t-1.
\]
For large \(s\), \(t+1<\sqrt{k'}=s^{12}\), contradicting \eqref{eq:G-upper}. The term \(1\) accounts for odd \(n'\).

\subsubsection{Conditional densities at the smaller rank}
We prove, uniformly over all traces, that
\begin{equation}\label{eq:condG}
                      \bigabs{\Pr_{k'}(\mathcal{G}\mid T)-\Pr_k(\mathcal{B}\mid T)}=O(1/s).
\end{equation}
Fix \(T\) and put \(r'=k'-|T|\). The \(r'\) selected middle vertices are uniform among the \(n'-2l_0\) middle vertices. The fraction of those vertices in the right half \(R\) is
\[
 \gamma=\frac{\lfloor n'/2\rfloor-l_0}{n'-2l_0},
 \qquad |2\gamma-1|\le\frac1{n'-2l_0}.
\]
The count \(j-|T_{\mathrm R}|\) is therefore hypergeometric, with mean \(r'\gamma\). Both middle block means are of order \(k'\), since \(r'\ge k'-2l_0\). Let \(\eta\) be independent and uniform on \([-1/2,1/2]\). Apply Lemma~\ref{lem:normal} with \(\eta\) added to the right count and \(-\eta\) to the left count. The left block has maximum length. The conditional law of \((2(j+\eta)-k')/\sqrt{k'}\) is within \(O(k'^{-1/2})\) in total variation of a normal law with mean \(a\) and variance \(v\), where
\begin{align*}
 a&=\frac{2|T_{\mathrm R}|+2r'\gamma-k'}{\sqrt{k'}}
   =\frac{|T_{\mathrm R}|-|T_{\mathrm L}|+r'(2\gamma-1)}{\sqrt{k'}}
   =O\!\left(\frac{l_0+1}{\sqrt{k'}}\right),\\
 v&=\frac{4r'}{k'}\left(1-\frac{r'}{n'-2l_0}\right)\gamma(1-\gamma)
   =1+O\!\left(\frac{l_0}{k'}+\frac1s\right).
\end{align*}
By Theorem~\ref{thm:pinsker}, this normal law is within
\(\tfrac12\sqrt{a^2+v-1-\log v}=O(|a|+|v-1|)\) of the standard normal in total variation. Removing \(\eta\) shifts the normalized count by at most \(1/\sqrt{k'}\). Bracketing its distribution function at \(z\pm1/\sqrt{k'}\) and using \(\sup\Phi'=1/\sqrt{2\pi}\) gives
\begin{equation}\label{eq:cdf}
 \sup_{z\in\R}\left|\Pr_{k'}\!\left(\frac{2j-k'}{\sqrt{k'}}\le z\,\middle|\,T\right)-\Phi(z)\right|
 =O\!\left(\frac{l_0+1}{\sqrt{k'}}+\frac1s\right)=O(1/s),
\end{equation}
since \(l_0=O(s^9\log^3(2s))\) and \(\sqrt{k'}=s^{12}\).
Every bound is independent of \(T\). If \(p(T)>0\), substituting \(z=q(T)-1/s\) gives \(\Pr_{k'}(\mathcal{G}\mid T)=\Phi(q(T))+O(1/s)=p(T)+O(1/s)\), since the standard normal density is bounded. If \(p(T)=0\), the conditional probability is zero and \(\Pr_k(\mathcal{B}\mid T)\le C/s\). This proves \eqref{eq:condG}.

\subsubsection{The distribution of the trace}
It remains to compare the probabilities of the traces themselves. On a ground set of size \(v\) with a uniform set of size \(h\), the vector of the \(2l_0\) marked inclusion indicators has the law of \(2l_0\) draws without replacement from \(v\) labels, exactly \(h\) of which carry a one. With replacement the indicators are independent, with success probability \(h/v\). Couple the two experiments to agree until the first repeated label. The probability of a repeat is at most \(\binom{2l_0}{2}/v\), by counting pairs of draws.

Let \(\pi_k\) and \(\pi_{k'}\) be the distributions of the exact trace at the two ranks. For the two experiments with replacement, use the same independent uniform \([0,1]\) number at each marked position, giving a one when it is below \(k/n\) or \(k'/n'\), respectively. The probability that the two vectors differ is at most \(2l_0|k/n-k'/n'|\). Thus
\begin{align}
 \tv(\pi_k,\pi_{k'})
 &\le \binom{2l_0}{2}\!\left(\frac1n+\frac1{n'}\right)
              +2l_0\left|\frac{k}{n}-\frac{k'}{n'}\right|
   =O\!\left(\frac{l_0^2+l_0}{sk'}\right)=o(1/s).\label{eq:traceTV}
\end{align}
Indeed the difference of the two success probabilities is \(t(k-k')/(nn')=O(1/(sk'))\). The last estimate follows from \(l_0^2/k'=O(s^{-6}\log^6(2s))=o(1)\).

\begin{proof}[Completion of the proof of Theorem~\ref{thm:transfer}]
For a trace event \(\mathcal{E}\), the contribution at a fixed trace \(T\) to the conditional probability of \(\mathcal{B}\cap \mathcal{E}\) is \(\Pr_k(\mathcal{B}\mid T)\) when \(T\) satisfies \(\mathcal{E}\), and zero otherwise. For \(\mathcal{B}\sym \mathcal{E}\) it is \(1-\Pr_k(\mathcal{B}\mid T)\) when \(T\) satisfies \(\mathcal{E}\), and \(\Pr_k(\mathcal{B}\mid T)\) otherwise. The same formulas hold for \(\mathcal{G}\), with \(\Pr_{k'}(\mathcal{G}\mid T)\) in place of \(\Pr_k(\mathcal{B}\mid T)\). In either case the two conditional answers differ by \(O(1/s)\) uniformly in \(T\), by \eqref{eq:condG}. Averaging first under the same trace law preserves this bound. Changing that law from \(\pi_k\) to \(\pi_{k'}\) costs at most \eqref{eq:traceTV}, since the integrand takes values in \([0,1]\). Finally, replacing \(\mathcal{B}\) by \(\mathcal{F}\) changes either probability by at most \(\Pr_k(\mathcal{F}\sym \mathcal{B})=O(1/s)\) by Proposition~\ref{prop:close}. This proves \eqref{eq:intersection} and \eqref{eq:difference} simultaneously for every \(\mathcal{E}\).
\end{proof}

\subsection{Normal approximation for block counts}\label{app:normal}
The same estimate controls the translation of a profile, the measure of \(K_T\), and the distribution of the count in the right half at rank \(k'\). We give the proof with the dimension in the error bound, since the number of blocks can grow with \(k\).

\begin{lemma}\label{lem:normal}
Take \(m+1\ge2\) nonempty blocks of lengths \(l_0,\ldots,l_m\) and choose a uniform \(r\)-set of vertices from their union. Put \(\theta=r/\sum_{j=0}^m l_j\) and suppose \(0<\theta\le1/2\). All parameters in this lemma refer to this sample. Number the blocks so that \(l_m\) is maximal. Write \(X_i\) for the count in block \(i\), \(\mu_i=\theta l_i\) for its mean, and \(\varepsilon=\sum_{i=0}^m\mu_i^{-1/2}\). For each \(0\le i<m\), fix an interval of length one contained in \([-1,1]\). Choose \(e_i\) uniformly from that interval, independently across these coordinates and independently of \(X\), and set \(e_m=-\sum_{i=0}^{m-1}e_i\).

On the hyperplane \(\sum_i v_i=0\), let \(\Gamma\) be the centered Gaussian measure whose density in the free coordinates \(v_0,\ldots,v_{m-1}\), is proportional to \(\exp(-Q(v)/2)\), where
\[
                        Q(v)=\sum_{i=0}^m\frac{v_i^2}{(1-\theta)\mu_i}.
\]
Then
\[
                    \tv\bigl(\Law(X+e-\mu),\Gamma\bigr)
                       =O(\varepsilon+\varepsilon^2),
\]
with an absolute implied constant.
\end{lemma}
\begin{proof}
If \(\varepsilon\ge1\), use \(\tv\le1\). Otherwise every \(\mu_i>1\).

\head{Comparing a point mass and a Gaussian density}
For any feasible integral \(x\) with sum \(r\), independent Bernoulli selections with parameter \(\theta\), conditioned to have total \(r\), give
\begin{equation}\label{eq:bin}
      \Pr(X=x)=
      \frac{\prod_{i=0}^m\Pr(\Bin(l_i,\theta)=x_i)}
           {\Pr\!\left(\Bin\!\left(\textstyle\sum_{j=0}^m l_j,\theta\right)=r\right)} .
\end{equation}
Here \(\Bin(l,\theta)\) denotes a binomial random variable with \(l\) trials and success probability \(\theta\). Likewise condition independent centered normal variables with variances \((1-\theta)\mu_i\) to have sum zero. Changing variables to the \(m\) free coordinates and the total has Jacobian of absolute value one. Dividing their product density at \(v\) by the normal density of the total at zero gives the following normalized density of \(\Gamma\).
\[
       g(v)=(2\pi)^{-m/2}\,
          \frac{\sqrt{(1-\theta)r}}{\prod_{i=0}^m\sqrt{(1-\theta)\mu_i}}\,
          e^{-Q(v)/2}.
\]

Fix a block \(I_i\) and write \(\xi_i=x_i-\mu_i\). Suppose \(|\xi_i|\le\mu_i/2\), and put \(u=x_i/l_i\). Stirling's formula with error \(O(1/j)\) for \(\log(j!)\) gives
\begin{align*}
 \log\Pr(\Bin(l_i,\theta)=x_i)
   &=-l_iD(u,\theta)-\tfrac12\log\!\bigl(2\pi l_i u(1-u)\bigr)+O(1/\mu_i),\\
 D(u,\theta)&=u\log(u/\theta)+(1-u)\log\!\bigl((1-u)/(1-\theta)\bigr).
\end{align*}
Indeed \(x_i\ge\mu_i/2\) and \(l_i-x_i\ge l_i/4\), which bounds all three factorial errors. As a function of \(u\), \(D(u,\theta)\) and its first derivative vanish at \(u=\theta\). Its second derivative there is \(1/(\theta(1-\theta))\), and its third derivative is \(-1/u^2+1/(1-u)^2\). On the interval \(\theta/2\le u\le3\theta/2\le3/4\), this third derivative is \(O(\theta^{-2})\). Taylor expansion gives
\[
        l_iD(u,\theta)=\frac{\xi_i^2}{2(1-\theta)\mu_i}
                         +O\!\left(\frac{|\xi_i|^3}{\mu_i^2}\right).
\]
On the same interval, replacing \(u(1-u)\) by \(\theta(1-\theta)\) in the logarithm costs \(O(|\xi_i|/\mu_i)\). Write \(\xi=x-\mu\). When \(|\xi_i|\le\mu_i/2\) for every \(i\), substitution in \eqref{eq:bin}, including the denominator at its mean, gives
\begin{equation}\label{eq:stir}
    \left|\log\frac{\Pr(X=x)}{g(\xi)}\right|
       \le C_1\left[\frac1r+
             \sum_{i=0}^m\left(\frac{1+|\xi_i|}{\mu_i}
                         +\frac{|\xi_i|^3}{\mu_i^2}\right)\right]
\end{equation}
for an absolute constant \(C_1\). The constant part of the Stirling factors is precisely the prefactor of \(g\) above.

\head{Controlling the remainder in expectation}
Now let \(\xi=X-\mu\). We have \(\Var X_i\le\mu_i\), so \(\E|\xi_i|\le\sqrt{\mu_i}\). The chance that some \(|\xi_i|>\mu_i/2\) is at most \(4\sum_i\mu_i^{-1}\) by Chebyshev and the union bound. We also need \(\E|\xi_i|^3=O(\mu_i^{3/2})\). In fact, the count \(X_i\) is the sum of \(r\) draws without replacement from the list of vertices, marked one on \(I_i\) and zero elsewhere. Hoeffding's comparison with sampling with replacement \cite[Theorem~4]{hoeffding}, applied to the exponential, gives for every real \(\lambda\)
\[
 \E e^{\lambda\xi_i}
   \le e^{-\lambda\mu_i}\left(1+\frac{\mu_i}{r}(e^\lambda-1)\right)^r
   \le \exp\{\mu_i(e^\lambda-1-\lambda)\}.
\]
For \(|\lambda|\le1\) the exponent is at most \(C_2\mu_i\lambda^2\) for an absolute \(C_2\ge1\). Markov's inequality with each sign and \(|\lambda|=\min\{1,z/(2C_2\mu_i)\}\) bounds \(\Pr(|\xi_i|>z)\) by \(2\exp(-c\min\{z^2/\mu_i,z\})\), with absolute \(c>0\). Integrating against \(3z^2\,dz\) on \([0,\infty)\) gives \(O(\mu_i^{3/2}+1)=O(\mu_i^{3/2})\). Consequently the expectation of the right side of \eqref{eq:stir} is \(O(\varepsilon)\). Here we used \(\mu_i>1\) and \(1/r\le\varepsilon\).

\head{Integrating over the unit boxes}
Conditional on \(X=x\), the vector \(X+e-\mu\) is uniform on a box of volume one in the free coordinates. These boxes have disjoint interiors for distinct \(x\). Thus its density \(f\) there is \(\Pr(X=x)\). Moving from \(\xi\) to \(\xi+e\) changes the Gaussian quadratic form by
\[
             Q(\xi+e)-Q(\xi)
                  =\sum_i\frac{2\xi_i e_i+e_i^2}{(1-\theta)\mu_i}.
\]
We have \(|e_i|\le1\) in each free coordinate and \(|e_m|\le m\). Since \(1-\theta\ge1/2\), the expectation of the absolute change is bounded by an absolute constant times
\[
 \sum_{i=0}^{m-1}(\mu_i^{-1/2}+\mu_i^{-1})
       +\frac{m}{\sqrt{\mu_m}}+\frac{m^2}{\mu_m}
       =O(\varepsilon+\varepsilon^2).
\]
Indeed \((m+1)/\sqrt{\mu_m}\le\sum_i\mu_i^{-1/2}=\varepsilon\) because \(\mu_m\) is maximal, and \(\sum_i\mu_i^{-1}\le\varepsilon^2\).

Finally \(\tv(f,g)=\int(f-g)_+=\E_f(1-g/f)_+\), where \(y_+=\max\{y,0\}\) and the integrand is evaluated under density \(f\). If some \(|\xi_i|>\mu_i/2\), the integrand is at most one and the event has probability at most \(4\varepsilon^2\). Otherwise \((1-g/f)_+\le|\log(f/g)|\). Its expectation on this event is bounded by \eqref{eq:stir} and half the expected absolute change of the quadratic form just estimated. This proves the lemma for every specified choice of smoothing intervals.
\end{proof}

\section{Families close to a clique}\label{app:almost-clique}
This appendix is dedicated to the proof of Theorem~\ref{thm:clique-repair}. In subsection \ref{app:clique-prelimiaries} we prove preliminary probability lemmas concerning sampling collections of disjoint sets. In subsection \ref{app:clique-perfect-matchings} we prove that any family with bounded hole density and relative degree on a sufficiently large ground set admits a perfect matching. The main idea behind this proposition is that the ground set of such a family can be decomposed into parts of almost equal size in such a way that in each part the number of holes in a random partition is bounded by an absolute constant. We also prove a random-restriction version of this statement, which we later use to complete the proof of Theorem~\ref{thm:clique-repair} and then in Appendix~\ref{app:almost-star} to prove Theorem~\ref{thm:star-stability}.

\subsection{Preliminaries} \label{app:clique-prelimiaries}

We introduce the definition of an 'increasing coordinate-wise order'.

\begin{definition}
    Let $S, T \in {[n]\choose k}$ and let $s_1, s_2, \ldots, s_k$ and $t_1, t_2, \ldots, t_k$ be their elements in increasing order. If for every $i \in [k]$ we have $s_i \le t_i$, we say that \textit{$S$ precedes $T$ in a coordinate-wise order} and write $S \preceq T$. 
\end{definition}

\begin{definition}
    We say that a function $f:{[n] \choose k} \to \mathbb{R}$ is (non-strictly) \textit{increasing with respect to coordinate-wise order} if for any $S, T \in {[n] \choose k}$ the fact that $S \preceq T$ guarantees $f(S) \le f(T)$. A subfamily of ${[n] \choose k}$ is \textit{increasing} if its indicator function is increasing with respect to coordinate-wise order.
\end{definition}

The next claim we shows that increasing functions are positively correlated.

\begin{claim}\label{claim:positive-associate}
    Let $S$ be a random $k$-subset of $[n]$ and $f, g : {[n] \choose k} \to \mathbb{R}$ be increasing with respect to the coordinate-wise order. Then $\cov(f(S), g(S)) \ge 0$.
\end{claim}
\begin{proof}
    We prove the claim by induction on $k$. If $k=0$, then $S$ is a constant and the claim follows. Assuming the claim holds for all $k' < k$, we prove it for $k$. 
    
    Let $M$ be the random variable denoting the largest element of $S$. If we fix $M = m$ for any $m \in \{k, \ldots, n\}$, then by applying induction hypothesis to $f$ and $g$ depending only on the uniformly random $(k-1)$-subset of $[m-1]$ we get $\cov(f(S),g(S) |M = m) \ge 0$. Taking the expectation, we get $$\E[\cov(f(S), g(S)\mid M)] \ge 0.$$

    Then we prove that $\E[f(S)\mid M=m]$ is a non-decreasing function of $m$. Consider the following coupling: let $A$ be a uniformly random $(k-1)$-subset of $[m]$. If $m \not \in A$, put $B=A$, otherwise let $B$ be $A$ after replacing $m$ with a uniformly random element of $[m-1]\setminus A$. Then $A$ is a uniformly random $(k-1)$-subset of $[m]$, random set $B$ is a uniformly random $(k-1)$-subset of $[m-1]$ and $B\cup\{m\} \preceq A\cup\{m+1\}$ always. By the fact that $f(S)$ is increasing, we get $\E[f(S)\mid M=m] \le \E[f(S)\mid M=m+1]$. By analogy, $\E[g(S)\mid M=m]$ is also increasing.

    Now let $S'$ be an independent copy of $S$ and $M'$ be its largest entry (i.e. an independent copy of $M$). We have $$\cov(\E[f(S) \mid  M], \E[g(S) \mid  M]) = \frac12\E[(\E[f(S) \mid  M] - \E[f(S') \mid  M'])(\E[g(S) \mid  M] - \E[g(S') \mid  M'])] \ge 0,$$ where the last inequality follows because both multipliers are nonnegative for $M \ge M'$ and non-positive otherwise.

    Finally, by the law of total covariance we get $$\cov(f(S),g(S)) = \E\left[\cov(f(S),g(S)\mid M)\right]+ \cov\!\left(\E[f(S)\mid M],\,\E[g(S)\mid M]\right) \ge 0.$$    
\end{proof}

We now prove a lemma concerning sampling tuples of disjoint sets.
\begin{lemma}
    Let $(A_1, A_2, \ldots, A_r)$ be a uniformly random sample of $r$ disjoint sets, where $A_i \in {[n] \choose k_i}$. For $i\in [r]$ let $\m H_i \subseteq {[n]\choose k_i}$ be increasing with respect to the coordinate-wise order. Put $Y_i = \I(A_i \in \m H_i)$. Then we have \begin{equation}\label{eq:disjoint-expectations-prod}
        \E\prod_{i=1}^r Y_i \le \prod_{i=1}^r \E Y_i
    \end{equation}

    \begin{equation}\label{eq:disjoint-expectations-sum}
        \p(Y_1 = Y_2 = \ldots = Y_r = 0) \ge \prod_{i=1}^r\left(1 - \E Y_i\right) - \sum_{1 \le i < j \le r}|\cov(Y_i, Y_j)|.
    \end{equation}
\end{lemma}

\begin{proof}
    To see \eqref{eq:disjoint-expectations-prod} fix $i \in [r]$ and put $H(A_i) = \E\left[\prod_{j=i+1}^r Y_j \mid A_i\right]$. The function $-H(A_i)$ is increasing, therefore by the law of total covariance and Claim \ref{claim:positive-associate} we have \begin{align*}\cov\left(Y_i, \prod_{j=i+1}^r Y_j\right) &= \E\left[\cov\left(Y_i, \prod_{j=i+1}^r Y_j\mid A_i\right)\right] + \cov\left(\E\left[Y_i \mid A_i\right], \E\left[\prod_{j=i+1}^r Y_j \mid A_i\right]\right)\\ &= 0 + \cov\left(Y_i, H(A_i)\right) \le 0.\end{align*}

    Hence for every $i$ we get $\E [Y_iY_{i+1}\ldots Y_r] \le \E Y_i \cdot \E\left[\prod_{j=i+1}^r Y_j\right]$. Applying this bound recursively gives~\eqref{eq:disjoint-expectations-prod}.

    To see \eqref{eq:disjoint-expectations-sum}, fix $i \in [r]$ and put $$h(A_i) = \E\left[\sum_{j=i+1}^rY_j + \I\left(\sum_{j=i+1}^rY_j = 0\right)\mid A_i\right].$$ This function is decreasing, therefore applying Claim \ref{claim:positive-associate} and linearity of the covariance we get \begin{align*}
        \cov(Y_i, \I[Y_{i+1} + \ldots + Y_r = 0] \le - \cov(Y_i, Y_{i+1}+\ldots + Y_r) \le \sum_{j > i}|\cov(Y_i, Y_j)|.
    \end{align*}

    Hence we have \begin{align*}\p\left(Y_i + Y_{i+1} + \ldots + Y_r = 0\right) &= \E\left[(1-Y_i)\I(Y_{i+1} + \ldots + Y_r = 0)\right] \\ &\ge (1 - \E Y_i)\p\left(Y_{i+1} + \ldots + Y_r = 0\right) - \sum_{j > i}|\cov(Y_i, Y_j)|.\end{align*}

    Applying this procedure recursively implies \eqref{eq:disjoint-expectations-sum}, since for all $i$ expectation $\E Y_i$ lies in $[0,1]$.
\end{proof}

We now apply \eqref{eq:disjoint-expectations-prod} to bound the density of an increasing family inside a random set. If $\m H \subseteq {[n]\choose k}$, we define its uniform measure as $\mu(\mathcal H) = |\m H|/{n \choose k}$. If we want to emphasize the ground set $[n]$, we may as well write $\mu_{[n]}(\cdot).$
\begin{lemma}\label{lem:restriction-tails}
    Let $n,m,\ell,w$ be positive integers with $w\ell\le m\le n$. Let $\m H\subseteq {[n]\choose\ell}$ be increasing with respect to the coordinate-wise order and let $U$ be a uniformly random $m$-subset of $[n]$. Given $U$, choose $(A_1,\ldots,A_w)$ uniformly among the ordered tuples of pairwise disjoint $\ell$-subsets of $U$. Put $Z=\sum_{i=1}^w\I(A_i\in\m H)$. For either $X=\mu_U(\m H \cap{U\choose \ell})$ or $X=Z/w$ we have
    \begin{equation}\label{eq:restriction-moments}
        \E X=\mu(\m H),\qquad \var(X)\le \frac{\mu(\m H)(1-\mu(\m H))}w,\qquad
        \E e^{\lambda wX}\le (1+\mu(\m H)(e^\lambda-1))^w\quad (\lambda>0).
    \end{equation}
    Moreover, for every $0\le a_0<\tau\le1$ there are constants $C,c>0$ depending only on $a_0$ and $\tau$ such that, whenever $\mu(\m H)\le a_0$,
    \begin{equation}\label{eq:restriction-tail}
        \p(X\ge\tau)\le C\mu(\m H) e^{-cw}.
    \end{equation}
\end{lemma}

\begin{proof}
    Put $Y_i=\I(A_i\in\m H)$. Given $U$, each $A_i$ is a uniformly random $\ell$-subset of $U$, so $\E[Z\mid U]=w\mu_U(\m H \cap{U\choose \ell})$. Without conditioning on $U$, the tuple $(A_1,\ldots,A_w)$ is uniform among the ordered disjoint tuples in $[n]$.  In particular, $\E Y_i=\mu(\m H)$ and $\E \mu_U(\m H)=\E[Z/w]=\mu(\m H \cap {U \choose \ell})$.

    For every pair of distinct elements $\{i, j\}\subseteq[w]$, the subtuple $(A_i, A_j)$ is also a uniform disjoint sample. Applying \eqref{eq:disjoint-expectations-prod} gives $\E[Y_iY_j] \le \E Y_i \E Y_j$, hence $\cov(Y_i,Y_j)\le0$ for $i\ne j$. Therefore we have
    $$\var(Z)=\sum_{i=1}^w\var(Y_i)+2\sum_{i<j}\cov(Y_i,Y_j)\le w\mu(\m H)(1-\mu(\m H)).$$
    By the law of total variance, $\var\left(\mu_U(\m H\cap{U \choose \ell})\right)=\var(\E[Z/w\mid U])\le\var(Z/w)$, proving both variance bounds.

    Fix $\lambda>0$. Since $Y_i\in\{0,1\}$, we have
    \begin{align*}\E e^{\lambda Z} &=\E\prod_{i=1}^w(1+(e^\lambda-1)Y_i)
    =\sum_{J\subseteq[w]}(e^\lambda-1)^{|J|}\E\prod_{i\in J}Y_i
    \\&\overset{\eqref{eq:disjoint-expectations-prod}}{\le}\sum_{J\subseteq[w]}(\mu(\m H)(e^\lambda-1))^{|J|}=(1+\mu(\m H)(e^\lambda-1))^w.\end{align*}
    By conditional Jensen's inequality, $e^{\lambda w\mu_U(\m H\cap{U \choose \ell})}=e^{\lambda\E[Z\mid U]}\le\E[e^{\lambda Z}\mid U]$. Taking expectations proves~\eqref{eq:restriction-moments}.

    To see \eqref{eq:restriction-tail}, choose $\lambda>0$ so small that $\lambda\tau-\log(1+a_0(e^\lambda-1))>0$. Such a choice is possible since this expression vanishes at $\lambda=0$ and its derivative there is $\tau-a_0>0$. Applying Markov's inequality to $e^{\lambda wX}-1$ gives
    $$\p(X\ge\tau)\le\frac{(1+\mu(\m H)(e^\lambda-1))^w-1}{e^{\lambda w\tau}-1}.$$
    The numerator is $$\mu(\m H)(e^\lambda-1)\sum_{j=0}^{w-1}(1+\mu(\m H)(e^\lambda-1))^j\le w\mu(\m H)(e^\lambda-1)(1+a_0(e^\lambda-1))^w.$$ The denominator is at least $(1-e^{-\lambda\tau})e^{\lambda w\tau}$, since $w\ge1$. Thus
    $$\p(X\ge\tau)\le\frac{\mu(\m H)(e^\lambda-1)}{1-e^{-\lambda\tau}}w e^{-w(\lambda\tau-\log(1+a_0(e^\lambda-1)))}.$$
    Taking $c=(\lambda\tau-\log(1+a_0(e^\lambda-1)))/2$ and large enough $C$ gives \eqref{eq:restriction-tail}.
\end{proof}

Now we consider averaging a function over all sets disjoint from a given set. For functions on the $k$-subsets of $[n]$ we use the inner product $\langle f,g\rangle_k=\E[f(S)g(S)]$, where $S$ is a uniformly random $k$-subset of $[n]$. Let $V_d(k)$ be the span of the functions $S\mapsto\I(J\subseteq S)$ with $|J|\le d$, and put $V_{-1}(k)=\{0\}$. We say that $f$ has \textit{pure degree $d$} if $f\in V_d(k)$ and $f$ is orthogonal to $V_{d-1}(k)$.

\begin{lemma}[Disjoint averaging]\label{lem:disjoint-averaging}
    Let $i,j$ be nonnegative integers satisfying $i+j\leq n$ and let $(A,B)$ be a uniformly random ordered pair of disjoint subsets of $[n]$ with $|A|=i$ and $|B|=j$. For a function $f$ on the $j$-subsets put $(Tf)(A)=\E[f(B)\mid A]$. If $f$ has pure degree $d\le\min(i,j)$, then $Tf$ has pure degree $d$ and
    \begin{equation}\label{eq:disjoint-averaging}
        \|Tf\|_i=\left(\frac{(i)_d(j)_d}{(n-i)_d(n-j)_d}\right)^{1/2}\|f\|_j,
    \end{equation}
    where $\|f\|_k^2=\langle f,f\rangle_k$. Thus the factor in \eqref{eq:disjoint-averaging} is the singular value on pure degree $d$. If $i<d\le j$ and $f$ has pure degree $d$, then $Tf=0$.
\end{lemma}
\begin{proof}
    Write $T^*g(B)=\E[g(A)\mid B]$. This is the adjoint of $T$, since $\langle Tf,g\rangle_i=\E[f(B)g(A)]=\langle f,T^*g\rangle_j$.

    Fix $J\subseteq[n]$ with $|J|=d\le j$, and write $e_J(S)=\I(J\subseteq S)$. Given $A$, the set $B$ is a uniformly random $j$-subset of $[n]\setminus A$. Thus $B$ can contain $J$ only if $A\cap J=\emptyset$, in which case the probability is $(j)_d/(n-i)_d$. By inclusion-exclusion,
    $$Te_J(A)=\frac{(j)_d}{(n-i)_d}\I(A\cap J=\emptyset)
    =\frac{(j)_d}{(n-i)_d}\sum_{K\subseteq J}(-1)^{|K|}e_K(A).$$
    In particular, $T$ maps $V_d(j)$ into $V_d(i)$, and the same holds for $T^*$ with $i$ and $j$ interchanged. Hence if $f$ has pure degree $d$, then $Tf$ is orthogonal to $V_{d-1}(i)$: for every $g$ in this space we have $\langle Tf,g\rangle_i=\langle f,T^*g\rangle_j=0$. If $d>i$, then $V_{d-1}(i)$ already contains every function on the $i$-subsets, since it contains the indicator of each individual $i$-set. This gives $Tf=0$.

    Now suppose $d\le\min(i,j)$. In the displayed sum only the term $K=J$ has index of size $d$. Applying the same formula to $T^*$, we get
    $$T^*Te_J-\frac{(i)_d(j)_d}{(n-i)_d(n-j)_d}e_J\in V_{d-1}(j).$$
    The same inclusion holds with $e_J$ replaced by any $f\in V_d(j)$, by linearity and preservation of $V_{d-1}$. If $f$ has pure degree $d$, taking the inner product with $f$ therefore gives
    $$\|Tf\|_i^2=\langle f,T^*Tf\rangle_j
    =\frac{(i)_d(j)_d}{(n-i)_d(n-j)_d}\|f\|_j^2,$$
    proving \eqref{eq:disjoint-averaging}.
\end{proof}

Now we estimate how conditioning a uniformly random $k$-set to lie in a family changes the probability of containing a given vertex. Before conditioning, this probability is $k/n$ for every vertex. The next lemma bounds the total deviation of these probabilities in terms of the uniform measure of the family. 

\begin{lemma}[One-point marginals]\label{lem:one-point-marginals}
    Let $1\le k\le n$, let $\m H\subseteq\binom{[n]}k$ be nonempty and let $A$ be a uniformly random member of $\m H$. For $x\in[n]$ put $u_x=\p(x\in A)$ and put $p=k/n$. Then
    \begin{equation}\label{eq:one-point-marginals}
        \sum_{x=1}^n\left(u_x\log\frac{u_x}{p}-u_x+p\right)\le\log\frac{1}{\mu(\m H)},
    \end{equation}
    where  $0\log 0=0$.
\end{lemma}
\begin{proof}
    Since $|A|=k$, we have $\sum_{x=1}^n u_x=k=np$. Thus the linear terms in \eqref{eq:one-point-marginals} sum to zero. Put $b_x=u_x/p$, so that $\sum_{x=1}^n b_x=n$.

    Let $S$ be a uniformly random $k$-subset of $[n]$. By Maclaurin's inequality for the nonnegative numbers $b_1,\ldots,b_n$, we have $$\E\prod_{x\in S}b_x =\frac{1}{\binom nk}\sum_{T\in\binom{[n]}k}\prod_{x\in T}b_x \le \left(\frac1n\sum_{x=1}^n b_x\right)^k=1.$$

    Since $A$ is uniform on $\m H$ and all the products are nonnegative, we have
    \begin{align*}
        \E\prod_{x\in A}b_x
        &=\frac{1}{|\m H|}\sum_{T\in\m H}\prod_{x\in T}b_x
        \le\frac{1}{|\m H|}\sum_{T\in\binom{[n]}k}\prod_{x\in T}b_x\\
        &=\frac{1}{\mu(\m H)}\,\E\prod_{x\in S}b_x
        \le\frac{1}{\mu(\m H)}.
    \end{align*}
    Every $x$ with $u_x=0$ is absent from $A$ with probability one. Hence the product over $A$ is positive with probability one, and Jensen's inequality for the logarithm gives
    $$\sum_{x:\,u_x>0}u_x\log\frac{u_x}{p}
    =\E\log\prod_{x\in A}b_x
    \le\log\E\prod_{x\in A}b_x\le\log\frac{1}{\mu(\m H)}.$$
    This proves \eqref{eq:one-point-marginals}.
\end{proof}

Note that the bounded value in the lemma above is proportional to the KL-divergence between the uniform distribution on $[n]$ and the distribution where the probability of each entry is proportional to~$u_x$.

\subsection{Perfect matchings in dense families}\label{sec:perfect-matchings}\label{app:clique-perfect-matchings}

Let $V$ be a finite ordered set. We recall that $\ff\subseteq\binom Vk$ is shifted if $S\preceq T$ and $T\in\ff$ imply $S\in\ff$. We call the members of $\binom Vk\setminus\ff$ holes. For a uniformly random $S\in\binom Vk$ the hole density of a family $\ff$ is $\p(S\notin\ff)$ ant the relative degree of $x$ is $\p(S\in\ff\mid x\in S)$. Denote the relative degree of vertex $x$ in the family $\ff$ by $\deg^{\rm rel}_{\ff}(x)$. A perfect matching is a partition of $V$ into members of $\ff$.

We use two consequences of shifting. First, the relative degree is smallest at the largest vertex: for $x<y$, replacing $y$ by $x$ injects the members containing only $y$ of the two vertices into those containing only $x$. Second, the density of an increasing family on an initial segment is at most its density on the whole ground set. Indeed, deleting the largest vertex and, if it was sampled, replacing it by a uniformly random unused vertex gives a uniform set of the same size on the smaller ground set by symmetry. This operation moves the set to the left. Iterating proves the assertion whenever the initial segment has room for the sampled set.

We now prove the main proposition in this part. It shows that a family with small hole density and constant relative degrees admits a perfect matching. To see it we decompose the ground set into smaller blocks in such a way that in each block the expected number of holes in a uniform partition is bounded by an absolute constant. After that we prove that each block admits a perfect matching.

\begin{proposition}\label{prop:dense-perfect-matching}
    For every $0<c<1$ there are $H_c>0$ and an integer $Q_c$ with the following property. Let $k\ge2$ and $v\ge Q_c$ be integers. If a shifted family $\ff\subseteq\binom{[vk]}k$ has hole density at most $H_c$ and every vertex has relative degree at least $c$, then $\ff$ has a perfect matching.
\end{proposition}
\begin{proof}
    Take $Q_c=Q$ and $H_c=1/Q$, where $Q$ is sufficiently large in terms of $c$. We first partition the ground set into blocks of size $qk$, $Q\le q<2Q$, so that in each block the expected number of holes in a uniform partition is bounded by an absolute constant.

    \medskip 
    \noindent\emph{Splitting into blocks.} For a block $B$ denote its hole density as $h(B)$ and its largest fraction of holes through a vertex as $d(B)$. We start with one block consisting of the whole ground set. While  there is a block $B$ of size at least $rk$ and $r \ge 2Q$, split it uniformly at random into to blocks with $\lfloor r/2\rfloor k$ and $\lceil r/2\rceil k$ vertices.
    
     Consider either child $U$, of size $wk$. By \eqref{eq:restriction-moments} we have $$\E[h(U)] = h(B); \qquad \var(h(U))\le\frac{h(B)(1-h(B))}{w}.$$ By Chebyshev's inequality, its hole density is at most $h(B)+3\sqrt{h(B)/w}$ except with probability at most~$1/9$ (if $h(B)=0$ this is certain).

    Conditional on $\max U=x$, the set $U\setminus\{x\}$ is a uniform subset of the vertices preceding $x$ in the block. The family of $(k-1)$-sets extending $x$ to a hole in $B$ is increasing. Its density on these earlier vertices is at most its density on the block with $x$ deleted, hence at most $d(B)$. Since $wk-1\ge w(k-1)$, the same variance bound and Chebyshev's inequality show that the missing fraction through $x$ in $U$ is at most $d(B)+3/\sqrt w$ except with probability at most $1/9$. This also holds after averaging over $x$. By shifting, $x$ has the largest missing fraction in $U$. A union bound over the two estimates for each child gives that with probability at least $5/9$ the random split satisfies both bounds for both children, i.e. splits satisfying all four bounds exist and we fix one of them.

    Let $U$ be one of the blocks obtained by the end of the procedure and assume it originated from the sequence of divisions of blocks $U = B_m \subseteq B_{m-1} \subseteq \ldots \subseteq B_0=B$. Let $|B_i| = w_ik$. Note that we have $$d(B_m)\le d(B_{m-1})+\frac3{\sqrt{w_m}} \le\ldots\le d(B_0)+3\sum_{j=1}^m\frac1{\sqrt{w_j}}.$$  Since for any $i$ we have $w_{i-1}\ge 2w_i-1\ge 3w_i/2$ and $w_m \ge Q$, by the sum of geometric progression there is an absolute constant $K_1$ such that $d(U) \le d(B_0) + K_1/\sqrt{Q} \le 1 - c + K_1/\sqrt Q \le 1 - c/2$, where the last inequality holds for appropriate choice of large $Q$. By analogy for square roots of the hole densities we have $\sqrt{h(U)} \le \sqrt{h(B_0)} +K_2/\sqrt{Q} \le (1 + K_2)/\sqrt(Q)$ for some absolute constant $K_2$. 
    
    \bigskip 
    
    In a uniformly random partition of $U$ into $w_m = |U|/k$ parts the expected number of holes among these parts is $w_mh(U) \le 2Q(1+K_2)^2/Q = 2(1+K_2)^2$. If this expected value is less than $1$, then $U$ admits a perfect matching. Our goal is to prove that in fact any of the terminal blocks admits a perfect matching. From now on fix terminal block $U$ with $1 \le h(U)|U|/k \le 2(1+K_2)^2$. 

    We will construct a random partition of \(U\) into \(q = |U|/k\) sets of size \(k\) and apply \eqref{eq:disjoint-expectations-sum} to show that with positive probability none of these sets is a hole. To bound the covariances in \eqref{eq:disjoint-expectations-sum}, we first prescribe different parts for vertices which occur particularly frequently in holes.

    \medskip 
    \noindent\emph{Separating exceptional vertices.} Let \(\mathcal H=\binom Uk\setminus\mathcal F\) be the family of holes in \(U\) and  let \(H\) be a uniformly random member of \(\mathcal H\). For every \(x\in U\) put \(u_x=\Pr(x\in H)\). We call a vertex \(x\) exceptional if \(u_x>q^{-1/2}\). Let \(R\) be the set of exceptional vertices and. We first show that \(|R|=O(\sqrt q)\). Applying Lemma \ref{lem:one-point-marginals} to \(\mathcal H\) with \(p=1/q\), we get
\[
\sum_{x\in U}\left(u_x\log(qu_x)-u_x+\frac1q\right)
\le\log\frac1{h(U)}\le\log q.
\]
Each summand is nonnegative, and for every \(x\in T\) we have
\[
u_x\log(qu_x)-u_x+\frac1q
\ge q^{-1/2}\left(\frac12\log q-1\right).
\]
Hence
\[
|R|\le\frac{\sqrt q\log q}{\frac12\log q-1}
=O(\sqrt q).
\]
Write \(R=\{x_1,\ldots,x_t\}\). We call the vertices of \(U\setminus R\) ordinary. Choose a uniformly random ordered partition of the \(M=qk-|R|\) ordinary vertices into sets \(A_1,\ldots,A_q\), where \(|A_i|=k-1\) for \(i\le |R|\) and \(|A_i|=k\) otherwise. Put
\[
P_i=
\begin{cases}
A_i\cup\{x_i\},&i\le |R|,\\
A_i,&i>|R|.
\end{cases}
\]
Thus \(P_1,\ldots,P_q\) form a partition of \(U\) into \(k\)-sets, with all exceptional vertices belonging to distinct parts. We call the first \(|R|\) parts prescribed and the remaining parts unprescribed.

Put \(Y_i=\mathbf1_{\{P_i\in\mathcal H\}}\), \(b_i=\mathbb E Y_i\) and \(B=\sum_{i=1}^q b_i\). We claim that
\[
B=O(1),\qquad b_i\le1-c/3\quad\text{for every }i\in[q].
\]
Indeed, let \(S\) be a uniformly random \(k\)-subset of \(U\). By the union bound,
\[
\Pr(S\cap R=\varnothing)\ge1-\frac {|R|}q.
\]
Similarly, for every \(x\in R\),
\[
\Pr(S\cap R=\{x\}\mid x\in S)
\ge1-(|R|-1)\frac{k-1}{qk-1}
\ge1-\frac {|R|}q.
\]
For \(i\le |R|\), the set \(P_i\) is uniformly distributed among the \(k\)-sets of \(U\) whose intersection with \(R\) is precisely \(\{x_i\}\). Hence
\[
\begin{aligned}
b_i
&=\Pr(S\in\mathcal H\mid S\cap R=\{x_i\})\\
&\le\frac{q}{1-|R|/q}
\Pr(S\in\mathcal H,\ S\cap R=\{x_i\}).
\end{aligned}
\]
By analogy, for every \(i>|T|\),
\[
b_i
=\Pr(S\in\mathcal H\mid S\cap R=\varnothing)
\le\frac{\Pr(S\in\mathcal H,\ S\cap R=\varnothing)}
{1-|R|/q}.
\]
Summing these bounds, we obtain
\[
\begin{aligned}
B
&\le\frac{q}{1-|R|/q}
\Pr(S\in\mathcal H,\ |S\cap R|=1)+\frac{q-|R|}{1-|R|/q}
\Pr(S\in\mathcal H,\ S\cap R=\varnothing)\\
&\le\frac{qh(U)}{1-|R|/q}=O(1),
\end{aligned}
\]
where the last equality follows from \(qh(U)=O(1)\) and \(|R|=O(\sqrt q)\).

Moreover, for every \(i\le |R|\) we have
\[
\begin{aligned}
b_i
&\le
\frac{\Pr(S\in\mathcal H\mid x_i\in S)}
{\Pr(S\cap R=\{x_i\}\mid x_i\in S)}\le\frac{d(U)}{1-|R|/q}
\le\frac{1-c/2}{1-|R|/q}
\le1-c/3
\end{aligned}
\]
for sufficiently large \(Q\). For every \(i>|R|\) we similarly have
\[
b_i\le\frac{h(U)}{1-|R|/q}=O(q^{-1})\le1-c/3.
\]
Finally, since for every \(i\in[q]\)
\[
-\log(1-b_i)=\int_0^{b_i}\frac{dz}{1-z}
\le\frac{3b_i}{c},
\]
we get
\[
\prod_{i=1}^q(1-b_i)
\ge\exp\left(-\frac3c\sum_{i=1}^q b_i\right)
=e^{-3B/c}=\Omega_c(1).
\]
It therefore remains to show that
\[
\sum_{1\le i<j\le q}|\operatorname{Cov}(Y_i,Y_j)|=o(1).
\]
Indeed, since $\m H$ is increasing and the exceptional vertices in the prescribed parts are fixed, each $Y_i$ is an increasing function of $A_i$ with respect to the coordinate-wise order. In this case \eqref{eq:disjoint-expectations-sum} implies that \(\Pr(Y_1=\cdots=Y_q=0)>0\) for sufficiently large \(Q\), as desired. 

    \medskip 
    \noindent\emph{Bounding the covariance error.} We first bound the sum of absolute covariances over pairs of parts at least one of which is prescribed. For every $i\in[q]$ let $f_i$ be the indicator function of the family of sets $A_i$ for which $P_i$ is a hole. Thus $Y_i=f_i(A_i)$ and $\E f_i=b_i$.

Fix distinct $i,j\in[q]$ and let $T$ be the disjoint averaging operator from Lemma~\ref{lem:disjoint-averaging} corresponding to sets of sizes $|A_i|$ and $|A_j|$. Since both sizes are at most $k$, for every function $f$ of pure degree $d\ge1$, by Lemma~\ref{lem:disjoint-averaging} we have
\begin{align*}
    \|Tf\|
    &\le\left(\frac{(k)_d^2}{(M-k)_d^2}\right)^{1/2}\|f\|\le\left(\frac{k}{M-k}\right)^d\|f\|.
\end{align*}
Since $M=qk-|R|$ and $|R|=O(\sqrt q)$, we have $k/(M-k)=O(q^{-1})$. By orthogonality of the pure degrees and the fact that $T$ preserves them, we therefore obtain
$$\|Tf\|\le O(q^{-1})\|f\|$$
for every function $f$ of mean zero, and
$$\|Tf\|\le O(q^{-2})\|f\|$$
for every function $f$ orthogonal to the functions of degree at most one.

By the definition of $L$ and the Cauchy--Schwarz inequality, we get
\begin{align*}
    |\cov(Y_i,Y_j)|
    &=\left|\E[(f_i(A_i)-b_i)(f_j(A_j)-b_j)]\right|=\left|\langle f_i-b_i,T(f_j-b_j)\rangle\right|\\
    &\le\|f_i-b_i\|\cdot\|T(f_j-b_j)\|\le O(q^{-1})\sqrt{\var(Y_i)\var(Y_j)}\le O(q^{-1})\sqrt{b_i b_j}.
\end{align*}

Hence, applying the Cauchy--Schwarz inequality once again, we obtain
\begin{align*}
    \sum_{\substack{1\le i<j\le q\\i\le |R|}}
    |\cov(Y_i,Y_j)|
    &\le O(q^{-1})
    \left(\sum_{i=1}^{|T|}\sqrt{b_i}\right)
    \left(\sum_{j=1}^q\sqrt{b_j}\right)\le O(q^{-1})\sqrt{|R|B}\sqrt{qB}=O(q^{-1/4}),
\end{align*}
where the last equality follows from $|R|=O(\sqrt q)$ and $B=O(1)$.

It remains to bound the sum of absolute covariances over pairs of unprescribed parts. For these pairs the above estimate alone gives $O(1)$. To improve this bound, we estimate separately the contribution of the functions of pure degree one. Let $\m H'=\m H\cap\binom{U\setminus R}{k}$
be the family of holes containing no exceptional vertices, and let $f$ be its indicator function. Put
$$b=\mu_{U\setminus R}(\m H'),\qquad p=\frac{k}{M}.$$
Note that for every $i>|R|$ we have $f_i=f$ and $b_i=b$. If $b=0$, all the remaining covariances are zero. Assume that $b>0$. Let $H'$ be a uniformly random member of $\m H'$ and for every $x\in U\setminus R$ put $v_x=\p(x\in H')$. We first show that
$$q^2b^2\sum_{x\in U\setminus R}(v_x-p)^2=o(1).$$

Indeed, recall that $S$ is a uniformly random $k$-subset of $U$. We have
$$b=\p(S\in\m H\mid S\cap R=\varnothing)
\le\frac{h(U)}{1-|R|/q}=O(q^{-1}).$$
Similarly, for every $x\in U\setminus R$,
\begin{align*}
    bv_x
    &=\p(S\in\m H,\ x\in S\mid S\cap R=\varnothing)\le\frac{\p(S\in\m H,\ x\in S)}
    {1-|R|/q}\\
    &=\frac{h(U)u_x}{1-|R|/q}=O(q^{-3/2}),
\end{align*}
where the last equality follows from $h(U)=O(q^{-1})$ and the fact that $x$ is ordinary.

Put $v_*=\max_{x\in U\setminus R}v_x$. Since $\sum_x v_x=k$, we have $v_*\ge k/M=p$. Consider the function
$$\varphi(z)=z\log\frac zp-z+p.$$
We have $\varphi(p)=\varphi'(p)=0$ and
$$\varphi''(z)=\frac1z\ge\frac1{v_*}
\qquad\text{for every }0<z\le v_*.$$
Hence by Taylor's theorem, for every $x\in U\setminus R$,
$$v_x\log\frac{v_x}{p}-v_x+p
\ge\frac{(v_x-p)^2}{2v_*},$$
where the for $v_x=0$ we set the right-hand site to be $p$ by definition and the inequality follows from $v_*=p$.

Applying Lemma~\ref{lem:one-point-marginals} to $\m H'$, we get
\begin{align*}
    \frac1{2v_*}\sum_{x\in U\setminus R}(v_x-p)^2
    &\le\sum_{x\in U\setminus R}
    \left(v_x\log\frac{v_x}{p}-v_x+p\right)\le\log\frac1b.
\end{align*}
Consequently,
\begin{align*}
    q^2b^2\sum_{x\in U\setminus R}(v_x-p)^2
    &\le q^2b^2\cdot 2v^*\cdot \log\frac1b\le 2q^2\cdot bv_*\cdot b\log\frac1b\\&\le O(q^2)\cdot O(q^{-3/2})
    \cdot O(q^{-1}\log q)=O(q^{-1/2}\log q)=o(1).
\end{align*}
Here we used that $b\log(1/b)=O(q^{-1}\log q)$, since $b=O(q^{-1})$.

We now bound the squared norm of the projection of $f-b$ onto the space of functions of pure degree one. Denote this projection by $f_1$ and put
$$f_{\ge2}=f-b-f_1.$$
Let $A$ be a uniformly random $k$-subset of $U\setminus R$ and for every $x\in U\setminus R$ put $I_x=\I(x\in A)$. Since $f_1$ has pure degree one, we can write
$$f_1(A)=\sum_{x\in U\setminus R}w_x I_x,
\qquad
\sum_{x\in U\setminus R}w_x=0.$$
Indeed, every function of degree at most one is a linear combination of the $I_x$, since $\sum_x I_x=k$, and the second equality follows from $\E f_1=0$.

For every pair of distinct vertices $x,y\in U\setminus R$ we have
$$\cov(I_x,I_y)
=\frac{k(k-1)}{M(M-1)}-\frac{k^2}{M^2}
=-\frac{p(1-p)}{M-1}.$$
Therefore
\begin{align*}
    \|f_1\|^2
    &=\var\left(\sum_xw_xI_x\right)=p(1-p)\sum_xw_x^2
    -\frac{p(1-p)}{M-1}\sum_{x\ne y}w_xw_y=\frac{M}{M-1}p(1-p)\sum_xw_x^2,
\end{align*}
where the last equality follows from $\sum_xw_x=0$. On the other hand, by orthogonality of $f_1$ and $f_{\ge2}$,
\begin{align*}
    \|f_1\|^2
    &=\langle f-b,f_1\rangle=\sum_xw_x\bigl(\E[fI_x]-bp\bigr)=b\sum_xw_x(v_x-p)\le b\left(\sum_xw_x^2\right)^{1/2}
    \left(\sum_x(v_x-p)^2\right)^{1/2}.
\end{align*}
Combining the two bounds, we obtain
$$\|f_1\|^2
\le\frac{(M-1)b^2}{Mp(1-p)}
\sum_x(v_x-p)^2
=O\left(qb^2\sum_x(v_x-p)^2\right),$$
since $p=k/M=\Theta(q^{-1})$.

Finally, fix two distinct unprescribed parts $i,j>|R|$. By Lemma~\ref{lem:disjoint-averaging}, the disjoint averaging operator $T$ preserves pure degrees. Hence
$$\langle f_1,Tf_{\ge2}\rangle
=\langle f_{\ge2},Tf_1\rangle=0.$$
Using the bounds on the operator norms obtained above, we get
\begin{align*}
    |\cov(Y_i,Y_j)|
    &=|\langle f-b,T(f-b)\rangle|\le|\langle f_1,Tf_1\rangle|
    +|\langle f_{\ge2},Tf_{\ge2}\rangle|\\
    &\le O(q^{-1})\|f_1\|^2
    +O(q^{-2})\|f_{\ge2}\|^2\le O\left(b^2\sum_x(v_x-p)^2\right)
    +O\left(\frac{b}{q^2}\right),
\end{align*}
where we used that
$$\|f_{\ge2}\|^2\le\|f-b\|^2
=\var(f)=b(1-b)\le b.$$
Summing over all pairs of unprescribed parts, we obtain
\begin{align*}
    \sum_{|R|<i<j\le q}
    |\cov(Y_i,Y_j)|
    &\le O\left(q^2b^2\sum_x(v_x-p)^2\right)+O(b)\\
    &=O(q^{-1/2}\log q)+O(q^{-1})=o(1).
\end{align*}

Together with the estimate for pairs containing at least one prescribed part, this gives
$$\sum_{1\le i<j\le q}|\cov(Y_i,Y_j)|=o(1),$$ as desired. Thus every terminal block admits a perfect matching. Taking the union of these matchings gives a perfect matching of the original family.
\end{proof}

Now we prove a random restriction version of the lemma above.

\begin{lemma}\label{lem:matching-restriction}
    For every $0<d<1$ there are constants $a_*,C,\gamma>0$ and an integer $w_0$, depending only on $d$, with the following property. Let $\ell\ge2$, $w\ge w_0$ and $n\ge w\ell$ be integers. Suppose $\ff\subseteq\binom{[n]}\ell$ is shifted, has hole density $a\le a_*$ and has relative degree at least $d$ at every vertex. For a uniformly random $w\ell$-subset $U$ of $[n]$ we have
    $$\p\left(\ff\cap\binom U\ell\text{ has no perfect matching on }U\right)
    \le Ca e^{-\gamma w}.$$
\end{lemma}

\begin{proof}
    We will apply Proposition~\ref{prop:dense-perfect-matching} to the restriction of $\ff$ to $U$. For this it suffices to show that, with sufficiently high probability, the hole density in $U$ is at most $H_{d/2}$ and the relative degree of every vertex in $U$ is at least $d/2$.

    Put $w_0=Q_{d/2}$, $\tau=\min\{H_{d/2},1/2\}$ and $a_*=\tau/2$. Let
    $\m H=\binom{[n]}\ell\setminus\ff$
    be the family of holes. Since $\ff$ is shifted, $\m H$ is increasing. Applying Lemma~\ref{lem:restriction-tails} to $\m H$ with $a_0=\tau/2$, we get
    $$\p\bigl(h(U)>\tau\bigr)
    \le C_1ae^{-\gamma_1w}$$
    for some constants $C_1,\gamma_1>0$ depending only on $d$.

    It remains to bound the probability that some vertex of $U$ has relative degree less than $d/2$. Since the restriction of $\ff$ to $U$ is shifted, its smallest relative degree is attained at the largest vertex of $U$.

    Fix $x\in[n]$ such that $\p(\max U=x)>0$. Let
    $$\m H_x=
    \left\{A\in\binom{[x-1]}{\ell-1}:
    A\cup\{x\}\in\m H\right\}$$
    and put $a_x=\mu_{[x-1]}(\m H_x)$.

    Since the family of $(\ell-1)$-sets extending $x$ to a hole is increasing, restricting it to the initial segment $[x-1]$ can only decrease its density. Hence
    \begin{align*}
        a_x
        &\le\frac{|\{H\in\m H:x\in H\}|}
        {\binom{n-1}{\ell-1}}\le1-d,
    \end{align*}
    where the last inequality follows from the relative degree assumption.

    Conditional on $\max U=x$, the set $U\setminus\{x\}$ is a uniformly random $(w\ell-1)$-subset of $[x-1]$. Moreover, the fraction of holes through $x$ in $U$ is precisely
    $$\mu_{U\setminus\{x\}}\left(
    \m H_x\cap\binom{U\setminus\{x\}}{\ell-1}
    \right).$$
    Since $w\ell-1\ge w(\ell-1)$, applying Lemma~\ref{lem:restriction-tails} to $\m H_x$ with $a_0=1-d$ and threshold $1-d/2$, we obtain
    $$\p\left(d(U)>1-\frac d2\ \middle|\ \max U=x\right)
    \le C_2a_xe^{-\gamma_2w}$$
    for some constants $C_2,\gamma_2>0$ depending only on $d$.

    Taking the expectation over the choice of $\max U$, we get
    $$\p\left(d(U)>1-\frac d2\right)
    \le C_2e^{-\gamma_2w}\E a_{\max U}.$$

    We now show that $\E a_{\max U}\le wa.$ Indeed, given $U$, choose a uniformly random $\ell$-subset $A$ of $U$. Observe that $A$ is unconditionally a uniformly random $\ell$-subset of $[n]$, so $\p(A\in\m H)=a$. On the other hand, conditional on $\max U=x$, we have
    $$\p(x\in A\mid\max U=x)
    =\frac{\ell}{w\ell}=\frac1w.$$
    Conditional on both $\max U=x$ and $x\in A$, the set $A\setminus\{x\}$ is a uniformly random $(\ell-1)$-subset of $[x-1]$. Hence
    $$\p(A\in\m H\mid x\in A,\ \max U=x)=a_x.$$
    Consequently,
    \begin{align*}
        a
        &=\p(A\in\m H)\ge\p(A\in\m H,\ \max U\in A)=\sum_{x=w\ell}^n
        \p(\max U=x)
        \p(A\in\m H,\ x\in A\mid\max U=x)\\
        &=\sum_{x=w\ell}^n
        \p(\max U=x)\frac{a_x}{w}=\frac1w\E a_{\max U},
    \end{align*}
    as claimed. Thus
    $$\p\left(d(U)>1-\frac d2\right)
    \le C_2wae^{-\gamma_2w}.$$

    Finally, whenever $h(U)\le\tau$ and $d(U)\le1-d/2$, the restriction of $\ff$ to $U$ satisfies the assumptions of Proposition~\ref{prop:dense-perfect-matching} with $c=d/2$ and $v=w$. Therefore, by the union bound,
    \begin{align*}
        &\p\left(\ff\cap\binom U\ell
        \text{ has no perfect matching on }U\right)\qquad\le\p(h(U)>\tau)
        +\p\left(d(U)>1-\frac d2\right)\\
        &\qquad\le C_1ae^{-\gamma_1w}
        +C_2wae^{-\gamma_2w}\qquad\le Cae^{-\gamma w},
    \end{align*}
    where the last inequality holds for
    $\gamma=\frac12\min\{\gamma_1,\gamma_2\}$ and sufficiently large $C$ depending only on $d$.
\end{proof}

\subsection{Clique stability}

Now we restate and prove Theorem~\ref{thm:clique-repair}.

\begin{theorem}[Theorem~\ref{thm:clique-repair}]
There are constants $\delta>0$ and $s_0$ with the following
property. Let $k\ge2$, $s\ge s_0$ and $sk\le n\le sk+s/2$.
Suppose that $\F\subseteq\binom{[n]}k$ satisfies $\nu(\F)<s$.
If some $(sk-1)$-set contains at least $(1-\delta)\binom{sk-1}k$
members of $\F$, then
\[
 |\F|\le\binom{sk-1}k,
\]
with equality only if $\F$ is a clique.
\end{theorem}

\begin{proof}
    Order the vertices of the given $(sk-1)$-set first and shift $\ff$. Shifting preserves the size and the matching bound and can only increase the number of members contained in this set. Put $m=sk-1$, let $\m H=\binom {[m]}k\setminus\ff$ and put $h=\mu_{[m]}(\m H)\le\delta$.

    Let $\m P$ be the family of $(k-1)$-sets $W\subseteq [m]$ such that every $k$-subset of $[m]$ containing $W$ belongs to $\ff$ and $[m]\setminus W$ has no perfect matching in $\ff$. Put $\pi=\mu_{[m]}(\m P)$. Observe that for every $F\in\ff$ meeting $[n]\setminus [m]$, every $(k-1)$-set $W\subseteq [m]$ containing $F\cap [m]$ belongs to $\m P$. Indeed, shifting all but one exterior vertex of $F$ into $W$ gives $W\cup\{y\}\in\ff$ for some $y\notin [m]$. Shifting $y$ into $[m]$ gives every extension of $W$. Moreover, a perfect matching on $[m]\setminus W$ together with $W\cup\{y\}$ would give $s$ disjoint members of $\ff$.

    Fix a nonempty $J\subseteq[n]\setminus [m]$ with $|J|\le k$. Choose a uniformly random $(k-|J|)$-subset $A$ of $[m]$ and complete it uniformly to a $(k-1)$-subset $W$ of $[m]$. Since $W$ is uniform and $A\cup J\in\ff$ implies $W\in\m P$, we have $\p(A\cup J\in\ff)\le\pi$. Summing over all $J$ gives
    \begin{equation}\label{eq:clique-count}
        |\ff|\le(1-h)\binom mk+\pi\left(\binom nk-\binom mk\right).
    \end{equation}
    We will show that $\pi\le5h/4$.

    \noindent \emph{Deleting vertices of small relative degree.}
    Put $\varepsilon=1/16$. Starting with $[m]$, delete a vertex whenever it belongs to more than $(1-\varepsilon)\binom{m-1}{k-1}$ remaining holes. Let $B$ be the set of deleted vertices, $b=|B|$ and $R=[m]\setminus B$. Since each hole is removed at most once,
    \begin{equation}\label{eq:clique-deleted}
        b\le\frac{h\binom mk}{(1-\varepsilon)\binom{m-1}{k-1}}
        =\frac{hm}{k(1-\varepsilon)}.
    \end{equation}

    Let $W$ be a uniformly random $(k-1)$-subset of $[m]$. Conditional on $x\in W$, a uniformly random extension of $W$ is a uniformly random $k$-subset of $[m]$ containing $x$. Since every vertex of $B$ has relative degree at most $\varepsilon$ in the original core and every extension of $W\in\m P$ belongs to $\ff$, the union bound gives
    \begin{equation}\label{eq:clique-meeting-B}
        \p(W\in\m P,\ W\cap B\ne\emptyset)
        \le\frac{b\varepsilon(k-1)}m.
    \end{equation}

    A uniformly random $k$-subset of $[m]
$ meets $B$ with probability at most $bk/m$. Similarly, conditional on containing a given $x\in R$, this probability is at most $b(k-1)/(m-1)$. Hence by the stopping condition and \eqref{eq:clique-deleted}, for sufficiently small $\delta$ we have
    $$h(R)\le\frac{h}{1-bk/m}\le2h,\qquad
    d(R)\le\frac{1-\varepsilon}{1-b(k-1)/(m-1)}
    \le1-\varepsilon/2.$$

    \noindent \emph{Bounding the density of $\m P$ on $R$.}
    Put $w=s-b-1\ge0.9s$, where the inequality follows from \eqref{eq:clique-deleted} for sufficiently small $\delta$ and large $s$. Choose a uniformly random ordered sample of $s$ disjoint $(k-1)$-sets $W_1,\ldots,W_s$ in $R$. This is possible since $|R|\ge s(k-1)$.

    For every $I\in\binom{[s]}{b+1}$ the set
    $$U_I=R\setminus\bigcup_{i\in I}W_i$$
    is a uniformly random subset of $R$ of size
    $$m-b-(b+1)(k-1)=(s-b-1)k=wk.$$
    Applying Lemma~\ref{lem:matching-restriction} with $d=\varepsilon/2$ and taking a union bound over all $I$, we get that all the sets $U_I$ admit perfect matchings except with probability at most
    \begin{align*}
        \zeta
        &=2C_1h\binom{s}{b+1}e^{-\gamma w}\\
        &\le2C_1h\exp\left((b+1)\log\frac{es}{b+1}
        -0.9\gamma s\right)
        \le he^{-\gamma' s}
    \end{align*}
    for some absolute $\gamma'>0$. Indeed, $(b+1)/s\le\delta/(1-\varepsilon)+1/s$, so the last inequality holds for sufficiently small $\delta$ and large $s$.

    Whenever all the sets $U_I$ admit perfect matchings, at most $b$ of the sampled sets belong to $\m P$. Indeed, otherwise assume without loss of generality that $W_1,\ldots,W_{b+1}\in\m P$. Extend $W_1,\ldots,W_b$ by distinct vertices of $B$. By the definition of $\m P$, all these extensions belong to $\ff$. Together with a perfect matching on $U_{[b+1]}$, they form a perfect matching on $[m]\setminus W_{b+1}$, contrary to $W_{b+1}\in\m P$.

    Taking expectations, we obtain
    $$s\mu_R\left(\m P\cap\binom R{k-1}\right)
    =\E\sum_{i=1}^s\I(W_i\in\m P)
    \le b+s\zeta.$$
    Combining this with \eqref{eq:clique-meeting-B} and \eqref{eq:clique-deleted}, we get
    \begin{align*}
        \pi
        &\le\frac{b\varepsilon(k-1)}m+\frac bs+\zeta\\
        &\le\left(\frac{1+\varepsilon}{1-\varepsilon}
        +e^{-\gamma' s}\right)h
        \le\frac54h,
    \end{align*}
    as claimed.

    \noindent \emph{Completing the proof.}
    Put $t=n-sk\le s/2$. We have
    $$\binom nk / \binom mk
    =\prod_{i=0}^{k-1}\left(1+\frac{t+1}{m-i}\right)
    \le\exp\left(\frac{t+1}{s-1}\right).$$
    Since $\frac54(e^{1/2}-1)<1$, for sufficiently large $s$ we have $\frac54\left(\binom nk-\binom mk\right)<\binom mk$. Hence by \eqref{eq:clique-count},
    $$|\ff|\le(1-h)\binom mk+\frac54h\left(\binom nk-\binom mk\right)\le \binom mk,$$
    with strict inequality whenever $h>0$.

    If $h=0$, then $\pi=0$ and $\ff=\binom{[m]}k$. Reversing the shifts by Lemma~\ref{reverseshifts} gives the equality assertion for the original family.
\end{proof}

\section{Families close to a star}\label{app:almost-star}

In this section we prove Theorem \ref{thm:star-stability}.

First, using Lemma \ref{lem:matching-restriction}, we prove that if several families have constant densities and small average hole densities, then these families have a rainbow matching. Applying this statement to the families $\mathcal{F}_i = \{F \in [s, n]: F \cup \{i\} \in \mathcal{F}\}$, we get Theorem \ref{thm:star-stability} in the case when all $i \in [s-1]$ have constant relative degree.

The bound on $|\mathcal{S} \setminus \mathcal{F}|$ implies that at least $s - O(\delta s)$ vertices in $[s-1]$ have constant relative degree. Starting with these vertices, we find other vertices with big relative degree one by one. The key ingredient for one step is a bound on
$$\E\bigl[\var(\mathbf1_{A\in \ff}+\mathbf1_{B\in \ff}\mid A\cup B)\bigr].$$
In Section \ref{sec:expanding_center} we bound this variance and prove that there is a vertex with large degree if the variance is small.

\subsection{Rainbow matchings in dense families}

\begin{lemma} \label{l.rel_deg_bound}
    Let $\mathcal{F} \subset {[q\ell + t] \choose \ell}$ be a shifted family with hole density $\eta$ and $\ff' = \mathcal{F} \cap {[q\ell] \choose \ell}$. Then the minimum relative degree in $\ff'$ is at least
    $$1 - \frac{\eta {q\ell+t \choose \ell}}{t{q\ell \choose \ell - 1}}.$$
\end{lemma}

\begin{proof}
    Denote the largest element in $[q\ell]$ by $x$. Since $\mathcal{F}'$ is shifted, $x$ has the smallest relative degree in $\mathcal{F}'$. Thus, it is sufficient to prove 
    \begin{equation} \label{eq:l.rel_deg_bound1}
        \deg^{\rm rel}_{\ff'}(x) \geq 1 - \frac{\eta {q\ell+t \choose \ell}}{t{q\ell \choose \ell - 1}}.
    \end{equation}
    
    Let $\mathcal{G} = {[q\ell] \choose \ell - 1} \times [q\ell + 1, q\ell + t]$ be the family of $\ell$-element sets that intersect $[q\ell + 1, q\ell + t]$ by exactly one element. 
    Consider the following coupling. Let $A$ be a uniformly random set from $\mathcal{G}$ and denote by $y$ the unique element in $A \cap [q\ell + 1, q\ell + t]$. Obtain $B$ from $A$ by the following procedure.
    \begin{itemize}
        \item If $x \notin A$ replace $y$ by $x$.
        \item If $x \in A$, replace $y$ by a random element from $[q\ell] \setminus A$.
    \end{itemize}
    Since $\mathcal{F}'$ is shifted and the replacement always moves vertex to the left,
    \begin{equation} \label{eq:l.rel_deg_bound2}
        P(A \notin \mathcal{F}) \ge P(B \notin \mathcal{F}).
    \end{equation}
    $B$ is a uniformly random set in ${[q\ell] \choose \ell}$ containing $x$ and, therefore,
    \begin{equation} \label{eq:l.rel_deg_bound3}
        \deg^{\rm rel}_{\ff'}(x) = P(B \in \ff').
    \end{equation}
    Finally, for a uniformly random set $S \in {[q\ell + t] \choose \ell}$, we have
    \begin{equation} \label{eq:l.rel_deg_bound4}
        P(A \notin \mathcal{F}) = P(S \notin \mathcal{F}\mid S \in \mathcal{G}) \leq \frac{(S \notin \mathcal{F})}{P(S \in \mathcal{G})} = \frac{\eta{q\ell + t \choose \ell}}{t{q\ell \choose \ell - 1}}.
    \end{equation}
    Combining \eqref{eq:l.rel_deg_bound2}, \eqref{eq:l.rel_deg_bound3} and \eqref{eq:l.rel_deg_bound4}, we obtain \eqref{eq:l.rel_deg_bound1}.
\end{proof}

\begin{corollary} \label{c.rel_deg_bound}
    Let $\mathcal{F} \subset {[q\ell + t] \choose \ell}$ be a shifted family with hole density $\eta$ and $t = \beta q$. Let $\ff' = \mathcal{F} \cap {[q\ell] \choose \ell}$. Then the minimum relative degree in $\ff'$ is at least
    $$1 - \frac{4\eta}{\min(\beta, 1)}.$$
\end{corollary}

\begin{proof}
    Let $u = \min(q, t)$. Apply Lemma \ref{l.rel_deg_bound} to the family $\ff \cap {[q\ell + u] \choose \ell}$. By shiftedness $\ff \cap {[q\ell + u] \choose \ell}$ has hole density $\eta' \leq \eta$. Since
    \begin{align*}
        \frac{{q\ell \choose \ell - 1}}{{q\ell + u \choose \ell}} &= \frac{\ell}{q\ell - \ell + 1}\frac{{q\ell \choose \ell}}{{q\ell + u \choose \ell}} = \frac{\ell}{q\ell - \ell + 1}\prod_{j=1}^u\left(1 - \frac{\ell}{q\ell + j}\right) \\
        &\geq \frac{1}{q}\left(1 - \frac{1}{q}\right)^{u} \geq \frac{1}{q}\left(1 - \frac{1}{q}\right)^{q} \geq \frac{1}{4q}
    \end{align*}
    and $\frac{u}{q} = \min(\beta, 1)$, Lemma \ref{l.rel_deg_bound} gives
    $$\deg^{\rm rel}_{\ff'}(x) \geq 1 - \frac{\eta' {q\ell+u \choose \ell}}{u{q\ell \choose \ell - 1}} \geq 1 - \frac{4\eta}{\min(\beta, 1)}.$$
\end{proof}

\begin{lemma}\label{l.star:colors}
For each $0<d\le1$ and $\beta>0$ there are $a>0$ and $q_0$ with the following property. Let $q\ge q_0$, $\ell\ge2$, $t\ge\beta q$. Suppose $\ff_1, \ldots, \ff_q$ are shifted families of $\ell$-sets on $[q\ell+t]$, each $\ff_i$ have density at least $d$ and their average hole density is at most $a$. Then one can choose one member of each family so that the chosen sets are pairwise disjoint.
\end{lemma}

\begin{proof}
    %Set
    %$$a = d\min\left(\frac{1}{64}, \frac{\beta}{64}, \frac{a^*(\frac{1}{2})}{8}\right),$$
    %where $a^*(\frac{1}{2})$ is a constant from Lemma \ref{lem:matching-restriction} for $d=\frac{1}{2}$.
    Let $\mathcal{F}$ be a family of sets that lie in at least $(1-\frac{d}{8})q$ families $\ff_i$ and $\eta$ be the hole density of $\ff$. Double counting of sets outside $\mathcal{F}_i$ gives $\frac{\eta q d}{8} \leq qa$. Thus, we may make $\eta$ arbitrary small by decreasing $a$. Take $a$ such that $\eta \leq \min(\frac{1}{8}, \frac{\beta}{8}, a^*(\frac{1}{2}))$, where $a^*(\frac{1}{2})$ is a constant from Lemma \ref{lem:matching-restriction} for $d=\frac{1}{2}$. Set $\mathcal{F}' = \mathcal{F} \cap {[q\ell] \choose \ell}$ and let $\eta' \leq \eta$ be the hole density of $\ff'$. By Corollary \ref{c.rel_deg_bound} all vertices in $[q\ell]$ have relative degree in $\ff'$ at least
    $$1 - \frac{4\eta}{\min(\beta, 1)} \geq 1 - \frac{1}{2}\frac{\min(1, \beta, 8a^*(\frac{1}{2}))}{\min(\beta, 1)} \geq \frac{1}{2}.$$

    Put $r=\lfloor q/2\rfloor$. Sample a uniformly random $r$-matching $\mathcal{M} = \{M_1, \ldots, M_r\}$ in ${[q\ell] \choose \ell}$. We consider $3$ events such that each event is satisfied with probability at least $\frac{3}{4}$.

    \begin{enumerate}
        \item Each $\ff_i$ contains at least $\frac{dr}{2}$ sets from $\mathcal{M}$. Let $Z_i = |\mathcal{M} \setminus \ff_i|$. Lemma \ref{lem:restriction-tails} for $\mathcal{H} = {[q\ell + t] \choose \ell} \setminus \mathcal{F}_i$ and $a_0 = 1 - d$ and $\tau = 1 - \frac{d}{2}$ gives $P(\frac{Z_i}{r} \geq (1-\frac{d}{2})) \leq C(1-d)e^{-cr}$ for some $C$ and $c$ depending only on $d$. For large enough $q$ we have $C(1-d)e^{-cr} \leq \frac{1}{4q}$. Thus, for a fixed $i$ the family $\ff_i$ contains at least $\frac{dr}{2}$ sets from $\mathcal{M}$ with probability at least $1 - \frac{1}{4q}$ and by union bound it holds for all $i$ simultaneously with probability at least $\frac{3}{4}$.
        \item At most $4\eta r$ sets from $\mathcal{M}$ lie outside of $\mathcal{F}'$. Since average number of sets in $\mathcal{M} \setminus \mathcal{F}'$ is $\eta'r \leq \eta r$ this event holds with probability at least $\frac{3}{4}$ by Markov inequality.
        \item For every $J \subset [r]$ with $|J| \leq 4\eta r$ restriction of $\mathcal{F}$ on the set $[q\ell]\setminus\bigcup_{j\notin J}M_j$ has a perfect matching. To estimate probability of this event we apply Lemma \ref{lem:matching-restriction} for every fixed $J$. For a fixed $J$, the set $U=[q\ell]\setminus\bigcup_{j\in J}M_j$ is a uniformly random subset of $[q\ell]$ with size $(q-r+|J|)\ell \geq \frac{1}{2}q\ell\geq w_0\ell$ for every constant $w_0$ and sufficiently large $q$. Relative degree of each vertex in $[q\ell]$ is at least $\frac{1}{2}$ and hole density of $\ff'$ is $\eta' \leq \eta \leq a^*(\frac{1}{2})$. Thus, Lemma \ref{lem:matching-restriction} gives
        $$\p\left(\ff'\cap {U_J \choose \ell}\text{ has no perfect matching}\right)\le C\eta' e^{-\gamma \frac{q}{2}},$$
        where $C$ and $\gamma$ are constants depending only on $d$. Since $4\eta r \leq \frac{r}{2}$, the number of $J \subset [r]$ with $|J| \leq 4\eta r$ is
        $$\sum_{i \leq 4\eta r} {r \choose i} \leq e^{h_e(4\eta)r},$$
        where $h_e(x) = -x\ln x - (1-x)\ln (1-x)$. By the union bound, restriction of $\mathcal{F}$ on the set $[q\ell]\setminus\bigcup_{j\in J}M_j$ has a perfect matching for every $J \subset [r]$ with $|J| \leq 4\eta r$ with probability at least
        $$1 - C\eta e^{h_e(4\eta)r - \gamma \frac{q}{2}} \geq 1 - e^{(h_e(4\eta) - \frac{\gamma}{2})q}.$$
        Decreasing $a$, we can make $\eta$ small enough that $h_e(4\eta) < \frac{\gamma}{2}$. Then for large enough $q$ probability of the event is at least $\frac{3}{4}$.
    \end{enumerate}
    By the union bound, all three events hold simultaneously with positive probability. To conclude the proof, we show how to construct the desired cross-matching in this case. Let $J$ be indexes of sets in $\mathcal{M}$ that lie outside of $\mathcal{F}$. By the second event $|J| \leq 4\eta r$ and by the third event $\mathcal{F}$ has a perfect matching on the set $[q\ell]\setminus\bigcup_{j\notin J}M_j$. Let $\mathcal{M}'$ be obtained by adding sets $M_j$ for $j \notin J$ to this matching. Then $\mathcal{M}'$ is a perfect matching in $\mathcal{F}'$ and by definition of $\mathcal{F}$ each set in $\mathcal{M'}$ lies at least in $(1 - \frac{d}{8})q$ families $\ff_i$. By first event, each $\ff_i$ contains at least $\frac{dr}{2}$ sets from $\mathcal{M}$ and all sets from $\mathcal{M}$, except at most $4\eta r$ lie in $\mathcal{M}'$. Thus, for sufficiently large $q$ and sufficiently small $\eta$ each $\ff_i$ contains at least $(\frac{d}{2} - 4\eta)\lfloor q/2\rfloor \geq \frac{dq}{8}$ sets from $\mathcal{M}'$. By Hall's lemma we can choose distinct representatives of families $\mathcal{F}_i \cap \mathcal{M}$. They form the desired cross-matching.
\end{proof}

\subsection{Admissible centers}

Consider the family $\mathcal{F}$ from Theorem \ref{thm:star-stability} such that $|\mathcal{F}| \geq {n \choose k} - {n - s + 1 \choose k}$.
Put $t=n-sk$, so that $s/4\le t\le s/2$. For $H \subset [n]$ and $x\in H$ write $\mathcal{L}_x(H)=\{A\in\binom{[n]\setminus H}{k-1}:A\cup\{x\}\in\ff\}$ and let $b_x(H)$ be its hole density. 

Let
$$G_0=\{x\in [s-1]:b_x([s-1])\le1/4\}.$$
By shiftedness of $\mathcal{F}$ we have $G_0 = [|G_0|]$.

\begin{lemma}\label{l.big_g0}
For sufficiently large $s,k$, we have $|G_0| \geq (1-O(\delta))s$.
\end{lemma}
\begin{proof}
    For every $x \in [s - 1] \setminus G_0$ there are at least $\frac{1}{4}{n-s+1 \choose k - 1}$ sets in $\mathcal{S} \setminus \mathcal{F}$ that intersect $[s-1]$ by a single element $x$. These sets are distinct for distinct $x$. Therefore, $\frac{1}{4}(s - 1 - |G_0|){n-s+1 \choose k - 1} \leq \delta{n \choose k}$. For $n \leq (k+1/2)s$, sufficiently large $k, s$ it implies $s - 1 - |G_0| =  O(\delta s)$ and, therefore $|G_0| \geq (1-O(\delta))s$.
\end{proof}

For $|G_0| < q \leq s-1$ we call the set $[q]$ an \textit{admissible center} if $b_j([j]) \leq \frac{1}{4}$ for all $|G_0| < j \leq q$. The following lemma implies that $[s-1]$ is an admissible center.

\begin{lemma} \label{l.growing_center}
    If $[q]$ is admissible and $q<s-1$, then $[q+1]$ is admissible. Consequently $[s-1]$ is admissible.
\end{lemma}

We will prove Lemma \ref{l.growing_center} in the next subsection. In the rest of this section we will prove some properties of admissible sets and derive Theorem \ref{thm:star-stability} from Lemma \ref{l.growing_center}.

Fix an admissible set $G = [q]$. Let $\mathcal{R} = \mathcal{F} \cap {[q+1, n] \choose k}$ and $\mathcal{F}_i = \mathcal{L}_i([q]) = \{A\in\binom{[q+1, n]}{k-1}:A\cup\{i\}\in\ff\}$.

\begin{lemma}\label{l.star_links}
For $\delta$ sufficiently small and $s,k$ sufficiently large, $\mathcal{F}_i$ have minimum density at least $1/2$ and average hole density $O(\delta)$.
\end{lemma}
\begin{proof}
If $i \in G_0$, we have $|\mathcal{L}_i([s-1])| \geq \frac{3}{4}{n - s + 1 \choose k - 1}$ and density of $\mathcal{F}_i$ is
$$\frac{|\mathcal{F}_i|}{{n-q \choose k-1}} \geq \frac{|\mathcal{L}_i([s-1])|}{{n-q \choose k-1}} \geq \frac{3}{4}\frac{{n-s+1 \choose k-1}}{{n \choose k-1}} \geq \frac{1}{2}.$$
If $i \in G \setminus G_0$, then $|L_i([i])| \geq \frac{3}{4}{n - i \choose k - 1}$ and $|\mathcal{L}_i([i]) \setminus \ff_i| \leq {n - i \choose k-1} - {n - q \choose k - 1} \leq \frac{1}{4}{n - i \choose k - 1}$ for sufficiently large $s$ and $k$. Thus, the density of $\mathcal{F}_i$ is at least
$$\frac{|\mathcal{F}_i|}{{n-q \choose k-1}} \geq \frac{\frac{3}{4}{n - i \choose k - 1} - \frac{1}{4}{n - i \choose k - 1}}{{n - q \choose k - 1}} \geq \frac{1}{2}.$$
Finally, let $\eta$ be the average hole density of $\mathcal{F}_i$. Then $\eta q {n-q \choose k - 1} \leq |\mathcal{S} \setminus \mathcal{F}| \leq  \delta{n \choose k}$. By Lemma \ref{l.big_g0} we have $q \geq |G_0| \geq (1-O(\delta))s$ and, therefore,
$$\eta \leq \frac{\delta}{1-O(\delta)} \frac{{n \choose k}}{s{n-s \choose k - 1}} = O(\delta).$$
\end{proof}

\begin{lemma}\label{star:counts}
Let $r \leq \frac{n-q}{k}$ and let $\mathcal{M} = \{M_1, \ldots, M_r\}$ be a uniformly random ordered matching of $r$ sets in ${[q+1, n] \choose k}$ and let $Z=|\mathcal{M} \cap \mathcal{R}|$. There is a constants $c>0$ such that
\begin{equation}\label{star:count-eq}
 \p(Z>s-1-q)\le e^{-cs},\qquad \E Z\le s - 1 - q+re^{-cs}.
\end{equation}
\end{lemma}

\begin{proof}
    For $r \leq s - q - 1$ the claim is obvious since $P(Z > s - 1 - q) = 0$ and $EZ \leq s - 1 - q$. Thus, we assume $r \geq s - q$. For a set of indexes $J \in {[r] \choose s - q}$ consider an event
    $$A_J = \{M_j \in \mathcal{R} \text{ for all } j \in J\}.$$
    By a union bound $P(Z > s - 1 - q) \leq \sum_{J} P(A_J)$.
    
    Let $U_J = [q+1, n] \setminus \bigcup_{j \in J} A_j$. Then $U_j$ is a uniformly random subset of $[q+1, n]$ with size $n - q - (s-q)k = q(k-1) + t$. We want to apply Lemma \ref{l.star:colors} with $\beta = 1/4, \ell = k - 1$ and $d = \frac{3}{4}$ for the families $\mathcal{F}_i \cap {U_J \choose k - 1}$. Thus, we will estimate the probability of its conditions. Apply Lemma \ref{lem:restriction-tails} with $q, k-1, {[q+1, n] \choose k - 1} \setminus \ff_i, \frac{1}{2}, \frac{3}{4}$ playing the roles of $w, \ell, \mathcal{H}, a_0, \tau$ respectively. In gives
    $$P(\eta_i \geq \frac{3}{4}) \leq C_1e^{-c_1q}$$
    for some constants $c_1, C_1$, where $\eta_i$ is a hole density of $\mathcal{F}_i \cap {U_J \choose k - 1}$. By union bound with probability at least
    $$1 - qC_1e^{-c_1q}$$
    we have $\eta_i\leq \frac{3}{4}$ for all $i \in [q]$ and therefore the condition on minimum density holds. Next, we bound the probability of the condition on average hole density. Let $a$ be the constant supplied by Lemma \ref{l.star:colors} for $d = \frac{1}{4}$ and $\beta = 1/4$. Let $I = \{i: \ff_i \text{ has hole density at most } \frac{a}{4}\}$. By Lemma \ref{l.star_links} average hole density of $\mathcal{F}_i$ is $O(\delta)$. Therefore,
    $$|[q] \setminus I| \leq \frac{O(\delta)q}{a/4} \leq \frac{a}{2}q$$
    for sufficiently small $q$. For every $i \in I$ apply Lemma \ref{lem:restriction-tails} again with $\frac{a}{4}$ and $\frac{a}{2}$ playing roles of $a_0$ and $\tau$ respectively. The lemma gives
    $$P(\eta_i \geq \frac{a}{2}) \leq C_2e^{-c_2q}$$
    for some constants $c_2, C_2$. By union bound with probability at least
    $$1 - qC_2e^{-c_2q}$$
    we have $\eta_i\leq \frac{a}{2}$ for all $i \in [I]$. If this event holds, the average hole density of $\mathcal{F}_i \cap {U_J \choose k - 1}$ is at most
    $$\frac{1}{q}\sum_{i \in [q]}\eta_i \leq \frac{1}{q}\left(\sum_{i \in I}\frac{a}{2} + \sum_{i \in [q] \setminus I}1\right) \leq \frac{a}{2} + \frac{|[q]\setminus I|}{q} \leq a.$$
    Therefore, all conditions of Lemma \ref{l.star:colors} are satisfied with probability at least $1 - qC_1e^{-c_1q} - qC_2e^{-c_2q} \geq 1 - e^{-c_0s}$ for some constant $c_0$. If all conditions of Lemma \ref{l.star:colors} are satisfied, the event $A_J$ can not hold. Otherwise, apply Lemma \ref{l.star:colors} to get disjoint $F_i \in \mathcal{F}_i$. Sets $F_i\cup\{i\}$ together with sets $M_j$ for $j \in J$ make an $s$-matching in $\mathcal{F}$, a contradiction. Therefore,
    $$P(A_J) \leq e^{-c_0q}.$$
    To bound $P(Z > s - 1 - q) \leq \sum_{J} P(A_J)$ we check that the number of ${r \choose s - q}$ grows slower than $e^{a_0q}$ for any constant $a_0$. Indeed
    $$r \leq \frac{n - q}{k} \leq \frac{s(k + 1/2)}{k} = (1 + \frac{1}{2k})s \leq 2s$$
    for sufficiently large $k$ and by Lemma \ref{l.big_g0}
    $s-q \leq C \delta s$ for some constant $C$. Therefore,
    $${r \choose s - q} \leq {2s \choose C\delta s} \leq \left(\frac{2es}{C\delta s}\right)^{C\delta s} = e^{C\delta s \ln\left(\frac{2e}{C\delta}\right)}.$$
    Since $\lim_{\delta \rightarrow 0}\delta \ln\left(\frac{2e}{C\delta}\right) = 0$, we have
    $${r \choose s - q} \leq e^{\frac{c_0}{2}s}$$
    for sufficiently small $\delta$. Therefore,
    $$\p(Z>s-1-q)\le{r \choose s - q}e^{-c_0s} \leq e^{-cs}$$
    for $c = \frac{c_0}{2}$.
    Finally, we bound $\E Z$.
    $$\E Z = \E Z\mathbf1_{\{Z\le s-1-q\}} + \E Z\mathbf1_{\{Z> s-1-q\}} \leq s-1-q + r\p(Z> s-1-q) \leq s - 1 - q+re^{-cs}.$$
\end{proof}

Now we are ready to complete the proof of Theorem \ref{thm:star-stability} using Lemma~\ref{l.growing_center}.

\begin{proof}[Proof of Theorem~\ref{thm:star-stability} assuming Lemma~\ref{l.growing_center}]
    By Lemma~\ref{l.growing_center}, $[s-1]$ is an admissible center. Let $\mu$ be the density of $\mathcal R=\ff\cap{[s, n] \choose k}$. Applying Lemma~\ref{star:counts} with $r=1$, we get
    \[
        \mu=\p(M_1\in\mathcal R)=\p(Z>0)\leq e^{-cs}.
    \]
    We will show that $\mu=0$. Set $\mathcal{F}_i = \mathcal{L}_i[s-1]$ and let $\eta=b_{s-1}([s-1])$ be the hole density of $\ff_{s-1}$. Each hole of $\ff_{s-1}$ gives a distinct member of $\mathcal S\setminus\ff$ by adding $s-1$. Since $|\ff|\geq|\mathcal S|$ and $\ff\setminus\mathcal S=\mathcal R$, we have
    \[
        \eta{n - s + 1 \choose k-1}\leq|\mathcal S\setminus\ff|
        \leq|\ff\setminus\mathcal S|=\mu{n - s + 1 \choose k}.
    \]
    Thus, for sufficiently large $k$,
    \begin{equation}\label{eq:star-last-link}
        \eta\leq\frac{n - s-k+2}{k}\mu\leq 2s\mu\leq 2se^{-cs}.
    \end{equation}

    Let $M$ be a uniformly random $k$-subset of $[s, n]$ and put $U=V\setminus M$. Then $U$ is a uniformly random subset of $V$ of size $(s-1)(k-1)+t$. By shiftedness of $\ff$ we have
    $$  \ff_1\supseteq\ff_2\supseteq\ldots\supseteq\ff_{s-1}.
    $$

    Let $a$ be the constant supplied by Lemma~\ref{l.star:colors} for $d=1/2$ and $\beta=1/4$. We may assume that $a\leq1/2$. If the hole density of $\ff_{s-1}\cap\binom U{k-1}$ is at most $a$, then each of the families $\ff_i\cap\binom U{k-1}$ has density at least $1/2$ and their average hole density is at most $a$. Thus, Lemma~\ref{l.star:colors} gives pairwise disjoint sets $F_i\in\ff_i\cap\binom U{k-1}$ for $i\in[s-1]$. If $M\in\mathcal R$, then $M$ together with the sets $F_i\cup\{i\}$ forms an $s$-matching in $\ff$, a contradiction. Thus,
    \begin{equation} \label{eq:mu_upper_bound}
        \mu=\p(M\in\mathcal R)
        \leq\p\left(\text{the hole density of }\ff_{s-1}\cap\binom U{k-1}
                       \text{ exceeds }a\right).
    \end{equation}

    By \eqref{eq:star-last-link}, $\eta\leq a/2$ for sufficiently large $s$. Apply Lemma~\ref{lem:restriction-tails} with ${[s, n] \choose k-1} \setminus \mathcal{F}_{s-1}, s-1, \frac{a}{2}, a$ playing role of $\mathcal{H}, w, a_0, \tau$ respectively. For some constant $\gamma$ we get
    \begin{equation} \label{eq:mu_lower_bound}
        \p\left(\text{the hole density of }\ff_{s-1}\cap\binom U{k-1}
                       \text{ exceeds }a\right) \leq C\eta e^{-\gamma(s-1)}
        \leq 2Cs e^{-\gamma(s-1)}\mu,        
    \end{equation}
    where in the last inequality we used \eqref{eq:star-last-link}. Combining \eqref{eq:mu_upper_bound} and \eqref{eq:mu_lower_bound}, we get
    \begin{equation} \label{eq:mu_compare_bounds}
        \mu \leq 2Cs e^{-\gamma(s-1)}\mu
    \end{equation}
    Since $2Cs e^{-\gamma(s-1)}<1$ for sufficiently large $s$, \eqref{eq:mu_compare_bounds} gives $\mu=0$. Hence $\ff\subseteq\mathcal S$ and $|\ff|\geq|\mathcal S|$ implies $\ff=\mathcal S$.
\end{proof}

\subsection{Extending an admissible center} \label{sec:expanding_center}

In this section we prove Lemma \ref{l.growing_center}. Fix an admissible center $[q]$ with $|G_0| \leq q < s - 1$. Set $m = s-1-q$ Let $ \mathcal{R}=\ff\cap{[q+1, n] \choose k}$ and let $\mu = \frac{|\mathcal{R}|}{{n-q \choose k}}$ be its density.
Remind that for the functions on the $k$-subset of $[q+1, n]$ we use the inner product $\langle f,g\rangle=\E[f(S)g(S)]$, where $S$ is a uniformly random $k$-subset of $[q+1, n]$ and that $V_d(k)$ is the span of the functions $S\mapsto\mathbf1_{J\subseteq S}$ with $|J|\le d$.

Denote by $f$ the indicator function of $\mathcal{R}$. The key idea of the proof of Lemma \ref{l.growing_center} is to consider a random variable $\var(f(A) + f(B)\mid A \cup B)$ for a random pair of disjoint $k$-sets $A,B$. The intuition behind considering it is that $\var(f(A) + f(B)\mid A \cup B) = 0$ for all $A\cup B$ if $\mathcal{R}$ is a star. Indeed, in $\mathcal{R}$ is a star with a center $x$, that $f(A) + f(B) = \mathbf1_{\{x \in A \cup B\}}$ depends only on $A \cup B$. More generally, a similar argument proves $\var(f(A) + f(B)\mid A \cup B) = 0$ for all $f \in V_1(k)$. We will prove an approximate converse statement: in $\E\var(f(A) + f(B)\mid A \cup B)$ is small, then $f$ is close to its projection on $V_1(k)$. For an indicator function it implies that either $|\mathcal{R}|$ is small, or $\mathcal{R}$ has a large degree vertex. $|\mathcal{R}|$ can not be too small, since $|\mathcal{F}| \geq {n \choose k} - {n - s + 1 \choose k}$ and $|\mathcal{F}| \leq {n \choose k} - {n - q \choose k} + |\mathcal{R}|$. Thus, $\mathcal{R}$ has a vertex with large degree. By shiftedness it implies that $q+1$ has large degree and, therefore, may be added to the admissible center.

First, let us prove that $\E\var(f(A) + f(B)\mid A \cup B)$ is indeed small.

\begin{lemma} \label{l.small_variance}
 For a uniformly random ordered pair of disjoint $k$-sets $A,B$ in $[q+1, n]$ we have
\begin{equation}\label{eq:growth-variance}
        \E\bigl[\var(f(A)+f(B)\mid A\cup B)\bigr]=O(\mu^2).
    \end{equation}
\end{lemma}

\begin{proof}
    Set $r = \lfloor\frac{n-q}{k}\rfloor$ and let $\mathcal{M} = \{M_1, \ldots, M_r\}$ be a random matching of $r$ sets in ${[q+1, n] \choose k}$ and $Z=|\mathcal{M} \cap \mathcal{R}|$. Lemma~\ref{star:counts} gives \eqref{star:count-eq}. To get a lower bound on $\E Z$, we bound $\mu$ and use $\E Z = r\mu$.

    Since $|\mathcal{F}| \geq {n \choose k} - {n - s + 1 \choose k}$, we have
    \[
        |\mathcal R|
        \geq\left({n \choose k} - {n - s + 1 \choose k}\right)-\left(\binom nk-{n - q \choose k}\right)
        ={n - q \choose k}-{n - s + 1 \choose k}.
    \]
    The right-hand side counts the $k$-subsets of $[q+1, n]$ meeting $[q+1,s-1]$. Let $p = \frac{k}{n-q}$ A uniform $k$-subset of $[q+1, n]$ contains any given vertex with probability $p$ and any given pair with probability $\frac{k(k-1)}{(n-q)(n-q-1)}\leq p^2$. By the first two terms of inclusion-exclusion formula, we get
    \[
        \mu\geq mp-{m \choose 2}p^2.
    \]
    Multiplying by $r$ and using $1-p\leq rp\leq1$ and $p \leq \frac{2}{s}$ for large $s$ and $k$, we get
    \begin{equation}\label{eq:growth-lower}
        \E Z\geq m(1-p)-{m \choose 2}p
        \geq m-\frac{2m^2}s.
    \end{equation}
    
    Since $m = O(\delta s)$ by Lemma \ref{l.big_g0}, \eqref{eq:growth-lower} gives $\E Z\geq m/2$ for sufficiently small $\delta$. Combining this with \eqref{star:count-eq} gives
    \begin{equation}\label{eq:growth-mu}
        \frac{m}{4s}\leq\mu\leq\frac{2m}{s}+e^{-cs}.
    \end{equation}

    The idea of the bound on $\E\bigl[\var(f(A)+f(B)\mid A\cup B)\bigr]$ is the following. If $\E\bigl[\var(f(A)+f(B)\mid A\cup B)\bigr]$ is large, than we may choose pairs $M_{2i-1}, M_{2i}$ for some $i$ and replace $M_{2i-1}, M_{2i}$ by a random partition of $M_{2i-1} \cup M_{2i}$ in such a way that $Z$ will sufficiently grow with high probability. It will contradict with the bound $\p(Z>m)\le e^{-cs}$ from Lemma \ref{l.star_links} and the fact the $\E Z$ can not be much smaller that $m$ by \eqref{eq:growth-lower}.

    Let $c$ be a constant from Lemma \ref{l.star_links}. Fix $0<\lambda<\min(1/4,c/(2\ln 2))$ and put $h=\lfloor\lambda s\rfloor$. Since $2h\leq r$, we may consider the pairs $(M_{2i-1},M_{2i})$, $i\in[h]$. Let $U_i=M_{2i-1}\cup M_{2i}$. Given $U_1,\ldots,U_h$ and $M_{2h+1},\ldots,M_r$, the ordered partitions of the $U_i$ into two $k$-sets are uniform and independent. For each $i$ let $M_{2i-1}',M_{2i}'$ be a second random independently chosen partition of $U_i$ into two $k$-sets.

    For a fixed $J\subseteq[h]$, replace the original partition by the second one for each $i\in J$ and denote by $Z_J$ the number of members of $\mathcal R$ in the resulting matching. For every fixed $J$ this matching has the same distribution as $\mathcal M$. Put $Z^*=\max_{J\subseteq[h]}Z_J$. By \eqref{star:count-eq} and the union bound,
    \[
        \p(Z^*>m)\leq 2^he^{-cs}\leq e^{-cs/2}.
    \]
    Since $Z^*\leq r$, we have $\E Z^*\leq m+re^{-cs/2}$. Hence, by \eqref{eq:growth-lower},
    \begin{equation}\label{eq:growth-gain}
        \E Z^*-\E Z\leq \frac{2m^2}s+re^{-cs/2}.
    \end{equation}

On the other hand, we obtain $Z^*$ by choosing for each pair the partition containing more members of $\mathcal R$. Set $D_i = f(M_{2i-1}) + f(M_{2i})$ and $D_i' = f(M_{2i-1}') + f(M_{2i}')$. By symmetry, the expected increase for one pair is
    \begin{align*}
        \E\max(D_i,D_i')-\E D
        &=\frac12\E|D_i-D_i'|
        \geq\frac14\E(D_i-D_i')^2
        =\frac12\E\bigl[\var(D_i\mid U_i)\bigr].
    \end{align*}
    The inequality follows from $|D_i-D_i'|\leq2$, and the last equality follows since $D_i$ and $D_i'$ are independent and identically distributed conditional on $U_i$. Summing over the $h$ pairs and applying \eqref{eq:growth-gain}, we obtain
    \[
        \frac h2\E\bigl[\var(f(A)+f(B)\mid A\cup B)\bigr]
        \leq\E Z^*-\E Z\leq\frac{2m^2}s+re^{-cs/2}.
    \]
    Since $h\geq\lambda s/2$ for sufficiently large $s$ and $m\geq1$, the expected conditional variance is $O(m^2/s^2)$. This proves \eqref{eq:growth-variance} by \eqref{eq:growth-mu}.
\end{proof}

Next, we prove that $f$ is close to its orthogonal projection onto $V_1(k)$ if $ \E\bigl[\var(f(A) + f(B)\mid A \cup B)\bigr]$ is small.
Let $P$ be the orthogonal projection of $f$ onto $V_1(k)$ and put $g=f-P$. Thus $P(A)$ is of the form $a+\sum_{x\in A}w_x$. Since $A$ and $B$ are disjoint,
$$P(A)+P(B)=2a+\sum_{x\in A\cup B}w_x$$
is determined by $U$. Consequently $\var(f(A) + f(B)\mid A \cup B)=\var(g(A)+g(B)\mid A \cup B)$.
\begin{lemma} \label{l.var_lower_bound}
    \begin{equation}\label{eq:var_lower_bound}
        \E\bigl[\var(f(A) + f(B)\mid A \cup B)\bigr]\geq\frac12\|g\|_k^2.
    \end{equation}
\end{lemma}

\begin{proof}
    Remind, that we say that $f$ has \textit{pure degree $d$} if $f\in V_d(k)$ and $f$ is orthogonal to $V_{d-1}(k)$.
    Write $g=\sum_{j=2}^k g_j$, where $g_j$ has pure degree $j$. For sufficiently large $s$ we have $n-q\geq4k$. Let $(Tf)(A)=\E[f(B)\mid A]$ where $A$ and $B$ are random disjoins $k$-element subsets of $[q + 1, n]$. By Lemma~\ref{lem:disjoint-averaging}, we have
    $$ \|Tg\|^2 \leq
        \frac{(k)_j}{(v-k)_j}\|g\|\leq\left(\frac{k}{v-k}\right)^2\|g\|\leq\frac19\|g\|.
    $$
    By orthogonality and the Cauchy--Schwarz inequality,
    \[
        |\E[g(A)g(B)]|
        =\bigl|\E[g(A)\E[g(B)\mid A]]\bigr| \leq \|g\|\|Tg\|
        \leq\frac19\|g\|^2.
    \]
    It follows that $\E(g(A)+g(B))^2\geq\frac{16}{9}\|g\|^2$.

    We next estimate $\E[(\E[g(A)\mid A\cup B])^2]$. Put $W=[q+1, n]\setminus (A\cup B)$. Given $W$, the set $A$ is a uniform $k$-set disjoint from $W$.
    Let $(T_{n-q-2k}f)(W)=\E[f(A)\mid W]$
    By Lemma \ref{lem:disjoint-averaging} we have
    \[
        \|T_{n-q-2k}g_j\|^2
        =\frac{(k)_j(n-q-2k)_j}{(2k)_j(n-q-k)_j}\|g_j\|^2
        \leq\frac{(k)_2}{(2k)_2}\|g_j\|^2
        \leq\frac14\|g_j\|^2.
    \]
    Summing over $j\geq2$, we get
    $$\E[(\E[g(A)\mid A\cup B])^2] = \|T_{n-q-2k}g\|^2 = \sum_{j=2}^k\|T_{n-q-2k}g_j\|^2\leq \sum_{j=2}^k\|g_j\|^2/4\leq\|g\|^2/4.$$
    Since $A$ and $B$ have the same conditional distribution given $U$, we obtain
    \begin{align*}
        \E\bigl[\var(f(A)+f(B)\mid A\cup B)\bigr]
        &=\E\bigl[\var(g(A)+g(B)\mid A\cup B)\bigr] \\
        &=\E(g(A)+g(B))^2-\E\bigl[(\E[g(A)+g(B)\mid A\cup B])^2\bigr] \\
        &=\E(g(A)+g(B))^2-4\E\bigl[(\E[g(A)\mid A\cup B])^2\bigr]\\
        &\geq\left(\frac{16}{9}-1\right)\|g\|^2 \geq \frac{1}{2}\|g\|^2.
    \end{align*}
\end{proof}

Together with \eqref{eq:growth-variance} Lemma \ref{l.var_lower_bound} gives $\|f-P\|_k^2=O(\mu^2)$. Since $f$ is an indicator of mean $\mu$,
$$\var(f)=\|f-\mu\|^2=\|P-\mu\|^2+\|f-P\|^2=\operatorname{Var}(P)+\|f-P\|^2 $$
and, therefore,
\begin{equation}\label{eq:growth-degree-one}
    \var(P)=\mu(1-\mu)-\|f-P\|_k^2\geq\mu-C\mu^2
\end{equation}
for some constant $C$ independent of $\delta$.

Finally, we prove an upper bound on $\var(P)$ that contradicts \eqref{eq:growth-degree-one} if $\mathcal{R}$ has no vertices with large degree.

\begin{lemma} \label{l.var_upper_bound}
    Suppose that $\deg^{\rm rel}_{\mathcal R}(x) < \frac{3}{4}$ for all $x \in [q+1, n]$. Then $\var(P) \leq \frac{7}{8}\mu$ if $k, s$ are sufficiently large and $\delta$ is sufficiently small.
\end{lemma}

\begin{proof}
    For $x\in [q+1, n]$ put $z_x=\frac{\deg^{\rm rel}_{\mathcal R}(x)}{\mu}$ and $I_x(A)=\mathbf1_{x\in A}$. Given $A\in\mathcal R$, the probability that $A$ contains $x$ is $\frac{p\deg^{\rm rel}_{\mathcal R}(x)}{\mu} = pz_x$, where $p = \frac{k}{n - q}$ is unconditional probability of $\{x \in A\}$. Applying Lemma~\ref{lem:one-point-marginals} to $\mathcal R$, we obtain
    \begin{equation}\label{eq:growth-entropy}
        \sum_{x\in V}p\varphi(z_x)\leq\ln\frac1\mu,
        \qquad \varphi(z)=z\ln z-z+1,
    \end{equation}
    where $\varphi(0)=1$.

    We express $\var(P)$ in terms of the $z_x$. Since $P \in V_1(k)$ and $\E P = \E f = \mu$, we may express $P(A)$ as
    \[
        P(A)=\mu+\sum_{x\in V}w_xI_x(A)
    \]
    for some cofficients $w_x$ such that $\sum_{x\in V}w_x=0$.
    We have $\var(I_x)=p(1-p)$ and $\cov(I_x,I_y)=-p(1-p)/(n-q-1)$ for $x\ne y$. Thus,
    \begin{align} \label{eq:cov_comp1}
        \cov(P,I_x) &= w_x\cov(I_x, I_x) + \sum_{y \neq x}w_y\cov(I_y, I_x) = w_xp(1-p) - \frac{p(1-p)}{n-q-1}\left(\sum_{y \neq x}w_y\right) = \nonumber \\
        &=w_xp(1-p) +  \frac{p(1-p)}{n-q-1}w_x = \frac{p(1-p)(n-q)}{n-q-1}w_x.
    \end{align}

    On the other hand,
    \begin{equation} \label{eq:cov_comp2}
        \cov(P,I_x)=\cov(f,I_x)=p\deg^{\rm rel}_{\mathcal R}(x)-p\mu=p\mu(z_x-1).
    \end{equation}

    Put $b=\frac{p(1-p)(n-q)}{n-q-1}$. Combining \eqref{eq:cov_comp1} and \eqref{eq:cov_comp2}, we get
    \begin{equation} \label{eq:cov_comp3}
        w_x = \frac{p\mu (z_x - 1)}{b}.
    \end{equation}
    
    Multiplying by $w_x$ and summing over $x\in V$, we obtain
    \begin{equation}\label{eq:growth-weights}
        \var(P)=\sum_{x\in [q+1, n]}w_x\cov(P,I_x) = b\sum_{x\in [q+1, n]}w_x^2
        =\sum_{x\in [q+1, n]}\frac{p^2\mu^2(z_x-1)^2}{b}.
    \end{equation}

    The function
    $$\psi(z) = \frac{\varphi(z)}{(z-1)^2}$$
    is decreasing. Indeed, since $\varphi(1)=\varphi'(1)=0$ and $\varphi''(z)=1/z$, integration gives
    \[
        \psi(z)
        =\int_0^1\frac{1-u}{1+u(z-1)}\,du.
    \]
    The right-hand side is decreasing in $z$.

    Since $\deg^{\rm rel}_{\mathcal R}(x)\leq3/4$ for every $x\in [q, n]$, we have $0 \leq z_x \leq \frac{3}{4\mu}$.
    For sufficiently small $\delta$ and large $s$, \eqref{eq:growth-mu} gives $\frac{3}{4\mu}>1$ and, therefore, $\varphi(\frac{3}{4\mu}) > 0$.
    Thus, we have
    \begin{equation} \label{eq:decreasing_varphi}
        (z_x-1)^2\leq\frac{(\frac{3}{4\mu}-1)^2}{\varphi(\frac{3}{4\mu})}\varphi(z_x).
    \end{equation}

    Combining \eqref{eq:growth-entropy}, \eqref{eq:growth-weights} and \eqref{eq:decreasing_varphi}, we conclude that
    \begin{align*}
        \frac{\var(P)}{\mu} &= \sum_{x\in [q+1, n]}\frac{p^2\mu(z_x-1)^2}{b} \leq \sum_{x\in [q+1, n]}\frac{p^2\mu}{b}\frac{(\frac{3}{4\mu}-1)^2}{\varphi(\frac{3}{4\mu})}\varphi(z_x) \\
        &= \frac{\mu(n-q-1)}{(1-p)(n-q)}\frac{(\frac{3}{4\mu}-1)^2}{\varphi(\frac{3}{4\mu})}\sum_{x\in [q+1, n]}p\varphi(z_x) \\
        & \leq \frac{\mu}{(1-p)}\frac{(\frac{3}{4\mu}-1)^2}{\varphi(\frac{3}{4\mu})}\ln\left(\frac{1}{\mu}\right) \\
        &= \frac{1}{1-p} \frac{\mu(\frac{3}{4\mu}-1)^2\ln\left(\frac{1}{\mu}\right)}{\frac{3}{4\mu}\ln \frac{3}{4\mu}-\frac{3}{4\mu}+1}
    \end{align*}

    As $\mu$ tends to zero, the last fraction tends to $3/4$. By \eqref{eq:growth-mu} and Lemma~\ref{l.big_g0}, $\mu\leq C'\delta+e^{-cs}$ for some constant $C'$, and $p\leq2/s$. We can therefore choose $\delta$ sufficiently small and $s,k$ sufficiently large so that the right-hand side is at most $7/8$.

\end{proof}

\begin{proof}[Proof of Lemma \ref{l.growing_center}.]
    Since $\mu\leq\frac{2m}{s}+e^{-cs}$ for sufficiently large $s, k$ and sufficiently small $\delta$, \eqref{eq:growth-variance} implies $\var (P) > \frac{7}{8}\mu$. It contradicts with conclusion on Lemma \ref{l.var_upper_bound}.
    Therefore, $\deg^{\rm rel}_{\mathcal R}(x) \geq \frac{3}{4}$ for some $x \in [q, n]$. By shiftedness, $q+1$ has the largest degree in $\mathcal{R}$. Thus $b_{q+1}([q+1]) = 1 - \deg^{\rm rel}_{\mathcal R}(q+1)\leq1/4$ and $[q+1]$ is an admissible center. Starting with $G_0$ and applying this argument $s-1-|G_0|$ times, we obtain that $[s-1]$ is admissible.
\end{proof}

\begingroup
\newcommand{\ip}[2]{\langle #1,#2\rangle}
\newcommand{\proj}{\mathcal P_1}
\newcommand{\W}{\mathcal W_1}
\hypersetup{bookmarksdepth=subsection}

\section{The Erd\H{o}s matching conjecture at fixed matching size}\label{app:fixed-matching-size}

\subsection[Transfer to the uniform layer]{From the product inequality to the uniform matching theorem}\label{app:fixed-1}
\noindent\emph{The two critical values of the ground set size}\par

\subsubsection{Two sections suffice}
Let $s$ be the size of a forbidden matching. Write $\nu(\F)$ for the
matching number of $\F$.
\begin{theorem}\label{n1:thm:main}
For every fixed $s\ge2$ there exists $k_0(s)$ such that for every $k\ge k_0(s)$,
simultaneously for all $n\ge sk$,
\begin{equation}\label{n1:eq:EMC}
 \max_{\F\subseteq\binom{[n]}k,\ \nu(\F)<s}|\F|
 =\max\left\{\binom{sk-1}k,\ \binom nk-\binom{n-s+1}k\right\}.
\end{equation}
For $s\ge3$ the only extremizers up to relabelling are the constructions
attaining the maximum, the clique on $sk-1$ points and the star meeting
$s-1$ points.
\end{theorem}
The transfer and repair lemmas in Section~\ref{n1:sec:transfer8}
are independent of the product estimates in Sections~\ref{app:fixed-2}--\ref{app:fixed-8}.

Put $p=1/s$, $q=1-p$, $b=q^{s-1}$ and $a=1-b$.
At $n=sk+\ell-1$ with $\ell$ fixed the two densities tend to
$q^\ell$ and $a$. We work first with independent bits of bias $p$.
A row is a set of labels. Our tuples of disjoint rows, including
partitions, are ordered and may include the empty row several times.
A family is \emph{unate} if it
is increasing on the positive labels and decreasing on the negative
ones. We use the same notation for a family and its indicator.

Call a pair of unate families $H\subseteq G$ with the same signs
\emph{admissible for $s$} if
\begin{enumerate}
\item inserting any one negative label into a row of $H$ gives a row of $G$,
\item no partition into $s$ rows has every row in $G$ and some row in $H$.
\end{enumerate}
The induction uses the assertion
\begin{equation*}\tag{$S_s$}\label{n1:eq:pair}
 \E F\le a,\qquad F=aG+bH.
\end{equation*}
Call a single unate family $f$ $(s,\ell)$-admissible if no
$s$ pairwise disjoint accepted rows leave at most $\ell-1$ labels unused.

\paragraph{Shifts.}
Within either sign, prefer an earlier label $i$ to a later label $j$.
In each two-bit fibre move the singleton $j$ to $i$ if the latter is
absent. This preserves unateness by sorting the two singleton values.
A disjoint tuple using a moved row can be pulled back by undoing that
move and, if $j$ is used, swapping $i,j$ in its row as well. The union
size is unchanged. This proves preservation of admissibility for a
single family, and works also on the uniform layer. For pairs, encode
$G,H$ as the zero and one sections of one extra negative bit. The
partition condition is exactly exclusion of an accepted partition of
the enlarged ground set. Shifting positive labels preserves insertion
since sorting preserves pointwise inequalities between sections.
For negative shifts this also proves insertion at unaffected bits.
At the two shifted bits an empty trace in $H$ requires both singletons
in $G$, and either singleton in $H$ requires the doubleton in $G$.
Nontrivial shifts terminate by decreasing the sum of the indices.
A list is shifted once no shift in it changes the family.
Dummy positives may be appended and dummy negatives prepended.

\begin{lemma}\label{n1:lem:two}
Assume $S_s$, $s\ge3$. If $f$ is $(s,\ell)$-admissible, shifted
on its negative labels, and $Z$ consists of the last $\ell\ge1$ of
them, then $\E f\le\max(a,q^\ell)$. For fixed $s,\ell$ and measures
tending to this bound, the following conclusions hold.
If $q^\ell>a$, $f$ approaches the family avoiding $Z$ in measure.
If $q^\ell<a$, $f$ approaches the lift of $G$ for an admissible
pair with $\E G,\E H\to a$.
\end{lemma}
\begin{proof}
Take $G$ to be the section on $Z$ at $\varnothing$, and $H$ that at
$\{\min Z\}$. Shifting $\min Z$ out to any unused negative label off
$Z$ proves insertion. A forbidden partition for the pair would give
one for $f$ by putting $\min Z$ in an $H$-row, leaving $\ell-1$ labels
unused. Every nonempty section is contained in $H$ by deletion and
shifting. Hence, writing $g=\E G$, $h=\E H$,
\[
 \E f\le q^\ell g+(1-q^\ell)h,\qquad 0\le h\le g,\quad ag+bh\le a.
\]
The triangle has vertices $(0,0),(1,0),(a,a)$. The maximum occurs
at a unique vertex, since $q^\ell+q^{s-1}=1$ is impossible on
clearing denominators and reducing modulo $s-1$. Near equality forces
convergence to this vertex. At $(1,0)$ the two errors are bounded by
$q^\ell(1-g)$ and $(1-q^\ell)h$. At $(a,a)$ use $f\subseteq G$
after lifting.
\end{proof}

\subsubsection{The input on the product}\label{n1:sec:induction}
Say that $S_s$ has the required stability if the following holds.
For fixed $s\ge3$, consider a sequence of admissible pairs with
$\E F\to a$ and $\liminf\E H>0$. Let $\Delta_i$ denote the one-section minus the zero-section.
Suppose the first $s-1$ positives start a shifted list, and
$\E\Delta_i F=o(1)$ uniformly over positives outside that list.
Equivalently, this holds for both $G$ and $H$, by monotonicity.
Both families must converge in measure to the star meeting those $s-1$ labels. In fact the transfer below uses
only the case $\E G,\E H\to a$.

\begin{proposition}\label{n1:prop:induct}
The assertion $S_s$ holds for every $s\ge2$, with the required
stability for $s\ge3$.
\end{proposition}
\begin{proof}
For $s=2$ the complement of an $H$-row is outside $G$, so
$\E H+\E G\le1$. Fix $s\ge3$ and assume $S_{s-1}$.
We need only the inequality at $s-1$.

\paragraph{Reduction to equality.}
It suffices to exclude the following situation at limiting equality
$\E F\to a$. The pair is shifted on the negatives, the positives
are as in the stability statement, $\liminf\E H>0$ and
\[
 e_{\rm out}:=\E[F\mid\text{the first $s-1$ positives are absent}]
\]
has positive limit. Indeed a strict violation can be shifted separately
on both lists, with dummy positives appended as needed. If the value is
$c>a$, then $\E H>0$ and the mass outside the star is at least $c-a$.
Intersect both families with an increasing symmetric threshold event
on $N$ fresh positives of probability tending to $a/c$. Such events
exist since the greatest atom of $\operatorname{Bin}(N,p)$ tends to
zero. The fresh labels have uniformly vanishing first coefficients
by symmetry and Bessel's inequality. Admissibility is preserved
by restriction. This gives just the
excluded sequence. For stability, shifting the negatives preserves both
means on each positive trace, hence all positive first coefficients.
It also preserves shifting on the positive list by pointwise sorting.
Once $e_{\rm out}\to0$, $F$ converges in $L^1$ to the star since its mean
tends to the measure of the star. The same holds for both sections since
their weights are positive, and transfers back through the negative shifts.

\paragraph{Excluding positive exterior mass.}
From now on pass to subsequences on which the bounded scalar
quantities in use converge, using the same symbols for limits.
Write
\[
 r=s-1,\quad \rho=1/r,\quad Q=1-\rho,\quad B=Q^{r-1},\quad A=1-B,
\quad m=\E(G-H).
\]
Thus $\E G=a+bm$ and $\E H=a(1-m)$, giving $0\le m<1$.
The other parameter is the squared norm of a first projection,
\[
 v=b^{-2}\sum_i pq\,(\E\Delta_i(AG+BH))^2 .
\]
Theorem~\ref{baseq:main} proves the exclusion for $3\le s\le5$.
For $s\ge6$ the argument is as follows.
\begin{enumerate}
\item Theorem~\ref{n10:cap:main} gives $m<.365$.
Theorem~\ref{n11:th} then gives $m<.14$ and $v<1.08$.
\item With positive exterior mass, Proposition~\ref{n13:res}
bounds the first $r$ positive coefficients and the part of $v$
outside the first $r-1$ of them.
\item Proposition~\ref{n14:central}, proved in Sections~\ref{app:fixed-7} and~\ref{app:fixed-8}
using these bounds, excludes positive exterior mass.
\end{enumerate}
This closes the induction.
\end{proof}

\subsubsection{Transfer and exact repair}\label{n1:sec:transfer8}
Fix $s\ge3$ and $\ell\ge1$, and put $n=sk+\ell-1$, $p=1/s$,
$q=1-p$, $\kappa=pq$. We let $k\to\infty$. A shifted family
contains every $k$-set whose prefix counts dominate those of a member.

\begin{lemma}\label{n1:lem:transfer8}
For a shifted $\mathcal F\subseteq\binom{[n]}k$ with
$\nu(\mathcal F)<s$, there is an $(s,\ell)$-admissible product family
$\mathcal F^*$ on $n$ labels with the following properties. The first
and last $R=\lfloor n^{3/5}\rfloor$ points are retained as positive
and negative marks, respectively, shifted within each list.
All middle points are positive, with $\E\Delta_i\mathcal F^*=o(1)$
uniformly over them. The joint laws of the marked trace and the
membership indicator on the uniform layer and in the product of
bias $p$ differ by $o(1)$ in total variation.
\end{lemma}

\begin{proof}
We approximate the middle prefix counts by weighted sums of independent
bits. Nonnegative weights let us compare disjoint rows simultaneously.

\paragraph{The coupling.}
Write $N=n-2R$. Expose the marks first and then the $N$ middle
points from left to right. At each step draw an independent uniform
variable on $[0,1]$. Select the point on the layer if this variable
is below the proportion of successes still required, and in the
product if it is below $p$. This gives the uniform $k$-set and
independent product bits. With $l$ points still unexposed the
proportion $\theta$ required on the layer is the density of that
$k$-set on those $l$ points, so
\[
 \mathbb E\theta=k/n,\qquad
 \operatorname{Var}(\theta)=\frac{k}{n}\left(1-\frac{k}{n}\right)
                       \frac{n-l}{(n-1)l}.
\]
The conditional probability of a mismatch is $|\theta-p|$.
Hence the two marked traces agree except on probability
$O((R+R^{3/2})/n)=o(1)$, by summing the bias and standard deviation
over the first $2R$ exposures.

Write $m$ for the required middle total on the layer. Let $X_i$
and $\eta_i$ be its middle bits and the corresponding product bits,
$S_j=\sum_{i\le j}X_i$ and
$\theta_i=(m-S_{i-1})/(N-i+1)$. Subtracting the interpolation of
the endpoints gives the recursion
\[
 S_i- im/N=\frac{N-i}{N-i+1}\big(S_{i-1}-(i-1)m/N\big)+X_i-\theta_i .
\]
Thus for $0\le j\le N$,
\[
 S_j-jm/N=\sum_{i=1}^N w_{ji}(X_i-\theta_i),\qquad
 w_{ji}=\begin{cases}
 (N-j)/(N-i)& i\le j<N,\\
 0&\text{otherwise}.
 \end{cases}
\]
The differences $(X_i-\theta_i)-(\eta_i-p)$ have conditional mean
zero given all previous uniforms and conditional variance at most
$|\theta_i-p|$. For their partial sums $M_j$, the variance formula
with $l=N-i+1$ gives
\[
 \mathbb E M_N^2\le\sum_{i=1}^N\mathbb E|\theta_i-p|
   =O\left(1+\sum_{l=1}^N l^{-1/2}\right)=O(\sqrt n).
\]
By the martingale maximal inequality,
$\mathbb E\max_j|M_j|^2=O(\sqrt n)$. For each $j<N$ the nonzero
weights increase to one. Thus summation by parts bounds the error
in replacing $X_i-\theta_i$ by $\eta_i-p$ for every $j$ by
$2\max_i|M_i|$.

Putting $B_j=\sum_i w_{ji}(\eta_i-p)$ gives
\begin{equation}\label{n1:transfer9:approx}
 \mathbb E\max_{0\le j\le N}|S_j-jm/N-B_j|^2=O(\sqrt n).
\end{equation}

\paragraph{The product test.}
Let $T$ denote the product trace on the two marked lists. Define
real capacities $C_i$ at all cuts. For $i\le R$ use $|T\cap[i]|$
and for $i\ge n-R$ use $k-|T\setminus[i]|$. Between these cuts put
\[
 C_{R+j}=|T\cap[R]|+\frac jN(k-|T|)+B_j .
\]
The capacities need not be the prefix counts of a feasible set.
Accept if some $Y\in\mathcal F$ satisfies $|Y\cap[i]|\le C_i$ for
every $i$. The middle formula interpolates the end capacities and
adds a nonnegative linear combination of centred product bits.
This gives the asserted monotonicities and shifts within each
marked list.

On $s$ disjoint inputs missing at most $\ell-1$ points the capacities
sum to at most $i$ at each cut $i$. At the left end this uses
disjointness. At the right end use $sk=n-\ell+1$ and at most $\ell-1$
missing suffix points. In the middle the result follows by
interpolation, since the centred bits of each coordinate sum to
at most $1-sp=0$ over the rows. Thus if all rows are accepted and
we order their witness points with multiplicity as
$y_1\le\cdots\le y_{sk}$, we have $y_i\ge i$.
Replacing $y_i$ by $i$ in its row gives disjoint members of
$\mathcal F$ by shiftedness, a contradiction.

\paragraph{Joint comparison.}
Use the same mark uniforms to form $T^+$ by raising the initial
bias and lowering the terminal bias by $\lambda=n^{-1/3}$, and
$T^-$ by reversing these changes. Leave the middle bits unchanged.
On each marked list the number of changes from $T$ in either
perturbation has law $\operatorname{Bin}(R,\lambda)$ and thus is
at least $R\lambda/2$ with probability $1-o(1)$. Since
$n^{1/4}=o(R\lambda)$, on an event of probability $1-o(1)$
the marked traces in the coupling agree and the maximum error in
\eqref{n1:transfer9:approx} is smaller than both end changes.
The layer prefix counts then lie between the two perturbed capacity
paths at every cut, by interpolation in the middle.

On this event the lower and upper tests bound the layer indicator
from below and above by shiftedness and the witness definition.
They always bound the unperturbed product test. The probability
that the tests differ is the difference of their expectations.
Each perturbed product law has likelihood ratio relative to the
original product law of second moment
$(1+\lambda^2/\kappa)^{2R}=1+o(1)$, since $R\lambda^2=o(1)$.
Cauchy--Schwarz shows the two expectations differ by $o(1)$.
This proves the joint comparison.

The same perturbations control all middle coordinates.
Except on probability $o(1)$ each end capacity at $R,n-R$ has
changed by at least one in each direction. On that event the upper
and lower tests sandwich both sections at \emph{every} middle bit. Indeed,
changing one bit moves a middle capacity by at most one, since
$0\le w_{ji}\le1$, while the perturbations move it by at least one
by interpolation. Thus $\E\Delta_i\mathcal F^*=o(1)$ uniformly.
\end{proof}

\begin{lemma}\label{n1:lem:repair8}
Suppose the shifted families above are at least as large as a given
model and differ from it by $o(1)$ in layer measure. For the star
meeting $[s-1]$, or the clique on $[sk-1]$ when $q^\ell>1/2$, they
eventually equal that model.
\end{lemma}

\begin{proof}
Write $\rho=1/(s-1)$. On $N$ points, the operator averaging over
$v$-sets disjoint from a given $u$-set takes the indicator of containing
a fixed $j$-set to $(-1)^j(v)_j/(N-u)_j$ times the same indicator
modulo indicators of lower degree, by inclusion-exclusion. Here
$(x)_j$ is the falling factorial. For equal layers these are the
eigenvalues on successive orthogonal differences of the degree
spaces by self-adjointness. For unequal layers (here $u,v\le k$ and $u+v\le N$), compose with the
adjoint, which exchanges $u,v$. The squared norm off constants is
$uv/((N-u)(N-v))$, since the products decrease with degree.

For the star, on the $N=n-s+1$ noncentral points let $U$ indicate
accepted $k$-sets and let $V$ on $(k-1)$-sets be the fraction of
centre extensions missing. Then $e=\mathbb E U=o(1)$ and counting
singleton losses gives
$g=\mathbb E V\le e(N-k+1)/((s-1)k)=(1+o(1))e$.
Let $\bar V$ be the average over the faces of a $k$-set, and $D$
disjoint averaging on $k$-sets. Given an accepted exterior row, take
$s-1$ uniform disjoint petals of size $k-1$ in its complement and
assign them the centres by a random bijection. One extension fails,
so $D\bar V\ge\rho$ on $U=1$. Off constants $D$ has spectrum in
$[-\rho-o(1),\rho^2+o(1)]$. Using $U\bar V\ge0$ and applying
$D+cI$ to the centred functions, with $c=(\rho-\rho^2)/2$, gives
\[
 \rho e\le\langle U,D\bar V\rangle
 \le(1+c)eg+\big((\rho+\rho^2)/2+o(1)\big)\sqrt{eg}.
\]
Since $\rho<1$, this forces $e=0$ eventually.

For the clique let $h=o(1)$ be the missing fraction on the core.
For a uniform $(k-1)$-set $P$ there, let $X$ be the missing fraction
of disjoint core $k$-sets. Then $\mathbb E X=h$ and
$\operatorname{Var}X\le\rho^2h$ by the norm above. Sample a uniform
set meeting the exterior and extend its core part uniformly to $P$.
This gives the stated law of $P$ by symmetry. If the sampled set is
accepted, so is $P$ with one of its exterior points by shifting.
Every partition of the remaining core into $s-1$ rows has a missing
row, whence $X\ge\rho$. The accepted fraction outside the clique
is thus at most $\mathbb P(X\ge\rho)\le(1+o(1))h$. Since the core
has limiting mass $q^\ell>1/2$, the size assumption forces $h=0$
eventually. In both cases the size comparison now gives equality.
\end{proof}

\subsubsection{The two critical layers and the proof of Theorem~\ref{n1:thm:main}}\label{n1:sec:finish8}
For $s=2$ the star bound follows from Erd\H os--Ko--Rado.
It also dominates the clique, since $\binom{2k-1}k=\binom{2k-1}{k-1}$.
For $s\ge3$ we have $1/s<\exp(-1)<b\le4/9$ and $q>a>1/2$.
Put $\ell_-=\lfloor\log_q a\rfloor$ and $\ell_+=\ell_-+1$.
Then $q^{\ell_-}>a>q^{\ell_+}$ by the congruence in
Lemma~\ref{n1:lem:two}.

At $n_\pm=sk+\ell_\pm-1$, shift a largest family.
By Lemma~\ref{n1:lem:transfer8} the product test has mean at least
$\max(a,q^{\ell_\pm})-o(1)$ by comparison with the two examples.
Lemma~\ref{n1:lem:two} and Proposition~\ref{n1:prop:induct} give the
family avoiding the last $\ell_-$ negatives at $n_-$ and the star on
the first $s-1$ positives at $n_+$, up to $o(1)$ in measure. Indeed
the two sections at $n_+$ retain the shifted initial list, and
conditioning on either exact terminal trace can increase a middle
first coefficient by at most the reciprocal of its probability,
a fixed constant, since the section differences are nonnegative.
Both models depend only on the retained marks. The joint comparison
and Lemma~\ref{n1:lem:repair8} now give equality on both layers for all
sufficiently large $k$.

Below $n_-$ append isolated points. Equality in the extended
family requires a clique, which is then supported on the original
ground set. Above $n_+$ let $M_j$ be the
missing $k$-sets in $[j]$ for a shifted family. Every member of the
lower shadow of $M_j$ gives a missing set by adjoining $j+1$.
Thus Kruskal--Katona gives
\[
 |M_j|\ge\binom{j-s+1}k\quad\Longrightarrow\quad
 |M_{j+1}|\ge |M_j|+\binom{j-s+1}{k-1}\ge\binom{j-s+2}k .
\]
Strict surplus persists, so equality requires the initial star on
$[n_+]$. Any accepted set avoiding its centres would shift into
that restriction while still avoiding them.

Finally, a nontrivial shift from $j$ to $i$ producing either model
must have $i$ in its defining set $U$ and $j$ outside. Colour each
$(k-1)$-set on $U\setminus\{i\}$ for the clique, or outside
$U\cup\{j\}$ for the star, by its unique original extension through
$i$ or $j$. Two disjoint sets of different colours would complete
to a forbidden matching, using the remaining $(s-2)k$ core points
or the other $s-2$ centres separately with unused noncentral points.
These completing sets avoid $i,j$ and were unchanged. The colouring
is constant since the ground set has at least $2k-1$ points and two
$(k-1)$-sets differing by one point have a common disjoint neighbour.
Thus reversing each shift preserves the model up to relabelling.
This proves Theorem~\ref{n1:thm:main}.
\hfill$\square$

\subsection[The product estimates]{Row inequalities, projections and squares}\label{app:fixed-2}
\noindent\emph{The common ingredients of the induction}\par

\subsubsection{Two representations of a pair}
Write
\[
 \begin{gathered} r=s-1,\quad p=1/s,\quad q=1-p,\quad \rho=1/r,\quad Q=1-\rho,\\
 b_0=q^r,\quad a_0=1-b_0,\quad B=Q^{r-1},\quad A=1-B.\end{gathered}
\]
Consider the induction step for $S_s$ at $s\ge3$. Write $\mu_\rho$ for product
measure of bias $\rho$. The pair $H\subseteq G$ is increasing on positives and decreasing on negatives.
Inserting one negative in a member of $H$ gives a member of $G$.
There is no partition into $s$ members of $G$, one in $H$,
with empty rows allowed to repeat. We assume $S_{s-1}$, so every
pair satisfying the corresponding conditions for $r$ rows obeys
$A\mu_\rho G+B\mu_\rho H\le A$.

Shift the negative list as in Section~\ref{app:fixed-1}, so that a harder negative
may be replaced by an easier one. We take a shifted positive list with dummy labels
appended as needed. The first coefficients on all other positives
are uniformly $o(1)$ for both $G$ and $H$.

Put $V=G-H$ and use the two functions
\[
 T=AG+BH=G-BV,\qquad f=G-vV,
\]
where $v$ is an independent bit of bias $b_0$. Write $K$ for the
conditional expectation of a second ordinary row given the first
in an independent uniform $s$-colouring. For $f$ also use a transition
at $v$, with probabilities of a one on the second row given by
$b_0(1+\rho)$ after zero and $b_0-\rho a_0$ after one.
These are probabilities since $p\le b_0\le q$.
Each coordinate is reversible with multiplier $-\rho$ on centred
bits. Thus on products of $j$ distinct centred bits the multiplier
is $(-\rho)^j$. We use the same notation for $K$ off designated labels.
Functions with the same directions of monotonicity on independent
bits have nonnegative covariance, by conditioning successively on
each bit. Applying $K$ reverses those directions.
In particular our first projection, including the extra bit when
present, is
\[
 \proj F=\sum_i(\E\Delta_i F)(\xi_i-\E\xi_i),
 \qquad\Delta_i F=F_{i=1}-F_{i=0}.
\]

\begin{lemma}\label{base:link}
On $G$ we have $KT\le A$. On $H$ we have
\[
 K(G-\lambda_0 V)\le A,\qquad
 \lambda_0=\frac{B-\rho}{Q},\qquad (A-KT)/\rho\ge (A/Q)KV .
\]
Also $K f\le A$ on $f=1$.
\end{lemma}
\begin{proof}
On the complement of an accepted $G$-row use $S_{s-1}$ directly.
On the complement of an $H$-row there is no partition into $r$
members of $G$. Take the two sections of $G$ at the hardest remaining
negative, using a dummy if necessary. They form an admissible pair
for $r$ rows. Shifting gives insertion, and a forbidden partition
could receive this negative on a row in the smaller section.
With $d$ the drop at the chosen label under bias $\rho$,
the bound for these sections gives $KG\le A+(B-\rho)d$.
Insertion gives $KV\ge Qd$, as desired.

For $f$ the two proposed transition probabilities dominate $B$ and
$\lambda_0$, respectively. Indeed
\[
 \frac B{b_0}=(1+\rho)(1-\rho^2)^{r-1}
 \le\frac{1+\rho}{1+\rho-\rho^2}\le1+\rho^2
\]
by Bernoulli's inequality. Thus $B\le b_0+a_0\rho^2$.
\end{proof}

\subsubsection{Reassigning positive labels}

Suppose an accepted first row leaves $r$ specified labels from the shifted positive list
available. For a second row on the remaining bits, including its own
$v$, let $D$ count the failed singleton extensions by these labels.
Then
\begin{equation}\label{base:re}
 K R\ge B,\qquad R=\phi(D),\qquad
 \phi(d)=\ind_{d>0}Q^{r-d}.
\end{equation}
Indeed the allowable choices form an initial segment of the
specified list. Introduce $r-1$ fresh positives, accepting a row
with all $r$ choices or a row meeting the first $r-D$ fresh labels.
In any successful partition give each row needing a hit a distinct
corresponding original label. The remaining rows can take the
unused labels. Insertion and negative shifting preserve allowable
choices. Thus both complementary arguments in Lemma~\ref{base:link}
apply. The new failure probability averaged over the fresh bits
at bias $\rho$ is $R$.

Mark the first $r$ positives. Let $U$ denote $f$ on the empty marked
trace, $E=\E U$, and $C_J=1-f_J$ on each exact nonempty trace $J$.
Suppose $\E f=a_0$, with limiting equalities allowed. Set
$x_i=q\E\Delta_i f/b_0$ on positives, where
$\Delta_i f=f_{i=1}-f_{i=0}$.
Counting the mass lost inside the star and the hits on refusals gives
\begin{equation}\label{base:mass}
 E=\sum_{J\ne\varnothing}\rho^{|J|}\E C_J,\qquad
 \E D\le rE,\qquad q^{r-1}\E C_{\{i\}}\le b_0(1-x_i).
\end{equation}
Here $D=\sum_i C_{\{i\}}$. In particular $E=0$ gives the star
in both sections. Put
\[
 \alpha=(\rho-\rho^2)/2,\qquad \beta=(\rho+\rho^2)/2.
\]
Since $UR=0$ and $K+\alpha\mathrm{Id}$ has norm $\beta$ on centred
functions, testing \eqref{base:re} against $U$ gives, for $E>0$,
\begin{equation}\label{base:cov}
 B\le (1+\alpha)\E R+
          \beta\sqrt{(1-E)\Var R/E}.
\end{equation}

\paragraph{A gap for $s\ge6$.}
If $0<E\le p$, put $y=E/p$, $m=\E R/y$, $n=\E R^2/y$.
By the arithmetic-geometric mean and $-m^2\le q^2 B^2-2qBm$,
\[
 B\le (1+\alpha)ym+\frac\beta2
 \left(B(1-yp)+\frac{n+y(q^2 B^2-2qBm)}{pB}\right).
\]
The right side increases strictly in $y$. Setting $y=1$ gives
\[
 Pm+Ln\ge qC,\quad P=(1-\rho^2)/2,\quad
 L=(1+\rho)^2/(4B),\quad C=PB+LB^2,
\]
strictly if $E<p$. But $P\phi(d)+L\phi(d)^2\le Cd$.
For $1\le d\le r$ each summand divided by $d$ is log convex, so
it suffices to use $1$ and $r$. At $r$ we need $P+L\le rC$.
Substitute for $r=5$, and for $r\ge6$ use $B> .3678$ and
$C=B(3+2\rho-\rho^2)/4$. Thus \eqref{base:mass} forces $E\ge p$.

\paragraph{Three planes for the bases.}
For $s=3,4,5$ and $E>0$ we claim
\begin{equation}\label{base:plane}
 a_*\sum_{i<r}x_i+(1-(r-1)a_*)x_r\le M_*,
 \qquad
 \begin{array}{c|rrrr}
 s&a_*&M_*&l&h\\\hline
 3&2/3&.75&1&1\\
 4&.32&.67&1.14&1.06\\
 5&.22&.672&1.75&1.16
 \end{array}
\end{equation}
At $s=3$ this also holds if $v$ has ordinary bias $p$ and the
ordinary transition, provided $\E f\ge a_0$. Indeed all three
relations in \eqref{base:mass} then hold with $\ge$ in the first.
On exterior success distribute the two marks to different rows.
At least one extension fails, giving \eqref{base:re} since $R=D/2$.

To prove \eqref{base:plane}, give the singleton failures the indicated
weights, and denote the mean of their weighted sum by $z$.
It is positive by \eqref{base:cov}. Write
$d=\E D/(rz)$, $t=\E R/z$ and $n=\E R^2/z$. Since $E\ge zd$,
\begin{align*}
 B &\le(1+\alpha)zt+\beta\sqrt{(1/d-z)(n-zt^2)}\\
   &\le(1+\alpha-\beta lh)zt+
      \tfrac\beta2\big((1/d-z)/l+l(n+zh^2)\big).
\end{align*}
The failures are nested. The triple $(d,t,n)$ is a convex combination
of
\[
 \frac{(k/r,Q^{r-k},Q^{2(r-k)})}{1-(r-k)a_*},\qquad 1\le k\le r,
\]
with weights proportional to $\PP(D=k)(1-(r-k)a_*)$.
The last upper bound is convex in the triple and affine in $z$.
At these displayed triples its value is less than $B$ at $z=0$
and at most $B$ at $z=q(1-M_*)$. For the latter substitution the
differences from $B$ are $3/64,0$ for $s=3$, greater than $.0006$
for $s=4$ and greater than $.00018$ for $s=5$.
Thus $z\ge q(1-M_*)$ and \eqref{base:mass} proves the claim.

\subsubsection{The remaining first projection}

Let $F$ stand for $f$ or $T$, with
$\E F=1-b_0(1+\eta)$. Mark any $j\ge1$ positives. Set
\[
 U=F_{\varnothing},\quad C_J=1-F_J,\quad
 D_0=\sum_{J\ne\varnothing}\rho^{|J|}C_J,\qquad
 W=\sum_{J\ne\varnothing}(\rho/Q)^{|J|} C_J.
\]
With $u=\E U$, $d=\E D_0$, $m=\E W$, $x_i=q\E\Delta_i F/b_0$,
$z=q^{r-j}$ and $M=Q^{-j}-1$, we have
\begin{equation}\label{base:tail1}
 u=1-z(1+\eta)+d,\quad
 d\le\sum_{J\ne\varnothing}|J|\rho^{|J|}\E C_J
 =pz\sum_{i\le j}(1+\eta-x_i),\quad
 m\le\frac{M}{q^{-j}-1}d.
\end{equation}
The first two formulas count refusals and hits on refusals.
The last follows by tilting the weights towards larger traces,
where the average refusal decreases.

\begin{lemma}\label{base:tail}
Write $\W(F)=\|\proj F\|_2^2$ for the squared norm of the first
projection. Put $A_j=1-Q^{r-1-j}$ and
\begin{align*}
 R_*&=\frac{(1+\rho^3)(u-m/2)^2-\rho^3u-A_j u
            -((1-\rho^2)m^2+\rho^2(1+\rho)M m)/4}{\rho-\rho^3},\\
 \epsilon_j&=\tfrac12\sum_{i=1}^j\binom ji
                \big((\rho/Q)^i/2-\rho^i\big)_+ .
\end{align*}
Then
\[
 \frac{\W(F)}{b_0^2}-\rho\sum_{i\le j} x_i^2
 \ge z^{-2}\big(\sqrt{(R_*)_+}-\epsilon_j\big)_+^2 .
\]
\end{lemma}
\begin{proof}
By Lemma~\ref{base:link}, averaging over all available marks gives
$K(U-W)\le A_j$ on $U>0$. With $F'=U-W/2$, self-adjointness gives
$\ip{F'}{KF'}\le A_j u+\ip W{KW}/4$.
Use $\E(F')^2\le u+M m/4$ and the lower multiplier $-\rho^3$
above degree one on the left. Use the upper centred multiplier
$\rho^2$ and $\E W^2\le M m$ on the right. This gives
$\W(F')\ge R_*$.
In passing to $U-D_0$, increasing a weight of $-C_J$ can only
increase the absolute values of the first coefficients by unateness.
Decreases cost in total at most $\epsilon_j$ in norm since every
$C_J$ has standard deviation at most $1/2$.
Finally the unmarked linear coefficients of $F$ are those of
$q^j(U-D_0)$, and each marked coefficient contributes
$b_0^2\rho x_i^2$ to $\W(F)$.
\end{proof}

\subsubsection{The same quadratic test for all row counts}\label{univ:sec}
We explain the common calculation behind Sections~\ref{app:fixed-3}, \ref{app:fixed-5} and~\ref{app:fixed-7}.
Take a unate $0\le T\le1$ on ordinary bits, with $KT\le A$ on
$T>0$. For $d_0>0$ put
\[
 U=\frac{A-KT}{\rho d_0},\qquad Y=TU,\qquad
 L=\proj(T/d_0),\qquad \mu=\E T,\qquad \alpha=\rho/d_0 .
\]
Thus $Y\ge0$. The multipliers of $U$ relative to $T/d_0$ are
$1$ on the linear part, $-\rho$ on the quadratic part, and in
$[-\rho,\rho^2]$ above the linear part. For any coordinate set
\[
 C_i=\E\Delta_i T/d_0,\qquad
 g_i=Q\E[(\Delta_i T)U_1]/C_i
\]
with $g_i=0$ at $C_i=0$. We have
\begin{equation}\label{baseq:der}
 \E\Delta_i Y=(A+g_i) C_i .
\end{equation}
Indeed, with $K'$ acting off $i$,
$\Delta_i U=K'(\Delta_i T)/d_0$ and
$K'T_0=A-\rho d_0 U_1$. Apply self-adjointness to
$\E[T_0\Delta_i U]$ and add $\E[(\Delta_i T)U_1]$.
On positives $g_i\ge0$.

The idea is to compare squares on the accepted and rejected
rows. The quadratic part of $U$ would require information on the
quadratic coefficients of $T$. We cancel it by choosing the slope
of a second square.

\begin{lemma}\label{univ:square}
Let $S,D,I$ be centred linear forms. Set
$P=jS^2+D+u$, $P'=wS+h$, $j>0$, and
$\beta=w^2/(2j)-\alpha$. For any real $c$ define
\[
 \mathcal R=(U+P)^2+T(\beta^2+(P')^2-2\beta P)-2Y(c+I).
\]
If $t^2+\sigma^2=1$, then
\begin{align}
 \mathcal R={}&(1-T)(U+P)^2
 +T\big((P-\beta+tU)^2+(P'-\sigma U)^2\big)\notag\\
 &+2Y\big((1-t)P+t\beta+\sigma P'-c-I\big).\label{univ:pt}
\end{align}
Moreover
\begin{align}
 \E\mathcal R={}&\E U^2+2u\E U+u^2+\mu(\beta^2+h^2-2\beta u)
       -2c\E Y-2\ip YI\notag\\
 &+\|D\|^2+2(1-d_0\beta)\ip LD+2d_0 wh\ip LS
      +2j(\E U+\alpha\mu+u)\|S\|^2\notag\\
 &+2j\ip{(1+\rho)L+D}{S^2}+j^2\E S^4.\label{univ:avg}
\end{align}
\end{lemma}
\begin{proof}
The first identity is pointwise expansion. For the second,
the terms multiplying $2j S^2$ from $U,T$ give $U+\alpha T$.
Its quadratic part vanishes and its linear part is $(1+\rho)L$.
This proves \eqref{univ:avg}, since $S^2$ has degree at most two.
\end{proof}

We always choose $c+I$ so the last bracket in \eqref{univ:pt}
is a nonnegative multiple of $(S-z)^2$. For \eqref{univ:avg}
use \eqref{baseq:der} and, for linear forms with coefficients
$s_i,d_i$ on $\xi_i-p$, the elementary identities
\[
 \ip{D}{S^2}=pq(q-p)\sum_i d_i s_i^2,\qquad
 \E S^4=3\|S\|^4+pq(1-6pq)\sum_i s_i^4.
\]

\subsection[The three bases]{Three, four and five rows}\label{app:fixed-3}
\noindent\emph{One quadratic inequality for the first induction steps}\par

\begin{theorem}\label{baseq:main}
For $s=3,4,5$ the assertion $S_s$ holds, including stability.
\end{theorem}
We argue by induction from $S_2$. Use the notation and hypotheses
of Section~\ref{app:fixed-2}. Work at limiting equality
$\E f=a_0$, with $\liminf\E H>0$ and positive limiting mean of $f$
on avoiding the first $r$ positives. We show this is impossible.
The reduction is given in Proposition~\ref{n1:prop:induct}.
We take convergent
subsequences for the moments used below. Fixed moments of the linear
forms are uniformly bounded by expansion and Bessel's inequality.
Thus $o(1)$ errors multiplying sums of squared coefficients disappear.

\subsubsection{The score and its first projection}

Put $e=\E V$, $t=1-e>0$. Then $\E(1-G)=b_0t$, $\E H=a_0t$.
Our score is $T=AG+BH$. The only change of score will be at $s=3$,
$e\le .18$, where we use the indicator with sections $G,H$ on
one additional \emph{ordinary} bit. In this case use $T$ for that
indicator throughout the quadratic inequality. In either version
put
\[
 U=(A-KT)/\rho,\quad Y=TU,\quad m=\E Y,\qquad
 a=\E T,\quad c=\E U=(A-a)/\rho,\quad v=\Var T.
\]
We have $U\ge0$ on $T>0$ by Lemma~\ref{base:link} or, for the
indicator, since at most one of the other two rows can succeed.
Write $L=L_++L_-$ for the linear projection of $T$, split by signs,
and $x=\E L_+^2$, $z=\E L_-^2$, $w=x+z$. The multipliers of $K$
from degree two onwards belong to $[-\rho^3,\rho^2]$. Hence
\begin{align}
 ac+w-\rho(v-w)&\le m\le ac+w+\rho^2(v-w),\label{baseq:spectral}\\
 \E U^2&\le c^2+Q(aA-a^2-\rho m)+\rho^3v+
 (1+\rho-\rho^2-\rho^3)w.\label{baseq:Usq}
\end{align}
The second bound uses the chord of the square on that interval.

\paragraph{The three-valued score.}
Here, with $\delta=B-b_0$,
\[
 a=A+\delta t,\qquad v=(a_0b_0+\delta^2 e)t.
\]
Write $y,u_0,v_0$ for the probabilities of $DH,DV,HV$ on two
ordered rows, where $D=1-G$. With $i$ rows in $D$ and $j$ in $H$
we have $(i-1)j\le(s-2)i(i-1)/2$ since $i=0$ forces $j=0$.
On averaging and applying Lemma~\ref{base:link} on $H,V$, respectively,
we obtain, with $\chi=(s-2)/s$,
\[
 y\le\chi(b_0t-u_0)+2\rho a_0t/s,\qquad
 y\ge B a_0t-\lambda_0 v_0,\qquad u_0\ge B(u_0+v_0).
\]
Also $(1-\rho^2)et\le J=u_0+v_0=e-\ip V{KV}\le(1+\rho)et$.
Consequently, with $D_0=\chi b_0-(B-2\rho/s)a_0$,
\begin{align}
 e&\le D_0/((\chi B-\lambda_0 A)(1-\rho^2)),\notag\\
 (1+\rho)A^2 et&\le m=\frac{y-B a_0t+A^2u_0+B^2v_0}{\rho}
 \le \frac{D_0t+(A-\chi)BJ}{\rho}.\label{baseq:m}
\end{align}
Indeed at fixed $J$ all three estimates use the endpoint $u_0=BJ$.
Together with \eqref{baseq:spectral} and $w\le v$, these give
\begin{equation}\label{baseq:range}
\begin{array}{c|c|cc}
 s & e\text{ at most}&\multicolumn{2}{c}{\text{lower and upper bounds on }X=w/t}\\\hline
 3 & .445 & .49 e & \min(.25,.198+.165 e)\\
 4 & .438 & .013+.46 e & .236\\
 5 & .493 & .014+.445 e & .242
\end{array}
\end{equation}
All comparisons after division by $t$ are affine. For instance
the lower bound on $X$ before rounding is
$((1+\rho)A^2e+\delta a/\rho-\rho^2v/t)/(1-\rho^2)$.
For $s=3,4$ use the upper bound on $m$ with $J\le(1+\rho)et$
and then the lower bound in \eqref{baseq:spectral}. The caps
$.25,.242$ for $s=3,5$ follow from $w\le v$.

\subsubsection{A common quadratic inequality}
Use Section~\ref{univ:sec} with $d_0=1$.
Write $\kappa=pq,\ c_i=|\E\Delta_i T|,\ w_i=\kappa c_i^2$ and
$y_i=\E\Delta_i V/\E\Delta_i T$. The $g_i$ are as in
\eqref{baseq:der}, with the signed derivative in the denominator.
Omit zero coefficients and omit $y_i$ in the indicator case.

Choose $-1<r_0<1$, $\lambda,b,\gamma>0$, $d,\tau,u,C$ real,
$\theta\ge0$. Put
\begin{align*}
 S&=s(L_++\gamma L_-),\quad W=s^2(x+\gamma^2z),\quad M=s(x+\gamma z),\\
 l&=1-r_0,\quad \sigma=\sqrt{1-r_0^2},\quad j=2\sqrt{\lambda b},\quad
 D'=2\lambda-\rho,\quad R=l(d+2b\tau)+\sigma j,\\
 h&=\big(C-l(u-b\tau^2)-r_0 D'\big)/\sigma,\quad
 P=bS^2+dS+u,\quad P'=jS+h,\\
 P_+&=2bs^2(1-2p)(1+\rho+sd),\qquad N_+=b^2s^4(1-6\kappa),\\
 P_-&=2bs^2\gamma^2(1-2p)(1+\rho+sd\gamma),\qquad
 N_-=\gamma^4 N_+.
\end{align*}
For the three-valued score define
\begin{align*}
 \omega&=Al,\quad u'=u-AC-\omega b\tau^2,\\
 K_*&=2b(u+A\rho)-
 \big(|d-AR+2\omega b\tau|-2\sqrt{b(1-\omega)u'}\big)_+^2,\\
 f_0&=u^2-2AD'u+A((D')^2+h^2),\qquad f_1=2d(u-AD')+2Ajh,\\
 f_*&=f_0-(f_1-\theta)^2/(4K_*).
\end{align*}
Require $R>0$, $\omega<1$, $u',K_*>0$. For the indicator take
$R>0$, $\theta=f_*=0$ and omit the last definitions and conditions.
Then
\begin{align}
 0\le{}&F-2lb\E[Y(S-\tau)^2]\notag\\
 &+\sum_{i\text{ pos}} w_i(P_+c_i+N_+c_i^2-2sR g_i-s\theta y_i)\notag\\
 &+\sum_{i\text{ neg}} w_i(-P_-c_i+N_-c_i^2-2sR\gamma g_i-s\gamma\theta y_i),\label{baseq:test}\\
 F={}&c^2+Q(aA-a^2-\rho m)+\rho^3v+(1+\rho-\rho^2-\rho^3)w\notag\\
 &+2(c+\rho a)(u+bW)+u^2+(2ub+d^2)W+3b^2W^2\notag\\
 &+((D')^2+h^2-4\lambda u)a-2Cm+2((1-D')d+jh-RA)M-e f_* .\notag
\end{align}

\begin{proof}
Take $P,P'$ as displayed above in Lemma~\ref{univ:square}
(our $b,j,D'$ are its $j,w,\beta$), with
$c+I=C+RS$ and $t=r_0$ in that lemma.
The last bracket of \eqref{univ:pt} is $lb(S-\tau)^2$.
We claim
\[
 \mathcal R\ge2lbY(S-\tau)^2+V(f_*+\theta S).
\]
Only the case $V=1$ of the three-valued score needs checking.
There the remainder before subtracting $f_*+\theta S$ is
\[
 f_0+f_1 S+\big(2b(u+A\rho)+(bS+d)^2\big)S^2+
 U^2+2U\big(b(1-\omega)S^2+(d-AR+2\omega b\tau)S+u'\big).
\]
Use $U\ge0$ and $b(1-\omega)S^2+u'\ge2\sqrt{b(1-\omega)u'}|S|$.
Completing the square first in $U$ and then in $S$ proves the bound.

Now apply \eqref{univ:avg} with $\|S\|^2=W$,
$\ip LS=M$ and $D=dS$, and use \eqref{baseq:Usq} and
\eqref{baseq:der}. The two last terms in \eqref{univ:avg}
give the $P_\pm,N_\pm$ terms and $3b^2W^2$.
\end{proof}

\subsubsection{One test at three rows}

Here $e\le.18$. Give the extra bit the ordinary bias and transition.
Then $a=(5+e)/9$, $v=a(1-a)$ and the largest decreasing coefficient
is $e$, since replacing this extra bit by any missing negative
preserves acceptance. Our exterior mass is still positive.
Use $\rho=1/2$ and define
\[
 w_-=(5e+e^2+36m)/27,\quad
 w_+=(3a^2-a+2m)/3,\qquad D_1=3(w_+-w).
\]
The spectral bounds \eqref{baseq:spectral} give $w_-\le w\le w_+$.

\paragraph{A cubic bound on each side.}
Let $h_0$ be the conditional probability that the other two rows fail.
The function $h_0$ is monotone in the same directions as $T$, since
adding a label to the first row removes it from a random other row.
Also $h_0-Y$ is the conditional probability of no success.
Its first projection is zero by symmetry, as the three centred
bits in each column sum to zero. The probability of one success
is $3m$, whence that of no success is $(1-e)/6-3m/2$.
Association conditional on one bit, with \eqref{baseq:der}, gives
for the largest positive coefficient $b_1$
\[
 (1+a/2)m-a(1-e)/6=\cov(T,h_0)\ge \kappa A b_1^2.
\]
This includes $b_1=0$. In particular
\[
 .07-.05e\le \frac{a(1-e)}{3(2+a)}\le m\le(1-e)/9,
 \qquad \kappa b_1^2\le2w/3.
\]
For the first comparison clear the denominator and use concavity
on $[0,.18]$. For the last use
$9\cov(T,h_0)\le3w_-$, verified at $m=(1-e)/9$ by the slopes.
If $b_2$ is the second positive coefficient,
\eqref{base:plane} gives $2b_1+b_2\le3/2$. Thus
\[
 \sum_{i\text{ pos}}w_i c_i\le H_0:=\min\{2(w-z)/3,\,w/2-z/6\}.
\]
Indeed $a+q b_1\le1$ by conditioning on a hit, so $b_1\le2/3$. For $z\le w/3$ use
$2wb_1/3+(w/3-z)b_2\le w/2-(3/2-2b_1)z$.

For a negative bit put $I_i=-\Delta_i T$,
$C_i=\ip{I_i}{K'I_i}$, $C_0=\kappa\sum_{i\text{ neg}}c_i C_i$,
$n=\sum_{i\text{ neg}} w_i c_i$. Since $U_0\ge0$ on $I_i=1$
and $U_1-U_0=-K'I_i$, we have $-2\sum_{i\text{ neg}}w_i g_i\le C_0$.
We claim
\[
 C_0\le\min\{(z+3n)/4,\ n+e D_1/2\}.
\]
The first bound uses the upper centred multiplier $1/4$.
For the second expand in orthonormal products of centred bits,
with coefficients $\widehat T(J)$. Then
\[
 C_0=\sum_{J\ne\varnothing}(-1/2)^{|J|-1}\widehat T(J)^2
                 \sum_{i\in J,\ i\text{ neg}} c_i,\qquad
 D_1=\sum_{|J|\ge2}\big(1-(-1/2)^{|J|-2}\big)\widehat T(J)^2.
\]
The singletons give $n$ and even terms in $C_0$ are nonpositive.
For odd $j\ge3$ use $j2^{1-j}\le (1+2^{2-j})/2$ and $c_i\le e$.

\paragraph{Substitution.}
In \eqref{baseq:test} discard the tangent saving and take
\[
 (r_0,\lambda,b,d,\tau,\gamma,u,C)
 =(-.351,.418,.07175,-.0507,2.153,1,.345,-.219).
\]
Write $P_0=P_+=P_-=.58027095$, $N_0=-N_+=-N_-=.1389976875$.
Squaring gives
\[
 |j-.34636108|,\quad |R-.67322720|,\quad |h+.12583532|<10^{-8}.
\] The term $F$ is at most
\[
 F_0=.012854-.150901e+e^2/24-.21525ew+.188m
                +1.2509791875w^2-.674225w .
\]
Use tangents to $-N_0 c_i^2$ at $1/2$ on positives and $.18$ on
negatives. Take the two bounds on $C_0$ with weights $1/5,4/5$,
use $R_0=.673228>R$, and insert $n\le ez$ with positive coefficient.
The resulting upper bound on the right of \eqref{baseq:test} is
\begin{align*}
 F_0+(P_0-N_0)H_0+N_0(w-z)/4+\tfrac65 R_0 eD_1
 +z\big(3R_0/20+.18^2N_0+e(2.85R_0-P_0-.36N_0)\big).
\end{align*}
A chord in $e$ suffices to remove $z$. For $z=0,w/3,w$
and all $0\le e\le .18$ the displayed expression is at most
\[
 .012854-.1509e+e^2/24+.188m+1.251w^2
 -(.4188+2.183e)w+2.424e w_+ .
\]
Indeed, collecting terms in $w$ after $D_1=3(w_+-w)$, their
coefficients are below $-.41883$ and $-.81182$ at the two
endpoints of $e$, respectively. Interpolate these coefficients and
use piecewise affinity in $z$.
Using a tangent and a chord of $e^2$, enlarge the interval for $w$ to
\[
 W_- = 4m/3+.1985e-.0012,\qquad W_+=2m/3+.12346+.08865e,
\]
and replace $w_+$ by $W_+$ above. Use the endpoints in $w$, then
$m=.07-.05e,(1-e)/9$ by successive convexity.
In these four quadratics put $e=.18y/(1+y)$ and multiply by
$1000(1+y)^2$. At the two lower endpoints the result is at most
$-1.9+.81y-.17y^2<0$. For the other three choices every coefficient
is below $-.17$. This includes the leading coefficients for $e=.18$
and completes the indicator case.

\subsubsection{Tests with the three-valued score}

All remaining cases use $T=AG+BH$. We now give the parameters of
\eqref{baseq:test}. The important distinction is whether $e$ itself
gives a saving at an increasing coordinate. When it does, we will use
only single-coordinate bounds. For smaller $e$ we use the estimates
on positive marks instead.

Restore $\alpha=(\rho-\rho^2)/2$ and $\beta=(\rho+\rho^2)/2$ and put $c_*=C+\alpha$. In rows 1--8 the interval is for $e$, and
$\gamma=1.04$ at three rows, $1.1$ otherwise. In rows 9--15 we have
$0\le e\le .16$, $\theta=0$, and the interval is for
$W_0=w/b_0^2$. These ranges suffice by \eqref{baseq:range}.
\[
\setlength{\arraycolsep}{3.8pt}
\begin{array}{cc|c|rrrrrrrr}
 &s&[e_L,e_R]&r_0&\lambda&b&d&\tau&u&c_*&\theta\\\hline
1&3&[.18,.24]&-.472&.4565&.06511&.0276&2.085&.3973&0&.02448\\
2&3&[.24,.31]&-.502&.4754&.06971&.0464&1.966&.4211&0&.02871\\
3&3&[.31,.445]&-.507&.5066&.06612&.0667&1.851&.4763&.116&.03085\\
4&4&[.16,.32]&-.539&.3612&.03694&.0363&2.742&.3764&0&.02531\\
5&4&[.32,.438]&-.554&.4488&.03467&.0736&2.218&.5245&.2561&.03034\\
6&5&[.16,.265]&-.544&.2993&.02225&.0253&3.485&.3447&0&.01096\\
7&5&[.265,.384]&-.547&.3195&.02726&.0351&2.835&.3743&.068&.02534\\
8&5&[.384,.493]&-.575&.4389&.02056&.0727&2.506&.5899&.3869&.03059\\
\hline
 &s&W_0&r_0&\lambda&b&d&\tau&u&c_*&\gamma\\\hline
9&4&[.07,.55]&-.475&.2345&.07054&-.0737&2.805&.1478&-.6&1.198\\
10&4&[.55,.9]&-.569&.3707&.03298&.0374&3.015&.3915&-.0474&1.272\\
11&4&[.9,1.45]&-.647&.4306&.02839&.0732&3.26&.4775&-.0453&1.274\\
12&5&[.07,.55]&-.498&.1884&.04604&-.0573&3.423&.1341&-.6&1.202\\
13&5&[.55,.83]&-.568&.3045&.02156&.0251&3.608&.3536&-.032&1.373\\
14&5&[.83,.94]&-.645&.3526&.02044&.0526&3.792&.4303&-.0357&1.36\\
15&5&[.94,1.45]&-.678&.3728&.01948&.0648&3.89&.4605&-.0347&1.33\\
\end{array}
\]
In these rows $\omega<.971$, $u'>.067$, $K_*>.020$, $R>.41$.
We give intermediate values with the final signs below.
All numerical parameters are rational. For checks involving square
roots, bracketing each by consecutive multiples of $10^{-8}$
by squaring suffices, carrying the endpoints through the formulas.

\paragraph{Decreasing coordinates.}

We bound the negative sum of \eqref{baseq:test} by $N(e)z$, using
the same argument throughout. Set $g=G_0-G_1$, $h'=H_0-H_1$.
These are disjoint indicators by insertion. Write $\zeta=\E g/c_i$.
Then
\[
 0\le\zeta\le1/A,\qquad y_i=(\zeta-1)/B,\qquad
 c_i\le\min(A,e/\ell(\zeta)),\qquad
 \ell(\zeta)=p/B+(q-pA/B)\zeta.
\]
Indeed $c_i=A\E g+B\E h'$ and $e\ge q\E g+p\E h'$.
On $h'=1$ we have $G_1=1$ so $U_1\ge0$. On $g=1$ we have $U_0\ge0$,
so $U_1\ge-K'(Ag+Bh')$. There we also have
$U_1\ge-(B/\rho)K'h'$. Indeed on the complementary labels off this
bit, $(G_0,H_1)$ is admissible for $r$ rows. A forbidden partition
could put the bit on the $H_1$-row and restore the fixed $G_0$-row.
Insertion holds by the original insertion condition. Thus
$K'(AG_0+BH_1)\le A$ by $S_{s-1}$.

Mix the two lower bounds with weight $\eta$ on the first. Put
\[
 \eta'=\eta+(1-\eta)/\rho,\quad Z'=A\eta g+B\eta'h',\qquad
 m_1=\eta'+(\eta-\eta')A\zeta,\quad
 m_2=A^2\eta^2\zeta+B(\eta')^2(1-A\zeta).
\]
Since $\E Z'=c_i m_1$ and $\E(Z')^2=c_i m_2$, we obtain
\[
 -g_i\le QA\ip g{K'Z'}/c_i
 \le QA\big((1-\rho^2)c_i\zeta m_1-\alpha A\eta\zeta+
                                         \beta\sqrt{\zeta m_2}\big).
\]
For the latter bound use the centred norm of $K'+\alpha\mathrm{Id}$
and
$\sqrt{(\zeta-c_i\zeta^2)(m_2-c_i m_1^2)}
 \le\sqrt{\zeta m_2}-c_i\zeta m_1$.

For $k>0$ and $\psi\ge0$ define
\begin{align*}
 J&=2sR\gamma QA,\quad n_-=\min(N_-,0),\qquad
 P'=P_--A\max(N_-,0)-2\psi n_-,\\
 H_k(\zeta)&=J\big(-\alpha A\eta\zeta+
               \beta(k\zeta+m_2/k)/2\big)
          -s\gamma\theta(\zeta-1)/B-n_-\psi^2,\\
 D(\zeta)&=J(1-\rho^2)\zeta m_1-P'.
\end{align*}
Use $n_- c_i^2\le n_-(2\psi c_i-\psi^2)$ and
$2\sqrt{\zeta m_2}\le k\zeta+m_2/k$.
The coefficient of $w_i$ in the negative sum is bounded by
$H_k(\zeta)+D(\zeta)c_i$. Before applying the square-root estimate
this is affine in $c_i$. Hence take $c_i=0,e/\ell(\zeta)$, and in
the second case take the endpoints $e_L,e_R$. We may use different
$k$ at the three points. Interpolate $N(e)$ linearly between
$N_L,N_R$. It suffices that
\begin{align}
 H_{k_0}(\zeta)&\le\min(N_L,N_R),\notag\\
 (N_i-H_{k_i}(\zeta))\ell(\zeta)-e_i D(\zeta)&\ge0
 \qquad(i=L,R).\label{baseq:negcheck}
\end{align}

In every row take $k_0$ to give equality at $\zeta=0$, namely
\[
 k_0=\frac{J\beta B(\eta')^2}
 {2(N_L-s\gamma\theta/B+n_-\psi^2)}.
\]
For rows 1--8 take $\eta=.7+.05s$, $\psi=1/5$ and $k_L=k_R=5/8$.
The last four columns are for the increasing coordinates.
\[
\begin{array}{c|rr|rrrr}
 &N_L&N_R&L&y_0&y_1&P_0\\\hline
1&.287&.2972&.447&.4002&.491&.2823\\
2&.3161&.3293&.83&.3305&.442&.2841\\
3&.3204&.374&.878&.3068&.37&.286\\
4&.3261&.4045&.404&.3109&.3552&.3479\\
5&.3804&.4751&1.513&.2052&.2421&.3553\\
6&.2627&.3898&.373&.254&.2742&.3302\\
7&.366&.4362&1.356&.1678&.1911&.3831\\
8&.4414&.5606&2.031&.1459&.1574&.424\\
\end{array}
\]
In \eqref{baseq:negcheck} the first comparison holds by affinity,
since $N_L\le N_R$, $k_0>0$ and $H_{k_0}(1/A)<N_L-.0002$.
The quadratics on the second
line have leading coefficient greater than $.056$ and discriminant
less than $-.00005$. To check, if $N_i-H_{k_i}=a'+b'\zeta$ and
$\ell=l_0+l_1\zeta$, the three coefficients in ascending order are
\[
 a'l_0+e_iP',\quad a'l_1+b'l_0-e_iJ(1-\rho^2)\eta',\quad
 b'l_1+e_iJ(1-\rho^2)(\eta'-\eta)A.
\]

For rows 9--15 put $\psi=0$ and $\nu=P'/J$. Use
\[
\begin{array}{c|rr|c|cc}
s&\eta&k_R&\nu&N_L/J&N_R/J\\\hline
4&.82&.58&[.56,.70]&.118&.268-2\nu/15\\
5&.865&.60&[.61,.69]&.0752&.23413-.132\nu
\end{array}
\]
The ranges of $\nu$ follow by substitution. Here $e_L=0$ and
$e_R=.16$, so the left endpoint is covered by the first comparison.
Divide by $J$ and check only the two endpoints of each interval
for $\nu$, by affinity. Again $N_L\le N_R$, $k_0>0$
and $H_{k_0}(1/A)<N_L-.0002J$. The four quadratics for $e_R$
have leading coefficient greater than $.057$ and discriminant
less than $-.00001$.

\paragraph{Increasing coordinates in rows 1--8.}

Write $H'=H_1-H_0$, $y=\E H'$, $v'=\E V_0$ and $d'=c_i$.
Then
\[
 y_i=(1-y/d')/A,\quad v'=e+(p/A)(y-d'),\qquad
 By\le d'\le By+A b_0(1-e_L)/q .
\]
For the last comparison use $\E\Delta_iG\le b_0t/q$.
On $H'=1$ we have $\Delta_i T\ge B$ and
$U_1\ge (A/Q)K'V_0$ by Lemma~\ref{base:link}. Thus
$d'g_i\ge AB\ip{H'}{K'V_0}$. For $L>0$ put
\[
 b'=\beta L/2,\quad c'=\alpha+\beta/(2L),\quad a'=1+b'+c'.
\]
The centred norm bound gives
\[
 \ip{H'}{K'V_0}\ge (1+\alpha)yv'-\alpha\E H'V_0
       -\tfrac\beta2\big(Ly(1-v')+v'(1-y)/L\big)
 \ge(a'y-c')v'-b'y .
\]
We used $\E H'V_0\le v'$. Write
\[
 u_0=d'-By,\quad U_*=A b_0(1-e_L)/q,\qquad k=s\theta/A,\quad\Lambda=2sRAB.
\]
Over $0\le u_0\le U_*$ let $y_*$ interpolate linearly between
$y_0,y_1$ from the table. Its slope lies in $[0,1/A]$.
To bound the positive sum in \eqref{baseq:test} by $P_0 x$
we prove
\begin{align}
 L_*&:=(P_++N_+d')(d')^2-(P_0+k)d'+ky
 \le\begin{cases}0&y\le y_*,\\
                 \Lambda q_*(y)&y\ge y_*,
    \end{cases}\label{baseq:envelope}\\
 q_*(y)&=(a'y-c')(e_L-pu_0/A+py)-b'y.\notag
\end{align}
The zero bound uses $g_i\ge0$ and the other uses the inner
product bound, since $a'y_*>c'$ as checked below.

At $u_0=0,U_*$ set $d_*=u_0+B y_*$ and
\begin{align*}
 D_0&=(P_0+k)d_*-(P_++N_+d_*)d_*^2-ky_*,\\
 D_1&=((2P_++3N_+d_*)d_*-(P_0+k))B+k-\Lambda q_*'(y_*),\\
 D_2&=\Lambda a'p-(P_++3\max(N_+,0)(u_0+B))B^2 .
\end{align*}
Direct substitution gives the following lower bounds.
\[
\setlength{\arraycolsep}{2pt}
\begin{array}{@{}cccccc@{}}
 q_*(y_*)&a'y_*-c'&P_++3\min(N_+,0)(u_0+B)&
 P_0+k-(P_++N_+u_0)u_0&D_2&D_0-(D_1)_+^2/(4D_2)\\\hline
 .000002&.035&.35&.17&.061&.000006
\end{array}
\]
By the third bound $L_*$ is convex. Below $y=y_*$ it is nonpositive
at all four vertices by the fourth and last bounds.
On the line, $q_*(y_*)$ is concave in $u_0$ by the slope condition,
so it is positive throughout. Above the line, fix $y$ and use
convexity of $L_*-\Lambda q_*(y)$ in $u_0$. It remains to check
$u_0=0,U_*$, where with $v=y-y_*\ge0$ we have
$L_*-\Lambda q_*(y)\le-D_0+D_1 v-D_2v^2\le0$.
This proves \eqref{baseq:envelope}.

\paragraph{Increasing coordinates in rows 9--15.}

There are $s=4,5$ rows in the matching problem and $e\le .16$.
Write
\[
 t_0=b_0/q,\qquad x_i=c_i/t_0\quad(i\text{ positive}),\qquad
 W_0=w/b_0^2,\qquad Z_0=z/b_0^2,\qquad n=s-2.
\]
We will need a bound on a cubic sum of these coefficients.
The inputs are two linear constraints on their first $n+1$ entries
and a truncation depending on $W_0$. Use the constants
\[
\begin{array}{c|rrrrrrr}
 s&a_*&M_1&C_{\max}&u_0&v_0&F_1&G_1\\\hline
 4&.32&.68&1.009&.558&.47&.55&1.5\\
 5&.22&.677&1.005&.53&.505&.842&2.2
\end{array}
\]
Let $S_0=\sum_{i\le n}x_i$. We claim
\begin{align}
 x_i&\le C_{\max},\quad
 a_*S_0+(1-na_*)x_{n+1}\le M_1,\quad
 S_0\le F_1+G_1W_0,\label{baseq:planes}\\
 c_i^2(c_i-2.5g_i)&\le t_0^3 X_i^3,\qquad
 X_i=\min(x_i,C_1),\qquad C_1=\min(C_{\max},u_0+v_0W_0).
 \label{baseq:clip}
\end{align}

\subparagraph{The linear constraints.}
The coefficients $x_i$ exceed their counterparts for $f$ by at
most $\delta e/b_0$, since $T$ is the average of $f$ over the
extra bit minus $\delta V$ and $\E\Delta_i V\ge-e/q$.
Now $1+\delta e/b_0\le C_{\max}$, giving the first two bounds
by \eqref{base:plane}.

Apply Lemma~\ref{base:tail} to $T$ with $j=n$, $z=q$.
In its notation $\eta=\delta e/b_0$, $A_j=0$,
$d\le pq(n C_{\max}-S_0)$.
Let $R_1(d)$ be $R_*$ there with the substitutions
\[
 u=p-q(C_{\max}-1)+d,\qquad
 m=\frac{Q^{-n}-1}{q^{-n}-1}d .
\]
These decrease the bound, since the expression increases with $u$
and decreases with $m$ on this range. In fact $u-m/2\ge p-.009 q$.
The concave quadratic $R_1(d)$ is less than $.45^2$ by completing
the square. By Cauchy--Schwarz on the marked coefficients,
\[
 W_0\ge\frac{\rho S_0^2}n+
       \frac{R_1(d)-.9\epsilon_n}{q^2}.
\]
The right side times $G_1$, plus $F_1-S_0$, is positive.
It suffices by concavity to put $d=0,pq(n C_{\max}-S_0)$.
The two resulting quadratics in $S_0$ have leading coefficients
greater than $.03$ and discriminants less than $-.0005$ for
each $s$. For example at $s=4$ and the second endpoint the
coefficients in increasing order are $.274466,-.297293,.081050$
within $10^{-6}$. This proves \eqref{baseq:planes}.

\subparagraph{Truncation.}
At an increasing coordinate with $c_i=y$ write $m_0=\E T_0=a-py$.
The functions $T_1$ and $K'T_0$ have opposite directions of monotonicity,
so $\ip{T_1}{K'T_0}\le m_0(m_0+y)$.
By unateness, the linear coefficients of the two sections have
the same weak signs. Hence $\W(T_0)\le(w-\kappa y^2)/q^2$ and
\[
 \ip{T_0}{K'T_0}\ge m_0^2-\rho^3/4-(\rho-\rho^3)(w-\kappa y^2)/q^2 .
\]
Subtract and use $m_0\le a_0-py$ to obtain
\[
 y g_i\ge (Q/\rho)D(y),\qquad
 D(y)=(p+\rho^2-\rho^4)y^2-\delta y-\rho^3/4-(\rho-\rho^3)w/q^2.
\]
At $y=t_0(u_0+v_0W_0)$ this is a quadratic in $W_0$ of positive
leading coefficient and discriminant less than $- .000006$.
From there $y^3-2.5(Q/\rho)yD(y)$ decreases, since
$2.5(Q/\rho)(2(p+\rho^2-\rho^4)-\delta/(t_0u_0))>3$.
This and $g_i\ge0$ prove \eqref{baseq:clip}.

\subparagraph{The contribution of the increasing coordinates.}
Write $v'=W_0,\ z'=Z_0$ and use $C,S$ locally as upper
bounds on $X_1,\sum_{i\le n} X_i$, respectively. Take
\[
 (C,S)=
 \begin{cases}
 (C_{\max},n C_{\max}), &\text{rows 11 and 15},\\
 (u_0+v_0v',F_1+G_1v'), &\text{otherwise}.
 \end{cases}
\]
Put
\[
 M_0=t_0 C_{\max},\quad A_1=P_++\max(N_+,0)M_0+1.6t_0\min(N_+,0),
 \quad A_2=-(.8 t_0)^2\min(N_+,0).
\]
Using a tangent for $N_+<0$ gives $P_+c_i+N_+c_i^2\le A_1 c_i+A_2$.
Write $D=2lb s^2$, $L=A_1 t_0$ and $\mathcal H=\rho\sum_{\rm pos}X_i^3$.
For any $0\le u_*\le \rho X_1^2$, the positive sum including
the tangent term in \eqref{baseq:test} is at most
\begin{equation}\label{baseq:pos}
 A_2(w-z)+b_0^2\big(L\mathcal H-D u_*(m-pAM_0)\big).
\end{equation}
Indeed $Y$ increases on positives since $U_1-U_0=K'\Delta_i T\ge0$.
Condition off the first positive, retaining the weight $Y_0$,
and put $g_1=0$ if $c_1=0$.
The variance of the linear form in \eqref{baseq:test} gives
\[
 \E[Y(s(L_++\gamma L_-)-\tau)^2]
 \ge s^2\kappa c_1^2\E Y_0
 \ge s^2 b_0^2u_*\big(m-p c_1(A+g_1)\big)
\]
by \eqref{baseq:der}. Bound $c_1$ in parentheses by $M_0$.
The loss in $g_1$ is absorbed since $2sR-D p M_0>3.7 A_1>0$.
Now apply \eqref{baseq:clip}.

In \eqref{baseq:test} with \eqref{baseq:pos} the coefficient
of $m$ is $-2c_*-Db_0^2 u_*\ge0$, even at $u_*=\rho C^2$,
by substitution at the right endpoint. Thus put
$m=ac+\rho^2v+(1-\rho^2)w$ and write $g=D(m-pAM_0)$.
For rows 9 and 12 take $u_*=0$ and $\mathcal H=C(v'-z')$
as an upper bound, using $z'=0,v'$ by convexity.

\subparagraph{Two endpoints for the cubic.}
In the remaining rows put $V_1=\rho\sum_{i\le n}X_i^2$,
$y=X_{n+1}$ and $y_*=(M_1-a_*S)/(1-na_*)$. Then
\[
 0\le y_*\le M_1,\qquad v'\ge Q C^2
\]
by endpoint substitution. Use $z'=0,v'-V_1$ by convexity.
Indeed we have the affine bound
\[
 \mathcal H\le y(v'-z'-V_1)+\rho\sum_{i\le n}X_i^3.
\]
The tail coefficients are at most $y$ up to a vanishing error.
Fix $v'$ and the first $n+1$ clipped coefficients. Interpolate
the two choices of $u_*$ linearly in $z'$. The only nonlinear
term left in $z'$ is a convex square, so enlarging the interval
to both endpoints is legitimate even if they are infeasible.

At $z'=0$ use $u_*=\rho X_1^2$ if $g\ge0$, and zero otherwise.
By \eqref{baseq:planes} the expression $L\mathcal H-gu_*$ is
at most
\[
 Lyv'+\rho X_1^2\Big(L\min\big(S-ny,(M_1-y)/a_*\big)-g_+\Big).
\]
Here the minimum bounds $\sum_{i\le n}(X_i-y)$. Let $J_1,J_2$
be the affine chords of $\rho C^2,\rho CS$ on the row interval.
Both are upper bounds. Replace $\rho X_1^2$ by $0$ or $J_1$.
The resulting functions increase up to $y_*$ since $nJ_1\le v'$
by endpoint comparison,
and are affine thereafter. Since $g_+\ge g$, it suffices to take the larger of
\[
 LM_1v',\qquad Ly_*v'+J_1\big(L(S-ny_*)-g\big).
\]
At $z'=v'-V_1$ use $u_*=V_1/n$, giving the bound
$V_1(LC-g/n)$. Here we use $V_1=0,J_2$ by convexity since
$V_1\le\rho CS$.

\subsubsection{The final signs}

In rows 1--8 discard the tangent term, using $P_0 x+N(e)z$
for the two sums. Take $\xi=2/3$ in rows 3, 5 and 8 and
$\xi=0$ otherwise. Put $m=m_0+m_1 w$, where
\[
 m_0=(1-\xi)(ac-\rho v)+\xi(1+\rho)A^2et,\qquad
 m_1=(1-\xi)(1+\rho).
\]
This is allowed by \eqref{baseq:spectral}, \eqref{baseq:m} since
the coefficient of $m$ is $-2c_*\le0$. Take $X_-,X_+$ from
\eqref{baseq:range}, at $e_L$ for the lower bound and $e_R$ for
the upper. At fixed $X=w/t$ and $Z=z/t$, $(F+P_0 x+N(e)z)/t$
is convex in $e$, since the numerator is quadratic in $t$
with constant term $f_0-f_*\ge0$. At fixed $e$ it is convex in
$X,Z$. Thus use $e=e_L,e_R$, $w=t X_-,t X_+$ and $z=0,w$.

In rows 9--15 use $m_0=ac+\rho^2v,\ m_1=1-\rho^2$ and
add \eqref{baseq:pos} and $N(e)z$ to $F$.
At fixed $v'$ the coefficient of $e^2$ in each resulting bound is
\[
 \delta^2\big(\rho^{-2}-Q-\rho^3+
                   (2c_*+Db_0^2 u_*)(\rho^{-1}+\rho^2)\big)>0 .
\]
Thus take $e=0,.16$. At fixed $e$ each bound is convex in $v'$.
Only the bounds with $J_1,J_2$ need checking. For rows 11 and 15
these are constants. For the other rows using the chords,
write dots for slopes in $v'$. In the bound with $J_1$ the
quadratic coefficient divided by $b_0^2$ is
\[
 3b^2s^4 b_0^2 + L\dot y_*+
 \dot J_1\big(L(G_1-n\dot y_*)-D m_1 b_0^2\big)>.007 .
\]
For $J_2$ use $\dot J_2\ge0$ and
$Lv_0-Dm_1 b_0^2/n>.06$.
Thus use the endpoints of each $v'$ interval.

For clarity, put
\begin{align*}
 H_0&=c^2+Q(aA-a^2)+\rho^3v+2(c+\rho a)u+u^2\\
    &\qquad +((D')^2+h^2-4\lambda u)a-e f_*-2c_*m_0,\\
 U_1&=s^2\big(2(c+\rho a)b+2ub+d^2\big),\qquad
 U_2=2s\big((1-D')d+jh-RA\big),\\
 H_1&=1+\rho-\rho^2-\rho^3+U_1+U_2-2c_*m_1,\\
 H_2&=N(e)+(\gamma^2-1)U_1+(\gamma-1)U_2 .
\end{align*}
To
\[
 H_0+w H_1+z H_2+3b^2s^4(w+(\gamma^2-1)z)^2
\]
add $P_0(w-z)$ in rows 1--8, and the bound in
\eqref{baseq:pos} otherwise.
The first three columns below give intermediate values within
$10^{-6}$. The last two bound the result multiplied by
$1000/t$ in rows 1--8 and $1000$ otherwise, at the left and
right endpoints of $e$.
\[
\begin{array}{c|rrr|rr}
 &R&h&f_*&e_L&e_R\\\hline
1&.744268&-.111438&.077104&-.6&-.6\\
2&.796279&-.146256&.088919&-.8&-.8\\
3&.784902&-.145247&.116869&-.7&-.7\\
4&.562225&-.063217&.059702&-.5&-.5\\
5&.561069&-.111025&.125317&-.3&-.2\\
6&.415458&-.022753&.049647&-.3&-.3\\
7&.449661&-.063394&.053939&-.2&-.1\\
8&.43224&-.087511&.149616&-.3&-.2\\
9&.701351&-.052312&.007381&-8.9&-3.5\\
10&.552558&-.085373&.071814&-1&-1\\
11&.594035&-.136913&.112854&-1.5&-1.3\\
12&.547846&-.026976&.006187&-9.7&-4.6\\
13&.416673&-.043992&.053874&-.3&-.3\\
14&.47128&-.078782&.082009&-.3&-.2\\
15&.488324&-.095941&.095342&-.7&-.5\\
\end{array}
\]
For example, in row 1 at $e=.18$ the values of $H_0,H_1,H_2$
are $.013607,-.55575,.248282$ within $10^{-6}$.
Use $w=.82X$ with $X=.0882,.2376$ and $P_0=.2823$.
All signs contradict \eqref{baseq:test}. This proves
Theorem~\ref{baseq:main}.

\subsection{One negative coordinate}\label{app:fixed-4}
\noindent\emph{Combining the two changes in the complementary inequalities}\par
Use the two-family formulation $S_s$ of
Section~\ref{app:fixed-1}.
Put
\[
 p=1/s,\, q=1-p,\, \rho=p/q,\, S=1+\rho,\, Q=1-\rho,\qquad
 b=q^{s-1},\, B=Q^{s-2},\, a=1-b,\, A=1-B .
\]
\begin{theorem}\label{n10:cap:main}
Fix $s\ge6$ and assume $S_{s-1}$. For a sequence of admissible
pairs $H\subseteq G$ with $a\E G+b\E H\to a$ and $\liminf\E H>0$,
one has $\limsup\E(G-H)<.365$.
\end{theorem}
We shift the negatives. All tests apply to the finite pairs.
We pass to subsequences and use limiting values for the bounded
scalar quantities, putting
\[
 V=G-H,\quad m=\E V,\quad t=1-m,\quad h=\E H=at,\quad
 \E G=1-bt.
\]

\subsubsection{The row inequalities}
Let $K$ average a second row given the first in a uniform independent
$s$-colouring. Put
\[
 f=AG+BH,\quad \mu=\E f=A+(B-b)t,\quad
 U=(A-Kf)/\rho,\quad k=A/Q .
\]
The basic inequalities are
\begin{equation}\label{n10:cap:link}
 U\ge0\quad\text{on }G,\qquad U\ge k K V\quad\text{on }H .
\end{equation}
This is Lemma~\ref{base:link}.

Write $M=\E(fU)$. The degree-$j$ multiplier of $K$ is $(-\rho)^j$, so
\begin{equation}\label{n10:cap:coarse}
 S A^2 mt\le M\le R:=\Var f-\mu(B-b)t/\rho
 =t\big(ab+(B-b)^2m-\mu(B-b)/\rho\big).
\end{equation}
For the left inequality use \eqref{n10:cap:link} on $H$ and $U\ge0$
on $V$ to get
\[
 M\ge k\ip H{K V}+\rho k\ip VU
   = kA\ip V{K(1-V)}\ge kA(1-\rho^2)mt.
\]
In particular $m<2/3$ since $R\le abt$, $SA^2>.39$
by $A\ge.632-.209\rho$, and $t>0$.
The elementary bounds on the weights are collected below.

\subsubsection{A single section}
Fix the hardest negative $i$, adding a dummy if necessary.
Off $i$ write $K'$ for the row operator and put
\[
 E=H_1\subseteq F=H_0\subseteq G_1\subseteq G_0,\qquad
 D=F-E,\quad W=G_1-F,\quad I=G_0-G_1 .
\]
We use $E,D,W,I$ also for their disjoint indicators. Define
\[
 Z=q(AI+BD),\qquad X=Z+W,\qquad J=I+SW .
\]
The gain $\rho SQ\Var Z$ in the next estimate will absorb the
covariance term involving $F$ and $X$. We have
\begin{equation}\label{n10:cap:group}
 \ip F{K'X}+k\ip E{K'J}\le M\le R-\rho SQ\Var Z.
\end{equation}
Indeed the upper bound in \eqref{n10:cap:coarse} loses at least
$1-\rho^2=SQ$ times the squared norm above degree one.
The part containing $i$ there has squared norm $\rho\Var Z$ since
$f_0-f_1=SZ$.

For the lower bound, $U_0=U_1+S K' Z$ and $\rho U_1=A-K'(AG_0+BF)$.
On $F$, the complement off $i$ admits no partition into $s-1$
members of $G_0$ with one in $G_1$. Otherwise put $i$ there.
As $G_1$ has the insertion property into $G_0$ by shifting,
$S_{s-1}$ gives $U_1\ge(B/\rho)K'W$. On $E$ there is no such
partition even into $G_0$ alone, giving the stronger
$U_1\ge kK'I+(B/\rho)K'W$ by the proof of \eqref{n10:cap:link}.
On $D$ keep $qU_0$ in $M$ and on $E$ keep $U_1+K' Z$.
This proves \eqref{n10:cap:group} since $qB/\rho\ge1$,
$B/\rho\ge1+Sk$ by $B\ge .36787+.18\rho$ and $k<.8$.

Suppose $.365\le m\le2/3$. Write
\[
 e=\E E,\quad l=h-e,\quad u=\E F=h+\rho l,\quad
 y=m-\rho l,\quad w=\E W,\quad x=Bl+Ay .
\]
Thus $\E D=Sl$, $\E I=S(y-w)$, $\E X=x+Bw$, $\E J=Sy$.
Set $\ell=\rho Q/2$, $\epsilon=\rho S/2$, $\lambda=.47$. The norm
of $K'+\ell\mathrm{Id}$ on centred functions is at most $\epsilon$.
By Cauchy--Schwarz and the arithmetic-geometric mean,
\begin{align*}
 \ip F{K'X}&\ge(1+\ell)u(x+Bw)-\ell Bl-\rho SQ\Var X-\rho S/(64Q),\\
 \ip E{K'J}&\ge(1+\ell)eSy-\tfrac\epsilon2(e/\lambda+\lambda\Var J).
\end{align*}
Here $\E(FX)=Bl$, $\E(EJ)=0$, $\Var F\le1/4$ and
$\Var E\le e$. The variance costs simplify since
\[
 \Var X-\Var Z=w(1-2x+(2A-1)w)\le w(1-2Bl-y)\le wt,
 \qquad \Var J\le1/4+\rho Sw .
\]
Indeed $w\le y$ and $\E J^2=S(y+\rho w)$. All $w$ terms can
be discarded together, since
$uB\ge atB>.21t$ whereas
$\rho SQt+\epsilon k\lambda \rho S/2<.21t$ by $t\ge1/3$, $k<.8$.

\paragraph{The remaining quadratic.}
Use $R\le R_0=tb(a-.48A\rho)$ by $(B-b)/\rho\ge.48b\rho$ and $\rho m\le t$.
Multiplying by $Q$ gives
\begin{align*}
 0\ge\Phi={}&(1+\ell)(Q u x + A S e y)-Q\ell Bl-Q R_0-\rho S/64
        -\epsilon A\big(e/(2\lambda)+\lambda/8\big).
\end{align*}
This is convex in $e$. At $e=0$ its value is concave and
its derivative is affine in $m$, the latter given by
\[
 (1+\ell)\big(-Q\rho x-QS h(B-A\rho)+A S y\big)
    +Q\ell B-\epsilon A/(2\lambda).
\]
Both are positive at $m=.365,2/3$, so $\Phi>0$ throughout,
a contradiction.

For the arithmetic here and below put $v=5\rho$, $Y=v(1-v)$.
Write $P=L_P+YP_*$, with $L_P$ linear between endpoint values
$P_0,P_1$. Use the weight bounds below, the displayed order
of factors and the product rule
\[
 (P H)_*=P_* L_H+H_* L_P+YP_*H_*-(P_1-P_0)(H_1-H_0)
\]
with $0\le Y\le1/4$ and $L_P$ between the endpoint bounds.
At $m=.365$, the endpoints and remainder for the value of
$\Phi$ at zero exceed $.0042,.00004,.00024$, and those for
the derivative exceed $.083,.00082,.0033$, respectively.
At $m=2/3$ all six exceed $.003$.
This proves Theorem~\ref{n10:cap:main}.
\subsubsection{Bounds on the weights}\label{n10:cap:ages}
The following single series calculation supplies the bounds for the
rest of the proof. We write $\rho$ for the reciprocal of $s-1$.
On $0\le\rho\le1/5$ let $x=5\rho$, $Y=x(1-x)$. The first
two columns enclose the end values of $P$, and the last column
encloses the remainder $(P-L_P)/Y$ after subtracting their chord.
The notation $b_0,b_1$ in Section~\ref{app:fixed-6} means the resulting lower
and upper polynomials for $b$, and similarly for the other rows.
\[
\begin{array}{c|ccc}
 P&P(0)&P(1/5)&(P-L_P)/Y\\\hline
 b&1/\mathrm e&( .40187,.40189)&(.0025,.0028)\\
 B&1/\mathrm e&( .40959,.40961)&(-.0059,-.0048)\\
 \alpha=\rho/b&0&.497664&(.038,.047)\\
 \gamma=(B/b-1)/\rho&0&.09607936&(.001,.0042)
\end{array}
\]
For $b,B$ enclose the left endpoint by $.367879,.367880$.
Write $b_-,b_+$ for $b_0,b_1$ when another use of the subscripts
would be ambiguous.

For the verification use $.36787944<1/\mathrm e<.36787945$ by
summing the exponential series. The coefficients at $\rho^k$,
$k\ge1$, of $\log b,\log B$ are $(-1)^{k-1}/(k+1),1/(k(k+1))$.
These, their negatives and their differences have absolute value
at most $1/k$. Exponentiating the majorant gives $(1-\rho)^{-1}$,
so the coefficients of
$\mathrm e b,\mathrm e B,\alpha/\mathrm e,\gamma$ are bounded
in absolute value by one. Positivity for $\log B+1$ also gives
$B\ge(1+\rho/2)/\mathrm e> .36787+.18\rho$. For convenience the coefficients from
degree zero through seven of the first and last are
\begin{align*}
 &\left(1,\tfrac12,-\tfrac5{24},\tfrac5{48},-\tfrac{337}{5760},
 \tfrac{137}{3840},-\tfrac{67177}{2903040},\tfrac{18289}{1161216}\right),\\
 &\left(0,\tfrac12,-\tfrac16,\tfrac38,-\tfrac{13}{60},
 \tfrac{47}{144},-\tfrac{397}{1680},\tfrac{581}{1920}\right).
\end{align*}
Use $n[\rho^n]e^f=\sum_{j=1}^n j[\rho^j]f\,[\rho^{n-j}]e^f$.
If $P=\sum a_k\rho^k$ after scaling as above, the chord remainder is
\[
 -\sum_{k\ge2}5^{-k}a_k(1+x+\dots+x^{k-2}).
\]
The tail from $k=8$ costs less than $.000024$ before undoing
the scaling. The sums through $k=7$ for $b,\gamma$ decrease in
$x$. Pair $k=3,4$ and $k=5,6$, using
$(\sum_{i=0}^{j+1}x^i)'\le3(\sum_{i=0}^{j}x^i)'$ for $j\ge1$.
Their endpoint ranges after scaling are $(.002541,.002790)$
and $(.00134,.00393)$, so $.0025<b_*<.0028$ and
$.001<\gamma_*<.0042$. The two other rows follow from
\[
 \alpha_*=\alpha(1/5)(\Delta b-xb_*)/b,\qquad
 B_*=(1+\rho\gamma)b_*-c b(1/5)+x(\gamma_* L_b/5-c\Delta b),
\]
where $c=.09607936/5$, $\Delta b=b(1/5)-b(0)$ and the last
parenthesis is negative. Here a subscript $*$ means the remainder
in the table.

In Section~\ref{app:fixed-7} we will also use
\begin{equation}\label{uniform:approx}
 \tfrac12-\rho/6+.33\rho^2\ \le\ \gamma/\rho\ \le\
 \tfrac12-\rho/6+.375\rho^2-.15\rho^3 .
\end{equation}
Indeed in the series for $\gamma$ the tail from degree five is
between $0$ and $47\rho^5/144$, by the next two coefficients and
a bound $\rho^8/(1-\rho)$ on the rest. In particular
$.48\rho\le\gamma\le\rho/2$, using the chord for the lower bound.

\subsection{Two changes at one coordinate}\label{app:fixed-5}
\noindent\emph{The intermediate range and the upper bound on first-level mass}\par
\subsubsection{Normalization and statement}
Assume $s\ge6$ and $S_{s-1}$. Use the admissible pairs of
\hyperref[app:fixed-4]{\emph{One negative coordinate}}, with the negatives
shifted, at limiting equality $a\E G+b\E H\to a$. As there, we
work with limiting scalar values. Write
\[
 p=1/s,\, q=1-p,\, \rho=p/q,\, S=1+\rho,\, Q=1-\rho,
 \, b=q^{s-1},\, B=Q^{s-2},\, a=1-b,\, A=1-B,
\]
\[
 V=G-H,\quad m=\E V,\quad t=1-m,\quad \E H=at,\quad \E G=1-bt,
 \quad f=AG+BH.
\]
Normalize the first projection by $b$ and set
\[
 P=B/b,\quad \delta=P-1,\quad \gamma=\delta/\rho,\quad
 \alpha=\rho/b,\quad G_*=\gamma t,\quad \mu=\E f=A+b\delta t,
\]
\[
 \nu=\Var(f/b)=(a/b+\delta^2m)t,\qquad
 U=(A-Kf)/(\rho b),\qquad Y=fU .
\]
Thus $\E U=-G_*$. The row inequalities of Section~\ref{app:fixed-4} read
\begin{equation}\label{n11:cond}
 U\ge0\text{ on }G,\qquad U\ge\frac{A}{bQ}KV\text{ on }H.
\end{equation}
For centred bits $\chi_i=\xi_i-p$, put $\kappa=pq$,
$\Delta_i f=f_{i=1}-f_{i=0}$ and
\[
 c_i=\E\Delta_i f/b,\qquad w_i=\kappa c_i^2,\qquad
 L=\sum_i c_i\chi_i,\qquad v=\E L^2=\sum_i w_i\le\nu .
\]
\begin{theorem}\label{n11:th}
No limit $m$ belongs to $[.14,.365]$. If $0\le m\le.14$, then $v<1.08$.
\end{theorem}
Every fixed moment of $L$ is bounded at fixed $s$, by expanding
and discarding singleton factors. Coordinate estimates can first be
applied with the actual state masses and then passed to limits.
The strict scalar comparisons below have slack, uniform over all
coordinates. We keep the actual coordinate changes in these bounds,
so no $o(1)$ is divided by a vanishing change.

Write $\ell=\rho Q/2$, $\epsilon=\rho S/2$. On centred functions
$K+\ell\mathrm{Id}$ has norm at most $\epsilon$.
The higher multipliers of $U$ relative to $f/b$ are in
$[-\rho,\rho^2]$. Using the upper endpoint and the chord of the
square on this interval gives
\begin{align}
 \E Y&\le-\mu G_*+b(v+\rho^2(\nu-v)),\label{n11:spec}\\
 \E U^2&\le G_*^2+(1+\rho-\rho^2-\rho^3)v+\rho^3\nu
           -\alpha Q(\E Y+\mu G_*).\notag
\end{align}
For $c_i\ne0$ let
\[
 D=b|c_i|,\qquad
 g_i=Q\E[(\Delta_i f)U_{i=1}]/c_i,\qquad
 y_i=\E\Delta_i V/\E\Delta_i f .
\]
By \eqref{baseq:der} with $d_0=b$ and $T=f$ we have
\begin{equation}\label{n11:der}
 \E\Delta_iY=(A+g_i)c_i,\qquad
 \E[YL]=Av+\sum_i g_iw_i,\qquad \E[VL]=b\sum_i y_iw_i .
\end{equation}

\paragraph{Arithmetic convention.}
All decimals are rational. For estimates on $0\le x=5\rho\le1$
we use the chord and remainder rule of
\hyperref[app:fixed-4]{\emph{One negative coordinate}}. Thus an expression
is bounded by its two endpoints and an interval for the remainder
multiplying $x(1-x)$. Use the displayed order of factors, the
enclosures there for $b,B$, and for $\alpha,\gamma$ use their exact
right endpoints $.497664,.09607936$ with the stated remainder bounds.
This requires only linear interpolation and quadratic comparisons.

\subsubsection{An affine product}
We first bound $v$ throughout $0\le m\le.365$.
On a negative coordinate write $I=G_0-G_1$, $J=H_0-H_1$.
These indicators are disjoint since $G_1\ge H_0$.
Put $g=\E I$, $h=\E J$, $z=g/D$, so $D=Ag+Bh$ and $0\le z\le1/A$.
Since $qg+ph\le m$,
\begin{equation}\label{n11:neg}
 D\le\frac{mSB}{\rho+(SB-\rho)z},\qquad
 -g_i\le QA(1-\rho^2)Dz+k_0+k_1z,
\end{equation}
where $k_0=Q\epsilon B/2$ and
$k_1=QA((A-B/2)\epsilon-A\ell)$.
Indeed $U_1\ge0$ on $J$, and $U_1\ge-K'(AI+BJ)/b$ on $I$.
Apply the centred norm bound to $\ip I{K'(AI+BJ)}/D$.
For $C=B+A(A-B)z$ this gives
\[
 (1+\ell)Dz-\ell Az+\epsilon\sqrt{z(1-Dz)(C-D)}
 \le(1-\rho^2)Dz-\ell Az+\epsilon\sqrt{zC}.
\]
Here the first radical is at most $\sqrt{zC}-Dz$ by Cauchy--Schwarz.
Use the tangent $B/(2A)+(A-B/2)z$ to $\sqrt{zC}$ at $1/A$.
On positive coordinates $g_i\ge0$ by \eqref{n11:cond}.

We use
\[
 .48\rho\le\gamma\le\rho/2,\quad b\ge.36787+.17\rho,\quad
 a/b\le1.719-1.14\rho,\quad \nu\le(1.72-1.14\rho)t .
\]
For the third bound multiply the second by $2.719-1.14\rho$.
For the bounds on $\gamma$ use Section~\ref{n10:cap:ages}.
By \eqref{n11:neg}, $Dz\le Sm$ and the two ends in $z$,
\begin{align*}
 -g_i/b&\le(1-\rho^2)^2(A/b)m+
        Q\max\{\epsilon P/2,\rho^2 A/b\}\\
 &\le Z_0=(1.72-1.14\rho)m+\rho/4 .
\end{align*}
Indeed $(1-\rho^2)P\le1$, $Q\rho A/b\le Q\rho(1.72-1.14\rho)\le.24$.

Put $C=1-f=1-G+BV$, $T=(f-\mu)/b-L$ and $U+G_*=L-\rho R$.
On degrees $j\ge2$ the multipliers of $R$ relative to $T$ are
$(-\rho)^{j-2}\in[-\rho,1]$. Thus
\[
 \omega=\nu-v=\E T^2,\quad \lambda=\omega-\E(TR),\qquad
 \E R^2\le\omega,\quad \E(R-T)^2\le S\lambda .
\]
Choose $c=1.35-\rho$, $d=c+G_*$ and set
$D_c=\E[C(c+L)(d+U)]/b$.
Using $\E[fL]=bv$ and \eqref{n11:der}, expansion gives
\[
 D_c\le c^2(1+\delta m)+(P-2c-G_*+Z_0)v+c\rho(\omega-\lambda).
\]
The product $(c+L)(d+U)=(d+U+\rho R)(d+U)$ is at least
$-\rho^2 R^2/4$. On $V$ we can retain also
$d^2+2dU+d\rho R$ by completing the square on $U$ alone.
Thus
\[
 D_c\ge P\big(d^2m+2d\E[VU]+d\rho\E[VR]\big)-\rho^2\omega/(4b).
\]
Since $(f-\mu)/b=-\rho G_*$ on $V$, we have
$S(R+G_*)=R-T-U$ there.
Use $U\ge0$ on $V$ and
$|\E[V(R-T)]|\le\sqrt{mtS\lambda}$.
After deducting $c\rho\lambda$ the cost is at most
\[
 \rho mt\,\frac{P^2d^2}{4cS}\le .35\rho mt ,
\]
since $P^2\le S$ and $d^2/c\le(1.35-\rho/2)^2/c=1.35+\rho^2/(4c)<1.36$.

If $v\ge v_0=1.08$, use $P-2c-G_*+Z_0<0$ and
$\omega\le(1.72-1.14\rho)t-v_0$. Comparison gives
\begin{align*}
 0\le{}&c^2t+v_0(1+\rho^2/2-2c-.48\rho t+Z_0)\\
 &+\rho(c+.68\rho)\big((1.72-1.14\rho)t-v_0\big)
     +.35\rho m-.48\rho(2-\rho)cmt .
\end{align*}
This is convex in $m$. At $m=0,.365$, respectively,
$\rho^3\le\rho^2/5$ gives the upper bounds
\[
 -.0135+.0756\rho-.13\rho^2,\qquad -.00068 .
\]
The first increases to a negative value at $\rho=.2$.
Thus $v<v_0$ throughout.

Henceforth $.14\le m\le.365$. Then $.35\le v\le1.08$.
Indeed $b\E Y\ge SA^2 mt$ by the first row estimate in
\hyperref[app:fixed-4]{\emph{One negative coordinate}}.
For the lower bound on $v$ use \eqref{n11:spec} and
\[
 (SA^2m+bA\gamma-\rho^2b(a+.0004b))t-.35b^2(1-\rho^2)>0 .
\]
This is concave in $m$. At $.14,.365$ the endpoint bounds exceed
$.0007,.044$ respectively, with positive remainders.

\subsubsection{A common bound for either sign}
Define
\[
 L_+=.40-.74\rho,\enspace N=.324-.45\rho,\enspace
 \theta=.03+.14m,\enspace Z=.08+(.173-.24\rho)(m-.14),\enspace
 \Delta=Z-\theta .
\]
\begin{lemma}\label{n11:coord}
On positive and negative coordinates, respectively,
\[
 L_+D-\theta B y_i-g_i\le Z,\qquad -ND-\theta B y_i-g_i\le Z.
\]
\end{lemma}
\begin{proof}
On negatives $-B y_i=1-z$. By \eqref{n11:neg}, we need only
the two endpoints in $D$. At zero use $\Delta>k_0$, $\theta>k_1$.
At the other end we need
\[
 (\Delta-k_0+(\theta-k_1)z)(\rho+(SB-\rho)z)
       +mSB\big(N-QA(1-\rho^2)z\big)\ge0 .
\]
This is affine in $m$. At $.14,.365$, writing the quadratic as
$u+vz+wz^2$, the smaller endpoint and the remainder of $4uw-v^2$ have
respective lower bounds $(.00073,.00015)$ and $(.000155,-.00059)$.
Here $u,w>0$, so both comparisons follow.

On a positive label write $g=\E\Delta_iG$, $h=\E\Delta_i H$,
$M=\E V_0=m+p(h-g)$ and $G_c=Sbt$. Thus
$D=Ag+Bh$, $-B y_i=1-g/D$, $0\le g\le G_c$.
Write $H'=\Delta_i H$. On $H'$ the change in $f$ equals $1-AV_0$,
so \eqref{n11:cond} gives
\[
 D g_i\ge A\ip{H'(1-AV_0)}{K'V_0}.
\]
It suffices to lower bound the inner product by $\Phi$ such that
\begin{equation}\label{n11:R}
 R=\theta g+\Delta D-L_+D^2+A\Phi\ge0.
\end{equation}

\paragraph{When $h\le M$.}
Thin $V_0$ to a function of mean $h$ by multiplying by $h/M$
(the zero case is immediate). The centred norm $\rho$ of $K'$
gives $\Phi=B h(Sh-\rho)_+$.
For fixed $h$ take $g=0,G_c$ by concavity, enlarging the interval
if necessary. At zero it suffices that $S\Delta\ge L_+B\rho$,
since $AS>L_+B$. At $G_c$ omit the positive part. For fixed
$h$ the result is concave in $m$, since $\theta+A\Delta$
increases. The quadratic in $h$ is nonnegative by
\[
 4G_c(\theta+A\Delta-L_+ A^2G_c)B(AS-L_+ B)
       -B^2(\Delta-2L_+ A G_c-A\rho)^2>0 .
\]
At $m=.14,.365$, lower bounds for the endpoints and remainder are
$(.0018,-.0057)$ and $(.010,-.0026)$ respectively.

\paragraph{When $h\ge M$.}
Set $e=\E H'V_0$ and $W=h-Ae$. The function $H'(1-AV_0)$ has
variance $h-(1-B^2)e-W^2$. By the centred norm bound with $\ell$
and the arithmetic-geometric mean, the inner product is at least
\[
 (1+\ell)MW-\ell B e-u\big(h-(1-B^2)e-W^2\big)-J M(1-M),
 \qquad u=3\epsilon/4,\quad J=\epsilon/3 .
\]
This decreases with $e$ since
$(1+\ell)A(Sm-\rho G_c)+\ell B-u(1-B^2)>0$.
At $m=.14$ both endpoints exceed $.012$ and the remainder is
positive. Use $e=M$ to obtain
\[
 \Phi=cM^2+b'MX+uX^2-d'M-uX,\qquad X=h-M,\quad M=Sm-\rho g+\rho X,
\]
where $c=(1+\ell)B+uB^2+J$, $b'=1+\ell+2uB$,
$d'=\ell B+uB^2+J$. We have $0\le X\le g$ by $\E V_1\ge0$.
For fixed $X$ the coefficient of $g^2$ in \eqref{n11:R}
is $-L_+(A-\rho B)^2+Ac\rho^2<0$. Hence it suffices to take $g=X,G_c$. On $g=X$ the
coefficient of $X^2$ is $-L_++Au<0$. The two ends of this
edge leave us with $g=0$ or $g=G_c$. The first case asks for
\[
 B\big(\Delta-L_+ B M+A((1+\ell)M-\ell)\big)
       -A\epsilon(3B^2/4+1/3)(1-M)\ge0,\qquad M=Sm.
\]
This increases with $m$, and at $.14$ the endpoint and remainder
bounds are $.0025,-.0032$.

For $g=G_c$ we make the comparison separately concave in $m,X$.
More precisely, let
\[
 \widetilde R=R-.42(m-.14)^2-.71\rho(X-.17)^2 ,
 \qquad D=A G_c+B(M+X) .
\]
With $g'=-Sb$, $M'=S-\rho g'$, $D'=A g'+B M'$,
the coefficients of $m^2$ and $X^2$ are respectively
\begin{align*}
 &.14g'+(.033-.24\rho)D'-L_+(D')^2+Ac(M')^2-.42,\\
 &-L_+(BS)^2+A(c\rho^2+b'\rho+u)-.71\rho.
\end{align*}
Their endpoints are below $-.001$ with negative remainders.
As $X\le G_c\le .42$, check $\widetilde R$ at the corners of
$[.14,.365]\times[0,.42]$. In lexicographic order, the smaller
endpoint and the remainder have the following lower bounds in
units of $.001$.
\[
 (2.5,-8.6),\qquad(1.9,-4.8),\qquad
 (2.3,-4),\qquad(65,-8.5).
\]
This proves $R\ge\widetilde R>0$.
\end{proof}

\subsubsection{Two squares on the same projection}
We finish the proof using the same $L$ on both signs.
The choice of parameters depends only on the interval containing $v$.
\[
\begin{array}{c|rrrrr}
 v&\beta&j&d&u&h\\\hline
 {}[.35,.69]&.71&.222&.25&.77&.01\\
 {}[.69,1.08]&1.375&.26&.46&1.24&-.23
\end{array}
\]
Write
\[
 D'=jL^2+dL+u,\quad E'=wL+h,\quad w=\sqrt{2j(\beta+\alpha)},
\]
\[
 M=1.6(d+3.4j)+.8w,\qquad C=1.6(u-2.89j)-.6\beta+.8h.
\]
In particular $M>0$, $C<-.21$. The point of using $L$ in both rows is that
$\E[HL]=bv-A\E[VL]$. By retaining one term of the square on $H$
we will change the coefficient of $\E[VL]$ to the value needed
for Lemma~\ref{n11:coord}. Set
\[
 \zeta=\frac{2.56j A}{bQ},\quad
 \psi=(1+\ell)m-.75\epsilon,\quad
 \tau=2MP\theta-\zeta A\psi,\quad
 f_*=u^2+A(\beta^2+h^2-2\beta u)-.01 .
\]

\paragraph{Pointwise estimate.}
We claim that
\begin{align}
 (U+D')^2\ge{}&2Y(ML+C)+f(2\beta D'-\beta^2-(E')^2)
       +V(f_*+\tau L)\notag\\
 &+3.2j HU(L-1.7)^2 .\label{n11:point}
\end{align}
Apply Lemma~\ref{univ:square} with $T=f$, $d_0=b$, $S=L$,
the polynomials $D',E'$ in place of $P,P'$, and $c+I=C+ML$.
At $(t,\sigma)=(-.6,.8)$ the last bracket of \eqref{univ:pt}
is $1.6j(L-1.7)^2$. This gives the estimate on $H$.
On $V$ the difference between the two sides is
\[
 .01+(f_1-\tau)L+\big(2j(u+A\alpha)+(jL+d)^2\big)L^2+
 U^2+2U\big(jL^2+(d-AM)L+u-AC\big),
\]
where $f_1=2d(u-A\beta)+2Ahw$.
Since $|d-AM|\le 2\sqrt{j(u-AC)}+.26$ by substitution and
$U\ge0$, the last two terms cost at most $.26^2L^2$.
In the two rows $|f_1-\tau|<.10,.15$ respectively, as checked
below. Thus the discriminant is negative, using
$2ju-.26^2>.27,.577$ respectively.
Off $G$ the claim is immediate.

\paragraph{The term on $H$.}
First use \eqref{n11:cond} in the last term of
\eqref{n11:point}, then take the tangent
$(L-1.7)^2\ge .8(1.5-L)$. Its expectation is at least
$\zeta\ip{H(1.5-L)}{K V}$. We have
\[
 \E[HL]=bv-A\E[VL],\qquad
 \E[HL^2]\le v-.36v^2
\]
since $1-H\ge1-f$ and
$\E[(1-f)L^2]\ge b^2v^2/(1-\mu)$. By disjointness,
the centred norm bound with $\ell$ and $\sqrt{xy}\le x/4+y$ give
\begin{align*}
 \ip{H(1.5-L)}{K V}
 &\ge (1+\ell)m\E[H(1.5-L)]-
       \epsilon\big(\E[H(1.5-L)^2]/4+mt\big)\\
 &\ge H_*+\psi A\E[VL],\\
 H_*&=1.5\big((1+\ell)m-.375\epsilon\big)at
          -\psi bv-\epsilon(v-.36v^2+4mt)/4.
\end{align*}
Thus the linear term on $V$ now has coefficient
$\tau+\zeta\psi A=2MP\theta$.

\paragraph{Averaging.}
Use \eqref{univ:avg}, \eqref{n11:der}, the second bound of
\eqref{n11:spec} and then the first with coefficient
$-2C-\alpha Q\ge0$. Here $\alpha Q<.40$ by the lower bound on $b$.
We obtain
\begin{align*}
 0\le{}&F+v(B_0+3j^2v)-\zeta H_*
   +\sum_i w_i\big(T_i-2M(Z+g_i+\theta B y_i)\big),\\
 F={}&G_*^2-2G_*u+u^2+\mu(\beta^2+h^2-2\beta u)+2C\mu G_*
       +\rho^2(\alpha\rho-2C)(a+b\delta^2m)t-mf_*,\\
 B_0={}&(1-\rho^2)(1+\rho^2-2Cb)
         +2\big(d+b(hw-\beta d)-M(A-Z)\big)
           +2j(\alpha\mu-G_*+u)+d^2,\\
 T_i={}&2j(q-p)(S+d)c_i+j^2(1-6\kappa)c_i^2 .
\end{align*}
The terms $T_i$ are bounded by $2ML_+D$ on positives and $-2MND$ on
negatives. The sum is therefore nonpositive by
Lemma~\ref{n11:coord}. It remains to show
\begin{equation}\label{n11:finish}
 2.56 j A H_*-\big(F+v(B_0+3j^2v)\big)bQ>0 .
\end{equation}
The left side is concave in each of $v,m$ separately. For $v$ use
$3j^2>.09\epsilon\zeta$. For $m$ the coefficient in $H_*$ of $mt$
is $1.5(1+\ell)a-\epsilon>0$, while the coefficient in $F$ of
$m^2$ is $\gamma^2(1+2Cb\rho-b\rho^4(\alpha\rho-2C))\ge0$.
Thus only the endpoints of the two intervals are needed.

\paragraph{Final comparisons.}
For the bounds on $T_i$ use, respectively,
\[
 D\le D_+=S(.635 b+.365 B),\qquad
 D\le D_-=S(.365 A+.635 B a).
\]
Indeed $D\le S(bt+Bm)$ on positives since $h\le g+Sm$
in the coordinate proof. On negatives $D\le S(Am+Bat)$ by
$qg\le m$, $qh\le at$. Both increase in $m$.
The two polynomials to be bounded below by zero are
\begin{align*}
 P_+&=L_+ M b^2S^2-jb(1-\rho^2)(S+d)
                -j^2(1-4\rho+\rho^2)D_+/2,\\
 P_-&=jb(1-\rho^2)(S+d)-j^2(1-4\rho+\rho^2)D_-/2
                -NS^2M b^2 .
\end{align*}

For use in the chord rule, $w$ has endpoint values within $.000001$
of $(.561462,.732259)$ and $(.845577,.986806)$ respectively.
Its two remainder intervals are $[.0314,.0446]$ and
$[.0201,.0263]$, since the remainder is
$(2j\alpha_*+(w_1-w_0)^2)/(w+L_w)$ with $L_w$ the chord.
Use $P=1+\rho\gamma$, $\mu=A+\rho b\gamma t$.
The table gives lower bounds in units of $.001$ for the endpoints
and remainder. In the last column use \eqref{n11:finish} at the four
pairs of endpoints $(m,v)$ in lexicographic order. The remainder
bound is common to the four pairs.
\[
\begin{array}{c|rr|rrr|rrrr|r}
 &\multicolumn{2}{c|}{P_+}&\multicolumn{3}{c|}{P_-}
 &\multicolumn{5}{c}{\eqref{n11:finish}}\\
 &\min& *&0&1& *&\multicolumn{4}{c|}{\text{endpoints}}& *\\\hline
 1&.17&6&2.56&2.17&-8.1&.95&11&24&.42&7\\
 2&.92&9&2.89&2.89&-9.9&3.4&35&11&2.6&7
\end{array}
\]
Finally, for $|f_1-\tau|$ take the same two ends in $m$.
The chord rule applied to
$(2MP\theta-f_1)bQ-2.56jA^2\psi$
gives absolute bounds $.023,.046$ respectively. Use $bQ>.32$.
This proves all the comparisons, finishing Theorem~\ref{n11:th}.

\subsection{The unmarked projection}\label{app:fixed-6}
\noindent\emph{One bound for small and large exterior measures}\par
We work at limiting equality in $S_s$, with $s\ge6$ and $S_{s-1}$
assumed. Use the hypotheses on the lists of Section~\ref{app:fixed-2} and write
\[
 r=s-1,\enspace n=r-1,\enspace \rho=1/r,\enspace S=1+\rho=1/q,\enspace Q=1-\rho,
 \enspace b=q^r,\enspace B=Q^n,\enspace A=1-B .
\]
Use $f=AG+BH$, $m=\E(G-H)\le.14$, $\delta=B/b-1=\rho\gamma$,
$J=1+\delta m$, so $\E f=1-bJ$. Here $\delta\le\rho^2/2$ by
Section~\ref{n10:cap:ages}.
On positives put $x_i=q\E\Delta_i f/b$. Thus $0\le x_i\le J$.
For the first projection $\proj$ write $v=\|\proj f\|^2/b^2$.

\begin{proposition}\label{n13:res}
Suppose the mean of $(1-b)G+bH$ conditional on missing the first $r$
listed positives has positive limit. Then
\begin{equation}\label{n13:plane}
 \frac Pn\sum_{i\le n}x_i+(1-P)x_r\le H_0,\qquad
 P=.676-.145\rho-.175\rho^2,\quad H_0=.678+.115\rho^2 .
\end{equation}
If $.42\le v\le1.08$, the variance outside the first $n$ marks satisfies
\begin{align}
 v-\rho\sum_{i\le n}x_i^2&\ge R_0,\qquad
 R_0=T-(.13+.7\rho)(v-.93)^2,\label{n13:tab}\\
 T&=.116+.15\rho+1.45\rho^2.\notag
\end{align}
\end{proposition}

\paragraph{Proof of the plane.}
In \eqref{base:cov} we have $E\ge p$ by Section~\ref{app:fixed-2}. Use $(1-E)/E\le r$,
then $\sqrt{r\Var R}\le(1.20+r\Var R/1.20)/2$ and
$-(\E R)^2\le .28^2-.56\E R$. This gives
\[
 B-.30\rho S-.28^2 l_2\le \E(l_1R+l_2R^2),\qquad
 l_2=S/4.8,\quad l_1=1+\rho Q/2-.56 l_2 .
\]
For $R$ the last singleton failure has weight $B$ and the others have
decreasing weights $\rho Q^{i-1}$. For its square replace $Q$ by $Q^2$,
$\rho$ by $1-Q^2$. Since failure probabilities increase along the list,
averaging the first $n$ weights gives an upper bound. By \eqref{base:mass}
the individual probabilities are at most $q(J-x_i)$, since
$x_i-q\E\Delta_i((1-b)G+bH)/b\le q\delta\E[(G-H)_{i0}]\le\delta m$.
This proves \eqref{n13:plane} using
\[
 l_1 B+l_2 B^2\le(1-P)(l_1+l_2),\qquad
 S(B-.30\rho S-.28^2 l_2)\ge(1-H_0+.07\rho^2)(l_1+l_2).
\]
Substitute $B_1,B_0$ respectively from Section~\ref{n10:cap:ages}.
For $x=5\rho\in[0,1]$, first reduce to degree four using
$cx^j\ge\min(c,0)x^{j-1}$ in descending order of $j$.
To reduce further, use
\begin{equation}\label{app:fixed-quadratic}
 2x^3-x^2\le x^4\le x^3,\qquad
 \tfrac32 x^2-\tfrac9{16}x\le x^3\le x^2 .
\end{equation}
Use the lower bound for a positive coefficient and the upper bound
for a negative one, collecting the cubic terms before the second step.
This gives lower bounds
$.00012,.000028$. For instance the first quadratic, in millionths,
dominates $544-2283x+3142x^2$ with $x=5\rho$.

\subsubsection{The empty trace}
Mark only the first $n$ labels. Use the notation of Lemma~\ref{base:tail},
calling the empty section of $f$ here $F$ and writing
\[
 D=\sum_{I\ne\varnothing}\rho^{|I|}(1-f_I),\qquad
 W=\sum_{I\ne\varnothing}(\rho/Q)^{|I|}(1-f_I),\qquad
 u=\E F,\quad d=\E D,\quad w=\E W .
\]
Set $M=Q^{-n}-1$, $N=q^{-n}-1$, $c=M/N$, $j=(c-1)/\rho$,
$q'=q(1-\gamma m)$ and $\Delta=J-n^{-1}\sum_{i\le n}x_i$.
By \eqref{base:tail1} and the row bound,
\begin{align}
 u&=\rho q'+d,\qquad 0\le d\le q^2Q\Delta,\qquad w\le cd,
 \label{n13:count}\\
 Z&=\proj(F-D),\quad \|Z\|^2=q^2\left(v-\rho\sum_{i\le n}x_i^2\right),
 \qquad K(F-W)\le0\quad\text{on }F>0 .\label{n13:row}
\end{align}
Suppose $\|Z\|^2\le q^2R_0$ and $.42\le v\le1.08$.
Use $d\le d_*=u-p+.07p\rho$ and $q'\ge q_*=q(1-.07\rho)$.
We use the following bounds throughout.
\begin{equation}\label{n13:simple}
 1.58\le j\le j_* =1.583+.66\rho,\ 
 Mc\le M_* =1.721+1.37\rho-1.3\rho^2,\ 
 \sqrt N(j-\rho c)\le K_*=2.077-2.87\rho .
\end{equation}
For the arithmetic, use the enclosures from the last section of
\hyperref[app:fixed-4]{\emph{One negative coordinate}}. Put $S=1+\rho$,
$P_1=1+\rho\gamma_1$. As $j=(q-\gamma/(1+\delta))/(q-b)$
and $N=(1-Sb)/(Sb)$, the four polynomial differences below suffice.
The right column gives lower bounds by the same quadratic reduction.
\[
\begin{array}{l|r}
1-S\gamma_1-1.58(1-Sb_0)&.0012\\
j_*(1-Sb_1)P_1-P_1+S\gamma_0&.0006\\
M_* S b_0-(1+\rho j_*)^2(1-S b_0)&.00038\\
K_*^2 S b_0-(j_*(1-\rho^2)-\rho)^2(1-S b_0)&.0029
\end{array}
\]

\paragraph{The small empty section.}
Suppose $u\le U_*=.164-.25\rho+2\rho^2$. The key is to test the square of
$Z$, whose norm is precisely the one we want to bound. Write
\[
 I=\ip FZ,\qquad \omega=u(1-u)-\|\proj F\|^2,\qquad
 L=\min(2.72(u-.35p),q^2 T).
\]
Then $\|Z\|^2\le L$ since $\E(F-D)^2\le u+Nd$ and $1<N<1.72$, $d\le u-.986p$. Indeed $1+N=q/b$
decreases in $\rho$ and is at least $(6/5)^4$.
We have $I\ge0$ by unateness. We claim
\begin{align}
 u(q_*-Sj_*d_*)&\le I+\rho^2\omega+
      \rho K_*\sqrt{\omega d_*}+\rho S M_*d_*/4, \label{n13:mix}\\
 I^2/u&\le uL+YI+L\sqrt{2\omega},\qquad
 I^2\le L(u(1-u)-\omega), \label{n13:quad}\\
 Y&=.009+.41\rho-.19\rho^2+2.16d_* .\notag
\end{align}
Indeed, in $\ip F{K(F-W)}\le0$, write primes for parts above degree
one. There $K=-\rho^3\mathrm{Id}+\rho^2 S J'$ with
$0\le J'\le\mathrm{Id}$ in operator order. Completing the square
in $J'$ gives
\[
 u(u-w)/\rho\le I-\ip{\proj F}{W-D}+
 \rho^2(\omega-\ip{F'}{W'})+\rho S Mw/4 .
\]
Since $F(W-D)\ge0$, the two mixed terms together are at most
$u(w-d)+\ip{F'}{(1-\rho^2)W-D}$.
All weights in the last function are nonnegative, and its maximum
and mean are at most $\rho(j-\rho c)$ times $N$ and $d$ respectively.
This proves \eqref{n13:mix} by Cauchy--Schwarz.

For \eqref{n13:quad}, if $z_i$ is the coefficient of $\xi_i-p$
in $Z$, then on positives $z_i=x_i\le x_r$ in the limit, by
\eqref{n13:row} and its underlying trace average, with unlisted
coefficients uniformly negligible. We can use the proof of the plane
before bounding every singleton loss by a coefficient. The
average loss over singletons $1,\ldots,n$ on the first $r$ marks
is at most $d/(qQ)$. Indeed, restricting to these singletons in $D$
and requiring mark $r$ absent costs only the factor $q$. The
score used for $D$ is no larger than the average over the extra
bit in Section~\ref{app:fixed-2}. Hence the proof of \eqref{n13:plane} gives
\[
 (q-p)x_r\le\frac{Q}{S(1-P)}
       \left(H_0-P+\frac{Pd_*}{q^2 Q}\right)\le Y .
\]
For the second inequality compare the coefficients of $1,d_*$
separately, multiplying by $S(1-P),1-P$ respectively. The reduced
quadratics exceed $.0004,.007$.
Thus the linear part of $Z^2$ contributes at most $YI$ to
$\E FZ^2$, since it has coefficients $(q-p)z_i^2$ and
$z_i\E\Delta_i F\ge0$. The quadratic part has norm at most
$\sqrt2 L$. This proves \eqref{n13:quad} since
$\E FZ^2\ge I^2/u$ and $I=\ip{\proj F}Z$.

Here are details for comparing the two bounds. Use
$z=\eta=.8$, $t=1/4$ and $k=.2+4u$. Put
\[
 D_1=u(q_*-Sj_*d_*)-\rho d_*(S M_*/4+K_*\eta/2),\quad
 C_1=\rho(\rho+K_*/(2\eta)),\quad a_1=1-2kC_1 .
\]
Then $I\ge D_1-C_1\omega$ by Young's inequality.
Also $a_1>0$ by substitution and $2z>Y$. Using
$I^2\ge2kLI-k^2L^2$ gives
$a_1\omega\le u(1-u)-2kD_1+k^2L$.
Now use $I^2/u\ge2zI-z^2u$ and
$\sqrt{2\omega}\le t/2+\omega/t$ in \eqref{n13:quad}. We obtain
\begin{align*}
 0\ge{}&a_1\big((2z-Y)D_1-z^2u-(u+t/2)L\big)\\
       &-\big((2z-Y)C_1+L/t\big)\big(u(1-u)-2kD_1+k^2L\big).
\end{align*}
In fact the right side is positive. Put $l=.35p+q^2 T/2.72$
and take $L=2.72(u-.35p)$ up to $l$, then $L=q^2T$.
Multiply by $S^8$ and take degree-four Bernstein coefficients
in $u$ on $[.35p,l]$ and $[l,U_*]$. For each coefficient reduce in
$x=5\rho$ directly to degree two,
using only $c x^j\ge\min(c,0)x^{j-1}$ for $j\ge3$. The minima
of the quadratics, in units of $.0001$, are bounded below by
\[
 (0,65,84,67,2)\quad\text{and}\quad(2,97,145,129,26).
\]
For example the last quadratic in these units dominates
$50.87-86.46x+77.66x^2$. Since $u>.35p$, this suffices.

\paragraph{The larger empty section.}
Let $u\ge U_*$. Since $x_i^2\le Jx_i$, the sum defining $d$
with multiplicities $|I|$ is at most
\[
 D_*=q^2\big(Q(1+.07\rho^2)-(v-R_0)(1-.07\rho^2)\big)\le N/2.
\]
For the last inequality multiply $N/2-D_*$ by $2S^2b_1$ after using
$N\ge (1-Sb_1)/(Sb_1)$. On writing $\rho=.2(1-x)$, $v=.42+.66z$, reduce first to degree two in $z$ at each power of $x$, then to degree two in $x$
at each power of $z$, using $ct^j\ge\min(c,0)t^{j-1}$ for $t\in[0,1]$.
The least Bernstein coefficient of the resulting polynomial gives a lower bound $.14$.
Furthermore
\[
 \frac{w-d}\rho\le\min\big(jd,\ 2D_*-(2-1/Q)d\big).
\]
Indeed $Q^{-i}\le Q^{-1}+2\rho(i-1)$ for $1\le i\le n$.
By convexity check $i=n$ only. For $n=4$ use $(5/4)^4$.
For $n\ge5$ use $Q^{-n}\le\exp(1-\rho/2)
\le2.71829(1-\rho/2+\rho^2/8)\le Q^{-1}+2(1-2\rho)$.

Use Lemma~\ref{base:tail} with $j$ there equal to $n$.
Here $\epsilon_n=\tfrac14\sum_{i=1}^n\binom ni n^{-i}(1-2Q^i)_+<.00042$.
For $4\le n\le6$ substitute $Q=n/(n+1)$ in the terms $i\ge4$,
and for $n\ge7$ bound the sum before its factor $1/4$ by
$\sum_{i\ge6}1/i!$. Thus $(q\sqrt{R_0}+\epsilon_n)^2\le q^2(R_0+.0006)$.
The lemma, on expanding $R_*$ and using $w\le cd\le M/2$, now gives
\begin{align*}
 0\ge D(Z_*)&:=(1+\rho^3)u(q_*-Z_*)-\rho^2 u\\
 &\quad+\tfrac14\rho S\big((1+1.58\rho)^2(u-p)^2-M_*d_*\big)
      -(1-\rho^2)q^2(R_0+.0006),
\end{align*}
with $Z_*=j_*d_*$ or $2D_*-(2-1/Q)(u-p)$.
Indeed the last quadratic in $w$ before bounding is $w^2-Mw$,
decreasing up to $M/2$. Also $d\ge u-p\ge0$ in this range.
Set $u_1=.52-.38(v-.42)-.26\rho\ge U_*$. The first expression
is concave in $u$, the second convex. At $U_*$ in the first
expression we can use $R_0\le T$. At $u_1$ use both expressions
and the derivative of the second. After multiplication by $S^2Q$
the four lower bounds, in that order, are
\[
 .00013,\qquad .006,\qquad .018,\qquad .67 .
\]
Use the same variables $x=1-5\rho$, $z=(v-.42)/.66$.
For the first expression with $R_0$ replaced by $T$, reduce to
degree six in $x$ by applying $cx^j\ge\min(c,0)x^{j-1}$ in descending order for $j>6$. Its Bernstein
coefficients in millionths are bounded below by
\[
 (3672,2554,617,135,1645,3806,4822).
\]
For the last three expressions use the bidegree $(2,2)$ rule above.
Thus one expression is
positive throughout $[U_*,u_1]$ and the other from $u_1$ onwards.
This proves the proposition. \hfill$\square$

\subsection{The square and the marked variance}\label{app:fixed-7}
\noindent\emph{A common comparison up to the upper bound on the linear mass}\par

\subsubsection{Setup}
Assume $s\ge6$ and $S_{s-1}$. Consider a
sequence of admissible pairs with shifted ordinary negatives
and a shifted list of positives. On all other positives the
first coefficients of $G$ and $H$ are uniformly $o(1)$.
We work at limiting equality, suppressing vanishing errors
and taking subsequences so that the bounded quantities used
in the argument converge. Pad the shifted list by dummy bits
if necessary. Write
\[
 r=s-1,\enspace n=s-2,\enspace p=1/s,\enspace q=1-p,\enspace
 \rho=1/r,\enspace Q=1-\rho,\enspace L=1-\rho^2=Q/q,
 \enspace \kappa=pq,
\]
\[
 g=q-p,\quad b=q^r,\quad B=Q^n,\quad a=1-b,\quad A=1-B,\quad
 G_*=(B/b-1)/\rho,\quad \alpha=\rho/b .
\]
For an admissible pair put
\[
 V=G-H,\quad e=\E V\in[0,.14],\qquad F=AG+BH.
\]
Here limiting equality means $\E(aG+bH)=a$. The exterior
mass is the mean of $aG+bH$ conditional on missing the
first $r$ listed positives. Our $e$ and $F$ are $m$ and $f$
in \hyperref[app:fixed-6]{\emph{The unmarked projection}}. Then
$\E G=a+be,\ \E H=a(1-e)$. Put
\[
 h_0=\rho G_* e,\quad h_+=.07\rho^2,\quad
 \mu=\E F=a-bh_0,\quad G_0=G_*(1-e),\quad
 \nu=(a/b+\rho^2 G_*^2 e)(1-e).
\]
Here $0\le h_0\le h_+$ by Section~\ref{app:fixed-6}.
Use $\chi_i=\xi_i-p$ on ordinary bits and put
\[
 c_i=\E\Delta_i F/b,\quad w_i=\kappa c_i^2,\quad
 v=\sum_i w_i\le \Var(F)/b^2\le\nu.
\]
In fact $F^2=F-ABV$, so $\Var(F)/b^2=\nu$.
On positives put $x_i=q c_i\in[0,1+h_0]$.
The marked positives are in shifted order, so $x_1\ge x_2\ge\cdots$.
The remaining positives have $x_i=o(1)$ uniformly by hypothesis.

Let $K$ be the disjoint second-row transition. Put
\[
 U=(A-KF)/(\rho b),\qquad Y=FU,\qquad m=\E Y,\qquad
 m_*=-\mu G_0+b(v+\rho^2(\nu-v)).
\]
The complementary estimate gives $U\ge0$ on $G$.
Let $v_2$ denote the squared norm of the quadratic projection
of $F/b$. The multipliers $(-\rho)^i$ imply
\begin{equation}\label{n14:m}
 m_*-m\ge b(\rho+\rho^2)v_2.
\end{equation}

\begin{proposition}\label{n14:central}
Under these assumptions, if $v\le1.08$ then the exterior mass is zero.
\end{proposition}

Suppose the exterior mass is positive. We shall use
\eqref{n13:plane} and, for $v\ge.42$, the lower bound $R_0$
in \eqref{n13:tab}.
Our main calculation is an upper bound for the sum of three
nonnegative quantities. One comes from the variance of $S$ under
the weight $Y$. Another involves two squares under the weight $F$.
The third measures the interaction of the two signs among the
linear coefficients.

\subsubsection{The square}

For $c_i\ne0$ define
\[
 g_i=Q\E[(\Delta_i F)U_{i1}]/c_i,\qquad
 y_i=\E\Delta_i V/(b c_i)
\]
and use zero when $c_i=0$. Self-adjointness off bit $i$ gives
$\E\Delta_i Y=(A+g_i)c_i$. On positives $g_i\ge0$.
On negatives put $c=-c_i$ and
$t_i'=A\E(G_{i0}-G_{i1})/(bc)$ for $c>0$. Then
\begin{equation}\label{n14:negative}
 0\le t_i'\le1,\quad y_i=(t_i'/A-1)/B,\quad
 c\le A/b,\qquad c t_i'\le .14 A/(qb).
\end{equation}
Writing $\alpha_0=(\rho-\rho^2)/2,\ \beta_0=(\rho+\rho^2)/2$,
we have
\begin{equation}\label{n14:kg}
 -g_i\le k(c,t_i')=Q\left(Lbct_i'+\rho^2 A t_i'
                   +\frac{\beta_0 B}2(1-t_i')\right).
\end{equation}
Indeed $G_{i0}-G_{i1}$ and $H_{i0}-H_{i1}$ have disjoint
supports. Their means $u,h$ satisfy $qu+ph\le e$, proving
\eqref{n14:negative}. The bound on $-g_i$ is \eqref{n11:neg}
at $z=t_i'/A$.

Choose real parameters $t,\sigma,j,w,z,u,d,h,\gamma$
with $t^2+\sigma^2=1,\ j>0,\ \gamma>0$.
Let $\ell\ge0$ and
\begin{align*}
 R&=1-t,\quad \lambda=w^2/(4j),\quad\beta=2\lambda-\alpha,\quad
 M_0=2Rjz+\sigma w,\quad D_0=RA+2\lambda b-1-\rho,\\
 \eta&=-2(R(u-jz^2)+t\beta+\sigma h)-\alpha Q,\\
 (\gamma_i,D_i)&=
 \begin{cases}
 (1,d)&i\ \mathrm{positive},\\
 (\gamma,D_0+\ell B b\, y_i)&i\ \mathrm{negative}.
 \end{cases}
\end{align*}
Set $S=\sum_i\gamma_i c_i\chi_i$ and
$P_1=j S^2+\sum_i D_i c_i\chi_i+u,\ P_2=wS+h$.
Use
\begin{align*}
 T={}&G_0^2+\rho^3\nu-\alpha Q\mu G_0
 +2(-G_0+\alpha\mu)u+u^2+\mu(\beta^2+h^2-4\lambda u)
 +(1+\rho-\rho^2-\rho^3)v\\
 &-Be\ell\big(2u-d^2/(2j)-\ell\big),\\
 B_2={}&2j(-G_0+\alpha\mu+u),\qquad B_1=2(hw b-M_0 A),\\
 O={}&B_2+B_1+d^2-2dD_0+3j^2v,\\
 H_+(x)={}& O+2jg(1+\rho+d)x/q+j^2(1-6\kappa)x^2/q^2,\\
 H_-(c,t')={}&B_2\gamma^2+B_1\gamma-2jg(1+\rho+D)\gamma^2 c
 +j^2((1-6\kappa)c^2+3v)\gamma^4\\
 &+2(M_0\gamma+RD)k(c,t')-D^2+2\ell b d\gamma(t'/A-1),
 \qquad D=D_0+\ell b(t'/A-1).
\end{align*}
Put $N=\sum_{\rm neg}w_i$ and $D_N=3j^2(\gamma^2-1)^2$.
Provided $M_0\gamma+RD\ge0$ for $0\le t'\le1$, we obtain
\begin{align}
 0\le{}&T+\eta m-D_N N(v-N)+\sum_{\rm pos}w_i(H_+(x_i)-2(M_0+Rd)g_i)
              +\sum_{\rm neg} w_i H_-(|c_i|,t_i')\notag\\
 &-2Rj\E[Y(S-z)^2]-\E F\big((P_1-\beta+tU)^2+(P_2-\sigma U)^2\big).
 \label{n14:sq}
\end{align}
Use Lemma~\ref{univ:square} with $d_0=b$, $T=F$,
$P=P_1$, $P'=P_2$ and
\[
 c+I=-(\eta+\alpha Q)/2+
    \sum_i(M_0\gamma_i+R D_i)c_i\chi_i .
\]
The last bracket of \eqref{univ:pt} becomes $Rj(S-z)^2$.
In \eqref{univ:avg} use \eqref{baseq:der} for the $I$ term.
By the multipliers,
\[
 \E U^2+\alpha Q m\le G_0^2-\alpha Q\mu G_0+
 (1+\rho-\rho^2)v+\rho^3(\nu-v).
\]
For $\E S^4$ use the cumulant identity
\[
 \E S^4=\sum_i w_i\gamma_i^4(3v+(1-6\kappa)c_i^2)
        -3(\gamma^2-1)^2N(v-N).
\]
Indeed the Gaussian term is $3(v-N+\gamma^2 N)^2$.
Finally
\begin{align*}
 \E (1-F)(U+P_1)^2&\ge B\E V(2\ell(U+P_1)-\ell^2)\\
 &\ge Be\ell(2u-d^2/(2j)-\ell)
 +2\ell B b\sum_{\rm neg}w_i y_i(D_i-d\gamma).
\end{align*}
Here $U\ge0$ on $V>0$ and $j S^2+dS\ge-d^2/(4j)$.
Combining the linear and cubic terms using
$\E\chi_i^3=\kappa g$ gives \eqref{n14:sq}.

\subsubsection{Two variance bounds}

\paragraph{An identity for successive exposures.}
For any function $P$ let $P^{[i]}$ be its average over the first
$i$ bits, with $P^{[0]}=P$. Suppose
$\Omega_0\ge\cdots\ge\Omega_n\ge0$ pointwise, where
$\Omega_i$ depends only on the bits outside $[i]$. Then
\begin{align*}
 \E[\Omega_0P^2]={}&
 \E[\Omega_n(P^{[n]})^2]+
 \kappa\sum_{i=1}^n\E[\Omega_i(\Delta_i P^{[i-1]})^2]\\
 &+\sum_{i=1}^n\E[(\Omega_{i-1}-\Omega_i)(P^{[i-1]})^2].
\end{align*}
Indeed, after splitting $\Omega_{i-1}=\Omega_i+
(\Omega_{i-1}-\Omega_i)$, averaging the first term over bit $i$
gives the square of the mean plus the variance. Summing telescopes.
For a weight increasing on the marked bits we may take
$\Omega_i$ to be its section at the first $i$ zeros. Then the last
sum is $p$ times a sum over increments of the weight, with the
corresponding squares evaluated at bit one. We will also use the
identity on a suffix of the list with a decreasing sequence of
lower bounds for such an increment.

\paragraph{The mixed differences.}

Fix $\theta>0$ and let $C$ be a clipping
level, $X_i=\min(x_i,C)$, $W=\rho\sum_{i\le n}X_i^2$.
The final square in \eqref{n14:sq} is at least
\begin{equation}\label{n14:mixed}
 2j^2\left(1-\frac{t^2\rho}{\rho+\theta}\right)
 (.255-h_+) W(W-\rho C^2)
 -\theta\rho\,v_2-\theta\rho^3(\nu-v)
\end{equation}
when $W\ge\rho C^2$. For smaller $W$ use zero.
Indeed rotate the square into the sum of squares of
\[
 \sigma(P_1-\beta)+tP_2,\qquad
 t(P_1-\beta)-\sigma P_2+U.
\]
In the latter replace $U$ by its affine part, retaining the
fraction $\theta/(\theta+\rho)$ of the resulting square.
The cost is bounded by $\theta/\rho$ times the squared norm of the
higher parts of $U$, as in \eqref{n14:mixed}.

For either resulting polynomial with quadratic term $j' S^2$
apply the identity with $\Omega_i=F^{(i)}$, the section at
the first $i$ zeros. Keep the variance sum. Apply the same identity
to $\Delta_i P^{[i-1]}$ on the remaining bits and keep its variance
sum. The mixed difference for $i<h$ equals $2j'c_i c_h$.
Thus the weighted square is at least
\[
 4(j')^2\sum_{i<h\le n}w_i w_h\,\E F^{(h)},
\]
where only the first $n$ positive labels are used.
Put $t_i=q^{r-i},\ u_i=1-t_i$. We have $\E F^{(h)}\ge u_h-h_+$
by counting refusals. Replace $w_i$ by $\rho X_i^2$.
The average of $X_i^2 X_h^2$ over $i<h$ decreases with $h$.
Chebyshev's inequality with weights $h-1$ therefore allows
$u_h$ to be replaced by
\[
 \frac{\sum_{h\le n}(h-1)(1-t_h)}{\binom n2}\ge .255.
\]
Now $2\rho^2\sum_{i<h}X_i^2 X_h^2\ge W(W-\rho C^2)$ gives
\eqref{n14:mixed}.

\paragraph{The marked variance.}
For $1\le i\le n$ set
\begin{align*}
 z_i&=1+h_+-i^{-1}\sum_{j\le i}X_j,\qquad l_i=q+ip,\qquad
 \omega=1+\rho-\beta_0/.8,\qquad \epsilon=.2\beta_0,\\
 n_i(m)&=L^i(m+Q^{n-i}-B)-(B/b)(1-L^i)/\rho,\\
 d_i&=\rho(i-1)L^{i-1}(\omega u_i-\epsilon/t_i),\\
 e_i&=\rho L^{i-1}\big((i-1)\omega u_i l_i
                     -i(u_i-p L Q^{n-i})\big)_+,\\
 f_i&=h_+(1+h_+)\rho(i-1)L^{i-1}\omega t_i,\\
 \Psi(m)&=\rho\sum_{i\le n} X_i^2(n_i(m)+d_i-f_i-e_i z_i).
\end{align*}
Then
\begin{equation}\label{n14:variance}
 \E[Y(S-z)^2]\ge\Psi(m)-(1+h_0)\sum_{\rm pos} w_i g_i.
\end{equation}
We give details, since the correction in the empty section will
offset much of the singleton error.

Let $u_i'=\E F^{(i)},\,m_i=\E Y^{(i)}$ and write
$z_i'=1+h_0-i^{-1}\sum_{j\le i}x_j$.
Counting refusals on hits of the first $i$ bits gives
\[
 0\le u_i'-(u_i-t_i h_0)\le ip t_i z_i'.
\]
Indeed the probability of rejection at a specified hit conditional
on that hit is $b(1+h_0-x_j)$.
In the identity
\[
 Q\Delta_i Y=Q(\Delta_i F)U_{i1}+
       F_{i0}\big(\rho U_{i0}+B/b-K_i(1-F_{i1})/b\big)
\]
condition the preceding bits to zero. The subtracted product
has conditional mean at least $u_i' L^{i-1}(1+h_0-x_i)$
by positive correlation and the least likelihood ratio $L$
on each earlier bit. The first term is nonnegative and has
conditional mean at most $q^{1-i}c_i g_i$. It follows that
\[
 m_i\ge Lm_{i-1}-\rho(B/b)u_i'
 +\rho L^{i-1}u_i'(1+h_0-x_i)
 -(\rho/Q)q^{1-i} x_i g_i .
\]
Here the coefficient of the last loss has been enlarged from
$\rho q^{-i}$ to $\rho q^{-i}/L$.
In the two terms in $u_i'$ insert the upper and lower bounds,
respectively. The two corrections involving $t_i h_0$
have nonnegative sum since $B/b\ge1+h_0$.
On iteration to $i$, the coefficient of $1+h_0-x_j$ divided
by $\rho L^{i-1}$ is
\[
 u_j-qL(Q^{n-i}-Q^{r-j})\ge u_i-pLQ^{n-i}.
\]
The minimum occurs at $j=i$ as $Q^{r-j}\le t_j$.
Consequently
\begin{equation}\label{n14:rec}
 m_i\ge n_i(m)+\rho i L^{i-1}(u_i-pLQ^{n-i})z_i'
       -(\rho/Q)\sum_{j\le i} q^{1-j}x_j g_j.
\end{equation}

Apply the identity with $P=S-z$ and $\Omega_i=Y^{(i)}$.
Indeed $Y$ increases on positives since $U$ does and $U\ge0$
on $G$. The variance sum gives $\sum_{i\le n}w_i m_i$.
The last sum of the identity gives in addition at least
\[
 \sum_{i\le n}w_i\frac{p Q^{i-1}}b
 \sum_{j<i}\ip{F^{(i)}}{K_{[i]}V_{ji}},
\]
where $V_{ji}$ is the difference between the singleton $j$
and empty sections on $[i]$, and $K_{[i]}$ acts off the marks.
Indeed the increment of $Y$ at $j$ after earlier zeros is at least
$F^{(j)} K_j\Delta_j F/b$, evaluated with those zeros.
For each $i>j$ this has a common lower weight
$F^{(i)} Q^{i-1}K_{[i]} V_{ji}/b$ independent of $[i]$.
These lower weights decrease pointwise with $i$, by retaining the
transition to zero and using monotonicity. For fixed $j$ apply the
identity to $P^{[j-1]}$ at bit $j$ equal to one, starting with
the increment of $Y$ and using these lower weights for $i>j$.
The variance at $i$ contributes $w_i$ times the mean of that weight,
which gives the displayed sum.

For $D,N\ge0,\ D+N\le1$, of means $u,d$, respectively,
\begin{equation}\label{n14:overlap}
 \ip D{KN}\ge (1+\rho)ud-\beta_0\sqrt{ud}
 \ge\omega ud-\epsilon.
\end{equation}
In fact the centred norm bound for $K+\alpha_0\mathrm{Id}$
costs $\alpha_0\E DN+\beta_0\sqrt{\Var D\Var N}$.
The overlap is absorbed since
\[
 \sqrt{\Var D\Var N}\le\sqrt{u(1-u)d(1-d)}
 -\sqrt{\E D(1-D)\E N(1-N)}
 \le\sqrt{ud}-ud-\E DN.
\]
The last bound in \eqref{n14:overlap} uses the tangent to the square
root at $.16$.

The omitted singleton $i$ has largest failure probability.
Counting singleton failures therefore bounds the mean of
$\E V_{ji}$ over $j<i$ below by
$1-u_i'-(u_i'-u_i+t_i h_0)/(i\rho)$.
Using also the bound zero, the product of the true average
with $u_i'$ is at least
\[
 t_i u_i(1-l_i z_i')-t_i^2 h_+(1+h_+).
\]
Indeed the second factor is at least $t_i(1+h_0-l_i z_i')$.
If it is negative the desired lower bound for the true product
is trivial. Otherwise use $u_i'\ge u_i-t_i h_0$.
Combining \eqref{n14:overlap} with \eqref{n14:rec} now yields
$n_i(m)+d_i-f_i-e_i z_i$ before the $g_j$ errors, since
$z_i'\le z_i$. Replace $w_i$ in both nonnegative variance
contributions by $\rho X_i^2$ before taking these bounds.
Finally
\[
 q^{1-j}\sum_{i=j}^n X_i^2
 \le q^{1-j}(n-j+1)(1+h_0)x_j\le n(1+h_0)x_j
\]
gives the asserted error in \eqref{n14:variance}.

\subsubsection{The prefix bound}

For $.42\le v\le1.08$ use
\begin{align}
 d_*&=.36787v-.10365-.449\rho+
       (.20+.45(1-v))\rho^2-h_+/2,\notag\\
 c_*&=.1035-.339\rho+.35\rho^2-.14\rho(1-v),\qquad
 E_* =.095+.10\rho.\label{n14:prefixconstants}
\end{align}
For a sequence $a_i$ denote its first $k$ average by $\bar a_k$.
With $b_i=n_i(m_*)+d_i-f_i$ we have
\begin{equation}\label{n14:pre}
 \bar b_k\ge d_*+c_*(1-k^2/n^2),\qquad
 \bar e_k\le E_*,\qquad 1\le k\le n.
\end{equation}

First $\bar f_k\le h_+/2$ since
$\rho(n-1)(1+h_+)\omega\le1$.
Also $m_*\ge -aG_*+bL v+\rho^2 a$ by $G_*\ge\rho^2$.
Thus we may prove the first bound for
\[
 a_i=n_i(-aG_*+bLv+\rho^2 a)+d_i,\qquad
 d_0=d_*+h_+/2.
\]
It suffices that
\begin{equation}\label{n14:three}
 \bar a_n\ge d_0,\quad
 a_1\ge d_0+c_*(1-1/n^2),\quad
 a_2-a_1+6c_*/n^2\ge0.
\end{equation}
In fact $\Delta^3 a_i\le0$ for the forward difference in $i$.
The sequence
$a_i+c_*(i^3-(i-1)^3)/n^2$ then increases and subsequently
decreases, since its first differences form a concave sequence
starting nonnegative. Its prefix averages attain their minimum
at one of the ends. To see the third-difference sign, use
\[
 \Delta^3[(i-1)z^{i-1}]
 =z^{i-1}(1-z)^2(3z+(i-1)(z-1))
\]
at $z=L,L/q,Q$. This gives
\[
 \Delta^3 a_i\le B\rho^3 q^{-i}+3\rho^5
 -3\rho^3\omega bq^{-1}(L/q)^i(1-\rho-\rho^2)^2<0
\]
because $L^i\ge .8$ and $B/b+3\rho^2/b<1.35$.
For the term $3\rho^5$, the combined contribution at $z=L$ is at most
$\rho^5 L^i(3\omega-B/b-\rho(m_0-B))\le3\rho^5$, where
$m_0=-aG_*+bLv+\rho^2a$.

For the $e_i$ bound put $x=i\rho$. Dropping
$((i-1)\omega-i)u_i\le0$, using $\omega q\le1-\rho/2$,
$Q^{r-i}\le t_i$ and $.59(1-x)\le u_i\le1-x$ gives
\[
 e_i\le (1-\rho/2)(x-\rho)^2(1-x)
       +\rho x(1-.59(1-x)).
\]
The average of this cubic through $k$ is at most $E_*$.
Indeed put $w=(k-1)\rho$, so $0\le w\le1-2\rho$.
At fixed $w$ the average minus $E_*$ is convex in $\rho$.
Its quadratic and cubic coefficients are
$7w^2/24+263w/600+.41$ and $w/12+.59$, respectively, by
summing the powers. At $\rho=0$ the average is
$w^2/3-w^3/4\le64/729$. At $\rho=.2$ its derivative in $w$ is
$-27w^2/40+703w/1500+347/3750>0$ for $0\le w\le.6$.
This leaves the edge $w=1-2\rho$, where $E_*$ minus the average
is $7/600-\rho/100-29\rho^2/150+\rho^3/12>0$.

\paragraph{Arithmetic for the three bounds.}
First the average used in \eqref{n14:mixed} is
$1-2(b/q^2-2\rho)/(Q(1-2\rho))$. With
$b\le b_+=.367880+.18405\rho-.07\rho^2$ this average minus $.255$,
multiplied by $Q(1-2\rho)$, is at least
\[
 .00924-.07462\rho+.15804\rho^2-.0881\rho^3+.14\rho^4.
\]
This decreases to a positive value at $\rho=.2$.

To check \eqref{n14:three} write $m_0=-aG_*+bLv+\rho^2 a$,
$\Lambda=B/b$.
Geometric summation gives
\begin{align*}
 \bar a_n={}&(1-G_*)(m_0-B)
 +\Lambda\left(\frac{1-b/q}{Q}-\frac{G_*}\rho\right)
 -\epsilon(q/b)(1-2B)\\
 &+\omega\left(q\left(1-(1+2\rho)\frac{G_*}\rho\right)
 -\frac{b/q^3-\rho q(3+2\rho)\Lambda}{(1-\rho-\rho^2)^2}\right),\\
 a_1={}&L m_0-\rho\Lambda(1-b/q),\\
 \frac{a_2-a_1}{\rho^2}={}&-a_1+
 \big(.375-.625\rho-\rho\omega-G_*\big)(1-b/q^2)
 -L(\epsilon/\rho)q^2/b.
\end{align*}
Use $b_\pm$ and \eqref{uniform:approx} for $b,G_*/\rho$,
with $\Lambda=1+\rho G_*$ and $B=b\Lambda$.
Bound each signed term separately. In the last line distribute
$1-b/q^2$ over the positive and negative terms. In the first line
the bracket multiplying $\Lambda$ is positive, and we group
\[
 (1-G_*)(m_0-B)
 =(1-G_*)\big(\rho^2-G_*+b(QG_*+Lv-1-\rho^2)\big).
\]
This decreases with $G_*$, since $m_0-B>-.36$ and
$(1-G_*)(1-bQ)>.53$. Use the upper bound on $G_*$, then $b_+$
at $v=.42$ and $b_-$ at $v=1.08$ according to the sign of the
coefficient of $b$. At the latter endpoint use
$QG_*\ge .384\rho$ and $.08+.384\rho-2.08\rho^2>0$.

Use the differences in \eqref{n14:three}, dividing the last
by $\rho^2$. After these substitutions multiply respectively by
$Q(1-\rho-\rho^2)^2 b_-$, $Q^2$, $Q^2 b_-$. The quadratic
reduction using \eqref{app:fixed-quadratic} gives the following lower bounds in millionths.
We give each quadratic as its three coefficients in ascending order,
rounding down, and the last column bounds the minimum on $[0,1]$.
\[
 \begin{array}{cc|rrr|r}
 v&\text{difference}&1&x&x^2&\text{lower bound}\\\hline
 .42&1&5&46&155&5\\
    &2&153&-532&4814&138\\
    &3&158815&-176287&35740&18260\\\hline
 1.08&1&7&41&19&7\\
     &2&159&5070&-3228&159\\
     &3&69494&-115957&46590&127
 \end{array}
\]
All three original comparisons are affine in $v$.
This proves \eqref{n14:pre}.

\subsubsection{Clipping the positive coefficients}
Set
\begin{equation}\label{n14:parameters}
 \theta=.063,\quad L_*=1.35,\quad J=.052-.11\rho,\quad
 \zeta=.083(1-5\rho+4\rho^2),\quad
 \phi(x)=x-\zeta x(1-x).
\end{equation}
For $.42\le v\le1.08$ take
\[
 C=C_0=.4764+.526v+.225\rho-.25\rho^2,\qquad C_+=1+h_+.
\]
We allow $C>C_+$, in which case $X_i=x_i$ on all positives.
Below $.42$ take $C=.74$. Here too $C\ge C_0$.

\paragraph{Clipping.}
On increasing labels,
\begin{equation}\label{n14:clip}
 x_i^2(\phi(x_i)-4.22g_i)\le X_i^2\phi(X_i).
\end{equation}
Only $x_i>C$ needs proof. In checking $C$ for $v\le.42$, replace $v$ by $.42$ in the bound on the covariance. This weakens that bound and gives $C_0\le.733$. Set $y=bc_i,\ u'=\mu-p y$.
We have
\[
 yg_i\ge n D(y),\qquad
 D(y)=y(A-u')-\rho^3 u'(1-u')-(\rho-\rho^3)(b^2v-\kappa y^2)/q^2 .
\]
Indeed $\cov(F_{i1},K_iF_{i0})\le0$ by positive correlation,
and $\cov(F_{i0},K_iF_{i0})$ has lower multipliers $-\rho,-\rho^3$
on the linear and higher parts. By unateness the squared linear
norm of $F_{i0}$ is bounded by $(b^2v-\kappa y^2)/q^2$.
Replacing $\mu$ by $a$ decreases $D$ on $y\ge b C_0/q$.
For this replacement write
\begin{align*}
 \frac{q^2 D(bx/q)}{\rho b^2}
 &=H_c x^2-D_c x-E_c-Lv,\qquad H_c=q+\rho^2 p^2+\rho L,\\
 D_c&=q(G_*+\rho^2 p(2a-1)/b),\qquad E_c=\rho^2q^2 a/b.
\end{align*}
The right hand side is positive at $x=C_0$. More explicitly, for
$u_c=C_0-.526v$ it suffices to prove positivity of both differences below.
\begin{align*}
 &4H_c(Lu_c/.526-E_c)-(D_c+L/.526)^2,\\
 &4.22 Q\big(H_c b/q-bD_c/(1.38q)\big)-1.5-.506\zeta.
\end{align*}
In the first inequality eliminate $v=(C_0-u_c)/.526$ before
completing the square. For both inequalities substitute $b=.36787+.17\rho$ and
$G_*=\rho/2-\rho^2/6+3\rho^3/8$. These are lower and upper
bounds respectively by Section~\ref{app:fixed-4}. They increase $D_c,E_c$.
The second difference increases with $b$ since
$H_c/q>(G_*-2\rho^2p)/1.38$.

For a short verification multiply the first difference by
$(1+\rho)^4 b^2$ after substitution. Its first four coefficients
in ascending order exceed $.00114,-.0201,-.016,1.25$.
The next two exceed $1,-3$ and all later coefficients exceed $-6$.
The tail starting in degree four is nonnegative since
$1-3\rho-6\rho^2/(1-\rho)>0$. Using
$\rho^3\ge.15\rho^2-.075^2\rho$ leaves a quadratic with negative
discriminant. The second difference multiplied by $1+\rho$ has
first three coefficients above $.01,.37,0$ and all later ones
above $-4$, so is positive as $.37>4\rho^2/(1-\rho)$.

For $C_0<x\le1+h_+$,
\[
 \frac{x^2\phi(x)-C_0^2\phi(C_0)}{x-C_0}
 \le(1.5+.506\zeta)x(x+C_0)
\]
by factoring the differences of cubes and fourth powers.
Now subtract the quadratic at $C_0$ and use $2C_0>1.38$.
This proves \eqref{n14:clip}.

\subsubsection{One comparison for the marked coefficients}
We now prove the scalar estimate used with the square.
Take $.42\le v\le1.08$. Set $V_*=v-R_0$, $Z=QC^2-V_*$ and $w_0=1.07-v$.
We choose the upper bound $\mathcal D$ affine in $v$ so that the
last square will need only the two ends of each interval. We use
$Y_*$ to majorize the crossing point of two bounds on $W$. Put
\begin{align*}
 \mathcal F&=.47-(.59-.135\rho)(v-.42),\\
 \mathcal D&=.455+.804\rho-1.38\rho^2+(v-.85)(.46+1.05\rho-2.69\rho^2),\\
 Y_*&=.146-.698\rho+2.09\rho^2+(.925+1.307\rho)w_0+(.24-1.86\rho)w_0^2.
\end{align*}
Let $\mathcal F(W)$ be affine from $.47$ at $0$ to $\mathcal F$
at $V_*$. We claim
\begin{equation}\label{n14:sc}
 \sum_{\rm pos}w_i\big(\phi(x_i)-4.22g_i\big)
 +\mathcal F(W)N-L_*\Psi(m_*)-JW(W-\rho C^2)\le\mathcal D .
\end{equation}
The dependence of $\mathcal F(W)$ on $W$ will let us use the
mixed term $D_N N(v-N)$ in \eqref{n14:sq}.

\paragraph{Dispersion.}
Write
\[
 M_i=X_i^2,\quad \bar M=W/Q,\quad
 G_c=1-\zeta+\zeta C,\quad
 K_*=L_*(d_*-E_*(C_+-C)).
\]
We will use
\[
 \lambda_*=.868-.13\rho\le1-\frac{L_* E_*}{G_c}.
\]
For $0\le u\le Q C^2$ define
\[
 \alpha(u)=\frac{L_* c_*}{C^2}\left(1+\frac{u}{Q C^2}\right),
 \qquad
 \Delta(u)=\alpha(u)(C^2-u/Q)
       =L_* c_*\left(1-\frac{u^2}{Q^2 C^4}\right).
\]
The squared prefix in \eqref{n14:pre} gives
\begin{align}
 L_*\Psi(m_*)\ge{}&K_* W+
 \alpha(W)\rho\sum_{i\le n}(M_i-\bar M)^2\notag\\
 &-(1-\lambda_*)\rho\sum_{i\le n}M_i(\phi(C)-\phi(X_i)).
 \label{n14:pay}
\end{align}
For the error, $\sum_{i\le k} e_i z_i\le k E_* z_k$ since
$z_i$ increases. Sum by parts with weights $M_i$ and use
$\sum_{k=1}^n(M_k-M_{k+1})kz_k=\sum_i M_i(C_+-X_i)$,
where $M_{n+1}=0$, and $\phi(C)-\phi(X_i)\ge G_c(C-X_i)$.
For the positive term in \eqref{n14:pay} put $\delta_k=M_k-M_{k+1}$
for $1\le k<n$. Write $u=k/n$ and let $\ell_k$ be the
difference between the averages of the first $k$ and the last
$n-k$ values of $M_i$. The variance is
\[
 \frac1n\sum_{i\le n}(M_i-\bar M)^2
    =\sum_{k<n}\delta_k u(1-u)\ell_k.
\]
Summing the first inequality of \eqref{n14:pre} by parts gives
the excess $c_*\sum_{k<n}\delta_k u(1-u)(1+u)$ in the average.
Now use
\[
 \ell_k\le\min\{C^2,(C^2-\bar M)/(1-u)\}
 \le C^2(1+u)/(1+\bar M/C^2).
\]
For the second inequality use the first bound if $u\ge\bar M/C^2$
and the second otherwise.

Put $y=X_r\in[0,H_0]$. A chord in $X_i^2$, valid also with
$y$ replaced by zero, gives
\begin{align}
 \lambda_*\rho\sum_{i\le n}M_i(\phi(C)-\phi(X_i))
 \ge{}& \lambda_* y^2\left(\frac{1-\zeta}{C+y}+\zeta\right)
                   (QC^2-W)\notag\\
 &+\alpha(W)\rho\sum_{i\le n}(M_i-y^2)(C^2-M_i).
 \label{n14:ch}
\end{align}
Indeed for $y<x\le C$, the derivative with respect to $x^2$ of
\[
 \frac{x^2(\phi(x)-\phi(y))}{x^2-y^2}
   =x^2\left(\frac{1-\zeta}{x+y}+\zeta\right)
\]
is at least $(1-\zeta)3/(8C)+\zeta$. After multiplication by
$\lambda_*$ this is at least $\alpha(W)$.
The numerical check below uses $\alpha(W)\le\alpha(V_*)$.
Subtract the value at $x$ from the value at $C$, multiply by
$x^2-y^2$ and sum to obtain \eqref{n14:ch}.
The two terms multiplied by $\alpha(W)$ in
\eqref{n14:pay} and \eqref{n14:ch} sum to $\Delta(W)(W-Q y^2)$.

\paragraph{Reduction to two endpoints and a crossing.}
Put
\[
 \Delta_*=\Delta(V_*),\quad J_*=J(2V_*-\rho C^2),\qquad
 U_*=\phi(C)-K_*-\Delta_*-J_*,\quad
 f(y)=y^2\left(\frac{1-\zeta}{C+y}+\zeta\right).
\]
We have $C>H_0\ge x_r=y$ by \eqref{n13:plane}. Thus
\[
 Qy^2\le W\le\min\{V_*,W_P(y)\},\qquad
 W_P(y)=Q\left(y^2+\frac{(C+y)(H_0-y)}P\right)
\]
by $X_i^2-y^2\le(C+y)(X_i-y)$ and Proposition~\ref{n13:res}.
Since $\Delta$ decreases, replace it by $\Delta_*$ in the
dispersion bound, and use $-JW^2\le J(V_*^2-2V_*W)$.
Together with \eqref{n14:clip} and the bound $x_i\le y$ on the
positive tail up to $o(1)$, this bounds the left side of
\eqref{n14:sc} above by
\[
 \mathcal L(y,W)=(v-W)\phi(y)+W U_*-\lambda_* f(y)(QC^2-W)
                    +Q\Delta_*y^2+JV_*^2
\]
when $\mathcal F(W)\le\phi(y)$. Indeed the tail and the negatives
together have weight at most $v-W$. Otherwise use the zero base point
in \eqref{n14:ch} and the bound
$\mathcal L(0,W)+(v-W)\mathcal F(W)$. This last expression is convex
in $W$, so it suffices to take $0,V_*$.

For fixed $y$ the expression $\mathcal L(y,W)$ is affine in $W$.
At $W=Qy^2,V_*,W_P(y)$ denote its values by $F_n,F_V,F_P$ respectively.
The following formulas account for all three.
\begin{align*}
 F_n(y)&=v\phi(y)+Qy^2\big((1-\lambda_*)(\phi(C)-\phi(y))-K_*-J_*\big)
                         +JV_*^2,\\
 F_V(y)&=V_*U_*+JV_*^2+R_0\phi(y)-\lambda_*Z f(y)+Q\Delta_*y^2,\\
 \frac PQ F_P(y)&=\frac PQ F_n(y)+(H_0-y)
 \big(CU_*+(U_*-C(1-\zeta))y-(1-\lambda_*) y^2(G_c+\zeta y)\big).
\end{align*}
On $[0,H_0]$, $F_n$ is increasing. On $[0,.86]$, $F_V$ is increasing.
Also $0<Y_*\le.86$ and $W_P(Y_*)\le V_*$.
Consequently we may use $F_V(Y_*)$ up to $Y_*$ whenever the upper
endpoint is wanted. If the true upper endpoint is smaller than $V_*$,
the value there is between the values at $Qy^2$ and $V_*$.
Beyond $Y_*$, if this part occurs, $W_P(y)\le V_*$ as $W_P$ decreases.
The polynomial $F_P$ is convex there. Its value at $Y_*$ is controlled
as before and $F_P(H_0)=F_n(H_0)$. Thus the only values to compare
with $\mathcal D$ are
\begin{equation}\label{n14:four}
 .47v+JV_*^2,\quad V_*U_*+JV_*^2+R_0\mathcal F,\quad
 F_n(H_0),\quad F_V(Y_*).
\end{equation}

\paragraph{Arithmetic of the comparison.}
For the derivative of $F_n$ use the lower bound
\[
 d_n=v(1-\zeta)-Q\big(4(1-\lambda_*)H_0^2+2H_0(K_*+J_*)\big)
\]
if $K_*+J_*\ge0$. Otherwise drop that term, giving positivity at once.
For $F_V$ take the tangent to $1-C^2/(C+y)^2$ at $.4$ to obtain
\[
 F'_V(y)\ge d(y):=
 R_0(1-\zeta)+2yQ\Delta_*-\lambda_*Z\left(
 (1-\zeta)\left(1-\frac{C^2}{(C+.4)^2}
       +\frac{2C^2(y-.4)}{(C+.4)^3}\right)+2\zeta y\right).
\]
For convexity, the fourth coefficient of $(P/Q) F_P$ is nonnegative,
and the cubic coefficient is at least $(1-\lambda_*)(1-P)(1-\zeta)$.
Thus half its second derivative from $Y_*$ onwards is at least
\[
 d_P=Pv\zeta/Q+(1-P)(K_*+J_*)-\zeta C^2+\Delta_*
 +(1-\lambda_*)G_c(PC-H_0)+3Y_*(1-\lambda_*)(1-P)(1-\zeta).
\]

Here are details of all the polynomial bounds. Write $D_0'=Q^2 C^4$,
so $D_0'\Delta_*=L_*c_*(D_0'-V_*^2)$. The first table gives lower bounds
for $Z$, the two estimates used in \eqref{n14:pay}, \eqref{n14:ch},
the crossing test and the derivative tests, in that order. The columns
after $Z$ are
\begin{align*}
 d_\lambda&=(1-\lambda_*)G_c-L_*E_*,
 & d_\alpha&=QC^4\big(\lambda_*(\zeta+3(1-\zeta)/(8C))-\alpha(V_*)\big),\\
 d_y&=P(V_*-W_P(Y_*)),&
 d_0',d_1'&=D_0'(C+.4)^3\,d(y)\quad(y=0,.86).
\end{align*}
\[
 \begin{array}{cccccccc}
 Z&d_\lambda&d_\alpha&d_y&d_n&d_0'&d_1'&D_0'd_P\\\hline
 .050&.00042&.0014&.00047&.053&.012&.011&.019
 \end{array}
\]
For the four differences of $\mathcal D$ and \eqref{n14:four}
multiply by $1,D_0',1,D_0'(C+Y_*)$, respectively. Lower bounds are
\[
 .0039,\qquad .00013,\qquad .00044,\qquad .00007 .
\]
For reproduction use $x=1-5\rho$ and $v=.42+.66z$.
In the table use bidegree $(3,3)$ except for $d_y$, where $(4,4)$
suffices. For the four differences use equal degrees $3,5,4,5$
respectively. Only in the last check take $v=.42+.33z$ and
$v=.75+.33z$ separately. The two lower bounds there are
$.00081,.00007$. The bounds $0<Y_*\le.86$ follow at once by
monotonicity in $w_0$ and the two resulting quadratics in $\rho$.
These comparisons prove \eqref{n14:sc}.

\subsection{Choosing the square}\label{app:fixed-8}
\noindent\emph{Completing the induction from five rows}\par
We finish Proposition~\ref{n14:central} using the notation of
\hyperref[app:fixed-7]{\emph{The square and the marked variance}}.
The parameter $e$ is the mean difference of the sections, so
$0\le e\le.14$. We give all the sign checks below.

\subsubsection{The test}
Put
\[
 D_j=j^2(1-4\rho+\rho^2),\qquad
 r_-=2jQ(1+\rho+d)+D_j,\qquad r_+=r_-+D_jh_+.
\]
Use $\theta,L_*,J,\zeta,\phi$ from \eqref{n14:parameters}.
For $.42\le v\le1.08$ take the following consecutive intervals,
using either test at a common endpoint.
\[
 [.42,.79],\qquad [.79,.95],\qquad [.95,1.08].
\]
Choose the parameters in \eqref{n14:sq} as follows. Divide all entries
by $1000$ and interpolate linearly between the two rows of each pair
as $\rho$ goes from $0$ to $1/5$. Set
$t=-2\tau/(1+\tau^2)$ and $\sigma=(1-\tau^2)/(1+\tau^2)$.
\[
\begin{array}{c|rrrrrrrrr}
 &\tau&w&j&\ell&z&u&d&\gamma&h\\\hline
1&472&639&404&777&1720&493&86&1273&-1\\
 &312&920&326&786&1720&735&-5&1219&-112\\\hline
2&450&661&318&885&1702&699&132&1310&8\\
 &311&852&247&1282&1856&873&104&1394&-129\\\hline
3&382&695&302&1573&1733&798&80&1276&23\\
 &332&789&211&1393&1942&918&118&1475&-155
\end{array}
\]
We require the following three groups of positive differences.
\begin{align*}
 \text{(I)}\quad& M_0\gamma+R(D_0-\ell b),\quad
 2(M_0+Rd)-2Rj(1+h_+)-4.22 r_+,\quad 2Rj-1.35r_+,\\
 &D_j-r_+\zeta,\quad 6-\eta,\\
 \text{(II)}\quad&2j^2(\rho+\theta-t^2\rho)(.255-h_+)-Jr_+(\rho+\theta),\\
 \text{(III)}\quad&\eta-\theta q/b-2Rj(1+h_+)^2 Q(1-G_*).
\end{align*}
The two comparisons needed are
\begin{align}
 T+\eta m_*+\theta\rho^3(\nu-v)+vO+r_+\mathcal D&<0,
 \label{n16:pos}\\
 H_-(c,y)-O&\le r_- \mathcal F(W)+D_N W ,
 \label{n16:neg}
\end{align}
where $y=t_i'$ for a negative coordinate and $c=|c_i|$.

To see sufficiency, use $r_0=(r_-+D_jh_0)/(1+\zeta h_0)$.
By (I), $0<r_-\le r_0\le r_+$ and $H_+(x)-r_0\phi(x)$ is convex,
with value $O$ at $0,1+h_0$. Since $v-N\ge W$, \eqref{n16:neg}
and the exact fourth moment in \eqref{n14:sq} together allow us
to charge the negative coordinates at most $N(O+r_0\mathcal F(W))$.
By \eqref{n14:variance} the cost in positive $g_i$ of using
$\Psi(m)$ is included in (I). In fact we may use $\max(0,\Psi(m))$
by nonnegativity. Its slope is at most
\[
 \rho\sum_{i\le n} L^i X_i^2
 \le (1+h_+)^2 Q (1-G_*)
\]
by geometric summation. Thus (III) and \eqref{n14:m} let us replace
$m$ by $m_*$ while paying $\theta\rho v_2$ in \eqref{n14:mixed}.
By (I) and (II) the two squares now contribute at least the
allowances $r_0 L_* \Psi(m_*)$ and $r_0 J W(W-\rho C^2)$,
apart from the remaining error $\theta\rho^3(\nu-v)$.
For the latter allowance use zero if $W<\rho C^2$.
Applying \eqref{n14:sc} gives a contradiction to \eqref{n16:pos}.

\paragraph{The specialization for $v\le.42$.}
Take
\[
 t=-1,\quad j=.75,\quad z=1.75,\quad \gamma=1,\qquad
 \sigma=w=\ell=u=d=h=0 .
\]
Drop the last two expectations in \eqref{n14:sq}. It suffices to
check \eqref{n16:pos} with $\theta=0$ and $\mathcal D=v\phi(.74)$.
Indeed $M_0=5.25$, $2M_0>4.22r_+$, $D_j\ge r_+\zeta$ and
$0<\eta<10$ by substitution. On positives use the same secant
and \eqref{n14:clip}. On negatives $D=2A-1-\rho$ and
$M_0+2D>0$. The two powers of $c$ outside $k$ give a nonpositive
sum since $c\le1.72$ and $1+\rho+D=2A\ge1.18$.
By \eqref{n14:negative} and \eqref{n14:kg},
\[
 k\le .14(1-\rho^2)^2 A+Q\max\{\rho^2 A,\rho(1+\rho)B/4\}
 \le .089+.08\rho
\]
using $A\le.633-.18\rho$, $B\le.41$ and $Q\rho A\le.104$.
Hence
\[
 H_--O\le(11.57-4\rho)(.089+.08\rho)<1.14<r_-\phi(.74).
\]
This proves sufficiency also in the first range.

\subsubsection{Reduction of the sign checks}
\paragraph{The positive comparison (IV).}
The left side of \eqref{n16:pos} is convex separately in $v,e$.
Indeed the coefficient of $v^2$ is $3j^2$ in every case. The coefficient of $e^2$ is
\[
 G_*^2\big(1-\rho^2 Q-(1+\theta)\rho^5-\eta b\rho(1+\rho^3)\big)\ge0
\]
since $\eta<10$ and $b<.41$. Thus we check the four corners.
At $v=0$, after division by $\rho(1-e)$ the left side is at most
\[
 \tfrac14\rho+\frac{\rho\mu}{b^2(1-e)}
 +\frac{\rho\nu}{1-e}\big(\rho^2+4jz^2 b\big)
 -(4jz^2-2\alpha)\mu\cdot.48 <0.
\]
Indeed $G_*/\rho\ge.48$, $\alpha<.5$, $.596<\mu<.633$,
$b\nu/(1-e)<.633$, $\nu/(1-e)<1.72$ and
$\rho/b^2\le.2/(.36787+.17\cdot.2)^2$ by the weight bounds.
The other endpoint $.42$ for this specialization is included
in the arithmetic below.

\paragraph{A common tangent on negative coordinates.}
In \eqref{n16:neg} the right side is affine in $W$ and
$0\le W\le V_*$. Its endpoint values are
\[
 F_1=.47r_-,\qquad F_2=r_-\mathcal F+D_N(v-R_0).
\]
Use $e=.14$ and the upper endpoint of the $v$ interval.
Indeed $B_2$ increases with $e$ and $\gamma>1$. In $O+F_i-H_-$
the derivative in $v$ is $3j^2(1-\gamma^4)$ for $i=1$. For $i=2$
it is at most $-6j^2(\gamma^2-1)+.081D_N<0$ since
$R_0'\ge-.081$, $\mathcal F$ decreases and $\gamma<1.5$.
Write $O+F_i-H_-=P(y)-cL(y)-ac^2$, using $a,L$ locally.
Both $P,L$ are quadratic. Their coefficients in ascending order
are given below, with
\[
 D'=D_0-\ell b,\quad E'=\ell b/A,\quad M'=M_0\gamma+RD',
 \quad k_0=Q(\rho+\rho^2)B/4,\quad k_1=Q\rho^2 A-k_0 .
\]
\begin{align*}
 P_0={}&B_2(1-\gamma^2)+B_1(1-\gamma)+d^2-2dD_0+
 3j^2v(1-\gamma^4)+F_i-2M'k_0+(D')^2+2\ell bd\gamma,\\
 P_1={}&-2(M'k_1+RE'k_0)+2D'E'-2E'd\gamma,\qquad
 P_2=(E')^2-2RE'k_1,\\
 L_0={}&-2jg(1+\rho+D')\gamma^2,\qquad
 L_1=-2jgE'\gamma^2+2M'Q(1-\rho^2)b,\\
 L_2={}&2RE'Q(1-\rho^2)b,\qquad a=j^2(1-6\kappa)\gamma^4 .
\end{align*}
By \eqref{n14:negative},
$c\le A/b$ and $cy\le C'=.14(1+\rho)A/b$.
For $l=3/4$ put
\[
 b_0=2L_0/l+3aC'/l^2,\qquad b_1=-L_0/l^2-2aC'/l^3.
\]
Group (V) of the sign checks consists of
\[
 -L_0-a(A/b+2C'/l)>0,\qquad P_2>0 .
\]
The first gives the uniform bound
\[
 L_0+ac\le y(b_0+b_1y).
\]
Indeed, for $y\ge\xi=.14(1+\rho)$ use $c\le C'/y$ and
\[
 y^2(b_0+b_1 y)-L_0 y-aC'=(y-l)^2(b_1 y-aC'/l^2)\ge0 .
\]
For $0\le y\le\xi$ use $c\le C'/\xi$ and the fact that
$y(b_0+b_1y)$ decreases up to $\xi$, since $b_1>0$ and its
derivative at $l$ is $-aC'/l^2$.
It remains to take $cy=0,C'$ in
\[
 P(y)-cy\big(L_1+b_0+(L_2+b_1)y\big).
\]
Thus groups (VI) and (VII), for $F_1,F_2$ respectively, require
only the two positive differences
\[
 4P_2P_0-P_1^2,\qquad
 4P_2(P_0-C'(L_1+b_0))-(P_1-C'(L_2+b_1))^2 .
\]

\subsubsection{Arithmetic with cubic polynomials}
We describe the arithmetic for the seven comparisons. Four
coefficients suffice. Put $Z=10\rho-1$ and use
\[
 \mathcal W=Z^4-Z^2+\tfrac18=(Z^2-\tfrac12)^2-\tfrac18,
 \qquad |\mathcal W|\le\tfrac18.
\]
Write $H=[H]+\mathcal W H_1$ by polynomial division, with $[H]$ of
degree at most three, and put $\epsilon(H)=|H_1|_1/8$, where
$|\cdot|_1$ sums the absolute values of the coefficients.
Represent each expression by a cubic $P$ and an absolute error $E$.
Add errors under addition and subtraction. Use
\[
\begin{aligned}
 (P,E)(P',E')&=\big([PP'],\epsilon(PP')+
                 E|P'|_1+E'|P|_1+EE'\big),\\
 (P,E)^{-1}&=\left(U,
 \frac{\epsilon(PU)+E|U|_1}{p_0-\sum_{i=1}^3|p_i|-E}\right),
 \quad [PU]=1,\quad P=\sum_{i=0}^3p_i Z^i .
\end{aligned}
\]
The second rule follows by multiplying back. The denominator
is positive for the inverted factors $1+\rho,1+\tau^2,j,b,A$.
For an explicit inverse put $y=Z^2$, $P=A_0(y)+Z B_0(y)$.
Reduce $D=A_0^2-yB_0^2$ modulo $y^2-y+1/8$. Then
$D(y)D(1-y)$ reduces to a constant, and $U$ is the reduction of
$(A_0-ZB_0)D(1-y)$ divided by this constant.

For $b,G_*$ start with the two degree-seven lists in
Section~\ref{n10:cap:ages}, multiplying the first by $.36787944$.
Geometric summation allows errors $.0000012,.0000032$
respectively. Substitute $\rho=(1+Z)/10$, reduce once, and add
$\epsilon$ of the polynomial reduced. For orientation, the resulting
coefficients and errors in millionths, to three decimals, are
\[
\begin{array}{c|rrrr|r}
 b&385543.489&16968.092&-664.778&30.967&1.413\\
 G_*&48690.707&47719.799&-649.791&319.813&4.503
\end{array}
\]

For each test take the degree-six Bernstein coefficients of the
resulting cubic on $Z=\pm x$, $0\le x\le1$, and subtract the
error. The table gives lower bounds in units of $10^{-6}$, taking
the negative of the left side in (IV).
\[
\begin{array}{c|rrrrrrr}
 &\mathrm I&\mathrm{II}&\mathrm{III}&\mathrm{IV}
 &\mathrm V&\mathrm{VI}&\mathrm{VII}\\\hline
 1&16800&1460&541000&4600&204000&127000&22700\\
 2&3500&70&153000&580&265000&120000&8200\\
 3&2900&84&3900&550&183000&30100&1800
\end{array}
\]
For the specialization at $.42$ the lower bound in (IV) is $.014$.
Use products from left to right after powers and parentheses,
$B=b(1+\rho G_*)$, $q=1/(1+\rho)$, $p=\rho q$, $g=Qq$,
$\kappa=pq$. In (IV) use $\nu=(a/b+(\rho G_*)^2e)(1-e)$ and
$-Be(2\ell(u-d^2/(4j))-\ell^2)$ for the last term of $T$.

For instance, in the last row the coefficients for (II) and for
the worst corner $(v,e)=(.95,.14)$ in (IV) are within $.01$ of
the entries below. The last column bounds the error before rounding.
\[
\begin{array}{c|rrrr|r}
 {\rm II}&142.847&260.500&455.101&-155.666&1.65\\
 {\rm IV}&3998.042&3209.386&-62.936&-4113.305&2024
\end{array}
\]
In both cases the least coefficient is on the negative half.
For a cubic with coefficients $(a,b',c,d)$ and error $E$, the
two minima occur at indices $2,3$, respectively. Thus the lower
bounds to use for these particular entries are
\[
 a-b'/3+c/15-E,\qquad a-b'/2+c/5-d/20-E .
\]
Even allowing $.01$ in each coefficient gives more than $84$ and $550$,
respectively. All comparisons use rational arithmetic.
If rounding the coefficients to the nearest multiple of
$\varepsilon$, allow an additional $2\varepsilon$ in the error at each operation.

This proves \eqref{n16:pos} and \eqref{n16:neg}, hence
Proposition~\ref{n14:central}. \hfill$\square$
\endgroup


\begin{thebibliography}{99}

\bibitem{afhrrs}
N. Alon, P. Frankl, H. Huang, V. R\"odl, A. Ruci\'nski and B. Sudakov,
Large matchings in uniform hypergraphs and the conjectures of Erd\H{o}s
and Samuels, \emph{J. Combin. Theory Ser. A} \textbf{119} (2012), 1200--1215.

\bibitem{arras2019stein}
B. Arras and C. Houdr\'e,
\emph{On Stein's Method for Infinitely Divisible Laws with Finite First Moment},
SpringerBriefs in Probability and Mathematical Statistics, Springer, Cham, 2019.

\bibitem{berger2022levy}
D. Berger, F. K\"uhn and R. L. Schilling,
L\'evy processes, generalized moments and uniform integrability,
\emph{Probab. Math. Statist.} \textbf{42} (2022), 109--131.

\bibitem{brz}
Z. W. Birnbaum, J. Raymond and H. S. Zuckerman, A generalization of
Tshebyshev's inequality to two dimensions, \emph{Ann. Math. Statist.}
\textbf{18} (1947), 70--79.

\bibitem{bde}
B. Bollob\'as, D. E. Daykin and P. Erd\H{o}s, Sets of independent edges of
a hypergraph, \emph{Quart. J. Math. Oxford Ser. (2)} \textbf{27} (1976), 25--32.

\bibitem{clz}
M. Cao, H. Liu and H. Zhang, A near-optimal linear range for the
Erd\H{o}s matching conjecture,
\href{https://arxiv.org/abs/2608.19118v2}{arXiv:2608.19118v2} (2026).

\bibitem{csw}
C. Chi, S. Sun and Y. Wang, A proof of the Erd\H{o}s matching conjecture
for large matchings via sharp tail probability for sums of i.i.d.\
nonnegative random variables,
\href{https://arxiv.org/abs/2610.16203v1}{arXiv:2610.16203v1} (2026).

\bibitem{dkw}
A. Dvoretzky, J. Kiefer and J. Wolfowitz, Asymptotic minimax character of the
sample distribution function and of the classical multinomial estimator,
\emph{Ann. Math. Statist.} \textbf{27} (1956), 642--669.
\href{https://doi.org/10.1214/aoms/1177728174}{doi:10.1214/aoms/1177728174}.

\bibitem{duchi}
J. Duchi, \emph{Statistics and Information Theory}, Stanford University lecture notes,
2025, \href{https://web.stanford.edu/class/ee377/lecture-notes.pdf\#page=32}{p.~31, Proposition 2.2.9(a)}.

\bibitem{erdos}
P. Erd\H{o}s, A problem on independent \(r\)-tuples,
\emph{Ann. Univ. Sci. Budapest. E\"otv\"os Sect. Math.}
\textbf{8} (1965), 93--95.

\bibitem{eg}
P. Erd\H{o}s and T. Gallai, On maximal paths and circuits of graphs,
\emph{Acta Math. Acad. Sci. Hungar.} \textbf{10} (1959), 337--356.

\bibitem{ekr}
P. Erd\H{o}s, C. Ko and R. Rado, Intersection theorems for systems of
finite sets, \emph{Quart. J. Math. Oxford Ser. (2)} \textbf{12} (1961), 313--320.

\bibitem{fshift}
P. Frankl, The shifting technique in extremal set theory, in
\emph{Surveys in Combinatorics 1987}, London Math. Soc. Lecture Note Ser.
123, Cambridge University Press, 1987, 81--110.

\bibitem{flin}
P. Frankl, Improved bounds for Erd\H{o}s' matching conjecture,
\emph{J. Combin. Theory Ser. A} \textbf{120} (2013), 1068--1072.

\bibitem{f3}
P. Frankl, On the maximum number of edges in a hypergraph with given
matching number, \emph{Discrete Appl. Math.} \textbf{216} (2017), 562--581.

\bibitem{fnear}
P. Frankl, Proof of the Erd\H{o}s matching conjecture in a new range,
\emph{Israel J. Math.} \textbf{222} (2017), 421--430.

\bibitem{FrKup2020}
P. Frankl and A. Kupavskii, Simple juntas for shifted families,
\emph{Discrete Anal.} (2020), Paper No.~14, 18~pp.
\href{https://doi.org/10.19086/da.14507}{doi:10.19086/da.14507}.
\href{https://arxiv.org/abs/1901.03816}{arXiv:1901.03816}.

\bibitem{fk}
P. Frankl and A. Kupavskii, The Erd\H{o}s matching conjecture and
concentration inequalities, \emph{J. Combin. Theory Ser. B} \textbf{157}
(2022), 366--400.

\bibitem{flmw}
P. Frankl, H. Lu, J. Ma and Y. Wu, Towards the Erd\H{o}s matching conjecture
for 4-uniform hypergraphs: stability and applications,
\emph{Mathematika} \textbf{72} (2026), e70133.

\bibitem{flm}
P. Frankl, T. \L uczak and K. Mieczkowska, On matchings in hypergraphs,
\emph{Electron. J. Combin.} \textbf{19} (2012), no.~2, P42.

\bibitem{frr}
P. Frankl, V. R\"odl and A. Ruci\'nski, On the maximum number of edges in
a triple system not containing a disjoint family of a given size,
\emph{Combin. Probab. Comput.} \textbf{21} (2012), 141--148.

\bibitem{frrshort}
P. Frankl, V. R\"odl and A. Ruci\'nski, A short proof of Erd\H{o}s'
conjecture for triple systems, \emph{Acta Math. Hungar.} \textbf{151}
(2017), 495--509.

\bibitem{fu}
W. Fu, Y. Han, G. Wang, J. Yan, P. Zhang and Z. Zhou,
Sharp small-deviation inequalities for sums of independent nonnegative
random variables,
\href{https://arxiv.org/abs/2607.23980v1}{arXiv:2607.23980v1} (2026).

\bibitem{hoeffding}
W. Hoeffding, Probability inequalities for sums of bounded random variables,
\emph{J. Amer. Statist. Assoc.} \textbf{58} (1963), 13--30.
\href{https://doi.org/10.1080/01621459.1963.10500830}{doi:10.1080/01621459.1963.10500830}.

\bibitem{hs}
W. Hoeffding and S. S. Shrikhande, Bounds for the distribution function
of a sum of independent, identically distributed random variables,
\emph{Ann. Math. Statist.} \textbf{26} (1955), 439--449.

\bibitem{hhl}
J. Hou, C. Hu and X. Liu, The Erd\H{o}s matching conjecture for 4-uniform
hypergraphs, \href{https://arxiv.org/abs/2605.26060v2}{arXiv:2605.26060v2}
(2026).

\bibitem{hls}
H. Huang, P.-S. Loh and B. Sudakov, The size of a hypergraph and its
matching number, \emph{Combin. Probab. Comput.} \textbf{21} (2012), 442--450.

\bibitem{JLR}
S. Janson, T. \L uczak and A. Ruci\'nski,
\emph{Random Graphs}, Wiley-Interscience, New York, 2000.

\bibitem{kallenberg_foundations_2002}
O. Kallenberg, \emph{Foundations of Modern Probability}, 2nd ed.,
Probability and Its Applications, Springer, New York, 2002.

\bibitem{katona}
G. O. H. Katona, A theorem of finite sets, in
\emph{Theory of Graphs} (Proc. Colloq., Tihany, 1966),
Academic Press, New York, and Akad\'emiai Kiad\'o, Budapest, 1968, 187--207.

\bibitem{kleitman}
D. J. Kleitman, Maximal number of subsets of a finite set no \(k\) of which
are pairwise disjoint, \emph{J. Combin. Theory} \textbf{5} (1968), 157--163.

\bibitem{kk}
D. Kolupaev and A. Kupavskii, Erd\H{o}s matching conjecture for
almost perfect matchings, \emph{Discrete Math.} \textbf{346} (2023), 113304.

\bibitem{kruskal}
J. B. Kruskal, The number of simplices in a complex, in
\emph{Mathematical Optimization Techniques}, University of California Press,
1963, 251--278.

\bibitem{kyprianou2006introductory}
A. E. Kyprianou,
\emph{Introductory Lectures on Fluctuations of L\'evy Processes with Applications},
Universitext, Springer, Berlin, 2006.

\bibitem{last2014perturbation}
G. Last, Perturbation analysis of Poisson processes,
\emph{Bernoulli} \textbf{20} (2014), no.~2, 486--513.
\href{https://doi.org/10.3150/12-BEJ494}{doi:10.3150/12-BEJ494}.

\bibitem{last2018lectures}
G. Last and M. Penrose, \emph{Lectures on the Poisson Process},
Institute of Mathematical Statistics Textbooks, vol.~7,
Cambridge University Press, 2018.

\bibitem{ling}
Z. Ling, On Samuels' conjecture,
\href{https://arxiv.org/abs/2608.18392v2}{arXiv:2608.18392v2} (2026).

\bibitem{lm}
T. \L uczak and K. Mieczkowska, On Erd\H{o}s' extremal problem on matchings
in hypergraphs, \emph{J. Combin. Theory Ser. A} \textbf{124} (2014), 178--194.

\bibitem{lms}
T. \L uczak, K. Mieczkowska and M. \v{S}ileikis, On maximal tail probability
of sums of nonnegative, independent and identically distributed random
variables, \emph{Statist. Probab. Lett.} \textbf{129} (2017), 12--16.

\bibitem{mp}
R. R. Martin and B. Patk\'os, A note on the Erd\H{o}s matching conjecture,
\emph{Studia Sci. Math. Hungar.} \textbf{62} (2025), 63--69.

\bibitem{massart}
P. Massart, The tight constant in the Dvoretzky--Kiefer--Wolfowitz inequality,
\emph{Ann. Probab.} \textbf{18} (1990), 1269--1283.
\href{https://doi.org/10.1214/aop/1176990746}{doi:10.1214/aop/1176990746}.

\bibitem{o2014analysis}
R. O'Donnell, \emph{Analysis of Boolean Functions},
Cambridge University Press, 2014.

\bibitem{papapantoleon2008introduction}
A. Papapantoleon, An introduction to L\'evy processes with applications
in finance, \href{https://arxiv.org/abs/0804.0482}{arXiv:0804.0482} (2008).

\bibitem{samuels}
S. M. Samuels, On a Chebyshev-type inequality for sums of independent
random variables, \emph{Ann. Math. Statist.} \textbf{37} (1966), 248--259.

\bibitem{ken1999levy}
K.-i. Sato, \emph{L\'evy Processes and Infinitely Divisible Distributions},
Cambridge Studies in Advanced Mathematics, vol.~68,
Cambridge University Press, 1999.

\bibitem{schilling2016introduction}
R. L. Schilling, An introduction to L\'evy and Feller processes,
Advanced Courses in Mathematics--CRM Barcelona 2014,
\href{https://arxiv.org/abs/1603.00251}{arXiv:1603.00251} (2016).

\bibitem{EB}
Y. Shenfeld and R. van Handel, The equality cases of the Ehrhard--Borell inequality,
\emph{Adv. Math.} \textbf{331} (2018), 339--386.
\href{https://doi.org/10.1016/j.aim.2018.04.013}{doi:10.1016/j.aim.2018.04.013}.

\end{thebibliography}
\end{document}